\documentclass[reqno,11pt]{amsart}
\usepackage{amsfonts,amsmath,amssymb,amsthm}
\usepackage[margin=2.75cm,heightrounded]{geometry}
\IfFileExists{nccmath.sty}{\usepackage{nccmath}}{}
\IfFileExists{cite.sty}{\usepackage{cite}}{}
\IfFileExists{dvipsnam.def}{\usepackage[dvipsnames]{xcolor}}{\usepackage{xcolor}}
\usepackage[colorlinks=true]{hyperref}
\hypersetup{
	citecolor=red,
	linkcolor=blue,
	pdftitle={Global minimizers of the Ginzburg-Landau equation},
	pdfauthor={Yong Liu, Leiga Zhao}
}
\newtheorem{theorem}{Theorem}[section]
\newtheorem{lemma}[theorem]{Lemma}

\newtheorem{prop}[theorem]{Proposition}
\newtheorem{cor}[theorem]{Corollary}
\theoremstyle{definition}

\theoremstyle{remark}

\numberwithin{equation}{section}
\allowdisplaybreaks
\newcommand{\R}{\mathbb{R}}
\newcommand{\C}{\mathbb{C}}

\DeclareMathOperator{\Div}{div}

\newcommand{\Z}{\mathbb{Z}}
\newcommand{\Hs}{\mathcal{H}}
\newcommand{\eps}{\varepsilon}
\newcommand{\weak}{\rightharpoonup}
\newcommand{\restr}{\mathbin{\vrule height 1.4ex width .08ex depth 0pt
  \vrule height .08ex width .8ex depth 0pt}}
\newcommand{\spt}{\operatorname{spt}}
\newcommand{\proj}{\Pi}
\newcommand{\e}{\mathrm{e}}
\newcommand{\diam}{\operatorname{diam}}
\newcommand{\tr}{\operatorname{tr}}
\newcommand{\dist}{\operatorname{dist}}
\newcommand{\ar}{\operatorname{arg}}
\newcommand{\area}{\mathcal{L}^2}
\newcommand{\av}{\operatorname{av}}
\newcommand{\im}{\operatorname{Im}}
\newcommand{\SU}{\mathrm{SU}}
\newcommand{\GL}{\mbox{Ginzburg--Landau}}
\newcommand{\Vc}{\mathcal{C}}
\newcommand{\rh}[1]{\markboth{#1}{#1}}
\providecommand{\cal}{\mathcal}

\makeatletter
\renewcommand{\maketag@@@}[1]{\hbox{\m@th\normalsize\normalfont#1}}
\makeatother

\author{Yong Liu}
\address[Yong Liu]{School of Mathematics and Statistics,
	Beijing Technology and Business University, Beijing, China}
\email{yliumath@btbu.edu.cn}

\author{Leiga Zhao}
\address[Leiga Zhao]{School of Mathematics and Statistics,
	Beijing Technology and Business University, Beijing, China}
\email{zhaolg@btbu.edu.cn}
\title{Global minimizers of the Ginzburg-Landau equation}

\begin{document}

\begin{abstract}
We study entire solutions of the  \GL\ equation. In $\R^4$, we show that a global minimizer with natural energy growth has to be constant or the standard 2d vortex of degree $1$ or $-1$. In $\R^8$, we construct nontrivial global minimizers.
\end{abstract}

\maketitle

\section{Introduction}\label{intro}
\rh{Global minimizers in dimensions four and eight}

We consider the \GL\ equation
\begin{equation}\label{gl}
 -\Delta u=u(1-|u|^2),\qquad u\colon\R^n\longrightarrow\C .
\end{equation}
The energy of \(u\) in an open set \(\Omega\) is
\[
 E(u,\Omega)=\int_\Omega\left(\frac12|Du|^2+\frac14(1-|u|^2)^2\right)\,dx .
\]
We call \(u\in H^1_{\rm loc}(\R^n,\C)\cap L^4_{\rm loc}(\R^n,\C)\)
a \emph{global minimizer} if, for every ball \(B\subset\R^n\),
\[
 E(u,B)\le E(u+\varphi,B)
 \qquad\text{for all }\varphi\in H^1_0(B,\C)\cap L^4(B,\C).
\]

Let us first recall the 2d vortex
\[
 U(r\e^{i\theta})=F(r)\e^{i\theta},\qquad
 F(0)=0,\quad \lim_{r\to\infty}F(r)=1 .
\]
Here \(F\) is the positive increasing solution of the radial
equation studied by Herv\'e--Herv\'e \cite{HH}.

Sandier \cite{Sand} proved that every global minimizer in
\(\R^2\) has finite potential energy.
For any solution in \(\R^2\) with this property and degree \(d\)
at infinity, Brezis--Merle--Rivi\`ere
\cite[Theorem 1 and Remark 1.1]{BMR} proved that
\[
                  \int_{\R^2}\frac{(1-|u|^2)^2}{4}\,dy
                       =\frac{\pi d^2}{2}.
\]
Mironescu \cite{Mir} proved radial symmetry for nonconstant
global minimizers in \(\R^2\). Up to translations, orthogonal transformations and a
constant phase, the only such minimizer is \(U\).

For the boundary value \(y/|y|\) on \(\partial B_R^2\),
Chen--Liu--Wei--Yang \cite{CLWY} proved minimality of the radial
solution by studying its quotient with the radial solution in the
plane. This answers a question of Brezis
\cite[Open Problem 2.2]{Brezis}. Ignat--Nguyen \cite{IN} obtained uniqueness of the radial
minimizer in the unit ball of \(\R^n\) for maps into \(\R^n\) with
the identity trace. For entire solutions in the plane,
Chen--Wei--Yan--Yang \cite{CWYY} proved that \(|u(y)|\to1\)
implies finite potential energy. This condition allows nonradial
solutions of higher degree \cite{CLWY2}. The second variation at
radial vortices was studied in \cite{DFK,DLMWY}. Under the same
condition at infinity, Liu--Zhao \cite{LZ} classified the stable
solutions in the plane.

By slicing, \(U\) extends to a global minimizer in every
dimension \(n\ge2\). We call \(u\) a \emph{2d vortex} if, up to
a translation, an orthogonal change of coordinates and a constant phase,
\[
 u(x,y)=U(y),\qquad (x,y)\in\R^{n-2}\times\C .
\]
Its zero set is an affine plane of codimension two. Since
\(E(U,B_R^2)=\pi\log R+O(1)\) by \cite[Lemma A.1]{GPS},
integration on the normal disks gives
\[
 E(u,B_R)=\pi\omega_{n-2} R^{n-2}\log R+O(R^{n-2}),
 \qquad \omega_k=|B_1^k|,\quad \omega_0=1 .
\]
This suggests measuring the energy of a global minimizer by
\[
 D(R)=\frac{E(u,B_R)}{\pi\omega_{n-2}R^{n-2}\log R},\qquad R>1 .
\]
For a 2d vortex, \(D(R)\to1\).

Farina \cite{Far} proved constancy in dimensions three and four
under the hypothesis \(|u(z)|\to1\) as \(|z|\to\infty\).
Note that a bound on \(D\) allows the modulus to vanish on an unbounded set.
In dimension three Sandier--Shafrir \cite[Theorems 1.1 and 1.2]{SS}
related small modulus at the center of a ball to a lower bound
on its energy. In particular,
\[
         \liminf_{R\to\infty}\frac{E(u,B_R)}{R\log R}<2\pi
                \quad\Longrightarrow\quad u\ \text{is constant}.
\]
Equality holds for a 2d vortex. The next question concerns
all finite values of the lower limit, including those large enough
to allow several sheets of vortices.

Let us now consider the rescaling \(v_R(z)=v(Rz)\). For \(\eps>0\) set
\[
 E_\eps(v,\Omega)=\int_\Omega\left(\frac12|Dv|^2+
           \frac{(1-|v|^2)^2}{4\eps^2}\right)\,dz .
\]
Writing \(e_\eps(v)\) for the integrand and \(e=e_1\), we have
\[
 E_{1/R}(v_R,\Omega)=R^{2-n}E(v,R\Omega),\qquad
 e_{1/R}(v_R)(z)=R^2 e(v)(Rz).
\]
The associated \((n-2)\)-dimensional current is
\[
 j(v)=\im(\bar v\,dv),\qquad T(v)=\frac1{2\pi}\star d j(v),
\]
where $\star$ is Hodge star operator. Thus for every smooth compactly supported \((n-2)\)-form \(\xi\),
\[
 \langle T(v),\xi\rangle=\frac1{2\pi}\int_{\R^n}d j(v)\wedge\xi .
\]
For a 2d vortex, \(T(v_R)\) converges to the current of the
oriented plane through the origin parallel to its zero set.

On a 2d domain with fixed boundary values,
Bethuel--Brezis--H\'elein \cite{BBH93,BBH} determined the limiting
vortices and their renormalized energy. For points \(p_i\) of
degree one, the interaction term is
\[
                         -2\pi\sum_{i<j}\log|p_i-p_j|.
\]
The lower bounds in \cite{Jer,Sa} control the energy of disks
carrying a given degree. In higher dimensions the degrees on
transverse disks enter the weak Jacobian of the map \cite{JS}.
For the relation between boundary degrees, liftings and lengths
of connections in dimension three, see \cite{BBM}.

Lin--Rivi\`ere \cite{LR} studied the convergence of minimizers
to currents of codimension two. Alberti--Baldo--Orlandi
\cite[Theorem 1.1]{ABO} proved compactness and computed the
limit in the sense of \(\Gamma\) convergence. On a bounded
Lipschitz domain \(\Omega\), the limiting energy of an integral
boundary \(T\) is its area with multiplicity,
\[
 T(v_\eps)\to T\ \text{in flat norm}\quad\Longrightarrow\quad
 \liminf_{\eps\downarrow0}
    \frac{E_\eps(v_\eps,\Omega)}{\pi|\log\eps|}\ge\|T\|(\Omega).
\]
For each such \(T\) a sequence attains the bound.
Observe that when we dilate a single global minimizer, both
the radius and the trace change. Under local logarithmic energy
bounds, Baldo--Orlandi--Weitkamp \cite{BOW} proved subsequential
convergence of the Jacobians to a locally minimizing current.
The weak limit of \(j(v_R)/\sqrt{\log R}\) may also contribute
to the energy where the limiting current vanishes. We determine
this contribution in Proposition~\ref{local}.

The estimates of \cite{BBO00,BBO,BOS} control concentration for
solutions of the equation. Pigati--Stern \cite{PS} obtained the
sharp lower bound at points of small modulus and constructed
critical points with nonintegral limiting density. For local
minimizers in bounded domains in dimension three, see
\cite{MSZ}. When several filaments approach one line,
Contreras--Jerrard \cite{CJ} derived an energy in which the
Dirichlet integral of the transverse positions competes with
their logarithmic interaction. Their transverse scale is
\(|\log\eps|^{-1/2}\). D\'avila--del Pino--Medina--Rodiac
\cite{DPMR} constructed entire solutions with interacting helical
filaments. In dimension four the transverse positions depend
on two variables. They can exchange labels around a circle.

The geometry of the limiting current changes in dimension four.
A minimizing integral cone of dimension one is a line with an
integer weight. In dimension two isolated singularities are
possible \cite{Chang,DL}. By Morgan \cite{Morgan}, the oriented
planes in a minimizing cone of dimension two in \(\R^4\) are
complex lines for a common orthogonal complex structure.
Conversely, the K\"ahler form calibrates their sum with positive
integer weights \cite{HL}. In particular, each surface
\[
                  \{(z_1,z_2)\in\C^2:z_1z_2=a\},\qquad a\in\C,
\]
minimizes area for its own boundary. At \(a=0\) the two coordinate
planes meet at right angles. For \(a\ne0\) the surface is smooth
and has the same cone at infinity. Both surfaces thus have the same leading area term at infinity.

In the magnetic problem Liu--Ma--Wei--Wu \cite{LMWW} constructed
a solution vanishing on the coordinate planes and a family of
solutions concentrating near dilations of the smooth surface,
up to a rigid motion. Liu--Wei--Ye \cite[Theorem 1.1]{LWY}
proved stability for the family obtained by gluing. For magnetic
solutions near minimal surfaces in a hyperplane of \(\R^4\),
see Badran--del Pino \cite{BdP}.

For the abelian Higgs model at critical coupling, Pigati--Stern
\cite{PSH} proved that, as \(\eps\to0\), the normalized energy
measures of critical points on a closed manifold with uniformly
bounded energy converge along a subsequence to the weight of a
stationary integral varifold of codimension two.
De Philippis--Halavati--Pigati \cite[Theorem 9.1]{DHP} proved
the following rigidity result in dimension four. Let \((u,\nabla)\)
be an entire critical point of the same model with \(\eps=1\)
and \(u(0)=0\). If
\[
 \lim_{R\to\infty}\frac{1}{\pi R^2}
 \int_{B_R}\left(|\nabla u|^2+|F_\nabla|^2+
                   \frac{(1-|u|^2)^2}{4}\right)\,dx
 \le 2\pi+\tau_0
\]
for a sufficiently small \(\tau_0>0\), then, up to a change of gauge,
\((u,\nabla)\) is the pullback of the standard degree-one vortex
or its conjugate by an orthogonal projection onto a 2d subspace.

The proof relies on the decay estimate in \cite[Theorem 1.4]{DHP}.
The excess splits into the tilt
\(\mathbf E_1(R,P)\) relative to a plane \(P\) and the error
in the vortex equations on the normal slices. Here
\(2\pi R^2\mathbf E_1(R,P)\) is the integral over \(B_R\) of the
sum of the squares of the covariant derivatives along \(P\) and
the curvature components with at least one index along \(P\).

To estimate the tilt, the authors use the stress tensor to
approximate the centers of vorticity on the normal slices by
a harmonic map. Its differential at the origin determines
a better plane at a smaller scale. Iterating the resulting
estimate in dimension four, they obtain
\[
             \lim_{R\to\infty} R^2\min_P\mathbf E_1(R,P)=0 .
\]
Passing to a limit of the minimizing planes, they conclude that
all these tangential derivatives and curvature components vanish.

A quadratic bound on the energy alone allows other global
minimizers. Badran \cite[Theorems 1 and 2]{Bad} proved that
every stable solution in \(\R^4\) at critical coupling with
quadratic energy growth satisfies the Bradlow equations for
some constant orthogonal complex structure. Conversely, every
holomorphic curve of quadratic area growth occurs as the zero
set of a solution of these equations with quadratic energy growth.
By the identity in \cite[(1.2)]{Bad}, these
solutions minimize the energy under compactly supported variations
of both the section and the connection. In particular, for every
\(a\in\C\), the curve \(\{z_1z_2=a\}\) is the zero set of a
magnetic global minimizer. In \eqref{gl} the phase contributes
logarithmic energy far from the zeros. A variation of the surface
must therefore control the phase all the way to the fixed trace.

The second example lies in \(\C^4\). We use the unitary
coordinates on \(\C^{2\times2}\) given by
\begin{equation}\label{matrix}
 X=\frac1{\sqrt2}
 \begin{pmatrix}z_1+i z_2&z_3+i z_4\\-z_3+i z_4&z_1-i z_2\end{pmatrix},
 \qquad 2\det X=\sum_{j=1}^4 z_j^2 .
\end{equation}
Let \(\Vc=\{X:\det X=0\}\), oriented by its complex structure.
The form \(\omega^3/3!\) calibrates both \(\Vc\) and the smooth
levels of the determinant, where \(\omega\) is the Euclidean
K\"ahler form. The two cones \(\{z_1z_2=0\}\) and \(\Vc\) have
density two. The question is which of them can arise by dilating
a single global minimizer.

Our first result in this paper is:

\begin{theorem}\label{finite}
Let \(u\colon\R^4\to\C\) be a global minimizer. Suppose that
\[
 \liminf_{R\to\infty}\frac{E(u,B_R)}{R^2\log R}<\infty .
\]
Then \(u\) is a constant of modulus one or a 2d vortex.
\end{theorem}

For the nonconstant maps in Theorem~\ref{finite} the zero set
is an affine plane and \(D(R)\to1\). Whether minimality alone
implies the growth hypothesis remains open here. We give two
geometric criteria in Propositions~\ref{smallslab} and~\ref{angzero}.

In dimension eight the determinant cone occurs at every sequence
of scales tending to infinity. We use a solution \(\Psi\) with
a prescribed zero set to construct the minimizer \(u\).

\begin{theorem}\label{eight}
There exist a global minimizer \(u\colon\R^8\to\C\) and
a smooth entire solution \(\Psi\) of \eqref{gl} such that
\(\Psi^{-1}(0)=\Vc\) and
\begin{equation}\label{pin}
              \int_{\R^8}\frac{|u-\Psi|^2}{1+|X|^2}\,dX<\infty .
\end{equation}
For both \(v=u\) and \(v=\Psi\), as \(R\to\infty\),
\begin{equation}\label{lim}
 \frac{R^2 e(v)(R\,\cdot)}{\pi\log R}\,dX
    \weak \Hs^6\restr\Vc,\qquad
 \frac{E(v,B_R)}{R^6\log R}\longrightarrow\frac{\pi^4}{3}
\end{equation}
and
\begin{equation}\label{current}
 T(v_R)\longrightarrow [\Vc]\qquad\text{locally in flat norm}.
\end{equation}
Moreover \(u\) is nonconstant and
\(u(\cdot+ta)=u\) for every \(t\in\R\) implies \(a=0\).
\end{theorem}

The limiting current has multiplicity one and
\(\Hs^6(\Vc\cap B_1)=\pi^3/3=2\omega_6\). Its support has just
one singular point. Invariance of \(u\) along a line would
imply the same invariance for this support. We emphasize that
the identity \(\Psi^{-1}(0)=\Vc\) concerns the auxiliary solution
\(\Psi\). The location of the zeros of the minimizer \(u\) near
the origin remains open.

Let us record a consequence of Theorems~\ref{finite} and~\ref{eight}.

\begin{cor}\label{interval}
The least dimension in which a nonconstant global minimizer
other than a 2d vortex can satisfy
\(\liminf_{R\to\infty}D(R)<\infty\) lies between five and eight,
inclusive. In every \(n\ge8\) there is such a minimizer with \(D(R)\to2\).
For \(n\ge4\), every nonconstant global minimizer with finite
lower limiting density and \(n-4\) independent directions of
translation invariance is a 2d vortex.
\end{cor}

Let us outline the proof of Theorem~\ref{finite}. We first show
that \(D(R)\) has an integer limit \(q\). At \(q=1\) the proof of
Proposition~\ref{height} is related to the harmonic approximation
in \cite{DHP}. We argue by contradiction and choose scales at
which the height is too large. By the stress tensor identity,
the normalized first moment of the energy on the normal slices
converges to a harmonic function of subquadratic growth. This
function is affine, so a rotation improves the height estimate
at the chosen scales. We obtain a fixed plane such that, for
every \(0<\alpha<1\), the zeros in \(B_R\) lie within
\(C_\alpha R^\alpha\) of this plane.

The remaining difficulty comes from the translations of \(U\).
By the formula for \(U\) and \cite[Lemma A.1]{GPS},
\[
      \int_{B_L^2}|\partial_{y_j}U|^2\,dy
          =\pi\log L+O(1),\qquad j=1,2 .
\]
We subtract the energy of \(U\) on each normal disk and let its
radius tend to infinity. This defines the renormalized energy
\(W\) of the slice \cite{GPS}. With \(x\) along the limiting
plane and \(y\) normal to it, we consider
\[
 \mathcal F(R)=\int_{B_R^2}\left(
 W(u(x,\cdot))+\frac12\int_{\R^2}|D_xu(x,y)|^2\,dy\right)\,dx .
\]
As in the excess of \cite{DHP}, the two nonnegative terms
measure the error on the normal slices and the variation along
the plane. For \(|y|>|a|\), the first Fourier mode of
\(\arg(y-a)-\arg y\) determines \(a\). Summing the corresponding
estimates over disjoint annuli, we obtain the factor \(\log R\)
in \eqref{dipole} that accounts for the growth of the translation
modes. In Section~\ref{one} we use minimality with two different
extensions of the boundary data to obtain
\[
 \mathcal F(r)\le (r/R)^\delta\mathcal F(R),\qquad
 \mathcal F(R)\le C_\alpha R^{2\alpha}\log R
 \qquad\text{for } R\ge r\gg1 .
\]
Here \(\delta>0\) is independent of the small exponent \(\alpha\).
Taking \(2\alpha<\delta\) and letting \(R\to\infty\), we obtain
\(\mathcal F(r)=0\). Thus \(D_xu=0\) and the normal slice is a
2d vortex by \cite[Proposition 2]{GPS}.

For \(q\ge2\) the area alone cannot distinguish the possible
cones. Near a plane of higher multiplicity we rescale the normal
variables by \(R/\sqrt{\log R}\). Varying the constant coefficient
of the polynomial whose roots are the resulting positions lowers
their limiting energy, even if they exchange labels. For distinct
planes the stress tensor controls the angles. We then smooth the
intersection and extend the change to the exterior with the
original trace. The leading terms cancel. For the perpendicular
pair the remaining change of normal scale contributes
\[
              -2\pi\int_\C\log\sqrt{1+|x|^{-4}}\,dx=-\pi^3 .
\]
This strict decrease concerns global minimality. Linear stability
is a separate question.

For Theorem~\ref{eight} we instead prove a positive lower bound
for the change of energy outside a ball. On surfaces obtained
by varying the two singular values and the normal angle, the
2d vortex estimate controls all variations except for its
symmetries. The angular energy controls the translations.
By Proposition~\ref{ext8} we obtain \eqref{pin} on passing to
the limit on expanding balls. Proposition~\ref{bestext} determines
the optimal constant in the exterior inequality.

This paper is organized as follows. Sections~\ref{firstsec}--\ref{manysec}
treat density one, density two and arbitrary finite density in
dimension four. Section~\ref{detsec} contains the construction in dimension
eight, and Appendix~\ref{append} treats interpolation between traces.

\section{Compactness and rigidity at the first energy level}\label{firstsec}
\rh{The first energy level}

We first recall the 2d vortex estimates and determine the
density at infinity in dimensions three and four. At density one,
Proposition~\ref{height} reduces the problem to a variation on
cylinders. We then relate the height to the normal degree in
dimension four.

\subsection{The 2d vortex and the density at infinity}\label{prelim}

We write \(D_r=B_r^2\) and use the real scalar product on \(\C\).
In the density formulas below \(m=n-2\).
Recall from \cite[Lemma A.1]{GPS} that, as \(r\to\infty\),
\[
 1-F(r)=\frac1{2r^2}+O(r^{-4}),\quad
 F'(r)=O(r^{-3}),\quad E(U,D_r)=\pi\log r+\gamma+o(1).
\]
We write \((\tau_c U)(y)=U(y-c)\).
For \(v\in H^1_{\rm loc}(\R^2,\C)\), set
\[
 \|v\|_{\mathcal H}^2=\int_{\R^2}
       \big(|D(v\bar U)|^2+(1-|U|^2)|Dv|^2\big)\,dy,\qquad
 \mathcal E=\{v:\|v\|_{\mathcal H}<\infty,\ 1-|v|^2\in L^2\}.
\]
By Gravejat--Pacherie--Smets \cite[Propositions 1 and 2]{GPS},
for \(v\in\mathcal E\) and \(|\lambda|=1\),
\[
 \begin{aligned}
 W(v)&=\lim_{M\to\infty}\int_{D_M}\big(e(v)-e(U)\big)\,dy
       =W(\lambda v(\cdot+c))\ge0,\\
 W(v)&=0\quad\Longleftrightarrow\quad
 v\in\{\lambda \tau_c U:c\in\C,\ |\lambda|=1\}.
 \end{aligned}
\]
Note that the weight in \(\mathcal H\) is fixed at the origin.
Thus the translation acts on \(v\) in the distance
\[
 d_U(v)=\inf_{c\in\R^2,\ |\lambda|=1}
 \left(\|v(\cdot+c)-\lambda U\|_{\mathcal H}
              +\||v(\cdot+c)|^2-|U|^2\|_2\right).
\]
By \cite[Theorem 1]{GPS} there are \(c_*,C>0\) such that
\begin{equation}\label{orb}
 v\in\mathcal E,\quad d_U(v)<c_*
                  \quad\Longrightarrow\quad d_U(v)^2\le C W(v).
\end{equation}
The centered slices used in Lemma~\ref{coerc} form a relatively
compact family. For Section~\ref{pl8}, where the supports may
grow, we prove compactness separately.

We also need an estimate on disks with perturbed boundary values. Set \(a=\eps/b\to0\). After a constant change of phase
suppose
\[
 v(b\e^{i\theta})=\rho(\theta)\e^{i(\theta+q(\theta))},\qquad
 \|\rho-1\|_\infty=O(a^2),\quad
 \|\rho'\|_\infty=O(a),\quad \|q\|_{C^1}=o(1).
\]
Then, uniformly under these bounds,
\begin{equation}\label{cdisk}
                  E_\eps(v,D_b)\ge\pi\log(b/\eps)+\gamma-o(1).
\end{equation}
Indeed, in units of \(b\), extend the map on \(1<r<2\) by
\[
 V(r,\theta)=\big[(2-r)\rho(\theta)+(r-1)F(r/a)\big]\,
                 \e^{i(\theta+(2-r)q(\theta))}.
\]
The estimates on \(F,F'\) and minimality of \(U\)
\cite[Theorem A, Lemma A.1]{GPS} imply
\[
 \begin{aligned}
 E_a(V,D_2\setminus D_1)
       &=\pi\log2+O(a^2+\|q\|_{C^1}+\|q\|_{C^1}^2),\\
 E_\eps(v,D_b)&\ge E(U,D_{2/a})-E_a(V,D_2\setminus D_1).
 \end{aligned}
\]
For the matching upper bound with trace \(\e^{i\theta}\), choose
\(0\le\chi\le1\) smooth, zero on \([0,1/2]\) and one near
\([1,\infty)\). For \(H\ge1\) define the truncated vortex
\[
 U^H(r\e^{i\theta})=[F(r)+\chi(r/H)(1-F(r))]\e^{i\theta}.
\]
Applying the same estimates on \(H/2<r<H\), we get
\[
 \gamma_H=E(U^H,D_H)-\pi\log H\longrightarrow\gamma,\qquad
 \sup_{H\ge1}\int_\C(1-|U^H|^2)^2\,dy<\infty .
\]
In particular
\[
 \min_{v|_{\partial D_H}=\e^{i\theta}} E(v,D_H)
             =\pi\log H+\gamma+o(1).
\]

For \(p\in\R^n\), let \(D_p(R)\) be the density \(D(R)\) of
Section~\ref{intro} with \(B_R\) replaced by \(B_R(p)\). We write
\[
 V_\eps(v)=\frac{(1-|v|^2)^2}{4\eps^2},\qquad
 \mu_\eps(v)=\frac{e_\eps(v)}{\pi|\log\eps|}\,dx\quad(0<\eps<1),
\]
so that \(\mu_{1/R}(u_R)(B_1)=\omega_m D(R)\).
For a weak minimizer, \(\Delta|u|\ge-|u|\) and the local
boundedness theorem \cite[Chapter 8]{GT} imply
\(u\in L^\infty_{\rm loc}\). By elliptic regularity and
\cite[Theorem 3]{Ma} we obtain
\[
 u\in C^\infty,\qquad |u|\le1,\qquad
 \sup_{p\in\R^n}\|D^k u\|_{L^\infty(B_1(p))}\le C_{k,n}.
\]
We use the local convergence theorem of Baldo--Orlandi--Weitkamp
\cite{BOW} and determine the additional term in the energy measure.

\begin{prop}\label{local}
Let \(n\ge3\), \(\eps_k\downarrow0\), \(L_k=|\log\eps_k|\), and let
\(u_k\) minimize \(E_{\eps_k}\) against compactly supported changes
in an open set \(\Omega\subset\R^n\). Assume \(|u_k|\le1\) and
\(E_{\eps_k}(u_k,K)=O_K(L_k)\) on every compact subset. After
passing to a subsequence,
\[
 T(u_k)\to T\ \text{locally in flat norm},\qquad
 \frac{j(u_k)}{\sqrt{L_k}}\weak H\ \text{in }L^2_{\rm loc},\qquad
 \mu_{\eps_k}(u_k)\weak\|T\|+\frac{|H|^2}{2\pi}\,dx .
\]
Here \(H\) is a smooth closed and coclosed differential form of degree one.
The integral cycle \(T\) minimizes area against changes supported
in any cube compactly contained in \(\Omega\).
\end{prop}
\begin{proof}
By \cite{BOW} and \cite[Theorem 1.1(i)]{ABO}, along a subsequence on
an exhaustion, \(T(u_k)\to T\) locally in flat norm, \(T\) minimizes
area locally and \(\mu_{\eps_k}(u_k)\weak\mu\ge\|T\|\).
It remains to determine \(\mu-\|T\|\). Since \(|u_k|\le1\),
\[
 \frac{|j(u_k)|^2}{2\pi L_k}\,dx\le\mu_{\eps_k}(u_k),\quad
 \frac{j(u_k)}{\sqrt{L_k}}\weak H,\quad
 d^*j(u_k)=0,\quad \frac{dj(u_k)}{\sqrt{L_k}}\to0
                       \ \text{in distributions}.
\]
Thus \(dH=d^*H=0\). Lower semicontinuity and
\(\|T\|\perp\mathcal L^n\) imply
\begin{equation}\label{lower}
 \mu\ge\|T\|+\frac{|H|^2}{2\pi}\,dx .
\end{equation}

Take concentric cubes \(Q_r=(-r,r)^n\Subset D\Subset\Omega\) with
\(\|T\|(\partial Q_r)=0\). A translation of the center is understood.
On \(D\), \(H=df\) and \(T\) is an integral boundary. By
\cite[Theorem 1.1(ii)]{ABO}, there are \(v_k\) on \(D\) with
\[
 T(v_k)\to T\ \text{in the filling norm},\qquad
 \frac{E_{\eps_k}(v_k,D)}{\pi L_k}\to\|T\|(D).
\]
Projection \(\Pi\) onto the closed unit disk preserves these limits,
by the lower bound and
\[
 \|j(\Pi v_k)-j(v_k)\|_1
 \le C\|1-|v_k|^2\|_2\|Dv_k\|_2=O(\eps_k L_k).
\]
We may smooth on a smaller cube by approximation in \(H^1\) and
\(L^4\). The local lower bound and convergence of the total
energies imply
\[
 \mu_{\eps_k}(v_k)\weak\|T\|,\qquad
 j(v_k)/\sqrt{L_k}\weak0\quad\text{in }L^2_{\rm loc},
\]
since \(\|T\|\) is singular. To restore \(H\), set
\(b_k=\e^{i\sqrt{L_k}f}v_k\). Then
\[
 \begin{aligned}
 j(b_k)/\sqrt{L_k}&=j(v_k)/\sqrt{L_k}+|v_k|^2H\weak H,\\
 \mu_{\eps_k}(b_k)
 &=\mu_{\eps_k}(v_k)+\left(\frac{j(v_k)\cdot H}{\pi\sqrt{L_k}}
          +\frac{|v_k|^2|H|^2}{2\pi}\right)\,dx
 \weak \nu:=\|T\|+\frac{|H|^2}{2\pi}\,dx .
 \end{aligned}
\]
As \(dH=0\) and
\(\sqrt{L_k}\|(|v_k|^2-1)H\|_{L^1_{\rm loc}}=O(\eps_k L_k)\),
\(T(b_k)\to T\) locally in the filling norm of \cite[Section 2.5]{ABO}.
For the two fillings on the collar \(A\) of \(Q_r\) we therefore have
\[
 d(j(u_k)-j(b_k))=d\beta_k,\qquad |\beta_k|(A)=o(1).
\]
By Lemma~\ref{join} in Appendix~\ref{append},
\[
 \mu(Q_{r-\delta})\le\nu(\overline Q_{r+\delta})
      \quad\Longrightarrow\quad \mu(Q_r)\le\nu(Q_r)
                \quad\text{as }\delta\downarrow0 .
\]
 Together with \eqref{lower}
this proves the energy identity.
\end{proof}

Let us apply Proposition~\ref{local} to the dilations of a
single global minimizer. The growth at infinity determines the
density of the limiting current and excludes a nonzero harmonic form.

\begin{prop}\label{entire}
Let \(n\in\{3,4\}\). If \(u\) is a global minimizer in \(\R^n\) and
\[
                    \liminf_{R\to\infty}D(R)<\infty ,
\]
then \(D(R)\) has a limit \(q\in\Z_{\ge0}\). Every sequence
\(R_j\to\infty\) has a subsequence such that
\[
 T(u_{R_j})\to C,\qquad
 \mu_{1/R_j}(u_{R_j})\weak\|C\|
 \quad\text{locally in }\R^n,
\]
where \(C\) is an integral cone of density \(q\) which minimizes area.
For \(q>0\) the cone is a line of weight \(q\) in dimension three.
In dimension four it is a sum of oriented planes with positive
integer weights totaling \(q\). A singular blowdown requires
at least two distinct planes and hence
\[
 \lim_{R\to\infty}\frac{E(u,B_R)}{R^2\log R}\ge 2\pi^2
 \qquad (n=4).
\]
\end{prop}

\begin{proof}
For an area minimizing cycle \(T\) of dimension \(m\),
the tangent cone theorem \cite[Theorems 3.4 and 3.10]{DL} and
the classification in dimension two \cite{Morgan} imply
\[
 C\in\operatorname{Tan}(T,p)
 \quad\Longrightarrow\quad
 C=\sum_i k_i[P_i],\qquad
 \Theta^m(\|T\|,p)=\sum_i k_i\in\Z_{\ge0}.
\]
Here \(P_i\) are oriented \(m\) dimensional planes with positive
integer weights. For \(m=1\) a nonzero cone is a single weighted line.

At each center \(p\), by Bethuel--Orlandi--Smets
\cite[Proposition 2.5]{BOS} we have
\begin{equation}\label{monoGL}
 \frac{d}{dR}\big(R^{-m}E(u,B_R(p))\big)
  =R^{-m}\int_{\partial B_R(p)}|\partial_Ru|^2\,dS
   +2R^{-m-1}\int_{B_R(p)} V_1(u)\,dx\ge0 .
\end{equation}
Thus \(D_p(R)\log R\) is nondecreasing.

Suppose that the lower and upper limits of \(D\) differ. Choose a
noninteger \(a>0\) strictly between them and choose \(b>a\) below
the upper limit. There are \(s_j\to\infty\) with \(D(s_j)\ge b\).
Let \(R_j>s_j\) be the first subsequent radius with \(D(R_j)=a\).
Then
\[
 a\log R_j\ge b\log s_j,\qquad s_j/R_j\to0.
\]
For every fixed \(0<\rho<1\) and all sufficiently large \(j\),
\[
 a\le D(\rho R_j)\le a\,\frac{\log R_j}{\log(\rho R_j)}.
\]
Consequently
\begin{equation}\label{ratio}
 \mu_{1/R_j}(u_{R_j})(B_\rho)
 =\omega_m\rho^m\,D(\rho R_j)
    \frac{\log(\rho R_j)}{\log R_j}
 \longrightarrow a\omega_m\rho^m .
\end{equation}
On \(B_1\), Proposition~\ref{local} applies since the normalized total
energy is \(a\omega_m\). The limiting measure has the values on balls
in \eqref{ratio}, initially at continuity radii and then at every
\(0<\rho<1\). Its smooth part contributes \(O(\rho^n)\) near zero.
The minimizing current therefore has density \(a\) at zero,
contrary to integrality.

Thus \(D(R)\to q<\infty\). Applying Proposition~\ref{local} on
an exhaustion, we obtain \eqref{ratio} with \(q\) in place of
\(a\) for every \(\rho>0\). For fixed \(p\) and \(\rho>|p|\),
\[
 \mu(B_\rho)=q\omega_m\rho^m,\qquad
 |H(p)|^2\le\frac1{|B_\rho|}\int_{B_{2\rho}}|H|^2\,dx
                 \le C_n q\rho^{-2}\longrightarrow0 .
\]
In view of \(\|T\|(B_\rho)/\rho^m=q\omega_m\), we have equality
in the monotonicity formula \cite[Chapter 7]{Simon}. Hence \(T\)
is a cone and the density formula above implies \(q\in\Z_{\ge0}\).
\end{proof}

The following characterization is due to Morgan \cite{Morgan}.
The converse follows from the K\"ahler calibration \cite{HL}.

\begin{prop}\label{planes}
For a nonzero minimizing integral cone of dimension two in \(\R^4\)
there is an orthogonal complex structure for which all its oriented
planes are complex lines. Conversely, every such sum with positive
integer weights is minimizing.
\end{prop}

\subsection{Rigidity at density one}\label{one}

We now prove rigidity below the second energy level. In this
argument both the center and the radius of a ball may vary.

\begin{prop}\label{first}
Let \(u\) be a global minimizer in \(\R^n\), \(n=3,4\), with
\begin{equation}\label{small}
                  \liminf_{R\to\infty}D(R)<2 .
\end{equation}
Then \(u\) is a constant of modulus one or a 2d vortex.
\end{prop}

We first make the density estimate uniform in the center.
At density one this also determines the limit at points of small
modulus. For any map \(v\), write \(K_v=\{|v|\le1/2\}\) and put
\(K=K_u\).

\begin{lemma}\label{uniform}
Let \(u\) be a global minimizer in \(\R^n\), \(n=3,4\). Then
\begin{equation}\label{allballs}
 q=\liminf_{R\to\infty}D(R)<\infty
 \quad\Longrightarrow\quad
 \lim_{R\to\infty}\sup_{p\in\R^n}D_p(R)=q .
\end{equation}
If \(q<2\) and \(K\ne\varnothing\), then \(D_p(R)\to1\) uniformly
on \(K\). In this case, for any \(p_j\in K,\ R_j\to\infty\),
the rescaled energies
\(\mu_{1/R_j}(u(p_j+R_j\,\cdot))\) converge along a subsequence
to area on a plane of dimension \(m\) through the origin with
multiplicity one. The currents converge to that plane with an orientation.
\end{lemma}
\begin{proof}
For fixed \(p\), inclusion of balls and Proposition~\ref{entire}
imply \(D_p(R)\to q\). If \eqref{allballs} fails, choose
\(q<a<\min\{b,q+1\}\) and sequences satisfying
\[
 s_j\to\infty,\quad D_{p_j}(s_j)\ge b,\qquad
 R_j=\min\{R>s_j:D_{p_j}(R)=a\}.
\]
In view of \eqref{monoGL}, we have
\[
 a\log R_j\ge b\log s_j,\qquad
 a\le D_{p_j}(\rho R_j)\le a\frac{\log R_j}{\log(\rho R_j)}
       \quad\text{for }s_j/R_j<\rho<1.
\]
Thus \(s_j/R_j\to0\). Applying \eqref{ratio} at \(p_j\) gives
\(a\in\Z\), contrary to \(q<a<q+1\).

Under \eqref{small}, \(q\le1\). If \(K\ne\varnothing\),
Pigati--Stern \cite[Corollary 1.7]{PS} imply
\[
       1-o(1)\le \inf_{p\in K}D_p(R)
        \le\sup_p D_p(R)\le1+o(1).
\]
For \(p_j\in K\) we therefore have \(\mu(B_\rho)=\omega_m\rho^m\)
for every \(\rho>0\). As in Proposition~\ref{entire}, \(H=0\)
and the limit is a plane of multiplicity one
\cite[Corollary 11.1]{DL}.
\end{proof}

If \(K=\varnothing\), write \(u=\rho\e^{i\varphi}\) globally. By
Lemma~\ref{uniform} and Poincar\'e's inequality,
\[
 \Div(\rho^2D\varphi)=0,\quad \tfrac14\le\rho^2\le1,\qquad
 \frac{1}{|B_R|}\int_{B_R}|\varphi-\varphi_{B_R}|^2\,dx
 \le CR^{2-n}E(u,B_R)\le C\log R .
\]
By the interior H\"older estimate \cite[Chapter 8]{GT} we obtain
\[
 \operatorname{osc}_{B_r}\varphi
 \le C(r/R)^\alpha\sqrt{\log R}\longrightarrow0
 \qquad (r\text{ fixed},\ R\to\infty).
\]
Since \(\Delta(1-\rho)=\rho(1+\rho)(1-\rho)\ge\tfrac34(1-\rho)\),
the maximum principle on \((-R,R)^n\) gives
\[
 0\le1-\rho(x)\le\sum_{i=1}^n
       \frac{\cosh(\sqrt3\,x_i/2)}{\cosh(\sqrt3\,R/2)}
       \longrightarrow0.
\]

For \(n=3\), the extension \(\widetilde u(x,z)=u(x)\) minimizes
by slicing.
For \(p\in K\), Fubini's theorem and Lemma~\ref{uniform} give
\[
 \frac{E(\widetilde u,B_R(p,0))}{R^2\log R}
 =\int_{-1}^1\frac{E(u,B_{R\sqrt{1-s^2}}(p))}{R\log R}\,ds
 \longrightarrow 2\pi\int_{-1}^1\sqrt{1-s^2}\,ds=\pi^2 .
\]
Here \eqref{allballs} and smoothness at bounded radii justify
dominated convergence. Since \(\partial_z\widetilde u=0\), the vortex plane
in dimension four contains the added direction. Henceforth
\(n=4\) and \(K\ne\varnothing\).

For \(v(z)=u(p+Rz)\), \(R\ge1\), put \(\eps=1/R\).
The stress tensor \(S=e_\eps(v)I-Dv^T Dv\) satisfies \(\Div S=0\).

Fix a smooth radial mollifier \(\xi\), supported in \(B_1\) with
integral one, and write \(\xi_s=s^{-4}\xi(\cdot/s)\).
The next estimates control the unscaled phase gradient.
The use of arbitrarily large balls eliminates a harmonic term.

\begin{lemma}\label{phase}
Uniformly for all centers \(a\) and \(s\ge 2\eps\), one has
\[
 \int_{B_s(a)}V_\eps(v)\,dz\le C s^2,\qquad
 \int_{B_s(a)}|j(v)|\,dz\le C s^3.
\]
If \(s\ge 2\eps\) and \(B_{2s}(a)\cap K_v=\varnothing\), write
\(v=\rho\exp(\mathrm i\varphi)\) there. At the center,
\begin{equation}\label{away}
 s|D\varphi|+\frac{s^2}{\eps^2}(1-\rho)
       +\frac{s^2}{\eps}|D\rho|\le C,\qquad
 s\,|j(v)(a)-(\xi_{s/4}*j(v))(a)|\le C\eps/s .
\end{equation}
In particular \(e_\eps(v)(a)\le C/s^2\).
\end{lemma}

\begin{proof}
By Lemma~\ref{uniform} and the uniform bound for \(|Du|\)
from the equation,
\(E_\eps(v,B_{4s}(a))\le Cs^2\log(s/\eps)\) for \(s\ge2\eps\).
On rescaling by \(s\), the potential estimate of
Bethuel--Orlandi--Smets \cite{BOS}, in the form
\cite[Proposition A.5]{PS}, gives the first bound when
\(s/\eps\) is large. The other ratios are covered by
\(V_\eps\le1/(4\eps^2)\).

Put \(j=j(v)\). Choose a smooth function \(g\) on \([0,1]\)
equal to \(1/r\) for \(r\ge1/4\), and define
\[
 b=g(|v|^2)j,\qquad J_v=d b,\qquad k=j-b .
\]
Outside \(K_v\), \(b=d\arg v\), so \(J_v\) is supported on \(K_v\).
The interior estimate \(|Dv|\le C/\eps\) follows by rescaling
the equation at scale \(\eps\). Since \(|J_v|\le C|Dv|^2\) on
\(K_v\) and \(|k|\le C(1-|v|^2)|Dv|\), we have
\begin{equation}\label{curl}
 \int_{B_s(a)}|J_v|\,dz\le Cs^2,\quad
 \|k\|_{L^2(B_s(a))}\le Cs,\quad
 \|k\|_{L^1(B_s(a))}\le C\eps s^2\sqrt{\log(s/\eps)}.
\end{equation}

Since \(d^*j=0\) and \(j=b+k\),
\[
 -\Delta j=d^*J_v+d^*d k,\qquad
 -\Delta G_s=\xi_s-\xi_{2s},\qquad
 G_s(z)=s^{-2}G_1(z/s).
\]
Indeed, radial integration gives
\[
 G_1'(r)=-r^{-3}\int_0^r t^3(\xi_1(t)-\xi_2(t))\,dt=0
 \quad\text{for }r\ge2.
\]
Choose \(G_1=0\) there. Convolution gives
\begin{equation}\label{dyad}
 (\xi_s-\xi_{2s})*j = K_s*J_v+ D K_s*k
\end{equation}
with the signs and contractions included in the kernels. By
\eqref{curl} and \(\|D^\ell K_s\|_\infty\le C_\ell s^{-3-\ell}\),
\[
 \begin{aligned}
 |((\xi_s-\xi_{2s})*j)(a)|&\le C(s^{-3}s^2+s^{-4}s^3)\le C/s,\\
 |(\xi_L*j)(a)|&\le CL^{-1}\sqrt{\log(L/\eps)}\longrightarrow0,\\
 |(\xi_s*j)(a)|&\le C\sum_{\ell\ge0}(2^\ell s)^{-1}\le C/s .
 \end{aligned}
\]
Pull the forms back by \(z\mapsto a+sz\), keeping their names.
For \(\chi\in C^\infty_c(B_4)\) equal to one on \(B_3\), set
\[
 T=(-\Delta)^{-1}d^*(\chi J_v)+(-\Delta)^{-1}d^*d(\chi k).
\]
Local integrability of the first kernel and the \(L^2\) multiplier
bound for the second give
\[
 \|T\|_{L^1(B_3)}\le C\big(\|J_v\|_{L^1(B_4)}+\|k\|_{L^2(B_4)}\big)
 \le C,\qquad \Delta(j-T)=0\quad\text{in }B_3 .
\]
Thus \(j-T=\xi_1*(j-T)\) on \(B_1\) and
\[
 \|j\|_{L^1(B_1)}
 \le C\big(\|\xi_1*j\|_{L^\infty(B_1)}+\|T\|_{L^1(B_3)}\big)\le C .
\]
Scaling back proves the second bound.

For \eqref{away}, scale the ball to \(B_2\) and write \(\eta=\eps/s\).
Then
\[
 \rho\ge1/2,\qquad \Div(\rho^2 D\varphi)=0,\quad \|D\varphi\|_{L^1}\le C.
\]
After subtracting the mean, by Poincar\'e's inequality and the
interior H\"older estimate \cite[Chapter 8]{GT} we have
\[
 \|\varphi\|_{C^\alpha(B_{7/4})}\le C\|\varphi\|_{L^1(B_2)}
                       \le C\|D\varphi\|_{L^1(B_2)}\le C.
\]
If \(\sup_{B_{3/2}}|D\varphi|\to\infty\), choose \(p\) with
\[
 M=|D\varphi(p)|,\qquad
 M(7/4-|p|)=\max_{B_{7/4}}(7/4-|x|)|D\varphi(x)|\to\infty .
\]
Rescale by \(x=p+z/M\), keeping the same notation. For
\(\lambda=M\eta\) we get on \(B_2\)
\[
 \begin{gathered}
 |D\varphi(0)|=1,\qquad |D\varphi|\le2,\qquad
 \operatorname{osc}_{B_2}\varphi\le CM^{-\alpha},\\
 -\Delta(1-\rho)+\lambda^{-2}\rho(1+\rho)(1-\rho)
                  =\rho|D\varphi|^2\le4 .
 \end{gathered}
\]
For \(\lambda\ge c>0\), \(\|D\rho\|_{L^\infty(B_1)}\le C_c\) by
interior estimates. For \(\lambda\to0\), take a fixed small cube
\(z_0+(-a,a)^4\subset B_2\) about each \(z_0\in B_{3/2}\).
Since \(\rho(1+\rho)\ge3/4\), the maximum principle gives
\[
 1-\rho(z)\le 6\lambda^2+\sum_{i=1}^4
 \frac{\cosh((z_i-z_{0,i})/(2\lambda))}{\cosh(a/(2\lambda))}.
\]
Evaluating at \(z_0\) and rescaling on balls of radius \(\lambda\),
we obtain
\[
 \sup_{B_{3/2}}(1-\rho)+\lambda\sup_{B_1}|D\rho|\le C\lambda^2 .
\]
In both cases the interior Schauder estimate gives
\(1=|D\varphi(0)|\le C\operatorname{osc}_{B_1}\varphi=o(1)\).

Returning to \(B_2\) with parameter \(\eta\), we now have on \(B_1\)
\[
 1-\rho\le C\eta^2,\qquad |D\rho|\le C\eta,\qquad
 |\Delta\varphi|=2\rho^{-1}|D\rho\cdot D\varphi|\le C\eta .
\]
Let \(\Delta h=\Delta\varphi\) in \(B_1\), \(h=0\) on \(\partial B_1\).
Then \(\|Dh\|_\infty\le C\eta\). By the mean value property for
\(D(\varphi-h)\),
\[
 |j(0)-(\xi_{1/4}*j)(0)|
 \le 2\|j-D(\varphi-h)\|_{L^\infty(B_1)}\le C\eta .
\]
Scaling back gives \eqref{away}.
\end{proof}

In Lemma~\ref{uniform} take \(R\to\infty\), \(p\in K\), and orient
the limiting plane \(P=\{y=0\}\) in \(\R^2_x\times\R^2_y\) so that
\begin{equation}\label{phase0}
 j(v)\longrightarrow d\arg y\qquad
 \text{locally uniformly off }\{y=0\}.
\end{equation}
In fact, if \(j(v)\weak J\), Lemma~\ref{phase} and the convergence
of \(T(v)\) imply
\[
 dJ=d(d\arg y)=2\pi\delta_0(y)\,dy_1\wedge dy_2,\qquad
 d^*J=d^*(d\arg y)=0 .
\]
For \(h=J-d\arg y\) we obtain
\[
 \Delta h=0,\qquad
 \sup_{B_{L/2}}|h|\le C L^{-4}\int_{B_L}|h|\,dz
 \le C L^{-1}\longrightarrow0 .
\]
By \cite[Corollary 1.7]{PS}, \(K_v\cap F=\varnothing\) eventually
for each \(F\Subset\R^4\setminus P\). Averaging at fixed radius
and using \eqref{away} gives \eqref{phase0}. For \(r,M>0\),
uniformly in \(|x|\le M\), we have
\[
 \deg(v(x,\cdot),\partial D_r)
 =\frac1{2\pi}\int_{\partial D_r}\frac{j(v)}{|v|^2}
 \longrightarrow1,\qquad
 \sup_{|x|\le M}\dist((x,0),K_v)\le r
\]
for all large indices in the last inequality. Thus \(K_v\to P\)
locally in Hausdorff distance.

We deduce a consequence of the averaging argument with explicit
dependence on the thickness of a tube. Fix \(q=(x,y_0)\in K_v\)
and \(z=(x,y)\) with \(d=|y-y_0|\). At dyadic scales
\(s=2^j d/128\), \(j\ge0\), up to \(L\ge d\), suppose
\(d/128\ge 2\eps\) and
\[
 K_v\cap B_{200s}(q)\subset
 \{|y'-y_0|\le b(s)\},\qquad b(s)\le s/10 .
\]
Suppose the degree on the normal circle at \(x\) of radius
\(s\) about \(y_0\) is one for these scales. Then
\begin{equation}\label{proj}
 |j(v)(z)-d\arg(y-y_0)|
 \le C\left(\frac1L+
 \frac{\eps\sqrt{\log(d/\eps)}}{d^2}
       +\sum_{s\le L}\frac{b(s)}{s^2}\right).
\end{equation}
When \(L=\infty\) the first term is zero. The differential
on the left treats \(y_0\) as fixed.

Put \(P=\{y'=y_0\}\), \(b=g(|v|^2)j\). By \eqref{curl} and Stokes' formula,
\[
 \begin{gathered}
 J_v=db,\qquad dJ_v=0,\qquad \spt J_v\subset K_v,\\
 \int_{\{x'\}\times D_s(y_0)}J_v
 =\int_{\{x'\}\times\partial D_s(y_0)}b
 =2\pi\deg(v(x',\cdot),\partial D_s(y_0))=2\pi
 \quad (|x'-x|\le4s).
 \end{gathered}
\]
Here the degree is constant by the tube bound. Take a smooth cutoff
\(\chi\) with
\[
 \mathbf1_{D_{3s}(x)\times D_{s/2}(y_0)}
 \le\chi\le\mathbf1_{D_{4s}(x)\times D_s(y_0)},\qquad
 |D\chi|\le C/s,
\]
and set \(F_t(x',y')=(x',y'+t\chi(x',y')(y_0-y'))\). On \(\spt J_v\) we have
\[
 |\partial_t F_t|\le b(s),\qquad |DF_t|\le C,\qquad
 F_t(x',y')\in B_{2s}(z)\ \Longrightarrow\ \chi(x',y')=1 .
\]
Indeed, \(d\le128s\), so only points in \(B_{200s}(q)\) occur.
For a smooth form of degree two \(\eta\) supported in \(B_{2s}(z)\), the
homotopy formula and \eqref{curl} give
\[
 \begin{aligned}
 \left|\langle J_v,\eta\rangle-2\pi\int_P\eta\right|
 &=|\langle J_v,\eta-F_1^*\eta\rangle|\\
 &\le C b(s)\|D\eta\|_\infty\int_{B_{200s}(q)}|J_v|\,dz
 \le Cs^2b(s)\|D\eta\|_\infty .
 \end{aligned}
\]
Recall that \(2\pi[P]=d(d\arg(y'-y_0))\).

Now replace \(j(v)(z)\) by its average at radius \(d/128\)
using \eqref{away}. The ball of radius \(d/16\) is free of
\(K_v\) by the first scale assumption. The corresponding average
of the plane phase is exact. Apply \eqref{dyad} at each scale
to both forms, using \(k=0\) for the plane. The homotopy
bound contributes \(C b(s)/s^2\) and the \(k\) term contributes
\(C\eps\sqrt{\log(s/\eps)}/s^2\). The final averages are
\(O(1/L)\). Summation proves \eqref{proj}.

\medskip
The following estimate is the main geometric step. Its uniformity
in the center will control the normal slices on the
entire base plane.

\begin{prop}\label{height}
There exists a linear plane \(P\) of dimension two such that
for each \(0<\alpha<1\)
\begin{equation}\label{osc}
 |\proj_{P^\perp}(p-p')|\le C_\alpha(1+|p-p'|)^\alpha
 \qquad (p,p'\in K).
\end{equation}
\end{prop}
\begin{proof}
Put
\[
 H(s)=\sup_{p\in K}\min_{A}
 \sup_{z\in K\cap\overline B_s(p)}
             |\proj_{A^\perp}(z-p)|,
\]
where \(A\) ranges over linear planes. Write \(A_s(p)\) for an
optimal plane. By local Hausdorff convergence, \(H(s)=o(s)\), and
for all large \(s\) we can choose \(v_i\) with
\[
 p+v_i\in K\cap\overline B_s(p),\quad |v_i|\ge s/3,\qquad
 |v_1\cdot v_2|\le\tfrac12|v_1||v_2| .
\]
For \(q\in K\cap\overline B_s(p)\) we have
\[
 |\proj_{A_s(p)^\perp}v_i|\le H(s),\qquad
 |\proj_{A_{2s}(q)^\perp}v_i|\le 2H(2s).
\]
Using \(v_1/s,v_2/s\) as a basis of their plane, we obtain
\[
 \begin{aligned}
 \|\proj_{A_s(p)}-\proj_{A_{2s}(p)}\|&\le C H(2s)/s,\\
 \|\proj_{A_{2s}(p)}-\proj_{A_{2s}(q)}\|&\le C H(4s)/s .
 \end{aligned}
\]

We show that \(H(s)=O_\alpha(s^\alpha)\) as \(s\to\infty\).
Suppose the assertion fails for some \(0<\alpha<1\). Fix
\(0<\beta<1\). There exist \(R\to\infty\) with \(H(R)/R^\alpha\to
\infty\) such that
\begin{equation}\label{pick}
 H(l)\le 2H(R)\max\{(l/R)^\alpha,(l/R)^{1+\beta}\}
 \quad(l\ge1).
\end{equation}
To see this, take \(r\to\infty\) with \(H(r)/r^\alpha\to\infty\)
and maximize \(H(l)/\max\{(l/r)^\alpha,(l/r)^{1+\beta}\}\)
within a factor two. The supremum is finite and the inequality
follows from submultiplicativity of the maximum of the two powers.

Choose \(p\in K\) realizing at least half the supremum at \(R\).
Rescale at \(p\) by \(R\), taking the optimal plane as \(y=0\).
Write \(h=H(R)/R,\ t=\log R,\ \eps=1/R\).
Thus \(h\to0\) and \(h/\eps^{1-\alpha}\to\infty\).
Summing the preceding bounds for the change of plane over
dyadic scales, we obtain
\begin{align}
 |y|&\le C h l^{1+\beta}
              && ((x,y)\in K_v\cap B_l,\ l\ge1),\label{big}\\
 |y-y'|&\le C_M h\max\{|z-z'|,\eps\}^\alpha
              && (z,z'\in K_v\cap B_M,\ |z-z'|\le1).
 \label{near}
\end{align}
For \eqref{big}, sum the changes of plane from scale one up to
\(l\), bounded by \(C h l^\beta\), and add the thickness at
that scale. For \eqref{near}, first compare the plane at the
new center at a fixed scale larger than \(2M+2\) to the original
one using overlapping balls. Sum down to scale \(d=|z-z'|\)
to obtain a slope bound \(C_M h d^{\alpha-1}\). Multiply by
\(d\) and add the thickness from \eqref{pick}. If \(dR\) is
below the fixed scale for the estimate for a plane, use the trivial
bound \(d\le C\eps\le C h\eps^\alpha\).

On each bounded base disk choose a zero \(y_0(x)\) with
\(|y_0|\le1\) for sufficiently large \(R\), using \eqref{phase0}.
Note that a measurable choice suffices. For instance, we may take
the lexicographic minimum on each compact fiber. These choices can be made on disks
exhausting the plane. By \eqref{big} and \eqref{near}, after a
subsequence \(y_0(x)/h\to B(x)\) uniformly on compact sets.
Indeed, the estimate for the difference of two such values
on a fixed disk, for nearby \(x,x'\), is at most
\(C_M(|x-x'|+C_M h+\eps)^\alpha\). A diagonal choice on a
countable dense set gives the uniform conclusion and continuity.
All points of \(K_v\) on compact sets satisfy
\(y=hB(x)+o(h)\). Moreover
\[
 B(0)=0,\qquad |B(x)|\le C(1+|x|)^{1+\beta}.
\]

We show that \(B\) is harmonic. Fix a compact base disk and a
smooth radial nonnegative normal cutoff \(\chi\), equal to one near zero
and supported in the unit disk. For any fixed \(\eta>0\),
\(d=|y-y_0(x)|\ge\eta h,\ |y|\le1\), we have
\begin{equation}\label{sharpj}
 |j(v)(x,y)-d\arg(y-y_0(x))|
 \le C_M\left(h d^{\alpha-2}
                   +\eps\sqrt t\, d^{-2}\right).
\end{equation}
In \eqref{proj} use
\[
 q=(x,y_0(x)),\quad b(s)=C_M h\max(s^\alpha,s^{1+\beta}),\quad L=c_M h^{-1/\beta}.
\]
The bounds \eqref{big}, \eqref{near}
apply after increasing \(C_M\) for the fixed enlargement of balls.
The required thinness follows for \(R\) large depending on
\(\eta\), and \(c_M\) sufficiently small. The degrees agree
with \eqref{phase0} by changing the radius continuously along
the central fiber. The geometric series gives \eqref{sharpj}.

Writing \(e=e_\eps(v)\), we obtain in the same region
\begin{equation}\label{ediff}
 \left|e-\frac1{2d^2}\right|
 \le C_M(h d^{\alpha-3}+\eps\sqrt t\,d^{-3}),\qquad
 |D_x v|\le C_M(h d^{\alpha-2}+\eps\sqrt t\,d^{-2})
\end{equation}
by \eqref{away}, since \(|v|\) is close to one and the reference
phase has zero tangential component. For each fixed \(\eta\)
these estimates hold for all sufficiently large \(R\).
We deduce on compact base disks
\begin{equation}\label{firstmom}
 \frac1{\pi th}\int\chi y\, e\,dy\ \weak B(x),\qquad
 \frac1{th}\int\chi |y|\,|D_xv|^2\,dy\,dx\to0 .
\end{equation}
The first convergence is in distributions. For it, subtract
\(y_0(x)\) from \(y\) inside the integral. The part with \(y_0\)
converges as asserted by the uniform convergence just proved
and Lemma~\ref{uniform}. The remaining integral from \(d<\eta h\)
is \(O(\eta ht)\) in local \(L^1\) before normalization.
On the complement the vector integral of
\(\chi(y)(y-y_0)/(2d^2)\) is \(O_M(h)\) by subtracting
\(\chi(y-y_0)\) and using oddness. The absolute first moment
of the error in \eqref{ediff} is
\(O_M(h+\eps t^{3/2})=o(ht)\), by integration in \(d\).
Now send \(\eta\downarrow0\).

For the second estimate in \eqref{firstmom} we use
\(\int |D_xv|^2\,dz=o(t)\) on compact sets. Indeed,
\(\operatorname{tr}_y S=|D_xv|^2+2V_\eps(v)\), and testing the stress
with \(\zeta(x,y)^2 (0,y)\) for a compact cutoff bounds the integral
on a smaller set by
\(C(\int |y|^2 e\,dz)^{1/2}(\int e\,dz)^{1/2}=o(t)\).
This treats \(d<h\), where \(|y|=O_M(h)\). For \(d\ge h\),
the second estimate of \eqref{ediff} gives a bound before
normalization of
\[
 C_M\left(h^2\int_h^2 d^{2\alpha-2}\,dd+\eps^2t/h\right)
 =o(ht).
\]

Finally integrate \(\Div S=0\) against \(\chi y_\beta\)
in \(y\) for the tangential equations and differentiate once
more in \(x\). For \(i,j\) tangential and \(\beta,\gamma\)
normal, with the repeated indices summed, this gives
\[
 \Delta_x\int \chi y_\beta e\,dy
 =\partial_i\partial_j\int\chi y_\beta
       \partial_i v\cdot\partial_j v\,dy+
 \partial_i\int y_\beta(\partial_\gamma\chi)S_{\gamma i}\,dy+
 \int(\partial_\gamma\chi)S_{\gamma\beta}\,dy .
\]
The last term uses the normal stress equation. On the derivative
support of \(\chi\) the stress differs by \(O_M(h+\eps\sqrt t)\)
from the stress of \(d\arg y\), by \eqref{sharpj} and
\eqref{away}. For that stress the mixed part is zero and the
last term vanishes by oddness. Divide by \(\pi th\) and use
\eqref{firstmom} to obtain \(\Delta_x B=0\).

The growth bound with \(1+\beta<2\) makes \(B\) linear by
interior estimates for second derivatives. Its graph multiplied
by \(h\) gives a plane through zero approximating \(K_v\cap
\overline B_1\) to \(o(h)\), contradicting our choice of \(p\).
This proves the required estimate for \(H\).
The changes of optimal plane at scales \(s,2s,\ldots\) are
now summable, with remainder \(O_\alpha(s^{\alpha-1})\).
Comparing any two fixed centers at arbitrarily large scales
shows that the limiting direction \(P\) is independent of the
center. Taking \(s=|p-p'|\) in the remainder estimate proves \eqref{osc}.
\end{proof}

\medskip
\noindent\emph{Energy of the normal slices.}
Fix the splitting \(\R^4=P\times P^\perp=\R^2_x\times\R^2_y\)
from Proposition~\ref{height}, translated so that \(0\in K\).
Use \(D_R\) for a disk in either factor. By \eqref{osc},
\begin{equation}\label{hold}
 |y-y'|\le C_\alpha(1+|x-x'|)^\alpha
       \qquad ((x,y),(x',y')\in K),
\end{equation}
since the term involving \(|y-y'|^\alpha\) can be absorbed.
All limiting planes in these coordinates have the same direction.
After choosing the orientation of \(y\), the normal degree at
infinity on every slice is one. Indeed, on the central slice
this follows on a sequence of expanding circles from \eqref{phase0}.
All circles of sufficiently large radius have the same degree
by \eqref{hold}. Any two fixed slices can be joined through a
bounded set of base points using a sufficiently large common
circle. Thus every slice has a zero and the diameter of its
part of \(K\) is uniformly bounded.

Define its center by a smooth vorticity integral, using
\(b=g(|u|^2)j(u)\) from the proof of Lemma~\ref{phase}. Set
\begin{equation}\label{center}
 a(x)=\frac1{2\pi}\int_{\R^2} y\,(d b)_{y_1y_2}(x,y)\,dy .
\end{equation}
Write \(J=db\). Since \(\int_{\R^2}J_{y_1y_2}\,dy=2\pi\),
\(|J|\le C\) and \(\spt J\subset K\), we have
\[
 \sup_{(x,y)\in K}|y-a(x)|\le C,\qquad
 |a(x)-a(x')|\le C_\alpha(1+|x-x'|)^\alpha .
\]
For any unit base direction \(v\), \(dJ=0\) implies
\[
 \begin{aligned}
 2\pi\partial_v a
 &=\int_{\R^2}y\,(\partial_{y_1}J_{v y_2}
                    -\partial_{y_2}J_{v y_1})\,dy\\
 &=\int_{\R^2}(-J_{v y_2},J_{v y_1})\,dy,\qquad
 |J_{v y_i}|\le C|\partial_v u| .
 \end{aligned}
\]
By the uniform bound on the slice diameter we get
\begin{equation}\label{acenter}
 |\partial_v a(x)|^2\le C\int_{\R^2}|\partial_v u(x,y)|^2\,dy .
\end{equation}

We use the following uniform estimates at infinity, valid for
\(d=|y-a(x)|\) large and each fixed \(0<\alpha<1\). After one
constant change of phase,
\begin{align}
 1-|u|+|D|u||&\le C d^{-2},&
 |D_xu|&\le C_\alpha d^{\alpha-2},\label{far}\\
 u&=|u|\e^{i(\arg(y-a(x))+\psi_x(y))},&
 |\psi_x|+d\,|D_y\psi_x|&\le C_\alpha d^{\alpha-1}.
 \label{liftfar}
\end{align}
Indeed, in \eqref{proj} take \(\eps=1,\ L=\infty\), a zero \(y_0\)
on the slice and \(b(s)=C_\alpha s^\alpha\) by \eqref{hold}. Since
\(|y_0-a(x)|\le C\), we obtain
\[
 |j(u)-d\arg(y-y_0)|+|d\arg(y-y_0)-d_y\arg(y-a(x))|
 \le C_\alpha\left(\frac{1+\sqrt{\log d}}{d^2}+d^{\alpha-2}\right).
\]
Here both centers are fixed in the angular differentials.
By \eqref{away} we get \eqref{far}. For
\(F_x(y)=u(x,y)\e^{-i\arg(y-a(x))}/|u(x,y)|\),
\[
 \sup_{\omega\in S^1}\int_d^\infty
 |D_y F_x(a(x)+t\omega)|\,dt+
 \sup_{|y-a(x)|=|y'-a(x)|=d}|F_x(y)-F_x(y')|
 \le C_\alpha d^{\alpha-1}.
\]
Thus \(F_x(y)\to\lambda_x\in S^1\). For fixed \(x,x'\), \eqref{far}
at fixed \(y\) gives
\[
 |\lambda_x-\lambda_{x'}|
 \le\limsup_{|y|\to\infty} C_\alpha
 \left(|x-x'||y|^{\alpha-2}+\frac{|a(x)-a(x')|}{|y|}\right)=0 .
\]
After rotation we have \(\lambda_x=1\), which proves \eqref{liftfar}.

Let us apply \eqref{orb} to the normal slices. Recall that
\(F(t)\) is comparable to \(t\) near zero \cite[Lemma A.1]{GPS}.
We also write \(F\) for the radial function \(y\mapsto F(|y|)\).

Write
\[
 u_x(y)=u(x,y),\quad W_x=W(u_x),\quad T_x=\int_{\R^2}|D_x u(x,y)|^2\,dy.
\]
By \eqref{far}--\eqref{liftfar}, for \(\widetilde u_x(y)=u_x(y+a(x))\),
\(r=|y|\) large and \(0<\alpha<1\),
\[
 \begin{aligned}
 |e(\widetilde u_x)-e(U)|&\le C_\alpha r^{\alpha-3},\\
 |D(\widetilde u_x\bar U)|^2+(1-|U|^2)|D\widetilde u_x|^2
 +(1-|\widetilde u_x|^2)^2&\le C_\alpha r^{2\alpha-4}.
 \end{aligned}
\]
Both bounds are integrable at infinity. Hence \(u_x\in\mathcal E\),
\(W_x,T_x\) are continuous and uniformly bounded, and by interior
estimates the centered family is relatively compact in \(\mathcal E\).
Along each convergent subsequence,
\[
 \widetilde u_{x_j}\longrightarrow V\quad\text{in }\mathcal E,\qquad
 W_{x_j}\longrightarrow W(V).
\]
We use this compactness to estimate the phase and modulus on each slice.

\begin{lemma}\label{coerc}
There is a fixed \(d_0\) such that for \(d=|y-a(x)|\) and
\(\sigma_x(y)=|u_x(y)|-F(d)\),
\begin{equation}\label{ext}
 \int_{d>d_0}\big(|D_y\psi_x|^2+|D_y\sigma_x|^2+
             |\sigma_x|^2\big)\,dy\le C W_x .
\end{equation}
If \(D\) is large, \(|a(x)|\le D/10\) and
\(\beta_x\) is the average of \(\psi_x\) over \(D<|y|<2D\),
then
\begin{equation}\label{inside}
 \|u_x-\e^{i\beta_x}\tau_{a(x)} U\|_{H^1(D_{2D})}^2
       \le C D^6 W_x .
\end{equation}
\end{lemma}
\begin{proof}
For any sequence with \(W_{x_j}\to0\), we pass to a subsequence.
In view of the preceding compactness and the equality case of
\cite[Proposition 2]{GPS}, we have
\[
 W(V)=0,\qquad V=\lambda \tau_{c_0} U,\qquad
 d_U(u_{x_j})\longrightarrow0 .
\]
For the last limit use the fixed translation \(c_0\) on the centered
slices and the uniform bounds at infinity. By \eqref{orb}, choosing
\(c,\lambda\) within twice the infimum, or on the exact orbit when
\(W_x=0\), we obtain for \(v=\bar\lambda u_x(\cdot+c)\), \(l=v-U\),
\begin{equation}\label{gps}
 \|l\|_{\mathcal H}^2+\||v|^2-F^2\|_2^2\le C W_x .
\end{equation}
For small \(W_x\), the translations satisfy \(|c-a(x)|\le C\).
Indeed, by \eqref{far},
\[
 |c-a(x)|\to\infty
 \quad\Longrightarrow\quad
 \||v|^2-F^2\|_{L^2(D_1)}\longrightarrow
 \|1-F^2\|_{L^2(D_1)}>0 .
\]
For \(W_x\) bounded away from zero, \eqref{gps} holds with
\(c=a(x),\lambda=1\) by uniform boundedness.

On any fixed large disk \(D_R\), take \(r>0\) small with
\(\inf_{D_r}|DU|>0\). By the product rule and Poincar\'e's inequality,
\[
 \begin{aligned}
 \|l\|_{L^2(D_r)}
 &\le C\big(\|D(l\bar U)\|_{L^2(D_r)}+\|Dl\|_{L^2(D_r)}\big),\\
 \|l\|_{H^1(D_R)}
 &\le C_R\big(\|l\|_{L^2(D_r)}+\|Dl\|_{L^2(D_R)}\big)
 \le C_R\sqrt{W_x}.
 \end{aligned}
\]
Write \(J_v=d(g(|v|^2)j(v))\). For \(R\) fixed sufficiently large,
both vorticities are supported in \(D_R\). By \eqref{center},
symmetry of \(U\) and the uniform derivative bounds,
\[
 2\pi|a(x)-c|
 \le R\|J_v-J_U\|_{L^1(D_R)}
 \le C_R\|l\|_{H^1(D_R)}\le C\sqrt{W_x}.
\]

For \(s\ge1\) let \(l_s=\av_{D_s}l\).
Since \(1-F^2\ge c_0/(1+|y|^2)\), \eqref{gps} and
Poincar\'e's inequality imply
\[
 \begin{aligned}
 \int_{D_s}|Dl|^2\,dy&\le Cs^2 W_x,\qquad
 |l_s-l_{2s}|\le C\|Dl\|_{L^2(D_{2s})}\le Cs\sqrt{W_x},\\
 |l_s|&\le Cs\sqrt{W_x},\qquad
 \int_{D_s}|l|^2\,dy\le C s^4 W_x .
 \end{aligned}
\]
Summing over dyadic annuli, we obtain
\[
 \int_{|y|>1}|l|^2|DF|^2\,dy
 \le C W_x\sum_{k\ge0}2^{-6k}2^{4k}\le C W_x .
\]
For \(p=v\e^{-i\arg y}\) we have \(p-F=l\bar U/F\). Hence
\[
 \begin{aligned}
 \int_{|y|>1}|D(p-F)|^2\,dy
 &\le C\int_{|y|>1}(|D(l\bar U)|^2+|l|^2|DF|^2)\,dy\le C W_x,\\
 |D\arg p|+|D(|p|-F)|&\le C(|D(p-F)|+|p-F||DF|)
 \quad (|p|\ge1/2).
 \end{aligned}
\]
The modulus difference itself is controlled in \(L^2\) by
\eqref{gps} there. Changing the center from \(c\) to \(a(x)\)
contributes at most \(C|c-a(x)|^2\) in these integrals, by the decay
of \(DF,D^2F\) and the inverse square bound for the derivative
of the phase gradient. This proves \eqref{ext}.

Combining the local estimates with \(|c-a(x)|\le C\sqrt{W_x}\),
we obtain
\[
 \|u_x-\lambda \tau_{a(x)} U\|_{H^1(D_{2D})}^2\le C D^4 W_x.
\]
On \(D<|y|<2D\) the small lift in \eqref{liftfar} and the
lower bound for the modulus show that
\(|\e^{i\beta_x}-\lambda|^2\le C D^2 W_x\).
For example first compare the unit phases in mean square on
the annulus, then use the Lipschitz inverse of the exponential
on the small arc containing the lifted phases. If \(\lambda\)
is outside a fixed larger arc, the same bound follows from a
fixed positive lower bound on the phase distance. Multiplying
by the squared \(H^1\) norm of \(\tau_{a(x)} U\) on \(D_{2D}\)
proves \eqref{inside} with room to spare.
\end{proof}

Define
\[
 \mathcal F(R)=\int_{D_R}\left(W_x+\tfrac12 T_x\right)\,dx .
\]
Then \(\mathcal F\) is nondecreasing, \(C^1\), and \(\mathcal F(R)\le C R^2\).
We apply Lemma~\ref{coerc} to the boundary slices.
We will compare it with the same integral for a map on
\(D_R\times\R^2\) equal to \(u\) on the lateral boundary.
The competitors used below have finite tangential energy,
and for fixed \(R\) have the same uniform estimates
\eqref{far}--\eqref{liftfar} in the normal variables at infinity,
with a constant allowed to depend on \(R\). In particular their
limiting phase is the same as that of \(u\).
Minimality on the complete cylinder follows from minimality for compact
perturbations. To see this, join the two moduli and their small
real phase corrections relative to \(\arg y\) using a normal
cutoff on \(M<|y|<2M\) of gradient at most \(C/M\).
In that annulus the normal energy of either map and of the
interpolation differs in integral from that of \(\e^{i\arg y}\)
by \(O_R(M^{\alpha-1})\). The tangential energy tends to zero
by square integrability of the two tangential derivatives
and the lower bound for the moduli. Let \(M\to\infty\)
after subtracting the same normal reference energy on each
slice. This proves the desired inequality on the cylinder.

\medskip
\noindent\emph{Extension on the cylinder.}
Use \(X=x/R\) on the unit base disk, and write its polar
coordinates as \((r,\theta)\). The normal variable \(y\) is
unchanged. The energy to be minimized with the given boundary
slices is
\begin{equation}\label{base}
 R^2\int_{D_1} W(v(X,\cdot))\,dX
 +\tfrac12\int_{D_1\times\R^2}|D_Xv|^2\,dX\,dy .
\end{equation}
Its value on \(v(X,y)=u(RX,y)\) is \(\mathcal F(R)\).
On the boundary abbreviate the maps and centers by
\(u_\theta(y)=u(R\e^{i\theta},y)\), \(a_\theta=a(R\e^{i\theta})\),
\(W_\theta=W(u_\theta)\), and similarly for \(\psi,\sigma\).
A prime denotes angular differentiation and a bar denotes
angular average for boundary data. Put
\[
 B=R\mathcal F'(R),\qquad D=R^{1/20},\qquad \ell=D/R,\qquad
 0<\alpha<1/200 .
\]
We take \(R\) large. By \eqref{acenter} and the definition of \(\mathcal F\),
\begin{equation}\label{budget}
 R^2\int W_\theta\,d\theta+
 \int\!\!\int |u_\theta'|^2\,dy\,d\theta+
 \int |a_\theta'|^2\,d\theta\le C B,\qquad
 \sup |a_\theta|\le H:=C_\alpha R^\alpha .
\end{equation}
The prime in the middle integral differentiates at fixed \(y\).
We increase \(H\) to at least one. All constants denoted by \(C\)
in coefficients of \(B\) below can be chosen independent of
\(\alpha\), by using \eqref{far} and \eqref{liftfar}
with, for instance, exponent \(1/4\). Only the lower bound
for \(R\) and terms denoted by \(C_\alpha\) or \(C_{\tau,\alpha}\)
need depend on \(\alpha\).

For \(|y|\ge D^{1/3}\) write
\[
 u_\theta=\rho_\theta \e^{i(\arg y+\phi_\theta)},\qquad
 L(y,c)=\im\log(1-c/y),\qquad
 \phi_\theta=L(y,a_\theta)+\psi_\theta .
\]
Here \(\im\) denotes imaginary part and the small branch of the
logarithm is used. These real lifts exist and are smooth and
periodic in \(\theta\) by \eqref{liftfar}, since
\(H=o(D^{1/3})\). Let \(a_\ell\) be the periodic mollification
of \(a_\theta\) in angle at width \(\ell\), using a fixed smooth
nonnegative kernel of integral one. We show that
\begin{equation}\label{dipole}
 (\log R)\|a_\ell'\|_{L^2(S^1)}^2\le C B .
\end{equation}
For each disjoint dyadic annulus \(s<|y|<2s\) inside
\(D^{1/3}<|y|<D^{1/2}\), define the real linear functional with values in \(\C\) on
real phases
\[
 {\cal A}_s(\phi)=\frac1s\int_s^{2s}
  -2i t\left(\frac1{2\pi}\int_0^{2\pi}
  \phi(t\e^{i\gamma})\e^{i\gamma}\,d\gamma\right)\,dt .
\]
Observe that the first Fourier coefficient in
\(L=-\im\sum_{j\ge1}(c/y)^j/j\) gives
\({\cal A}_s(L(\cdot,c))=c\). The operator norm on
\(L^2\) of the annulus is bounded independently of \(s\), and
it kills constants. Thus for \(m_s(\theta)={\cal A}_s(\phi_\theta)\),
\[
 \|m_s'\|_2^2\le C\int\!\!\int_{s<|y|<2s}|u_\theta'|^2\,dy\,d\theta,\qquad
 \|m_s-a\|_2^2\le C s^2\int W_\theta\,d\theta ,
\]
where the second estimate uses Poincar\'e on the annulus and
\eqref{ext}. The first uses \(\rho_\theta\ge1/2\).
We mollify the first term and differentiate the mollified
error to obtain
\[
 \|a_\ell'\|_2^2\le C\|m_s'\|_2^2+C(s/D)^2 B .
\]
There are at least \(c\log R\) such annuli for large \(R\)
and \(\sum (s/D)^2\le C/D\). Summation gives \eqref{dipole}.
This is the logarithmic gain needed for the two translation modes.

We construct two extensions using the same formula. Fix
\(0<\tau\le1/2\) and take \(4\ell<\tau\). For a boundary function
\(b=b(\theta)\), with values in a real Hilbert space, define
\(P b\) on \(D_1\) as follows. It equals \(b\) for \(1-\ell\le r\le1\),
interpolates linearly in \(r\) to its angular mollification
\(b_\ell\) at \(r=1-2\ell\), then linearly to its mean \(\bar b\)
at \(r=1-\tau\), and is \(\bar b\) on the remaining disk.
Let \(p(r)\) be the coefficient of \(\bar b\) in this definition,
zero for \(r\ge1-2\ell\) and one for \(r\le1-\tau\). Set
\[
 P_c b=P b-p(r)(1-c)\bar b,\qquad 0\le c\le1 .
\]
For \(P_0\) the extension vanishes on the inner disk. We use
the following elementary estimates with \(L^2\) norms in the
indicated base variables.
\begin{align}
 \|P b\|_{L^2(D_1)}^2&\le C\|b\|_2^2,\qquad
 \|P_0 b\|_{L^2(D_1)}^2\le C\tau\|b\|_2^2,\label{p0}\\
 \|D_XP b\|_{L^2(D_1)}^2
 &\le C\left(\ell\|b'\|_2^2+\tau\|b_\ell'\|_2^2+
                   \tau^{-1}\|b_\ell-\bar b\|_2^2\right).
 \label{p1}
\end{align}
Indeed, angular convolution contracts \(L^2\),
\(\|b-b_\ell\|_2\le C\ell\|b'\|_2\), and all radial changes take
place at \(r\ge1/2\). In particular \eqref{p1} is bounded by
\(C\tau\|b'\|_2^2+C\tau^{-1}\|b-\bar b\|_2^2\).
For \(P_0\) one may replace \(\bar b\) in the last term of
\eqref{p1} by zero.

Take \(A=P a\) in the interior, keeping the same mean.
By \eqref{budget}, \eqref{dipole}, \eqref{p1} and Poincar\'e's
inequality on the circle we have
\begin{align}
 \log R\int_{D_1}|D_X A|^2\,dX&\le C B &&(\tau=1/2),\label{ac1}\\
 \log R\int_{D_1}|D_X A|^2\,dX&\le
 C(\tau+\ell\log R) B+C_\tau H^2\log R
                  &&(0<\tau\le1/2).\label{ac2}
\end{align}
For \eqref{ac2} use the absolute bound \(H\) for the last
term in \eqref{p1}. In all cases \(|A|\le H\).

The first extension will use \(\tau=1/2\) and \(c(y)=1\)
everywhere. In the second we let \(c(y)\) be a radial cutoff
equal to zero up to radius \(R\), equal to one beyond \(2R\),
with \(0\le c\le1,\ |Dc|\le C/R\). Write \(c_0\) for its value
on \(D_R\), either one or zero. For both extensions, constants
in estimates written \(C\tau B\) are absolute with respect to
\(\tau\), and \(o(B)\) means an upper bound by a coefficient
tending to zero times \(B\), with \(\tau,\alpha\) fixed.

Choose a radial cutoff \(\chi(y)\) equal to zero for
\(|y|\le D\), equal to one for \(|y|\ge2D\), with
\(|D_y\chi|\le C/D\). Let
\(\beta_\theta\) be the average of \(\psi_\theta\) on
\(D<|y|<2D\). It also equals the average of \(\phi_\theta\)
there since \(L(y,a_\theta)\) has zero circular mean.
Consequently
\begin{equation}\label{beta}
 D^2\|\beta'\|_2^2\le C B,\qquad
 D^2\|\beta\|_2^2\le C_\alpha R^{2\alpha},
\end{equation}
by \eqref{budget} and \eqref{liftfar}. Define
\[
 \begin{split}
 b(X)&=P_{c_0}\beta,\qquad
 s(X,y)=\chi(y) P_{c(y)}\sigma_\theta(y),\\
 q(X,y)&=(1-\chi(y)) b(X)+\chi(y)P_{c(y)}\psi_\theta(y),\\
 v_0(X,y)&=(F(|y-A|)+s(X,y))\e^{i(\arg(y-A)+q(X,y))}.
 \end{split}
\]
Only values of the exterior data at \(|y|>D\) are used.
Inside that disk \(v_0=\e^{ib}\tau_A U\), with its usual smooth
value at \(A\). The real correction \(s\) is uniformly small
on its support. We first estimate the normal energy.

For each \(X\) we have
\begin{equation}\label{wn}
 W(v_0(X,\cdot))\le C\int_{\R^2}
   (|D_y s|^2+s^2+|D_y q|^2)\,dy .
\end{equation}
Indeed, expanding about \(\tau_A U\) in polar variables, we see
that the terms linear in \(s\) vanish by the radial equation. The term
\(\int F(|y-A|)^2 D_y\arg(y-A)\cdot D_y q\,dy\) vanishes by integration
over circles about \(A\). Equivalently one can first use disks
centered at \(A\) and let their radii increase, since \(s=O_X(|y|^{-2})\)
at infinity and \(F'=O(|y|^{-3})\). On the support of \(s\)
the phase gradient of \(\tau_A U\) is bounded, so the remaining
mixed term is controlled by \(C(s^2+|D_y q|^2)\).
This proves \eqref{wn}. The integration can be centered at \(A\)
by translation invariance of the renormalized energy.

For \(c\equiv1\), integrate \eqref{wn} in \(X\) and use
\eqref{p0}, \eqref{ext}. The derivative of \(\chi\) in
the phase term contributes at most \(C W_\theta\) before extension
by the annular Poincar\'e inequality for \(\psi_\theta-\beta_\theta\).
For \(c_0=0\) do the same calculation on \(|y|<R\), now gaining
the factor \(\tau\) in \eqref{p0}. On \(|y|\ge R\) one has
\[
 |\sigma_\theta|+|D_y\sigma_\theta|\le C |y|^{-2},
 \qquad
 |\psi_\theta|+|y|\,|D_y\psi_\theta|\le C_\alpha |y|^{\alpha-1}.
\]
These inequalities follow from \eqref{far}, \eqref{liftfar}
and \(H=o(R)\), and are preserved with enlarged constants
by \(P_{c(y)}\), including differentiation of \(c\).
We have proved
\begin{equation}\label{normal}
 R^2\int_{D_1} W(v_0(X,\cdot))\,dX
 \le\begin{cases}
 C B,& c\equiv1,\\
 C\tau B+C_\alpha R^{2\alpha},& c_0=0 .
 \end{cases}
\end{equation}

For use on the annulus \(\mathcal A=\{D<|y|<2D\}\), note that
\begin{equation}\label{ann}
 \int_{S^1\times\mathcal A}
  (|\sigma_\theta'|^2+|\psi_\theta'|^2)\,dy\,d\theta\le CB,\qquad
 \int_{S^1\times\mathcal A}
  (|\sigma_\theta|^2+|\psi_\theta|^2)\,dy\,d\theta\le C_\alpha R^{2\alpha}.
\end{equation}
Indeed, the derivatives of \(L(y,c)\) and \(F(|y-c|)\) with respect
to \(c\) are bounded by \(C/D\) on this annulus for \(|c|\le H\).
Apply \eqref{budget} for the first estimate and
\eqref{far}--\eqref{liftfar} for the second.

For \(|y|<2D\) we bound the integral of \(|D_X v_0|^2\) by
\[
 C\log R\int_{D_1}|D_X A|^2\,dX+C D^2\int_{D_1}|D_X b|^2\,dX+
 C\int_{D_1\times\mathcal A}
     \left(|D_X P_{c_0}\sigma_\theta|^2+
           |D_X P_{c_0}\psi_\theta|^2\right)\,dy\,dX.
\]
In fact \(\int_{D_{2D}}|D_y(\tau_A U)|^2\,dy\le C\log R\), and
the phase gradient multiplying the correction \(s\) on the
annulus has size \(O(1/D)\). For \(c_0=1\) the displayed
bound is \(CB\) by \eqref{ac1}, \eqref{p1}, \eqref{beta},
\eqref{ann} and Poincar\'e on the circle.
For \(c_0=0\) use \eqref{ac2} and the version of \eqref{p1}
for \(P_0\), estimating its last term by the absolute squared
norm. The bound becomes
\[
 C\tau B+o(B)+C_{\tau,\alpha}R^{2\alpha}\log R .
\]

For \(|y|\ge2D\) it is essential to combine the derivatives
of the phase terms before integration. The modulus and the
real phase correction relative to \(\arg y\) are respectively
\begin{align*}
 &P\rho_\theta+[F(|y-A|)-P F(|y-a_\theta|)]
             -p(r)(1-c(y))\bar\sigma,\\
 &P\phi_\theta+[L(y,A)-P L(y,a_\theta)]
             -p(r)(1-c(y))\bar\psi .
\end{align*}
For the first terms,
\[
 \int_{S^1\times\{|y|>2D\}}
       (|\rho_\theta'|^2+|\phi_\theta'|^2)\,dy\,d\theta\le C B .
\]
By \eqref{p1} and Poincar\'e's inequality we get the bound \(CB\) for
their squared base gradients in the first extension.
In the second, we need the variance estimate
\begin{equation}\label{var}
 \int_{S^1\times\{|y|>2D\}}
 (|\rho_\theta-\bar\rho|^2+|\phi_\theta-\bar\phi|^2)\,dy\,d\theta
 \le C_\alpha R^{2\alpha}\log R .
\end{equation}
For \(2D<|y|\le2R\), use
\[
 |\rho_\theta-1|\le C|y|^{-2},\qquad
 |\phi_\theta|\le C_\alpha |y|^{\alpha-1}+C H/|y| .
\]
For \(|y|>2R\), apply Poincar\'e in angle and the estimate
\(|u_\theta'|\le C_\alpha R |y|^{\alpha-2}\) from \eqref{far}.
This proves \eqref{var}. All applications of \eqref{p1} here
may first be made with \(y\) in a bounded annulus, since a
constant in \(\theta\) has zero base gradient after extension
by \(P\). Thus the first terms contribute at most
\(C\tau B+C_{\tau,\alpha}R^{2\alpha}\log R\) in the second
variation. The last terms occur only for the second extension
and only up to radius \(2R\). Since
\(\int_{D_1}|D_Xp|^2\,dX\le C/\tau\), the absolute estimates for
\(\sigma,\psi\) bound their contribution by \(C_{\tau,\alpha}R^{2\alpha}\).

In the brackets we may subtract any real affine function of
the center from the corresponding function \(G(c)=F(|y-c|)\) or
\(G(c)=L(y,c)\), since \(A=P a\) and \(P\) preserves constants.
In particular subtract \(-\im(c/y)\) from the latter. The
remaining functions satisfy
\[
 |D_c G(c)|\le C H/|y|^2,\qquad |c|\le H ,
\]
by the logarithm expansion and the decay of \(F'\). Thus
\[
 \int_{D_1}|D_X[G(A)-P G(a_\theta)]|^2\,dX
 \le \frac{C_\tau H^2}{|y|^4}
 \left(\int_{D_1}|D_X A|^2\,dX+
       \int_{S^1}|a_\theta'|^2\,d\theta\right)
\]
by \eqref{p1} and Poincar\'e in angle. Integration in \(y\)
contributes \(C_\tau (H/D)^2 B=o(B)\) by \eqref{budget} and
\eqref{p1} applied to \(a\). In particular the nonintegrable
square of the derivative of the leading phase has canceled.
Combining the bounds gives
\begin{equation}\label{tang}
 \int_{D_1\times\R^2}|D_Xv_0|^2\,dy\,dX
 \le\begin{cases}
 CB,& c\equiv1,\\
 C\tau B+o(B)+C_{\tau,\alpha}R^{2\alpha}\log R,& c_0=0 .
 \end{cases}
\end{equation}

In the strip \(1-\ell\le r\le1\) the map \(v_0\) is independent
of \(r\). Its value \(v_{0,\theta}\) agrees with \(u_\theta\)
for \(|y|\ge2D\). Put \(e_\theta=u_\theta-v_{0,\theta}\).
We show that
\begin{align}
 \|e_\theta\|_{H^1(\R^2)}^2+
 \|v_{0,\theta}-\e^{i\beta_\theta}\tau_{a_\theta} U\|_{H^1(D_{2D})}^2
 &\le C D^6 W_\theta,\label{tr1}\\
 \int_{S^1}\|e_\theta'\|_{L^2(\R^2)}^2\,d\theta
 &\le C(\log R) B .\label{tr2}
\end{align}
Recall that \(v_{0,\theta}=\e^{i\beta_\theta}\tau_{a_\theta} U\)
up to radius \(D\). On \(\mathcal A\) the modulus correction
is \(\chi\sigma_\theta\) and the phase correction to that
vortex is \(\chi(\psi_\theta-\beta_\theta)\). Their squared
\(H^1\) norms are at most \(CD^2 W_\theta\) by \eqref{ext}
and Poincar\'e on \(\mathcal A\). The gradients of the vortex
are bounded, so this also bounds the squared norm of the
difference of maps on \(\mathcal A\). Apply \eqref{inside} to
obtain \eqref{tr1}. For \eqref{tr2}, differentiate at fixed \(y\)
on \(D_{2D}\), using \eqref{budget}, \eqref{beta}, \eqref{ann}
and the bound \(C\log R\) for the integral of the squared
translation derivatives of the vortex on that disk.

Set \(v=v_0+\zeta(r)e_\theta\), where \(\zeta\) increases linearly
from zero to one on the strip and vanishes inside. In the strip,
\[
 W(v(X,\cdot))\le CD^6 W_\theta .
\]
Indeed, by \eqref{wn} and the annular estimate we have
\(W(v_{0,\theta})\le C W_\theta\). The first variation at
\(\e^{i\beta_\theta}\tau_{a_\theta} U\) against \(e_\theta\) vanishes
by the equation and compact support. Subtract it from the linear
term at \(v_{0,\theta}\). The inequality of Cauchy and Schwarz and \eqref{tr1} bound
the resulting term by \(CD^6 W_\theta\), and Taylor's formula
gives the same bound for the remainder, since both maps are
uniformly bounded. The additional energy in \eqref{base}, allowing
a fixed factor on the tangential energy of \(v_0\), is at most
\[
 C\left(\ell D^6+\ell\log R+\frac{D^6}{\ell R^2}\right)B=o(B).
\]
Here the three terms come from the normal energy, the angular
derivative, and the radial derivative, respectively. In fact
\(\ell=R^{-19/20}\) and \(D^6=R^{3/10}\).

The new map has the required trace and finite tangential energy.
For fixed \(R\), its modulus and phase at infinity have the
estimates \eqref{far} and \eqref{liftfar} by the formulas for
\(s,q\) outside \(2R\). Hence the variation on the whole
cylinder is justified.

\medskip
\noindent\emph{Conclusion of the proof of Proposition~\ref{first}.}
Use the first extension with exponent \(1/400\), and the second
with \(0<\alpha<1/200\) and \(\tau\) sufficiently small. By
\eqref{normal}, \eqref{tang} and the strip estimate, for large \(R\),
\[
 \mathcal F(R)\le C_*R\mathcal F'(R),\qquad
 \mathcal F(R)\le\tfrac14 R\mathcal F'(R)+C_\alpha R^{2\alpha}\log R ,
\]
where \(C_*\) is independent of \(\alpha\). Since \(\mathcal F(R)=O(R^2)\),
\[
 \begin{aligned}
 (R^{-4}\mathcal F(R))'&\ge-C_\alpha R^{2\alpha-5}\log R,\\
 \mathcal F(R)&\le C_\alpha R^4\int_R^\infty s^{2\alpha-5}\log s\,ds
       \le C_\alpha R^{2\alpha}\log R .
 \end{aligned}
\]
Taking \(2\alpha<1/C_*\) in the first bound, we get
\[
 0\le R^{-1/C_*}\mathcal F(R)\le\lim_{s\to\infty}s^{-1/C_*}\mathcal F(s)=0 .
\]
Thus \(\mathcal F\equiv0\), \(D_xu\equiv0\), and the normal slice has zero
renormalized energy. The result follows from \cite{GPS}.
\hfill\(\square\)

\subsection{Normal degree and height above a plane}\label{multi}

We now allow arbitrary energy growth in dimension four.
A small height on all large balls determines an integer degree
on circles normal to an approximating plane.
We measure the height of \(K\) by
\[
 h(R)=\min_P\ \sup_{z\in K\cap\overline B_R}
                    \operatorname{dist}(z,P),
\]
where \(P\) ranges over linear 2-planes. We take \(h(R)=0\)
if the intersection is empty. The plane may depend on \(R\).
Both hypotheses below are invariant under
translations by a fixed vector.

\begin{prop}\label{geom}
Suppose that \(u\) is a global minimizer in \(\R^4\) and
\begin{equation}\label{thin}
 \frac{h(R)}{R}\longrightarrow0,\qquad
 \liminf_{R\to\infty}\frac{\sqrt{\log R}}{R}h(R)=0 .
\end{equation}
Then \(u\) is a constant of modulus one or a 2d vortex.
The same conclusion holds if the first condition in \eqref{thin}
is replaced by \(\liminf_{R\to\infty}D(R)<\infty\).

Under the first condition alone, the absolute normal degree
\(q\) on circles of radius \(R/2\) about zero in the orthogonal
complement of any optimal plane for \(h(5R)\) is eventually
constant, and \(D(R)\to q\).
If \(q\ge2\), then \(h(R)\ge c(u)R/\sqrt{\log R}\) for all
sufficiently large \(R\).
\end{prop}

In particular the conclusion holds when \(h(R)=O(R^\alpha)\)
for any fixed \(\alpha<1\). We first derive an estimate on a
cylinder, then derive the growth estimate using only sublinear
height. Finally a 2d lower bound rules out a higher degree
in the narrower cylinders from the second condition.

Let \(v\) be a smooth minimizer for \(E_\eps\) on a neighborhood
of \(\overline D_2\times\overline D_s\), with \(|v|\le1\),
\(\eps\ll s<1/4\). Write
\(V(x,\gamma)=v(x,s\e^{i\gamma})\).
Assume \(|V|\ge1/2\), and let \(q\) be its degree on the normal
circle, independent of \(x\). We may conjugate so \(q\ge0\).
For \(1\le r\le5/4\), set
\[
 \begin{split}
 \mathcal B_s(r)=\int_{D_2\times S^1}
 (1+|\log\lvert |x|-r\rvert|)
 \left(|\partial_\gamma V|^2+
       s^2 |D_xV|^2+s^2 V_\eps(V)\right)\,dx\,d\gamma .
 \end{split}
\]
The weight is understood almost everywhere. It is uniformly
integrable in \(x\) for fixed \(r\), and its integral in
\(1\le r\le5/4\) is bounded uniformly in \(x\).

\begin{lemma}\label{disk}
With \(q\) fixed and \(\eps/s\) sufficiently small,
\begin{equation}\label{disccomp}
\begin{split}
 E_\eps(v,D_r\times D_s) &\le |D_r|\,\pi q\log(s/\eps)\\
   &\quad + C_q\big(1+\mathcal B_s(r)+s^2\log(s/\eps)+s^2 E_\eps(v,D_2\times D_s)\big).
\end{split}
\end{equation}
\end{lemma}

\begin{proof}
On \(D_2\times S^1\) write
\(V=\rho\exp(i(q\gamma+\phi))\) with a periodic real lift
\(\phi\). This exists since the degree of the quotient is zero.
Let \(\bar\phi(x)\) be the angular mean of \(\phi\).
The angular derivatives of \(\rho,\phi\) are bounded by
\(C_q(1+|\partial_\gamma V|)\), and the base derivatives by
\(C|D_x V|\). On the unit normal disk we construct a family
\(W(x,\cdot)\) with trace \(V(x,\cdot)\) such that, for \(a=\eps/s\),
\begin{align*}
 E_a(W(x,\cdot),D_1)&\le \pi q\log(1/a)+
    C_q\left(1+\int_{S^1}(|\partial_\gamma V|^2+s^2V_\eps(V))
                                  \,d\gamma\right),\\
 \int_{D_1}|D_xW|^2\,dz&\le C_q\int_{S^1}|D_xV|^2\,d\gamma .
\end{align*}
Choose distinct \(z_j\in D_{1/4}\), \(1\le j\le q\), and put
\[
 P_a(z)=\prod_{j=1}^q\frac{z-z_j}{\max\{a,|z-z_j|\}},\qquad
 P_a(\e^{i\gamma})=\e^{i(q\gamma+\phi_*(\gamma))}.
\]
Here \(P_a=1\) for \(q=0\) and \(\phi_*\) is smooth, periodic and
independent of small \(a\). In fixed disjoint disks about the \(z_j\)
the other factors have bounded gradients. Hence
\[
 E_a(P_a,D_1)\le q\pi\int_a^1r^{-1}\,dr+C_q
                 \left(1+\int_{D_1}|z|^{-1}\,dz\right).
\]
For a smooth radial \(0\le\eta\le1\), zero on \(D_{1/2}\) and one
near \(\partial D_1\), take
\[
 W(x,z)=P_a(z)\e^{i\bar\phi(x)+i\eta(\phi(x,\gamma)-\bar\phi(x)-\phi_*(\gamma))}
             (1+\eta(\rho(x,\gamma)-1)),\qquad \gamma=\arg z .
\]
On \(D_1\setminus D_{1/2}\), \(\rho\le|W|\le1\). Differentiation
and \(\int_{S^1}|\phi-\bar\phi|^2\,d\gamma\le
\int_{S^1}|\partial_\gamma\phi|^2\,d\gamma\) prove both estimates.

Set \(\lambda(x)=\sin\!\left(\pi\min\{\,\big||x|-r\big|,1/2\,\}\right)\).
In particular \(|D_x\lambda|^2\le\pi^2(1-\lambda^2)\).
For \(|y|<\lambda s\) use the map
\[
 \begin{cases}
 W(x,y/(\lambda s)),& |x|<r,\\
 v(x,y/\lambda),& |x|>r .
 \end{cases}
\]
For \(\lambda s<|y|<s\) use \(V(x,\arg y)\).
The map agrees with the given trace, including the trace at
\(|x|=2\). The traces on \(|x|=r\) agree for almost all \(y\)
because for every \(y\ne0\) the map is \(V(x,\arg y)\) near
that circle. The energy bounds below show that both pieces
are in \(H^1\), so the traces suffice for gluing.

On the annulus the energy per base point is bounded by
\[
 C\int_{S^1}\big(|\log\lambda|\,|\partial_\gamma V|^2+
               s^2|D_xV|^2+s^2V_\eps(V)\big)\,d\gamma .
\]
This contributes at most \(C\mathcal B_s(r)\) after integration.
On the contracted disk the normal Dirichlet integral is unchanged
and the potential acquires the factor \(\lambda^2\). For either
vortex \(Z(x,z)\), namely \(W(x,z)\) or \(v(x,sz)\), the
integrated squared base derivative after the substitution
\(y=\lambda s z\) is
\[
 s^2\int_{D_1}
 \left|\lambda D_x Z-(D_z Z\,z)\otimes D_x\lambda\right|^2\,dz
 \le s^2\int_{D_1}\big(|D_xZ|^2+\pi^2|D_zZ|^2\big)\,dz .
\]
Indeed, use
\(|\lambda A-B|^2\le |A|^2+|B|^2/(1-\lambda^2)\)
and the bound for \(D_x\lambda\), with the evident interpretation
where \(\lambda=1\).
For \(|x|>r\) this keeps the original energy with coefficient one
and adds at most \(Cs^2 E_\eps(v,D_2\times D_s)\) in total.
For \(|x|<r\) use the estimates on \(W\).
The term \(C_qs^2\log(s/\eps)\) comes from transporting
the new vortices. Minimality and cancellation of the original
energy over \(|x|>r\) prove \eqref{disccomp}.
\end{proof}

We prove that if \(h(R)=o(R)\) then \(E(u,B_R)=O(R^2\log R)\).
Choose an optimal plane \(P_R\) in the definition of \(h(5R)\).
Write \(v(x,y)=u(R O_R(x,y))\) in coordinates adapted to \(P_R\),
so that \(K_v\cap B_5\subset\{|y|\le h(5R)/R\}\).
For large \(R\), denote by \(q_R\)
the absolute degree of \(v(0,\cdot)\) on \(\partial D_{1/2}\).

For \(R\le S\le2R\) both degrees can be computed at radius
\(R/2\) in the original variables. Suppose \(q_T>0\) for
\(T\in\{R,S\}\). For an orthonormal basis \(e_1,e_2\) of \(P_T\),
constancy of degree on the disks over \(P_T\cap B_{R/4}\) gives
\[
 z_i=\tfrac R4 e_i+y_i,\qquad u(z_i)=0,\quad y_i\in P_T^\perp,
 \qquad |y_i|+\dist(z_i,P_R)+\dist(z_i,P_S)=o(R).
\]
Hence \(\|\proj_{P_R}-\proj_{P_S}\|=o(1)\) uniformly in \(S\).
A rotation through \(o(1)\) joins the circles outside \(K\), so
\[
 \max(q_R,q_S)>0\ \Longrightarrow\ q_R=q_S,\qquad
 q_R=q\quad\text{for all large } R .
\]

Write \(A(R)=R^{-2}E(u,B_R)\). A crude bound is \(A(R)\le CR\)
for \(R\ge2\), by interpolating linearly to the constant one in
the outer annulus of width one using the uniform bounds for \(u,Du\).
If the proposed logarithmic bound fails, we can choose
\(R\to\infty\) with
\begin{equation}\label{record}
 A=A(R),\qquad A/\log R\to\infty,\qquad
 A(LR)\le 2 L A\quad(L\ge1).
\end{equation}
Indeed, take \(r\) with \(A(r)/\log r\) arbitrarily large and
choose \(R\ge r\) maximizing \(A(s)/s\) for \(s\ge r\) within
a factor two. Note that \(s/\log s\) is increasing on this interval.

For this sequence, \(\eps=1/R\), the normalized forms of degree one
\(j(v)/\sqrt A\) have a weak limit \(J\) in \(L^2_{\rm loc}\)
along a subsequence, with
\(\int_{B_L}|J|^2\,dz\le C L^3\) for \(L\ge1\).
They are coclosed. On each fixed ball the sets of small modulus
lie in tubes tending to zero thickness about some limiting plane,
after a diagonal subsequence. For \(B_L\) we take optimal
planes for \(h(LR)\) pulled back by \(O_R\) and use compactness
of the Grassmannian. On \(B_5\) we take \(\{y=0\}\).
Each ball may have its own approximating plane.

Off the corresponding plane \(d\arg v\) is closed for large
\(R\), and on any compact subset there,
\[
 \frac1{\sqrt A}\int |j(v)-d\arg v|\,dz
 \le C_L\eps\sqrt A\longrightarrow0
\]
by the potential energy bound and \(A\le CR\).
Thus \(dJ=0\) off the plane \(P\) in \(B_L\). For
\(r=\dist(z,P)\), put
\[
 \chi_\eta=\min\{1,\max\{0,\log(r/\eta^2)/|\log\eta|\}\}.
\]
For each smooth test form \(\zeta\) compactly supported in \(B_L\),
\[
 |\langle dJ,\zeta\rangle|
 \le\limsup_{\eta\downarrow0}
 \|J\|_{L^2(B_L)}\|\zeta\|_\infty
 \left(\frac{C_L}{|\log\eta|^2}\int_{\eta^2}^\eta\frac{dr}{r}\right)^{1/2}
 =0 .
\]
Since \(d^*J=0\), we obtain
\[
 \Delta J=0,\qquad
 \sup_{B_{L/2}}|J|^2\le CL^{-4}\int_{B_L}|J|^2\,dz
 \le C/L\longrightarrow0 .
\]

On each compact subset of \(B_5\setminus\{y=0\}\) we actually
have the stronger estimate
\begin{equation}\label{zerofar}
 \int e_\eps(v)\,dz=o(A).
\end{equation}
Work in a slightly larger ball disjoint from the plane and
write \(v=\rho \e^{i\varphi}\) there. The normalized gradients
\(D\varphi/\sqrt A\) are bounded in \(L^2\) and converge weakly
to zero by the preceding \(L^1\) estimate. After subtracting
the mean, \(\varphi/\sqrt A\to0\) strongly in \(L^2\).
The Caccioppoli inequality for
\(\operatorname{div}(\rho^2 D\varphi)=0\) gives
\(\int |D\varphi|^2\,dz=o(A)\) on smaller balls. Testing
\[
 -\Delta(1-\rho)+\eps^{-2}\rho(1+\rho)(1-\rho)
 =\rho|D\varphi|^2
\]
against \((1-\rho)\) times a squared interior cutoff gives
\(\int(|D\rho|^2+V_\eps(v))\,dz=o(A)\) on a further smaller ball.
A finite cover proves \eqref{zerofar}.

Fix \(0<\sigma<1/8\). We can take \(s\in[\sigma,2\sigma]\)
and \(1\le r\le5/4\) with \(\mathcal B_s(r)=o_\sigma(A)\), by first
averaging in \(r\) and then using polar integration in \(s\)
and \eqref{zerofar}. The degree is \(q\) and the modulus on
the circles is at least \(1/2\) for large \(R\).
Since \(B_1\setminus (D_r\times D_s)\) is contained in
\(\overline B_1\cap\{|y|\ge\sigma\}\), we deduce from
\eqref{disccomp}, \eqref{record}, and \eqref{zerofar}
\[
 A=E_\eps(v,B_1)\le C_q(1+\log R)+C_q\sigma^2 A+o_\sigma(A).
\]
Here \(E_\eps(v,B_3)\le54 A\) by \eqref{record}, and the
coefficient of \(\sigma^2 A\) is independent of \(\sigma\).
Taking \(\sigma\) small and then \(R\) large is a contradiction.
This proves the growth bound.

Under either hypothesis of Proposition~\ref{geom} we now have
\(\liminf D(R)<\infty\). By \eqref{allballs}, Lemma~\ref{phase}
applies with constants depending on \(u\).

We work along any sequence for which \(h(5R)=o(R)\).
Under the first assumption in \eqref{thin} all large scales
qualify. Under the second assumption we can take the indicated
radii divided by five. In the splitting given by \(P_R\) put
\[
 K_v\cap B_5\subset\{|y|\le h\},\qquad
 h=h(5R)/R=o(1),\qquad
 t=\log R,\quad \eps=1/R.
\]
In this paragraph \(h\) without argument denotes the rescaled
height. Set \(s=\max(16h,t^{-1/2})\), so \(s\to0\) and
\(\log(1/s)=o(t)\). The absolute degrees on the central circle of radius
\(1/2\) are bounded by \eqref{away}. Pass to a subsequence
with fixed absolute degree \(q\), conjugating if necessary.
By continuity the same degree occurs on every normal circle
about zero with \(h<|y|\le1\) and \(|x|\le2\). On
\(s\le |y|\le1,\ |x|\le2\), we have
\[
 e_\eps(v)\le C |y|^{-2}
\]
by \eqref{away} at a fixed small multiple of \(|y|\).
In particular \(\mathcal B_s(1)\le C\), where the notation
refers to the weighted boundary integral in Lemma~\ref{disk}.
Since \(E_\eps(v,B_3)\le C t\), that lemma gives
\begin{equation}\label{upperq}
 E_\eps(v,D_1\times D_s)
 \le |D_1|\,\pi q\log(s/\eps)+C(1+s^2 t) .
\end{equation}
Adding the energy for \(|y|\ge s\) in \(B_1\) contributes at most
\(C\log(1/s)=o(t)\). Thus \(D(R)\le q+o(1)\).
For \(q=0\) this already gives the limit. Suppose \(q\ge1\).
We show that on each normal slice over \(|x|\le1\)
\begin{equation}\label{planlow}
 \int_{D_s}\left(\tfrac12|D_yv|^2+V_\eps(v)\right)\,dy
 \ \ge\ \pi q\log(s/\eps)
           +\pi(q^2-q)\log\frac{s}{4h}-C_q .
\end{equation}

The existence of a zero and \(|Dv|\le C/\eps\) imply \(h\ge c\eps\).
We first estimate the energy in \(D_{4h}\). Rescale by \(h\), with
\(a=\eps/h\) and \(w(z)=v(x,hz)\) on \(D_4\). It suffices to take
\(a\) small and \(E_a(w,D_4)\le a^{-1/2}\), since otherwise the
desired logarithmic bound follows by increasing \(C_q\).
Apply Sandier--Serfaty \cite[Proposition 2.1]{SaSe} with zero
magnetic potential, \(\beta=1/2\), radius sum at most \(1/4\),
and the parameter in part (3) equal to \(\pi q\). The disks
meeting \(\{|w|<1/2\}\subset D_1\) lie in \(D_2\).
Their degrees satisfy \(\sum_B d_B=q\). In either case
we obtain
\[
 E_a(w,D_4)\ge \pi q\log(4/a)-C_q.
\]
For \(4h<l<s\), put
\[
 \rho=|v(x,\cdot)|,\qquad P_l=\int_{\partial D_l}V_\eps(v)\,ds.
\]
Since \(\rho\ge1/2\) and the degree is \(q\), we have
\[
 \begin{aligned}
 \int_{\partial D_l}\rho^{-2}\,ds
    &\le 2\pi l+C\eps\sqrt{lP_l},\\
 \int_{\partial D_l}\tfrac12|\partial_{\rm tan}v|^2\,ds+P_l
    &\ge \frac{2\pi^2q^2}{2\pi l+C\eps\sqrt{lP_l}}+P_l
     \ge\frac{\pi q^2}{l}-\frac{Cq^4\eps^2}{l^3}.
 \end{aligned}
\]
Integration adds \(\pi q^2\log(s/(4h))-O_q(\eps^2/h^2)\)
to the disk bound, proving \eqref{planlow}.

Integrating \eqref{planlow} over \(D_{\sqrt{1-s^2}}\) and using
the upper bound on \(B_1\) gives
\[
 q(1-s^2)\frac{\log(s/\eps)}t-O_q(t^{-1})
       \le D(R)\le q+o(1),\qquad D(R)\to q .
\]
For \(q\ge2\), integrate over \(D_1\). By \eqref{upperq} we obtain
\[
 (q^2-q)\log\frac{s}{4h}\le C_q(1+s^2t).
\]
If \(16h<t^{-1/2}\), then \(s=t^{-1/2}\) and the last
inequality gives \(h\ge c_qt^{-1/2}\). Thus in both cases
\[
 h(5R)\ge c_qR/\sqrt{\log R}.
\]
Replacing \(5R\) by \(R\) proves the height estimate. The second
condition in \eqref{thin} gives \(h=o(t^{-1/2})\) along the chosen
sequence, hence \(q\le1\). Proposition~\ref{first} proves the
remaining assertion of Proposition~\ref{geom}. \hfill\(\square\)

In particular suppose the normalized energy measures at radii
\(R_j\) converge locally to a plane of multiplicity \(q\ge2\)
through zero. Then \(\liminf D(R)<\infty\) and \cite[Corollary 1.7]{PS} gives
\(h(5R_j)=o(R_j)\). For any subsequence on which the absolute
normal degree is fixed, the preceding estimates show that it agrees
with \(\lim D(R_j)=q\). We also have
\(h(5R_j)\ge c R_j/\sqrt{\log R_j}\). Applying the same argument
to \(R_j/5\) gives this bound also for \(h(R_j)\).

This bound concerns the height of the entire set of small modulus.
Pairwise separation of zeros is a separate question.

\section{The second energy level}\label{twosec}
\rh{The second energy level in dimension four}

Recall that a cone of density two consists of a plane counted twice
or two distinct planes. In the first case we study the two positions
on each normal disk at scale \(R/\sqrt{\log R}\). In the second
we smooth the intersection. If the planes approach each other,
Section~\ref{broad} reduces the problem to the first case.

\begin{prop}\label{three}
A global minimizer in \(\R^4\) with \(\liminf_{R\to\infty}D(R)<3\)
is a constant of modulus one or a 2d vortex.
\end{prop}

\subsection{Two vortices near a double plane}\label{dscale}

Recall the definition of \(h\) in Section~\ref{multi}.
Even if both sheets approach a common plane, the leading term
of the energy allows a separation of order \(R/\sqrt{\log R}\).
The following estimate rules out a bound of this order over
arbitrarily long intervals in \(\log R\).

\begin{prop}\label{double}
Suppose \(u\) is a global minimizer in \(\R^4\) with \(D(R)\to2\).
For every \(C_0<\infty\) there are \(\Lambda>1\) and \(R_0\)
such that for every \(R>R_0\) there is \(S\in[R,\Lambda R]\)
with
\[
 h(S)> C_0 S/\sqrt{\log S}.
\]
In particular the estimate \(h(R)=O(R/\sqrt{\log R})\) is
impossible. If \(h(R)=o(R)\) and the eventual normal degree
has absolute value two, the energy hypothesis follows from
Proposition~\ref{geom}.
\end{prop}

Suppose the conclusion fails. Let us compare the two rescalings
at \(t=\log R\). With \(\delta=t^{-1/2}\) they are
\[
 (\xi,z)\mapsto(x_0+\delta\xi,\delta z),\qquad
 (x,z)\mapsto(x,\delta z).
\]
The first gives parallel planes. The second gives two functions
on a 2d disk, with logarithmic interaction as in
Contreras--Jerrard \cite{CJ}. Here the labels may be permuted
along the boundary circle.

By assumption there are intervals \([s_j,S_j]\) in the \(t\) variable with
\[
 s_j\to\infty,\qquad S_j-s_j\to\infty,\qquad
 \sup_{s_j\le t\le S_j}\sqrt t\,\e^{-t}h(\e^t)\le C_0 .
\]
After shortening them by a fixed amount at each end, put
\[
 \eps=\e^{-t},\quad a=\eps/\delta,\quad
 v(x,y)=u(R O_R(x,y)),\qquad w(x,z)=v(x,\delta z).
\]
Here \(O_R\) sends the base plane onto an optimal plane for
\(h(5R)\). In these coordinates \(K_v\cap B_5\) lies in
\(\{|y|\le M\delta\}\), with \(M\ge1\) fixed. In what follows,
statements about convergence on such intervals are uniform there,
as can be seen by taking arbitrary sequences.
By \eqref{away}, the absolute degree on the normal circles of
radius \(1/2\) over \(|x|\le2\) is bounded. On each subsequence
of fixed degree, \eqref{upperq} and \eqref{planlow} determine
its absolute value. After conjugation if necessary, for large \(R\),
\[
 \deg(v(x,\cdot),\partial D_{1/2})=2,\qquad
 \lim_{s\to\infty}\sup_p D_p(s)=2
\]
by \eqref{allballs}.

Fix \(D>16(M+1)\). On each normal disk put
\[
 N(x)=E_a(w(x,\cdot),D_D),\qquad
 T(x)=\delta^2\int_{D_D}|D_x w|^2\,dz,\qquad L=2\pi\log(1/a).
\]
The density of \(N+T/2\) in the \(z\) variable is
\(e^*(x,z)=\delta^2 e_\eps(v)(x,\delta z)\). We have
\begin{equation}\label{uniform2}
 N-L\ge-C_D,\qquad
 \int_{D_2}\big(|N-L|+T\big)\,dx\le C_D .
\end{equation}
The first bound follows from the 2d disk estimate in
Section~\ref{multi}. For the second apply Lemma~\ref{disk}
with normal radius \(D\delta\) on a base disk of radius two.
For this fixed change in base radius one can use \(x\mapsto 2x\)
in that lemma, multiplying the normal term by four and keeping
the base Dirichlet term unchanged. Note that the variation uses
only \(|x|\le4\). Estimate \eqref{away} on the normal boundary
bounds the weighted term by \(C_D\) since \(K_v\cap B_5\)
is in the prescribed tube. Also \(\delta^2 E_\eps(v,B_{9/2})\)
is bounded. This proves \eqref{uniform2}. As a matter of fact,
taking the outer base radius slightly larger than four, we obtain
the same estimate on a neighborhood of \(\overline D_2\).

Write \(K_x=\{z\in\overline D_D:|w(x,z)|\le1/2\}\).
It is nonempty and lies in \(\overline D_M\). If \(d(x)\) is
its diameter, the same 2d argument centered at a zero
on the slice gives
\begin{equation}\label{repel}
 N(x)-L\ge 2\pi\log^+(1/d(x))-C_D .
\end{equation}
For \(d(x)<1/8\), use a disk of radius one about that zero,
containing the set of small modulus in a concentric disk of radius
\(d(x)\), and \eqref{planlow} with parameter \(a\). The larger
diameters are covered by \eqref{uniform2}.

For any choice \(x_j\in\overline D_2\), the maps
\[
 (\xi,z)\longmapsto w_j(x_j+\delta_j\xi,z)
\]
are isotropic rescalings with parameter \(a_j\to0\).
Along a subsequence their normalized energy measures
converge on compact sets to an unordered pair of horizontal
planes \(\{z=p_1\},\{z=p_2\}\) with repetition allowed.
Their sets of small modulus converge locally to the union of
the two planes. Off this union the currents \(j(\cdot)\) converge
locally uniformly to
\begin{equation}\label{pairform}
 d\arg(z-p_1)+d\arg(z-p_2).
\end{equation}

By Proposition~\ref{local}, \eqref{allballs} and \eqref{away},
the limit satisfies
\[
 H=0,\qquad \mu=\|T\|,\qquad
 \spt\mu\subset\{|z|\le M\},\qquad \mu(B_r)\le2\pi r^2.
\]
In the stationarity identity take
\[
 X\longmapsto(0,\chi_A(X)^2z),\qquad
 \chi_A(X)=\min\{1,(\log(A^2/|X|))_+/\log A\}.
\]
By the growth bound we get
\[
 \int_{B_A}|\nabla_{\rm tan}z|^2\,d\mu
 \le\frac{CM^2}{\log^2 A}\int_{B_{A^2}\setminus B_A}|X|^{-2}\,d\mu
 \le\frac{CM^2}{\log A}\longrightarrow0.
\]
Thus the tangent planes are horizontal. Stationarity in the base
directions and integer rectifiability give
\[
 \partial_{\xi_i}\mu=0,\qquad
 \mu=d\xi\otimes\nu,\qquad
 \nu(\{z\})=\Theta^2(\mu,(\xi,z))\in\Z_{>0}
              \quad\text{for }\nu\text{ a.e. }z.
\]
By closedness and the growth bound,
\[
 T=\sum_k d_k[\![\{z=p_k\}]\!],\qquad \sum_k|d_k|\le2 .
\]
Applying \eqref{phase0} with the signed weights on a large normal
circle gives \(\sum_kd_k=2\). This proves \eqref{pairform}.
Using the degree on small circles about each center and
\cite[Corollary 1.7]{PS}, we obtain convergence on each
fiber, uniformly over compact base sets. On compact sets off
the planes, by \eqref{pairform} and \eqref{away}, we have
\[
 j_\xi=o(1),\qquad 1-|w_j|=O(a_j^2),\qquad D|w_j|=O(a_j)
\]
in the rescaled coordinates.

Choose a measurable pair \(P_j(x)\) of points realizing the
diameter of \(K_x\), allowing repetition. One can take successive
coordinate minima on the compact set of maximizing pairs.
For any sequence \(x_j\) as above the pair converges along the
same subsequence to \(\{p_1,p_2\}\). Indeed, the limit of
\(K_{x_j}\) is precisely the support of the two planes.
Consequently \(K_x\) lies within \(o(1)\) of \(P_j(x)\)
uniformly, and for any fixed \(A\)
\begin{equation}\label{slow}
 \sup_{|x-x'|\le A\delta_j}
 \operatorname{dist}_2(P_j(x),P_j(x'))\longrightarrow0
\end{equation}
on these base disks. The distance of two pairs is the minimum
Euclidean distance over the two matchings. All the exterior
estimates just obtained hold uniformly at fixed positive
distance from \(P_j(x)\), with the reference form in
\eqref{pairform} evaluated at \(P_j(x)\). This follows by
the same subsequence argument.

On a slice on which the two points of \(P_j(x)\) stay at
distance at least \(\eta>0\), the potential integral satisfies
\begin{equation}\label{pot2}
 \int_{D_D} V_{a_j}(w_j(x,z))\,dz\ge \pi-o_\eta(1)
\end{equation}
uniformly. Take a sequence of such fibers and, by the degree,
a zero \(p_j\) near either center in the original variables.
After translating and passing to a subsequence, we obtain
\[
 u(p_j+O_{R_j}\,\cdot)\to u_*\quad\text{in } C^\infty_{\rm loc},\qquad
 u_*(0)=0,\qquad D_{p_j}(s_j)\to1,\quad s_j=cR_j\delta_j,
\]
where the last limit follows from isotropic convergence for
\(0<c<\eta/4\). If the upper density of the minimizing limit
\(u_*\) exceeds one, we can choose a diagonal sequence with
\[
 l_j\to\infty,\quad l_j<s_j,\quad
 D_{p_j}(l_j)\ge b>a>1,\quad a<2 .
\]
The first radius in \([l_j,s_j]\) of density \(a\) contradicts
the proof of Lemma~\ref{uniform}. Thus Proposition~\ref{first}
applies to \(u_*\).

Let \(L\) be the orthogonal projection from the normal slice to
the two vortex coordinates of \(u_*\). By Brezis--Merle--Rivi\`ere
\cite[Theorem 1 and Remark 1.1]{BMR},
\[
 \int_{\R^2}V_1(U(Ly))\,dy=
 \begin{cases}
 \pi/(2|\det L|),&\det L\ne0,\\
 +\infty,&\det L=0
 \end{cases}
 \quad\ge\frac\pi2 .
\]
Take disjoint disks about the two zeros and let their radii tend
to infinity after \(j\to\infty\). This proves \eqref{pot2}.
By \eqref{repel} the exceptional set of base
points has measure at most \(C_D/\log(1/\eta)\) for small
\(\eta\). Integrating first over \(|x|<1-\eta\) and then letting
\(\eta\downarrow0\) gives
\begin{equation}\label{potall}
 \int_{B_1}V_\eps(v)\,dx\,dy\ge \pi^2-o(1).
\end{equation}

We need a bounded error in the energy at the ends of the
intervals. With \(\Theta(t)=R^{-2}E(u,B_R)\) we have
\begin{equation}\label{theta2}
 \Theta(t)=2\pi^2 t+\pi^2\log t+O_{C_0}(1).
\end{equation}
Indeed, inside the tube of normal radius \(D\delta\) use
\eqref{uniform2} and replace the base by \(D_1\). The affected
base annulus has area \(O_D(\delta^2)\), contributing \(O_D(1)\)
including the integrated excess. In \(D\delta\le |y|\le1\),
\(|x|\le1\), we show that
\[
 j(v)=2d\arg y+ O\big(1+\delta/|y|^2\big).
\]
For small \(|y|\) repeat \eqref{proj} with the projection
onto \(y=0\), starting at \(|y|/128\) and stopping at a small
fixed scale. The argument allows the projection point to lie outside \(K_v\)
in that proof. The tube has thickness \(M\delta\) and the
fiber degree is two. Increase \(D\) once so that the thickness
restriction at the first scale holds. The term involving
\(\eps\sqrt t\) is smaller than the stated error.
For the larger radii use \eqref{away}. Together with the
modulus estimates in \eqref{away}, this gives the energy
\(4\pi^2\log(1/\delta)+O_D(1)\) outside the tube in \(B_1\),
by integration of \(2/|y|^2\) with base area \(\pi(1-|y|^2)\).
Adding \(\pi L+O_D(1)\) proves \eqref{theta2}.

In the variable \(t\), \eqref{monoGL} reads
\[
 \Theta'(t)=\int_{\partial B_1}|\partial_\nu v|^2\,dS+
                    2\int_{B_1} V_\eps(v)\,dx\,dy.
\]
By \eqref{theta2} and \eqref{potall} the first term on the
right has mean tending to zero over the long intervals.
Averaging over translated bounded subintervals, followed by
a diagonal choice, gives scales \(t_j\to\infty\) such that
on every fixed compact annulus about zero,
\begin{equation}\label{rsmall}
 \int |(x\cdot D_x+y\cdot D_y)v_j|^2\,dx\,dy\longrightarrow0.
\end{equation}
Indeed, integration of the spherical term in log radius on
a bounded interval is equivalent to this integral with a bounded
positive weight. The rotations chosen at the different radii
preserve the spherical integral. We keep these scales
for the rest of the proof.

Let us now prove compactness of the unordered pair on the
base disk. For \(\xi\in C_c^\infty(D_D,\R)\), set
\(M_\xi(x)=(\pi t)^{-1}\int\xi(z)e^*(x,z)\,dz\).
Along the sequence in \eqref{rsmall} we suppress the index \(j\).
For \(i,k\) in the base and \(\alpha\) normal, the stress equation
in the base directions is
\begin{equation}\label{mom2}
 \partial_i M_\xi=\partial_k
 \left(\frac{\delta^2}{\pi t}\int\xi\,\partial_iw\cdot\partial_kw\,dz\right)
       -\frac1{\pi t}\int\partial_\alpha\xi\,
                       \partial_\alpha w\cdot\partial_iw\,dz .
\end{equation}
Integrals with omitted variable here are in \(z\). Repeated
coordinate indices are summed. The differentiated coefficient
has \(L^1\) norm \(O_\xi(1/t)\). The last term in absolute value
is bounded by
\[
 C_\xi \sqrt{T(x)}\sqrt{1+(N(x)-L)_+/t}.
\]
It is thus the sum of a bounded \(L^2\) term and a term of
\(L^1\) norm \(O_\xi(\delta)\).

Let \(\kappa_\delta\) be a smooth base mollifier at scale
\(\delta\) supported on \(D_\delta\). On smaller disks
\(\kappa_\delta*M_\xi\) is bounded in \(H^1\). Indeed,
\(\|\kappa_\delta\|_2=O(\delta^{-1})\) and
\(\|D\kappa_\delta\|_2=O(\delta^{-2})\), so \eqref{mom2}
controls the gradient. Furthermore
\begin{equation}\label{smom}
 \kappa_{\delta_j}*M_\xi(x)
     -\sum_{p\in P_j(x)}\xi(p)\longrightarrow0
 \quad\text{uniformly on compact base disks}.
\end{equation}
Counting repetitions, we apply the isotropic limit preceding
\eqref{pairform} at arbitrary centers
against \(\kappa(-\cdot)\xi\), using
\(|\log a|/t\to1\).
The same difference without mollification tends to zero in
\(L^1\). In view of the isotropic convergence, \eqref{slow}
and \eqref{away}, the normal and base energies outside any fixed
neighborhood of the pair are bounded by a constant depending on that neighborhood.
Where the two centers are separated by a fixed amount, a disk
of fixed small radius about each contains a single cluster of
degree one and has normal energy at least
\(\pi\log(1/a)-C\), by the 2d disk estimate. The total
energy divided by \(\pi t\) tends in \(L^1\) to two by
\eqref{uniform2}. Where the centers are close, use this total
and the uniform continuity of \(\xi\). Let the neighborhood
size and the minimum separation tend to zero, using first
a neighborhood much smaller than this separation.

An unordered pair of complex numbers is determined by its
first two moments. Indeed, for the pair \(\{b+f,b-f\}\) they
are \(2b\) and \(2(b^2+f^2)\). Taking the real and imaginary
parts of \(z,z^2\) in \eqref{smom}, with a cutoff equal to one
on \(D_{M+1}\), we obtain by Rellich compactness
\[
 P_j(x)\longrightarrow P(x)=\{b(x)+f(x),b(x)-f(x)\}
 \quad\text{almost everywhere on }D_2
\]
after a subsequence. The mean \(b\) and square \(f^2\) are in
\(H^1_{\rm loc}\). From \eqref{repel} and Fatou's lemma
\(\log |f|\in L^1_{\rm loc}\), in particular \(f\ne0\) almost
everywhere. We may use all compactly supported tests in \(z\)
and obtain on smaller base disks
\begin{equation}\label{mu2}
 (\pi t)^{-1}e^*\,dx\,dz\weak
 \mu=d x\sum_{p\in P(x)}\delta_p .
\end{equation}

On the same cylinders one has, as measures,
\begin{equation}\label{isom}
 \frac{\partial_\alpha w\cdot\partial_\beta w}{\pi t}
       \,dx\,dz\weak\delta_{\alpha\beta}\mu .
\end{equation}
To see this, recall that the normal stress
\(S^*_{\alpha\beta}=e^*\delta_{\alpha\beta}
 -\partial_\alpha w\cdot\partial_\beta w\)
has normal divergence
\(\partial_i(\delta^2\partial_iw\cdot\partial_\beta w)\).
After division by \(t\) the mixed coefficient tends to zero
in \(L^1\), by \eqref{uniform2}. Any limit of the normalized
normal stress is absolutely continuous with respect to \(\mu\).
Testing with products of base and normal functions shows that
for almost every \(x\) its atomic fiber has zero divergence
in \(z\). Such a matrix of measures supported on at most two points
vanishes, by prescribing the gradients of the tests at those
points. This gives \eqref{isom}.

For each \(i\) the vector measures
\[
 -(\pi t)^{-1}
    \big(\partial_\alpha w\cdot\partial_iw\big)_{\alpha=1,2}
         \,dx\,dz
\]
converge along a subsequence to \(V_i(x,p)\mu\), where on
every open base disk \(\Omega\Subset D_2\)
\begin{equation}\label{kin2}
 \liminf_j\int_\Omega T\,dx\ \ge\
 \pi\int_\Omega\sum_{p\in P(x)}\sum_i |V_i(x,p)|^2\,dx .
\end{equation}
Indeed, for smooth compactly supported test fields \(A_i(x,z)\),
the inequality of Cauchy and Schwarz and \eqref{isom} bound the
limiting pairing by
\[
 \left(\liminf\frac1\pi\int_\Omega T\,dx\right)^{1/2}
 \left(\int\sum_i |A_i|^2\,d\mu\right)^{1/2}.
\]
Use the representation theorem in \(L^2(\mu)\), first on
compact sets. Equation \eqref{mom2} now gives
\begin{equation}\label{trans}
 \partial_i\sum_{p\in P(x)}\xi(p)
   =\sum_{p\in P(x)}D\xi(p)\cdot V_i(x,p).
\end{equation}
In local coordinates on the space of distinct pairs these are
exactly the derivatives of the two points. More explicitly,
use \(z,z^2\) in \eqref{trans}. On the set where the roots lie
in two fixed disjoint disks, each root is a smooth function
of \(b,f^2\) on a neighborhood of the corresponding pair.
One can restrict to smaller disks and use a smooth extension
of that function on the coefficient space. By the Sobolev chain
rule and the two linear equations we have \(\partial_i p=V_i\)
almost everywhere there. A countable collection of such
charts covers all distinct pairs.

Testing \eqref{rsmall} after the normal change of variables gives
\[
 \delta^2\int |x_i\partial_iw+z_\alpha\partial_\alpha w|^2
          \,dx\,dz=o(1)
\]
on compact cylinders away from \(x=0\). Pair this expression
before squaring with \(\partial_\beta w/(\pi t)\) and use
\eqref{isom} and the inequality of Cauchy and Schwarz. It gives
\(x_i V_i(x,p)=p\) for almost every \((x,p)\) with respect to \(\mu\).
Thus \(x\cdot D b=b\) and \(x\cdot D(f^2)=2f^2\).
Integrating on almost every ray, we obtain
\begin{equation}\label{cone2}
 P(r \e^{i\theta})=\{r\,b_0(\theta)\pm r\,F(\theta)\}.
\end{equation}
The functions \(b_0,F^2\) have continuous \(H^1\)
representatives on the circle. Choose a continuous square
root \(F\) on the parameter interval \([0,2\pi]\), using
a choice on each component of the complement of the zero set.
The end values agree up to sign. By \eqref{kin2} and
\eqref{trans} the integral of \(|F'|^2\) off the zero set is
finite. This lift is \(H^1\) on the whole interval, by summing
the fundamental theorem of calculus on the component intervals
where it is nonzero and assigning zero values at interior
zeros. The zero set has measure zero. In this notation the
lower bound in \eqref{kin2} is exactly
\(2\pi\int_\Omega (|Db|^2+|Df|^2)\,dx\), where the sign of \(f\)
is chosen locally away from coincidences. Thus only derivatives
of local Sobolev representatives enter the formula.

For almost every \(x\) with distinct limiting points \(p_1,p_2\),
\begin{equation}\label{sharpn}
 \liminf_j(N(x)-L)\ge
 2\gamma+4\pi\log D-2\pi\log |p_1-p_2|-C_M/D .
\end{equation}
Indeed, fix \(x\) and let \(\eta<|p_1-p_2|/4\).
By \eqref{pairform} the boundary data on \(\partial D_\eta(p_i)\)
satisfy, after rotation by a constant phase,
\[
 \|q_i\|_{C^1}\le C\eta/|p_1-p_2|+o_j(1),\quad
 \|1-\rho_i\|_\infty=O_\eta(a^2),\quad
 \|\rho_i'\|_\infty=O_\eta(a).
\]
By the interpolation in \eqref{cdisk} we have
\[
 E_a(w,D_\eta(p_i))\ge\pi\log(\eta/a)+\gamma-o_\eta(1)-o_j(1),
\]
with \(j\to\infty\) first. On \(A_\eta=D_D\setminus
\bigcup_i\overline D_\eta(p_i)\), let \(g(z)=\sum_i\log|z-p_i|\).
By \eqref{pairform} and integration by parts,
\[
 \begin{aligned}
 \lim_j\tfrac12\int_{A_\eta}|D_z w|^2\,dz
 &=\tfrac12\int_{\partial A_\eta}g\,\partial_\nu g\,ds\\
 &=4\pi\log D-2\pi\log\eta-2\pi\log|p_1-p_2|
      +O_M(D^{-1})+o_\eta(1).
 \end{aligned}
\]
Adding the three contributions proves \eqref{sharpn}.

Define the functional on unordered pairs on a base disk by
\begin{equation}\label{eff}
 \mathcal I_\Omega(P)
 =\pi\int_\Omega
  \big(|Db|^2+|Df|^2-2\log|2f|\big)\,dx ,
 \qquad P=\{b\pm f\}.
\end{equation}
Set \(c_j=L+2\gamma+4\pi\log D\). Combining
\eqref{sharpn}, \eqref{uniform2}, Fatou's lemma and
\eqref{kin2}, we have
\begin{equation}\label{limlow}
 \liminf_j\int_\Omega(N+T/2-c_j)\,dx
    \ge \mathcal I_\Omega(P)-C_{M,\Omega}/D .
\end{equation}

\medskip
\noindent\emph{Boundary values on the collar.}
To prove minimality of the limit we also need an upper bound.
We describe the construction for the two traces in detail. The difficulty
is that the vortex positions on the boundary are known only up
to \(o(1)\) in the \(z\) variable, while the regions where the modulus changes in
this variable have radius of order \(a\). Linear interpolation
of the complex maps can be expensive even when their centers
are very close.

Choose a base radius in \((1/2,1)\) on which the boundary
integrals of \(|N-L|+T\) and the squared angular derivatives
of the four mollified moments in \eqref{smom} stay bounded
along a subsequence, and those moments tend to the prescribed
limits in \(L^2\) on the circle. This is possible by first
taking a subsequence for almost everywhere convergence in
radius of the \(L^2\) errors, then using Fatou's lemma for the
bounds. By the Sobolev estimate on an interval the moment
convergence is uniform. By \eqref{smom}, the actual pairs converge
uniformly on that circle, even at a coincidence. Invert the
continuous map from a bounded unordered pair to its mean
and squared half difference, which is a homeomorphism onto
its image by compactness.

We may take this radius to be one. For a radius \(r_*\) rescale
both \(x,z\) by \(r_*\), replacing \(a,D\) by \(a/r_*,D/r_*\)
and leaving \(\delta\) unchanged. The energy is then divided
by \(r_*^2\), the new constant \(c_j\) is the old one minus
\(2\pi\log r_*\), and the limiting pair is unchanged by
\eqref{cone2}. The bounds continue to hold, increasing \(M\)
by at most a factor two. We always take \(D\) large and fixed
before the limit in \(j\). Constants in errors written
\(C_M/D\) are uniform for this choice of base radius.

On \(D_1\times D_D\) first remove a phase \(\beta_j(x)\)
equal to an argument of \(w_j(x,D)\) at the positive real
point of the outer circle. A smooth lift exists on the whole
base disk. By the isotropic convergence,
\(\delta |D_x\beta_j|=o_j(1)\) uniformly. This changes the
energy by \(o_j(1)\) on maps with bounded integrated \(T\)
and bounded modulus. On \(D/2\le|z|\le D\) the resulting phase
is \(2\arg z+\psi\), where for fixed \(D\)
\[
 |\psi|\le C_M/D+o_j(1),\qquad
 |D_z\psi|\le C_M/D^2+o_j(1),\qquad
 \delta |D_x\psi|=o_j(1).
\]
This follows by integrating \eqref{pairform} from the positive
real point and using the total degree two. The modulus is
\(1+O_D(a^2)\) with normal and scaled base derivatives \(O_D(a)\).
Interpolate the modulus to one and \(\psi\) to zero with
a smooth cutoff in \(|z|/D\), equal to the new values for
\(|z|\ge 3D/4\). This replaces the map by its product with a
smooth nonzero factor equal to one inside \(D/2\).
The factor and its inverse have modulus \(1+O_D(a^2)\),
normal derivative at most \(C_M/D^2+o_j(1)\), and scaled
base derivative \(o_j(1)\).

The modified map has normal outer trace \(\e^{2i\arg z}\).
The total change of energy is at most \(C_M/D+o_j(1)\) in
absolute value.
We point out that the same bound holds when we undo these changes
on bounded competitors with bounded integrated \(T\) for fixed \(D\)
and normal energy bounded by \(C_M+o_j(1)\) on the outer annulus. For the potential
term use that the change of the modulus deficit divided by
\(a\) is \(O_D(a)\) there. For the Dirichlet terms use
the inequality of Cauchy and Schwarz on the annulus of area \(O(D^2)\). The competitors
below have these bounds, with the annular estimate taken after
the collar width tends to zero. Undoing the changes restores
the original traces on both parts of the cylinder boundary.

The base trace \(A_j(\theta,z)\) of the modified map satisfies
\begin{equation}\label{abcost}
 \int_{S^1}\bigg(|N(A_j)-L|
       +\delta^2\int_{D_D}|\partial_\theta A_j|^2\,dz\bigg)\,d\theta\le C_D .
\end{equation}
Here and below \(N(Z)=E_a(Z,D_D)\) on each normal disk.
Let \(P_0(\theta)=\{b_0\pm F\}\) be the limiting pair on
the circle. Uniformly at fixed positive distance from
\(P_0(\theta)\), \(A_j\) has modulus \(1+O(a^2)\), normal
modulus derivative \(O(a)\), and agrees in phase with the
product of the two angular maps centered at \(P_0(\theta)\)
up to \(O_M(1/D)+o_j(1)\). Its phase gradient there agrees
with the product gradient up to \(o_j(1)\) inside \(D/2\)
and \(O_M(D^{-2})+o_j(1)\) outside. These statements follow
from uniform pair convergence, \eqref{pairform}, and integration
along paths to the outer circle avoiding the two points.
For each fixed distance, the paths can have bounded length
by detouring around the two disks, using smaller disks for
the variation. Constants in \(O(a^2),O(a)\) may depend on that
distance. The phase variation here and below is modulo
\(2\pi\), with a small real difference whenever it is used.

Let \(\ell=2\pi/n\) with \(n\) an integer tending to infinity.
Consider also a trace \(B_j(\theta,z)\) with the same external
normal trace, given by a product of two fixed smooth vortices as
before \eqref{sharpn} at scale \(a\), centered at a smooth
unordered pair \(P_\ell=\{b_\ell\pm F_\ell\}\) and adjusted
to \(e^{2i\arg z}\) in the outer annulus by the same kind of
phase cutoff. We require
\begin{equation}\label{appair}
 \sup_\theta\operatorname{dist}_2(P_\ell,P_0)\le \ell^3,\qquad
 \min|F_\ell|\ge c\ell^6,\qquad
 \int_{S^1}(|b_\ell'|^2+|F_\ell'|^2)\,d\theta\le C .
\end{equation}
The bound on the integrated angular term in \eqref{abcost}
holds on this trace as well for large \(j\), since the squared
translation derivatives of each vortex integrate to \(O(t)\).
The normal excess in absolute value is bounded pointwise by
\(C_D(1+|\log\ell|)\) for \(j\) large at fixed \(\ell\).
This follows by integrating the product energy outside its
vortex disks as in \eqref{sharpn}. The constants can be taken uniform
for fixed 2d vortices as \(\ell\downarrow0\).

\begin{lemma}\label{coll}
There are maps on \(\{1-\ell<|x|<1\}\times D_D\) with outer
base trace \(A_j\), inner base trace \(B_j\), and external
normal trace \(e^{2i\arg z}\), for which
\[
 \limsup_{\ell\downarrow0}\limsup_{j\to\infty}
   \int_{1-\ell<|x|<1}\big(N+T/2-L\big)\,dx\le0 .
\]
They have uniformly bounded modulus. The integrated tangential
energy and the normal energy on \(D/2<|z|<D\) tend to zero
in this same order of limits.
\end{lemma}
\begin{proof}
Use the coordinates \((\theta,1-|x|)\) on the strip. Their
metric factors are bounded above and below independent of
\(\ell\). We estimate the normal energy after subtracting
\(L\) at each point, keeping the exact coefficient of \(L\)
throughout. Constants in this proof may depend on the fixed \(D\)
and maps. Take \(j\to\infty\) for fixed \(\ell\) first.

Divide the strip into squares of side \(\ell\), using a common
translation of the angular grid. Choose that translation so
that the sum of \(|N(A_j)-L|\) at the \(n\) division points
is at most \(C_D/\ell\), by averaging. We first fill the
vertical sides of these squares, joining \(A_j\) to \(B_j\)
at the fixed angle. Then each square has a full boundary
map, which will be extended from its center along rays.
We estimate the energy for both operations.

For a representative pair and a small length \(k>0\), we
can enclose both points in one or two disjoint disks of radii
between \(k\) and \(C k\), so that moving each point by at
most \(k/100\) keeps it well inside its disk. For example if
the separation is bigger than \(20k\), take two disks centered
at the points of radii in \([k,2k]\). Otherwise take one disk
at the mean of radius in \([100k,200k]\). Thus the points
are in the inner quarter of their disks, and the disks have
room for fixed enlargements. All disks used below lie inside
\(D/2\) when \(\ell\) is small.

For each vertical side use \(k=\ell^2\) and representative
pair \(P_0\) at its angle. Away from the disks the two traces
have phases differing by a bounded small real function by
\eqref{appair} and the exterior estimates. They have modulus
\(1+O_\ell(a^2)\) and modulus derivatives \(O_\ell(a)\).
Their phase gradients are bounded by \(C\) times the sum
of the inverse distances to the representative points, plus
\(C_D\), for all large \(j\). In particular their exterior
energies are \(O_D(1+|\log\ell|)\). Interpolate the moduli
and phases linearly along the side there. Its derivative in
the side parameter has size \(O(1/\ell)\).

Inside each disk, of center \(c\) and radius \(d\), run the
following contraction from each end to the midpoint.
At distance \(l\in[0,\ell/2]\) from the chosen end set
\(\lambda=1-2l/\ell\). Compress the map at this end in the
disk about \(c\) by factor \(\lambda\), extending the current
interpolated circle value constantly on normal rays in the
annulus \(\lambda d<|z-c|<d\). To make the inner trace agree,
before compression multiply the map at this end on the outer
half of its disk by
\begin{equation}\label{adjust}
 \big(1+\eta(\rho_{\rm new}/\rho_{\rm old}-1)\big)
       \exp\big(i\eta(\varphi_{\rm new}-\varphi_{\rm old})\big).
\end{equation}
Here the data are those on the circle in the angular direction
of \(z-c\), and \(\eta\) is a fixed cutoff in \(|z-c|/d\),
zero up to \(1/2\) and one near one. The phase difference is
a real lift given by the interpolation. Its angular derivative
is bounded independently of \(\ell\) since the circle radius
times the exterior gradient is bounded. Thus \eqref{adjust}
adds at most \(C\) to the normal energy in that disk for all
large \(j\), using the modulus estimates also on the outer
half. The normal Dirichlet integral is invariant under
compression and the potential decreases. The annulus contributes
\(C(1+|\log\lambda|)\) in normal energy. At the midpoint
the two traces coincide for almost every \(z\).

Let \(Z\) denote the map on the full side, parametrized by
arclength \(l\). Evaluating \(A_j\) at the outer endpoint, we get
\begin{align}
 \int_{\rm side}(N(Z)-L)_+\,dl
  &\le C_D\ell(1+|\log\ell|+|N(A_j)-L|),\label{edgea}\\
 \delta^2\int_{\rm side}\!\int_{D_D}|\partial_l Z|^2\,dz\,dl
  &\le C_D k^2/\ell+o_j(1).\label{edgeb}
\end{align}
For \eqref{edgeb}, the derivative from the compression contributes
at most \(C\delta^2 d^2\ell^{-2}(N_{\rm end}+C)\)
per unit length by the change of variables on the compressed
disk. The other derivatives contribute \(O_{\ell,D}(\delta^2)\)
per unit length. Use \(N_{\rm end}\le L+O_{\ell,D}(1)\).
The bounds are uniform for the selected grid.

Parameterize its boundary by arclength \(p\), writing
\(Z(p,z)\) for the prescribed map. For the angular interval
\(I\) of the square put
\[
 k_I=C_1\left(\ell+
       \int_I(|b_0'|+|F'|)\,d\theta\right).
\]
The integral is taken in a continuous lift over \(I\), including
a change of sign at the parameter seam if necessary.
Use the disks described above with \(k=k_I\) about the pair
at the middle angle. Choose \(C_1\) a large absolute constant.
Every point of every pair on the square boundary, and all
the smaller disks on the two sides, lie in the inner quarter
of the assigned disks. In addition
\begin{equation}\label{sumk}
 \max_I k_I\to0,\qquad
 \sum_I k_I^2\le C\ell\left(1+\int_{S^1}(|b_0'|^2+|F'|^2)\,d\theta\right).
\end{equation}
This follows by the inequality of Cauchy and Schwarz. Select the radii \(d\) in
the indicated ranges so that for each disk
\begin{equation}\label{circle}
 d^2\int_{\partial Q}\int_0^{2\pi}
  |\partial_p Z(p,c+d \e^{i\gamma})|^2\,d\gamma\,dp
 \le C\int_{\partial Q}\int_{D_D}|\partial_p Z|^2\,dz\,dp ,
\end{equation}
by averaging in radius. Here \(Q\) denotes the square.

On the exterior \(\Omega\) of the disks write
\(Z(p,z)=\rho_p\e^{i(G+\chi_p)}\). Here \(\e^{iG}\) is the product
of the angular maps at the centers, counted with multiplicity and
adjusted to \(\e^{2i\arg z}\) outside \(D_{3D/4}\). For a point
\(q\in D_{d/4}(c)\) we have
\[
 \left|\arg\frac{z-q}{z-c}\right|
 \le\arcsin\frac{|q-c|}{|z-c|}
 \le\begin{cases}
 \arcsin(1/4)& |z-c|\ge d,\\
 \arcsin(1/2)& |z-c|\ge d/2 .
 \end{cases}
\]
The same short phase interpolation on the vertical sides therefore
gives a single real lift. For \(D\) large we obtain
\[
 \begin{aligned}
 \|\chi_p\|_{L^\infty(\Omega)}
   &\le 2\arcsin(1/4)+O_M(1/D)+o_j(1),\\
 |D_z(G+\chi_p)|&\le C/d\qquad(d/2\le |z-c|\le d),\\
 \|1-\rho_p\|_{L^\infty(\Omega)}
       +a\|D_z\rho_p\|_{L^\infty(\Omega)}&\le C_{\ell,D}a^2,\\
 \int_\Omega |D_z(G+\chi_p)|^2\,dz&\le C_D(1+|\log\ell|).
 \end{aligned}
\]

At the point \(x_Q+s(p-x_Q)\), \(0<s\le1\), with \(x_Q\)
the center and \(p\) also denoting the corresponding boundary
point, use outside the disks
\[
 (1+s(\rho_p-1))\exp(i(G+s\chi_p)).
\]
In each disk compress \(Z(p,\cdot)\) by \(s\), using
\eqref{adjust} with the new circle value just defined, and
extend that value constantly in the normal radial direction
on the remaining annulus. As on the sides, for the map \(Y\)
so obtained,
\begin{equation}\label{fanN}
 N(Y)-L\le (N(Z(p,\cdot))-L)_+
                 +C_D(1+|\log\ell|+|\log s|).
\end{equation}
Only one copy of the original energy near the zeros enters this estimate.

On each triangle the area element is \((\ell/2)s\,ds\,dp\). Base derivatives are bounded
by \(C(\ell^{-1}|\partial_s|+s^{-1}|\partial_p|)\) in the
sense of the chain rule. On the exterior and the radial
annuli, the factor \(s\) in the interpolated modulus and
phase difference cancels \(s^{-1}\) in the \(p\) derivative.
The circle values on the annuli are controlled by \eqref{circle}.
In a disk before compression, call the corrected map \(Z_s\).
The \(p\) derivative after compression has squared integral
\(s^2\int |\partial_p Z_s|^2\,dz\). Before compression this last
integral without \(s^2\) is at most
\[
 C\int_{B_d(c)}|\partial_p Z|^2\,dz+
 C d^2\int_0^{2\pi}|\partial_p Z(p,c+d \e^{i\gamma})|^2
                                      \,d\gamma .
\]
This follows from \eqref{adjust}, since the moduli on the
circle are bounded below. The \(s\) derivative after compression
has squared integral at most \(C d^2(1+N(Z(p,\cdot)))\),
by changing variables and using the bounded phase difference.
The exterior \(s\) derivatives have squared integral bounded
by \(C_D\). Consequently
\begin{align*}
 \int_Q T(Y)\,dx
 &\le C\ell\delta^2\int_{\partial Q}\int_{D_D}|\partial_p Z|^2\,dz\,dp\\
 &\quad +C\frac{k_I^2}{\ell}\delta^2
              \int_{\partial Q}(1+N(Z(p,\cdot)))\,dp+C_D\delta^2 .
\end{align*}
The constructions are bounded and agree on the joining faces.
The displayed finite energy bounds justify the Sobolev extensions
through the collapsed sets. For example the square center times
the normal disk is removable by a logarithmic base cutoff.
On a vertical side the two half maps have equal traces
almost everywhere at the midpoint.

We sum over the squares. In view of \eqref{abcost}, \eqref{edgea}
and \eqref{edgeb}, the total boundary integrals of
\((N-L)_+\) and the scaled squared tangential derivative are
bounded by \(C_D(1+|\log\ell|)\) and \(C_D+o_j(1)\), respectively.
In the second line of the last display the leading term in
\(N\) contributes at most \(C\sum k_I^2\) and its excess contributes
\(o_j(1)\) for fixed \(\ell\). Use \eqref{sumk} and
integrate \eqref{fanN}. The total excess is bounded above by
\(C_D\ell(1+|\log\ell|)+o_j(1)\). The normal outer annulus
is always in the exterior and its contribution tends to zero as well.
This proves the lemma.
\end{proof}

\medskip
\noindent\emph{Variation of the squared separation.}
We prove that the functional \eqref{eff} of the homogeneous pair
can be decreased with the same boundary values. The proof uses
the fact that in two normal dimensions the logarithm is harmonic
away from zero. The square of the half difference is unaffected
by exchanging the two points.

On \(D_1\) write \(b=r b_0(\theta)\) and \(f=r F(\theta)\).
The square \(H=f^2\) is single valued. For a complex map \(H\) set
\[
 {\cal J}(H)=\int_{D_1}\left(
          \frac{|DH|^2}{4|H|}-\log |H|\right)\,dx .
\]
For \(H=f^2\) the integrand agrees almost everywhere with
\(|Df|^2-2\log|f|\). Thus
\[
 \mathcal I_{D_1}(P)=\pi\big(\int|Db|^2\,dx+
{\cal J}(H)-2|D_1|\log2\big).
\]
We shall use smooth angular data approximating \(b_0,F\)
without imposing a positive lower bound on the original
\(|F|\).

\begin{lemma}\label{average}
Let \(F\) be a bounded \(H^1\) lift with periodic or antiperiodic
ends, \(F\ne0\) almost everywhere and \(\log|F|\in L^1\).
Put \(\chi(r)=(1-r^2)^2\). For \(\lambda>0\) small and
\(\zeta\) uniformly distributed on the unit complex disk,
\[
 \mathbb E\,{\cal J}(H+\lambda\chi\zeta)
 \le {\cal J}(H)-c\lambda+o(\lambda)
\]
where \(c>0\) depends only on an upper bound for \(|F|\).
The same estimate holds uniformly along a uniformly convergent
sequence of such lifts with this almost everywhere nonzero
limit, in the sense that the error divided by \(\lambda\)
tends to zero as \(\lambda\to0\) and the sequence index tends
to infinity.
\end{lemma}
\begin{proof}
Write \(A=|F(\theta)|^2>0\) at a fixed angle, and \(s=A r^2\).
First keep the original numerator \(|DH|^2\) in the Dirichlet
term, changing only its denominator. For \(w>0\) define
\[
 g(w)=w\,\mathbb E\frac1{|w+\lambda\zeta|}.
\]
It is bounded by an absolute constant, by integration on disks.
For every \(B>0\),
\begin{equation}\label{rearr}
 \int_0^B(g(w)-1)\,dw\le0 .
\end{equation}
Indeed, the left side multiplied by \(2\pi\) is the expected
change of the integral of \(|z|^{-1}\) over the disk \(D_B\)
when the singularity is translated. It is nonpositive by
layer integration over disks, since the overlap of two disks
is largest when they are concentric.

At this angle \(|DH|^2/(4|H|)=|F|^2+|F'|^2\) is independent
of \(r\). The expected change from the denominator alone
is proportional, with nonnegative factor, to
\[
 \int_0^A \left(g\left(\frac{s}{(1-s/A)^2}\right)-1\right)\,ds .
\]
The function \(w=s/(1-s/A)^2\) increases convexly from zero
to infinity. Hence \(d s/d w\) is nonnegative and
nonincreasing. Integrating \eqref{rearr} against this weight
gives a nonpositive change. One may first truncate in \(w\)
and integrate by parts, then use boundedness of \(g\).

We next control the two terms involving derivatives of the
cutoff in the numerator. For complex \(h\), \(k>0\), one has
\[
 \mathbb E\frac1{|h+k\zeta|}\le\frac{C}{|h|+k},\qquad
 \left|\mathbb E\frac{\zeta}{|h+k\zeta|}\right|
              \le\frac{C k}{(|h|+k)^2}.
\]
For \(|h|>2k\) subtract the constant \(1/|h|\) in the second
estimate using \(\mathbb E\zeta=0\). For the other values
rescale the locally integrable kernel. The squared cutoff
derivative term, divided by \(\lambda\), is bounded by
\[
 C\lambda|\chi'|^2/(s+\lambda\chi)\le C|\chi'|^2/\chi.
\]
For the mixed term only the radial derivative of \(H\) enters.
Since \(|H_r|=2s/r\), its expected absolute contribution
after averaging the signed term and dividing by \(\lambda\)
is bounded by
\[
 C\frac{|\chi'|}{r}\frac{s\lambda\chi}{(s+\lambda\chi)^2}
 \le C\frac{|\chi'|}{r}.
\]
Both majorants are bounded, and the expressions they bound
tend to zero for almost all \((r,\theta)\). This holds also
in the joint limit in the statement. Dominated convergence
proves an \(o(\lambda)\) upper bound.

Finally, the circular mean identity for the logarithm gives
\[
 \mathbb E\log|H+\lambda\chi\zeta|-\log|H|
 =\mathbb E\log^+\frac{\lambda\chi|\zeta|}{s}\ge0 .
\]
On \(r^2\le \lambda/(16(1+\|F\|_\infty^2))\), and
\(|\zeta|\ge1/2\), the last logarithm is bounded below by
a positive constant for \(\lambda\) small. This disk has
area bounded below by \(c\lambda\), giving the required gain.
All averages are justified by the integrable bounds above
and the assumed integrability of the original logarithm.
\end{proof}

We now show that we can take the boundary data in
\eqref{appair} and fill them by pairs \(Q_\ell\) on the unit
disk such that, for some \(\kappa>0\) independent of small
\(\ell\),
\begin{equation}\label{gain}
 \mathcal I_{D_1}(Q_\ell)\le \mathcal I_{D_1}(P)-\kappa .
\end{equation}
Put \(\eta=\ell^3/10\) and choose \(\sigma\in\{0,1/2\}\) so that
\(f(\theta)=\e^{-i\sigma\theta}F(\theta)\) is periodic. Choose
smooth periodic \(b_\ell,G\) with
\[
 \|b_\ell-b_0\|_{H^1\cap C^0}+\|G-f\|_{H^1\cap C^0}=o(\eta).
\]
For \(a\) uniform on \(D_\eta\), set
\(F_{\ell,a}=\e^{i\sigma\theta}(G+a)\). Covering \(G(S^1)\)
by arclength, using \(\|G'\|_1\le C\), gives
\[
 \mathbb P\{\min|F_{\ell,a}|<s\}
 \le\frac{|\{z:\dist(z,G(S^1))<s\}|}{\pi\eta^2}
 \le C\frac{s+s^2}{\eta^2}.
\]
For \(\log^-r=\max\{0,-\log r\}\), the bounds
\[
 \mathbb E\log^-|G+a|
 \le\begin{cases}
     \log^-|F|+C,& |F|\ge4\eta,\\
     \log(1/\eta)+C,& |F|<4\eta
    \end{cases}
 \le \log^-|F|+C'
\]
follow from \(|G-f|\le\eta/10\) and integration on \(D_\eta\).
Since \(\log^+|G+a|\) is bounded, by dominated convergence we have
\[
 \mathbb E\int_{S^1}\big|\log|F_{\ell,a}|-\log|F|\big|\,d\theta=o(1).
\]
With \(s=c_1\eta^2\) and \(c_1\) small, the first probability is
less than \(1/2\). We can therefore choose \(a\) so that
\(F_\ell=F_{\ell,a}\) satisfies \eqref{appair} and
\[
 \mathcal I_{D_1}(\{r b_\ell\pm r F_\ell\})
                   \longrightarrow\mathcal I_{D_1}(P).
\]

Fix \(\lambda>0\) small enough for the strict average decrease
in Lemma~\ref{average} for all small \(\ell\).
Use \(H_\ell=r^2 F_\ell^2\) and select a nonzero complex
number \(\zeta_\ell\) in the unit disk so that
\begin{equation}\label{winner}
 Q_\ell=\left\{ r b_\ell(\theta)\ \pm\
       \sqrt{H_\ell+\lambda\chi\zeta_\ell}\right\}
\end{equation}
satisfies \eqref{gain}. We may take all zeros of the expression
under the square root to be regular, by Sard's theorem applied
to \(-H_\ell/(\lambda\chi)\) away from the origin and boundary.
None occur sufficiently close to the origin or boundary for
fixed \(\ell,\zeta_\ell\), so there are finitely many.
Observe that the pair in \eqref{winner} is independent of
the choice of square root. Each local derivative of the square
root is \(O(\operatorname{dist}(x,x_*)^{-1/2})\) near a
regular zero \(x_*\). This is square integrable in two base
dimensions. At the origin the mean is Lipschitz and the
quantity under the square root is nonzero. Both
\(\int |D Q_\ell|^2\,dx\), understood as the sum for the two
points, and the integral of the absolute logarithm of the
separation are bounded independently of \(\ell\) by
\eqref{gain} and uniform boundedness of the points.

Fix \(\ell\), \(\nu>0\) and \(Q_\ell=\{p_1(x),p_2(x)\}\) as in
\eqref{winner}. With the truncated vortex of Section~\ref{prelim},
choose \(A\) large and set
\[
 Z_j(x,z)=\prod_{i=1}^2 U^A\left(\frac{z-p_i(x)}a\right),
 \qquad \gamma_A\le\gamma+\nu .
\]
Adjust the phase to \(2\arg z\) on the outer annulus as in
the construction of \eqref{abcost}. The product is globally defined. In local
charts the ordinary chain rule applies and its bounds extend
over the finitely many branch points, by square integrability
and boundedness. The product trace is the specified \(B_j\).
For fixed \(\ell\), the following upper estimate holds on
the unit disk,
\begin{equation}\label{recovery}
 \limsup_j\int_{D_1} (N(Z_j)+T(Z_j)/2-c_j)\,dx
 \le \mathcal I_{D_1}(Q_\ell)+2\pi\nu+C_M/D .
\end{equation}
We enlarge \(M\) by a fixed factor when bounding the positions
of the new points. The constant \(C_M\) is independent
of \(\ell,\nu,D\) for \(D\) large enough.

To verify \eqref{recovery}, at each distinct pair the normal
calculation of \eqref{sharpn} is an upper bound with an
additional \(2\nu\) in place of the lower bound. Indeed, on
the two disks of radius \(Aa\) the other factor is a
smooth angular map of bounded gradient for this fixed pair.
The mixed terms there tend to zero. Outside the vortex disks the canonical
product calculation applies. The outer adjustment contributes
\(O_M(1/D)\) by the bounds on the product phase. For domination,
if the separation is \(d\), the normal energy minus \(L\)
is bounded above by
\[
 C_{D,\nu}(1+\log^+(1/d)).
\]
To see this, bound the mixed term by integrating
\(C_\nu/((a+|z-p_1|)(a+|z-p_2|))\), splitting into disks of
radius \(d/2\) and their complement. Each individual gradient
energy is at most \(\pi\log(1/a)+C_{D,\nu}\), and the total
potential is bounded since the deficits are confined to
the vortex disks. This gives the required upper bound.

For the base energy, integration on a fixed small disk about
each distinct point gives
\[
 \delta^2\int_{D_D}|D_x Z_j|^2\,dz
       \longrightarrow \pi (|D_xp_1|^2+|D_xp_2|^2)
\]
almost everywhere. Recall that for a single vortex the two diagonal
translation integrals are \(\pi\log(1/a)+O(1)\). Angular integration
away from the vortex also bounds the mixed integral.
Products between the gradients at the two distinct points
are integrable with a bound depending on their separation.
The left side is at most \(C_\nu\sum |D_xp_i|^2\) for large
\(j\), by the estimate for one vortex and the product rule.
The outer correction contributes \(o_j(1)\) to the base energy.
This proves \eqref{recovery}.

Use this map on \(|x|<1-\ell\), rescaling the base alone by
\(1-\ell\). The integrated base Dirichlet term is unchanged
in two dimensions. The normal integral after subtraction
of \(c_j\) is multiplied by \((1-\ell)^2\). Its change contributes
\(O_D(\ell)\) in the limit, using the normal lower bound by
the disk estimate and the uniform bound in \eqref{gain}.
Fill the remaining collar by Lemma~\ref{coll}. The change from
subtracting \(L\) to subtracting \(c_j\) on the collar is
\(O_D(\ell)\). Undo the trace adjustments of
the construction of \eqref{abcost}. In fact the base energy of these competitors
is bounded for \(j\) large at fixed \(D,\ell,\nu\), and the
normal outer annular energy is \(O_M(1)+o_\ell(1)\) in the
limit in \(j\).

By minimality, \eqref{limlow}, \eqref{recovery} and \eqref{gain},
letting \(j\to\infty\) and then \(\ell\downarrow0\), we obtain
\[
 \mathcal I_{D_1}(P)\le \mathcal I_{D_1}(P)-\kappa+
                                   2\pi\nu+C_M/D .
\]
The limiting homogeneous pair is fixed before taking \(D\)
large. Indeed, the diameter pairs are defined by the same
set in \(D_M\), and the compactness argument may first use
one fixed larger disk. For any further increase in \(D\) the
same pair is obtained along the chosen subsequence. The choice
of the good base circle leaves it unchanged by homogeneity.
The gain in Lemma~\ref{average} is therefore independent of
\(D\). Taking \(D\) sufficiently large and \(\nu\) sufficiently
small gives a contradiction, proving Proposition~\ref{double}.
\hfill\(\square\)

\subsection{Two distinct planes and the energy of their intersection}\label{distinct}

Let us next consider a cone consisting of two distinct planes.
Note that the hypothesis concerns the measures and is independent
of the orientations of the two planes.

\begin{prop}\label{main}
For a global minimizer in \(\R^4\) and distinct planes \(P,Q\)
of dimension two through the origin, the following convergence
is impossible along any sequence \(R_j\to\infty\).
\begin{equation}\label{contra}
 \mu_{1/R_j}(u_{R_j})\weak\Hs^2\restr P+\Hs^2\restr Q
 \quad\text{locally in }\R^4.
\end{equation}
Consequently, if a singular blowdown exists, then
\[
 \liminf_{R\to\infty}\frac{E(u,B_R)}{R^2\log R}\ge3\pi^2 .
\]
\end{prop}

Families minimizing in a fixed domain with prescribed traces
lead to a different problem. For example, the union of two
complex lines is calibrated and can minimize area. All angles
between complex lines are allowed at the level of area alone.

We argue by contradiction. First, the logarithmic growth
coefficient has an integer normalization. In the situation
of \eqref{contra} this normalization is two. We then study
the motion of the two planes as the scale changes. Writing
\(t=\log R\), the mean squared cosine \(p(t)\) of the principal
angles of suitable fitted planes satisfies \(tp'(t)=4p(t)+o(1)\)
on the interior of intervals of separation. This excludes
recurrent acute angles. The position of the vortices relative
to the limiting planes requires a more precise estimate because
a displacement of size \(1/\sqrt t\) may change the energy by order one.

Once the limiting planes are the coordinate axes in \(\C^2\),
we replace the intersection by \(xy=\sigma\), \(\sigma=\pm1\).
On a bidisk of radius \(L\) the change of area contributes
\(-2\pi^2 t/L^2\). Transport of the original map outside
the bidisk adds \(2\pi^2 t/L^2\) to leading order. The energy
saving that remains comes from the increased normal length scale
\(\sqrt{1+|x|^{-4}}\) on the slices. We compute this term in
\eqref{in} with the exterior trace fixed.
The geometric information used below comes from
Propositions~\ref{entire} and~\ref{planes}.

Assume \eqref{contra} from now on. Then \(D(R_j)\to2\).
Conversely, if \(\liminf D<3\) and some blowdown is singular,
Proposition~\ref{entire} gives \(2\le q<3\), hence \(q=2\), and
the singular cone has precisely two distinct simple planes.
Either way \(D(R)\to2\). By Proposition~\ref{planes} every limit
is either a double plane or a pair of distinct complex lines for
some orthogonal complex structure. In oriented orthonormal frames
the matrix of mixed inner products of the latter planes is
\(cO\), where \(0\le c<1\) and \(O\in SO(2)\). Indeed, this is
the matrix of a complex linear projection preserving orientation
when \(c>0\). It remains to prove that \(c=0\).

For \(R=\e^t\), put \(\eps=1/R\), \(v=u_R\),
\(e=e_\eps(v)\) and \(V=V_\eps(v)\).
The stress tensor \(S=eI-Dv^TDv\) satisfies \(\Div S=0\).
Constants on fixed bounded sets may depend on the set and on \(u\).
Here \(t\to\infty\).
For \(a\in K_v\) and \(s/\eps\to\infty\), by Pigati--Stern
\cite[Corollary 1.7]{PS} we have
\begin{equation}\label{clear}
 E_\eps(v,B_s(a))\ge(\pi^2-o(1))s^2\log(s/\eps).
\end{equation}
By \eqref{allballs} the bound in Lemma~\ref{phase} is uniform
in the center. In particular,
by \cite[Proposition A.5]{PS},
\[
 E_\eta(v,B_1)\le C|\log\eta|
 \quad\Longrightarrow\quad \int_{B_{1/2}}V_\eta(v)\,dz\le C'
\]
for solutions at scale \(\eta\).

Suppose now that \(T(v)\) converges along a sequence to two
distinct oriented planes \(P,Q\) of weight one. On compact sets
off their union,
\begin{equation}\label{limj}
 j(v)\longrightarrow a_{P,Q}:=d\arg_P+d\arg_Q,\qquad
 S\longrightarrow \tfrac12 |a_{P,Q}|^2 I-a_{P,Q}\otimes a_{P,Q}.
\end{equation}
Here \(\arg_P\) is the polar angle of the projection on \(P^\perp\),
oriented so that \(P\) followed by \(P^\perp\) gives the ambient
orientation. Indeed, \eqref{clear} excludes \(K_v\) there.
Any distributional limit of \(j\) is coclosed with curl given
by the limiting current, as is \(a_{P,Q}\). Their difference
is an entire harmonic differential form of degree one with \(L^1(B_L)\) norm at most
\(CL^3\) for \(L\ge1\), by Lemma~\ref{phase}. It vanishes by
the mean value property. Local uniform convergence follows
from \eqref{away} on finitely many balls, or directly from the
phase estimates in its proof. In particular, a small normal circle
about a point of \(P\setminus\{0\}\) has degree one with the indicated
orientation for all large indices. This holds uniformly over
compact parts of \(P\setminus\{0\}\) for a sufficiently small fixed
normal radius, and also for nearby planes and frames.

In dimension four the normal trace of the stress is nonnegative.
We use this sign to bound the height and to obtain compactness
for the normalized height.

Write \(z=(x,y)\) in orthogonal coordinates along and normal to
a plane, with \(x,y\in\R^2\). Then
\begin{equation}\label{trace}
 \tr_{y} S=|D_x v|^2+2V.
\end{equation}
If \(f=|y|^2\), then \(\Div(S Df)=2\tr_y S\ge0\) by \eqref{trace}.
Consequently, for every center \(a\),
\begin{equation}\label{mean}
 r^{-2}\int_{B_r(a)} f e\,dz\quad\text{is nondecreasing in }r .
\end{equation}
In fact, putting \(Z=z-a\), the divergence of \(fSZ\) gives
\[
 r\int_{\partial B_r(a)}f(e-|\partial_r v|^2)\,dS
 =\int_{B_r(a)} f(2e+2V)\,dz+
 \int_{B_r(a)}\tfrac12(r^2-|Z|^2)\Div(S Df)\,dz.
\]
Here the radial derivative is centered at \(a\).
The same calculation works for any fixed affine plane.

Use nested cylinders over a compact patch of a simple plane in
a limiting cone, away from zero and from the other plane. The
normal radii are fixed and small. The coordinates may rotate
with the sequence provided they converge to the indicated
splitting. A cutoff \(\zeta\) equal to one on the smaller cylinder
can be chosen with \(D_y\zeta\) supported a fixed distance off
the cone. Testing the stress with \(\zeta^2(0,y)\) gives
\begin{equation}\label{cacc}
 \int_{\rm smaller} (|D_xv|^2+2V)\,dz
 \le C+C\int_{\rm larger}|y|^2 e\,dz .
\end{equation}
In view of \eqref{limj}, the terms with \(D_y\zeta\) are bounded.
In the remaining term absorb half of
\(\int\zeta^2|D_x v|^2\,dz\) by the inequality of Cauchy and Schwarz, using
\(S_{i\beta}=-\partial_{x_i}v\cdot\partial_{y_\beta}v\)
for the mixed entries.

\medskip
The following lemma deals with the possibility that several
nearby concentrations contribute to the average height. At the
scale of a large height error, the density bound of one rules
out a nonzero variance.

\begin{lemma}\label{harm}
In the cylinders just described let \(a=a_t\to0\), \(ta^2\to\infty\).
Suppose \(\int |y|^2 e\,dz\le Cta^2\) on the larger cylinder.
Along a subsequence there is a harmonic map \(b\)
from the smaller base to \(\R^2\) so that on compact subcylinders
about the plane
\[
 \frac{1}{t}\int |y/a-b(x)|^2 e\,dz\longrightarrow0.
\]
\end{lemma}

\begin{proof}
Shrink the cylinders a fixed amount whenever necessary.
First \(K_v\) lies in \(|y|\le C_0a\) there. Indeed, all points
of \(K_v\) have \(|y|=o(1)\) by \eqref{clear}. For a point with
\(|y|=d\ge a\), use \eqref{clear} on its ball of radius \(d/2\)
and \eqref{mean} out to a fixed radius. Since \(\log(d/(2\eps))\sim t\), we obtain \(ctd^2\le Cta^2\).
For a sufficiently large fixed \(M>2C_0+2\), \eqref{away}
then gives, on smaller cylinders,
\begin{equation}\label{tail}
 e\le C/|y|^2\quad (|y|\ge Ma),\qquad
 \int_{|y|\ge Ma}|y|^2 e\,dz\le C.
\end{equation}
By \eqref{cacc} one also has \(\int|D_x v|^2\,dz\le Cta^2\).

Take a smooth normal cutoff \(\chi\) equal to one near zero and
supported in the cylinder. Define
\[
 m_t(x)=\frac1{\pi t}\int\chi e\,dy,\qquad
 b_t(x)=\frac1{\pi t}\int\chi (y/a)e\,dy.
\]
We first show \(m_t\to1\), \(b_t\to b\) strongly in \(L^1_{\rm loc}\)
along a subsequence. The first convergence holds weakly as measures
by convergence to a simple plane in the cylinder. The second family is bounded
in local \(L^1\) by the inequality of Cauchy and Schwarz. To see the compactness, integrate
\(\Div S=0\) in \(y\), first against \(\chi\), then against
\(\chi y_\beta\), and take one more divergence in \(x\).
For a component \(f_t\) of \(m_t,b_t\) the result has the form
\begin{equation}\label{cz}
 \Delta_x f_t=\partial_i\partial_j H^t_{ij}
                  +\Div_x g_t+\ell_t,\qquad
 \|H^t\|_1=o(1),\quad \|g_t\|_\infty+\|\ell_t\|_\infty=o(1).
\end{equation}
Here \(i,j\) are tangential indices and summation is understood.
For \(\psi=1,y_\beta/a\), respectively, \eqref{cacc} gives
\[
 H^t_{ij}=\frac1{\pi t}\int\chi\psi\,\partial_i v\cdot\partial_jv\,dy,
 \qquad \|H^t\|_1\le
 \begin{cases}Ca^2&\psi=1,\\ Ca&\psi=y_\beta/a.\end{cases}
\]
For the first moment the additional term is
\[
 \frac1{\pi ta}\partial_i\int\chi S_{i\beta}\,dy
   =\frac1{\pi ta}\int\partial_{y_\gamma}\chi\, S_{\gamma\beta}\,dy .
\]
All terms differentiated on the cutoff are small by \eqref{limj}.

Localize the coefficients of \eqref{cz} by a cutoff equal to
one on a smaller disk \(D\). For the 2d fundamental solution
\(\Gamma\) of \(\Delta\), write on \(D\)
\[
 f_t=\partial_{ij}\Gamma*H^t_{ij}
       +D\Gamma*g_t+\Gamma*\ell_t+h_t,\qquad \Delta h_t=0 .
\]
By the weak \((1,1)\) estimate for \(D^2\Gamma\) and local
integrability of \(\Gamma,D\Gamma\),
\[
 \begin{aligned}
 |\{|\partial_{ij}\Gamma*H^t_{ij}|>\tau\}|&\le C\tau^{-1}\|H^t\|_1=o(1),\\
 \|D\Gamma*g_t+\Gamma*\ell_t\|_{L^\infty(D)}
     &\le C_D(\|g_t\|_\infty+\|\ell_t\|_\infty)=o(1).
 \end{aligned}
\]
The first term also tends to zero in distributions by duality.
Local smooth convergence of the harmonic remainders now gives
\((m_t,b_t)\to(1,b)\) in measure along a subsequence, with
\(\Delta b=0\). On compact continuity sets \(D'\Subset D\),
\[
 m_t\ge0,\quad \int_{D'}m_t\,dx\to|D'|
 \quad\Longrightarrow\quad \|m_t-1\|_{L^1(D')}\to0 .
\]
By \eqref{tail} and the inequality of Cauchy and Schwarz,
\[
 |b_t|\le M m_t+o_{L^1}(1),\qquad b_t\longrightarrow b
 \quad\text{in }L^1(D').
\]

Cover the compact base by grid squares \(D\) of side \(a\) and
center \(x_D\). For fixed \(L>4(M+2)\), put \(B_D=B_{La}(x_D,0)\).
By monotonicity and bounded overlap,
\[
 \int_{B_D}e\,dz\le C_Lta^2,\qquad
 \sum_D\int_{B_D}|D_xv|^2\,dz\le C_Lta^2 .
\]
For the exceptional squares we have
\[
 \mathcal E_t=\left\{D\colon\int_{B_D}|D_xv|^2\,dz>ta^3\right\},
 \qquad \#\mathcal E_t\le C_L/a,\qquad
 \sum_{D\in\mathcal E_t}|D|\le C_La .
\]
For any sequence \(D\notin\mathcal E_t\), let
\[
 V_D(X,Y)=v(x_D+aX,aY),\qquad \eta=\eps/a,\qquad
 \mu_D=\frac{e_\eta(V_D)}{\pi t}\,dX\,dY .
\]
By the degree argument following \eqref{limj}, we obtain along a subsequence
\[
 V_D(0,c_D)=0,\qquad |c_D|\le C_0,\quad c_D\to c,\qquad
 |\log\eta|/t\to1 .
\]
Apply Proposition~\ref{local} on bounded sets. For fixed \(Z,r\),
write \(z_D=(x_D,0)+aZ\). At a small fixed radius \(s\) the original
limit consists of one simple plane. Thus
\[
 \frac{\mu(B_r(Z))}{\pi r^2}
 \le\liminf\frac{E_\eps(v,B_{ar}(z_D))}{\pi^2t(ar)^2}
 \le\lim\frac{E_\eps(v,B_s(z_D))}{\pi^2ts^2}=1,
 \qquad \mu_D\weak\mu .
\]
At \(Z=(0,c)\) the reverse inequality follows from \eqref{clear}
on balls of radius \(r'<r\), followed by \(r'\uparrow r\).
The growth bound excludes the harmonic part. Equality in
monotonicity gives \(\mu=\Hs^2\restr P\) for a simple affine plane \(P\).
For \(\zeta\in C_c^\infty(B_L)\), \(i=1,2\), the stress identity gives
\[
 \left|\int \partial_{X_i}\zeta\,d\mu_D\right|
 \le\frac{C}{t}\|D\zeta\|_\infty
 \|D_X V_D\|_{L^2(B_L)}\|DV_D\|_{L^2(B_L)}
 \le C_L\sqrt a\,\|D\zeta\|_\infty .
\]
Hence \(\partial_{X_i}\mu=0\) in \(B_L\), and \(P=\{Y=c\}\).
By compactness on a slightly larger cylinder we obtain
\[
 \sup_{D\notin\mathcal E_t}\min_{|c|\le M}\frac1{ta^2}
 \int_{D\times B_{Ma}^2}|y/a-c|^2 e\,dz=o(1).
\]
Take \(c_t\) equal to a minimizing constant on each such square
and zero on \(\mathcal E_t\). Summing and using \eqref{tail}, we have
\[
 \begin{aligned}
 \frac1{\pi t}\int\chi|y/a-c_t|^2e\,dz
 &\le o(1)+C_La+C/(ta^2)=o(1),\\
 \|b_t-m_tc_t\|_{L^1(D')}&=o(1),\\
 \|c_t-b\|_{L^1(D')}&\le M\|1-m_t\|_1
     +\|m_tc_t-b_t\|_1+\|b_t-b\|_1=o(1),\\
 \int_{D'}m_t|c_t-b|^2\,dx
 &\le 4M^2\|m_t-1\|_1+2M\|c_t-b\|_1=o(1).
 \end{aligned}
\]
\end{proof}

\medskip
\noindent\emph{Fitting the planes.}
To monitor separation, take a nonnegative smooth radial
function \(\beta(r)\) supported in \(\e^{-3}<r<\e^3\), positive on
\([\e^{-2},\e^2]\), with \(\int_0^\infty\beta(r)r^3\,dr=1\).
Define
\[
 N(t)=\frac1{\pi^2t}\int \beta(|z|)\,z\otimes z\,e(z)\,dz,
 \qquad p_0(t)=\frac{\tr(N(t)^2)-4}{4}.
\]
At a limiting cone \(N\to\proj_P+\proj_Q\), counting a double
plane twice. Thus \(p_0\to c^2\) there, with \(c=1\) for a double
plane. Also for any fixed \(L\),
\begin{equation}\label{cslow}
 \sup_{|s|\le L}|p_0(t+s)-p_0(t)|\to0 .
\end{equation}
This follows by passing to a subsequence with \(s\) convergent
and using homogeneity of the limiting measure. The same argument
works for any smooth annular test of \(e/t\).

Fix \(0<d<1\). Consider large times in the closed set
\(p_0(t)\le1-d\). All limiting pairs here have angle bounded
away from zero. Choose a smooth function \(\phi\) on \([0,1]\)
positive except at zero, equal to the identity very near zero
and equal to one outside a small neighborhood of zero. Choose
this neighborhood so the corresponding angular tubes about
any limiting pair are disjoint, with room to enlarge them.
For two unoriented planes \(A,B\) through zero put
\[
 F(A,B,z)=|z|^2
 \phi\left(\frac{|\proj_{A^\perp}z|^2}{|z|^2}\right)
 \phi\left(\frac{|\proj_{B^\perp}z|^2}{|z|^2}\right),\qquad
 h(t)^2=\min_{A,B}\frac1t\int\beta F(A,B,z)e(z)\,dz .
\]
Let \(P_1^0(t),P_2^0(t)\) minimize this integral. Along any sequence
with limiting planes \(P_1,P_2\), compactness of the tests and their
first two derivatives gives, on the product of Grassmannians,
\[
 \frac1t\int\beta F(A,B,z)e(z)\,dz
 \xrightarrow{C^2} I(A,B):=\pi\sum_{i=1}^2\int_{P_i}\beta F(A,B,z)\,d\Hs^2(z).
\]
For \(H=(H_1,H_2)\), \(H_i\colon P_i\to P_i^\perp\), we have
\[
 \begin{gathered}
 I(A,B)=0\quad\Longleftrightarrow\quad \{A,B\}=\{P_1,P_2\},\\
 \tfrac12D^2I(P_1,P_2)[H,H]=\pi\sum_i\int_{P_i}\beta|H_i x|^2\,dx
 \ge c\sum_i|H_i|^2 .
 \end{gathered}
\]
Thus \(h(t)\to0\). For all large times in this set the unordered
pair is unique and depends smoothly on \(t\) locally, with a continuous
labeling on each interval. In fact
\begin{equation}\label{speed0}
 |(\proj_{P_i^0})'|\le C\big(h(t)+1/t\big).
\end{equation}
To check this, differentiate the first derivative of the
objective in a plane coordinate, holding the planes fixed.
For any fixed annular test \(f\) the identity
\[
 \frac{d}{d t}\int f e\,dz=-\int (2f+z\cdot Df)e\,dz
\]
follows by differentiating \(R^2 e_1(u)(Rz)\) with \(R=\e^t\).
The derivative
of \(F\) in a plane coordinate is homogeneous of degree two.
The derivative of the radial cutoff also occurs, so for this
estimate we use \(|\beta'|\le C\sqrt{\beta}\), which follows
from smoothness and nonnegativity. Since
\(|D_{A,B}F|\le C|z|\sqrt F\), the inequality of Cauchy and Schwarz bounds the
result by \(Ch\), including the factor \(1/t\) from the
objective. Inverting the Hessian gives \eqref{speed0}.

For \(|s|\le1\) in the separated range the two pairs at \(t\)
and \(t+s\) can be matched so that
\begin{equation}\label{over}
 \max_i\|\proj_{P_i^0(t)}-\proj_{P_i^0(t+s)}\|
      \le C(h(t)+h(t+s)).
\end{equation}
Indeed, after scaling to a common annulus the pairs approach
the same limiting pair by \eqref{cslow} and the preceding
compactness argument. In a smaller tube on the overlap both
integrands measure squared distance to the corresponding
plane. If the second plane is a graph \(y=B x\) over the first,
\(|Bx|^2\le2|y|^2+2|y-Bx|^2\). The tangential second moment in
this tube divided by \(t\) is uniformly positive definite
by convergence to a simple plane. This gives \eqref{over}.

\medskip
The rate below is needed because the interaction between the
phases is of order one, whereas the unnormalized energy is of
order \(t\). The condition on the length of the interval avoids
any assumption of separation at every scale.

\begin{prop}\label{cheight}
If \(p_0(s)\le1-d\) for \(|s-t|\le 6\log t\), then for all
large \(t\)
\[
 h(t)\le C_d/\sqrt t .
\]
\end{prop}

\begin{proof}
Suppose there are such \(t_j\) with \(\sqrt{t_j}h(t_j)\to\infty\).
Maximize \(h(s)\exp(-|s-t_j|/2)\) on the stated interval,
at \(T=T_j\). Since \(h\) is bounded and \(h(t_j)\gg t_j^{-1/2}\),
the distance from \(T\) to both ends tends to infinity.
With \(a=h(T)\), we have \(a\to0\), \(Ta^2\to\infty\), and
\[
 h(T+s)\le a\exp(|s|/2)
\]
for every fixed \(s\) when \(j\) is large. Use coordinates at
time \(T\) based on the two optimal planes, taking a convergent
subsequence of frames. For every integer \(k\), on the annulus
\(\e^{k-1}\le|z|\le\e^{k+1}\), in a fixed small angular tube
of either plane one has
\begin{equation}\label{growth}
 \frac1T\int |y|^2 e\,dz\le C a^2 \e^{4k+|k|}.
\end{equation}
The constant is independent of \(k\), although the choice of \(j\)
may depend on \(k\). Indeed, summing \eqref{over} in unit steps,
we bound the difference of the planes by \(Ca\e^{|k|/2}\).
Changing scale contributes \(\e^{4k}\) to the second moment.
The energy of the rescaled annulus divided by \(T\) is bounded
uniformly for fixed \(k\). We obtain \eqref{growth}
by the definition of \(h(T+k)\). For fixed \(k\) the tube can
be chosen well inside the region where \(F\) is squared
distance to the relevant plane.

Apply Lemma~\ref{harm} on compact patches and take a diagonal
subsequence. The limits agree on overlaps by the strong
conclusion of that lemma and convergence of the base measures.
On each punctured plane we obtain a harmonic map \(b_i\)
satisfying
\[
 \int_{\e^{k-1}<|x|<\e^{k+1}} |b_i|^2\,dx
 \le C\e^{4k+|k|}.
\]
This follows first on compact subsets and then by exhaustion.
The mean value inequality gives \(b_i=O(|x|^{1/2})\) near zero
and \(b_i=O(|x|^{3/2})\) at infinity. The singularity is
removable with value zero, and the interior second derivative
estimate on expanding balls makes \(b_i\) linear.

Now use the planes \(y=a b_i(x)\) as competitors in the definition
of \(h(T)\). On the two tubes Lemma~\ref{harm} makes the
normalized objective \(o(a^2)\). On the rest of the fixed
annulus the energy is \(O(1)\) by Lemma~\ref{phase} and
\eqref{clear}, so this part is \(O(1/T)=o(a^2)\).
This contradicts \(h(T)=a\).
\end{proof}

We will also use the following consequence at the ends of a
separated interval \([A,B]\). On any portion of length
\(O(\log t)\) adjacent to an end \(t\to\infty\), the
variation in the fitted pair, measured by the distance between
any two of its values, is \(o(1)\). To verify this, maximize
\(h(s)\exp(-|s-t|/2)\) on
\([t-6\log t,t+6\log t]\cap[A,B]\) for an arbitrary \(t\)
in the interval. The proof just given shows that there are
fixed constants \(L,C\) such that either \(h(t)\le C/\sqrt t\)
or a maximizer is within \(L\) of one end. Otherwise a
sequence contradicts the same harmonic argument. The artificial
ends at distance \(6\log t\) cannot contribute more than
\(Ct^{-3}\). Thus, on the whole interval,
\begin{equation}\label{ends}
 h(t)\le C/\sqrt t+
 C\sup_{[A,B]}h\,\big(\e^{-(t-A)/2}+\e^{-(B-t)/2}\big).
\end{equation}
For \(B=\infty\) the last exponential is omitted. Integrating
\eqref{speed0} gives the assertion for intervals with
\(A\to\infty\). In this use it is enough to take the supremum
near the respective ends. All constants above are uniform
for the given separation bound.

\medskip
\noindent\emph{Variation of the angle.}
Take a smooth nonpositive function \(\psi\) supported in
\(1/2<r<2\) such that \(\int_0^\infty \psi(r)r\,dr=-1/2\).
Set \(w(r)=\psi'(r)/r\). Then \(\int w r^3\,dr=1\).
Use smooth angular cutoffs \(\chi_i\) equal to one near
\(P_i^0(t)\), with disjoint supports in slightly wider tubes.
They depend on the fitted planes through fixed functions of
the squared normalized distance. When the planes are separated, set
\[
 M_i=\int w(|z|)\chi_i(z)\,z\otimes z\, e(z)\,dz .
\]
Let \(P_i\) be the plane spanned by the eigenvectors corresponding
to the two largest eigenvalues of \(M_i\).
The choice of \(w\) allows a rotation test supported in the same
annulus. Although \(w\) changes sign, \(M_i/(\pi^2t)\) approaches
\(\proj_{P_i^0}\) in norm by compactness. Thus \(P_i\) is defined
and smooth for large \(t\), with the same labeling as \(P_i^0\).
Moreover
\begin{equation}\label{shift}
 \|\proj_{P_i}-\proj_{P_i^0}\|\le Ch(t).
\end{equation}
Indeed, the mixed part relative to \(P_i^0\) is \(O(th)\) by
the inequality of Cauchy and Schwarz, since \(\beta\) is bounded below on the support
of \(w\) and \(F\) controls the squared distance there. The
diagonal parts have spectra separated by a distance comparable to \(t\). The estimate follows
by projecting the eigenvector equations onto the normal space.

For the moment assume \(|s-t|\le 6\log t\) is in the separated
range. In either tube use coordinates \(z=(x,y)\) with the
base plane now equal to \(P_i(t)\). By \eqref{cacc},
\eqref{shift} and Proposition~\ref{cheight}, we obtain on the supports
of the tests and in slightly larger tubes,
\begin{equation}\label{bounded}
 \int\big(|y|^2 e+|D_xv|^2+V+|Dv\,z|^2\big)\,dz\le C.
\end{equation}
For the last term use \(Dv\,z=D_xv\,x+D_yv\,y\).
Also \(K_v\) lies in \(|y|\le C/\sqrt t\) there by \eqref{mean}
and \eqref{clear}, as in Lemma~\ref{harm}.

For a real \(2\times2\) matrix \(B\), put
\(K_B(x,y)=(-B^Ty,Bx)\). Write \(A:B=\tr(A^TB)\) for the
matrix inner product. In differentiating a mixed part we
hold the orthonormal frames fixed at the time of evaluation.
For \(\|B\|\le1\) we show that
\begin{equation}\label{torque}
 (M_i')_{yx}:B
 =-\int\psi S(D\chi_i,K_Bz)\,dz+o(1).
\end{equation}
The notation \(K_Bz\) denotes the value of the indicated linear
map. In fact \(v_t=Dv\,z\), and the equation gives
\[
 \partial_t e=\Div(Dv^T v_t)+2V .
\]
Apply this to the test \(w\chi_i(y\cdot Bx)\). The term with
\(D(y\cdot Bx)\) equals
\[
 -\int w\chi_i\, v_t\cdot Dv K_Bz\,dz
 -2\int w\chi_i\, v_t\cdot D_xv\, B^Ty\,dz .
\]
The first integral with its minus sign equals the right side of
\eqref{torque} without the error. This follows from
\(\int S:D(\psi\chi_i K_Bz)\,dz=0\), since \(K_B\) is skew and
\(D\psi=wz\).

Here are bounds for all discarded terms. In \(|y|\le\delta\)
with small fixed \(\delta\), the second integral is \(O(\delta)\)
by \eqref{bounded}. The term with \(Dw\) is bounded there by
\(C\delta\int|v_t|^2\,dz\), since \(Dw\) is radial. The potential
term is bounded by \(C\delta\int V\,dz\). The spatial derivative of
\(\chi_i\) vanishes there. On the complement of these thin tubes,
by \eqref{limj} and \eqref{away} we have \(v_t\to0\), \(V\to0\) and
bounded gradients on the relevant compact sets, since the
limiting phase is homogeneous of degree zero locally. The term
with \(\partial_t\chi_i\) is \(O(t^{-1/2})\) by \eqref{speed0},
with support away from the planes. Sending \(\delta\to0\)
proves \eqref{torque}. The argument is uniform by subsequence
compactness.

Recall that we orient the frames according to the current.
For a transverse pair let \(E,F\) be its two orthonormal
frames with two columns, \(D=E^TF\), and take
\[
 G=(I-EE^T)F(I-D^TD)^{-1/2},\qquad
 A=D(I-D^TD)^{-1/2}.
\]
In the orthogonal frame \((E,G)\) the second plane is \(x=Ay\).
Put \(J(x_1,x_2)=(-x_2,x_1)\), \(L=(I+AA^T)^{-1/2}\).
The phase form of this pair is, up to a common sign,
\[
 a=d\arg y+d\arg\big(L(x-Ay)\big).
\]
Indeed, the rows of \(L(I,-A)\) are orthonormal normal covectors
to the second plane. The two signs agree because interchanging
the two oriented spaces of dimension two preserves orientation,
and the change from \(F\) to its projected frame has positive
determinant. A common change of sign leaves the stress
\(S_a=\tfrac12|a|^2 I-a\otimes a\) unchanged.

Set \(b(x)=-A^T(\det L)Jx/|Lx|^2\). This is the normal gradient
of the second phase at \((x,0)\), by \(L^TJL=(\det L)J\).
For any cutoff \(\chi\) supported away from the second plane
and equal to one near the first,
\begin{equation}\label{flux}
 -\int\psi S_a(D\chi,K_B z)\,dz
 =-2\pi\int_{\R^2}\psi(|x|)\,Jb(x)\cdot Bx\,dx
 =:\mathcal F(D):B .
\end{equation}
To verify the sign, integrate the divergence of
\(\psi\chi S_a K_Bz\) outside \(|y|\le\rho\).
The stress is divergence free there on the support and
\(S_a(z,K_Bz)=0\). At \(y=\rho n\) the outer normal of the
remaining domain is \((0,-n)\), and the singular normal
gradient is \(Jn/\rho\). After multiplying by \(\rho\) from
the area element, the term of order \(1/\rho\) integrates to
zero in \(n\). The term of order one is
\[
 \big[-n(Jn\cdot b)+Jn(n\cdot b)\big]\cdot Bx=Jb\cdot Bx.
\]
The tangential part of \(K_Bz\) is \(O(\rho)\), and the
remaining terms vanish. This proves \eqref{flux}.
In particular, with \(s=(1-c^2)^{1/2}\),
\begin{equation}\label{calc}
 \mathcal F(cI)=\pi^2(c/s)I,\qquad
 \mathcal F(D)=\pi^2(-J D^T J)+O(|D|^3)\quad(D\to0).
\end{equation}
Indeed, \(A=(c/s)I\) in the first case, and in the second
\(A=D+O(|D|^3)\), \(L=I+O(|D|^2)\). In both cases use
\(\int \psi(|x|)xx^T/|x|^2\,dx=-(\pi/2)I\).

Put \(p(t)=\tr(\proj_{P_1}\proj_{P_2})/2\). We have
\(p-p_0\to0\) uniformly in the separated range. For any sequence
of interior times as in Proposition~\ref{cheight}, pass to
limiting oriented planes and choose oriented limiting frames
with \(D=cI\). By \eqref{limj}, \eqref{torque} and \eqref{calc},
\((M_1')_{yx}\to\pi^2(c/s)I\) in frames converging to the
ones above. The analogous assertion holds with the planes
interchanged. The derivative of an orthogonal projector has
only mixed entries. For
\(Z=(\proj_{P_i}')_{yx}\), differentiating the commutation
of \(M_i\) and \(\proj_{P_i}\) gives
\begin{equation}\label{spec}
 Z(M_i)_{xx}-(M_i)_{yy}Z=(M_i')_{yx}.
\end{equation}
The diagonal parts divided by \(t\) tend to \(\pi^2 I,0\).
Thus \(tZ\to(c/s)I\). The mixed part of the other projection
in these limiting frames is \(scI\). Differentiating the trace
gives
\begin{equation}\label{drift}
 t p'(t)=4p(t)+o(1)
\end{equation}
uniformly at the indicated interior times. The two terms each
contribute \(2c^2\). This computation uses the exact
differentiated identity throughout.

We next check the condition on the length of the interval.
If \(\liminf p_0<\limsup p_0\), choose
\(0<a<b<1\) strictly between these limits. There are arbitrarily
late intervals \([A,B]\) on which \(p_0\) goes from \(b\) down to
\(a\), staying in \([a,b]\). Apply the preceding estimates with
\(d=1-b\). On the parts within \(6\log t\) of either end
the change in \(p\) is \(o(1)\) by \eqref{ends}, \eqref{speed0}
and \eqref{shift}. If the two parts overlap this already gives
a contradiction. On the remaining interval \(p'>0\) by
\eqref{drift}, again a contradiction. Hence \(p_0\) has a limit.
A limit in \((0,1)\) is impossible by integrating \eqref{drift}
on a half line. The given distinct pair excludes limit one.
Thus \(p_0\to0\) and all limiting pairs are perpendicular.

There is still a question of simultaneous rotation of the
planes. We provide the error estimate needed to settle it.
From now on all sufficiently large times are in a fixed
separated range. Label the planes continuously on this half line.
Orient them by the degree on a small meridian, using the ambient
orientation. This orientation is continuous, since the meridians
lie outside \(K_v\) and the absolute degree is one by \eqref{limj}.
In particular any subsequential oriented limit has these
orientations. Use the same convention for nearby fitted planes.

For the rest of the argument put \(\ell=t^{-1/2}\).
We will prove on every fixed compact annulus that
\begin{equation}\label{little}
 \sup_{z\in K_v}\dist(z,P_1(t)\cup P_2(t))=o(\ell),
\end{equation}
where the supremum is taken on the indicated annulus. The
distinction between \(O(\ell)\) and \(o(\ell)\) is essential.

First, \eqref{torque} and \eqref{spec} imply
\(\|(\proj_{P_i})'\|\le C/t\), since the angular derivatives
of the cutoffs are supported away from the planes. Thus
the variation over a fixed interval is \(O(1/t)\).
On the annulus \(r/\e<|z|<\e r\), \(r=\e^k\), take a small fixed
angular tube of \(P_i(t)\) and use \(y\) for its normal coordinate.
Changing scale from \(t+\log r\) in \eqref{bounded} gives
\begin{equation}\label{patch}
 \int |y|^2e\,dz\le C r^4,\qquad
 K_v\ \text{in the tube lies in }\ |y|\le C r\ell .
\end{equation}
The constants can be chosen independent of each fixed integer \(k\),
with \(t\) sufficiently large depending on \(k\). To see the
scaling explicitly, the volume times energy acquires the factor
\(r^2\), and the squared distance the factor \(r^2\). The change
of frames contributes at most \(C r^4 t (|k|/t)^2\) to the first
bound. One covers the annulus by finitely many subannuli in
the range of \eqref{bounded}. The complementary region is
free of \(K_v\) by \eqref{clear} and subsequence compactness.

On each fixed patch of Lemma~\ref{harm}, set \(a=\ell\), so \(ta^2=1\).
There is still a harmonic map \(b\) such that the first moments
\(b_t\) converge strongly in \(L^1_{\rm loc}\) to \(b\).
For every sufficiently large fixed \(M\), one also has
\begin{equation}\label{inner}
 \frac1t\int_{|y|\le M\ell}|y/\ell-b(x)|^2e\,dz=o(1)
\end{equation}
over compact parts of the base. Indeed, by \eqref{patch},
\eqref{cacc} and \eqref{away}, on each smaller cylinder,
\[
 \begin{gathered}
 K_v\subset\{|y|\le C\ell\},\qquad
 \int|D_xv|^2\,dz\le Ct\ell^2=C,\qquad \log(\ell/\eps)\sim t,\\
 \frac1t\int_{|y|>M\ell}(1+|y|/\ell)e\,dz
 \le C\frac{\log(1/\ell)}t+\frac C{t\ell}=o(1).
 \end{gathered}
\]
Note that the errors in \eqref{cz} still tend to zero. Applying
the square construction of Lemma~\ref{harm} at the zeros on the normal disks,
we obtain
\[
 \frac1t\int_{|y|\le M\ell}|y/\ell-c_t|^2e\,dz=o(1),\qquad
 \|b_t-m_tc_t\|_{L^1}=o(1).
\]
Since \(m_t\to1\), \(b_t\to b\) strongly in local \(L^1\) and
\(|c_t|\le M\), we get \eqref{inner} on the shrinking tube.

Pass to a diagonal subsequence in the moving frames. As before
we get a harmonic function \(b_i\) on each punctured plane.
By \eqref{patch} and \eqref{inner},
\(\int_{r/\e<|x|<\e r}|b_i|^2\,dx\le C r^4\)
for \(r=\e^k\). Thus \(b_i=O(|x|)\) everywhere and is linear.
Its linear part vanishes. In fact the defining mixed part
of \(M_i\) is zero, and division by \(\pi t\ell\) gives
\[
 0=\lim\frac1{\pi t\ell}\int w\chi_i\, y x^T e\,dz
   =\int_{\R^2} w(|x|)\,b_i(x)x^T\,dx.
\]
The exterior bound for the first moment justifies this limit.
Since \(\int w(|x|)xx^T\,dx=\pi I\), we have \(b_i=0\).
It follows that \(\int_{|y|\le M\ell}|y|^2 e\,dz=o(1)\)
on each fixed compact patch along the full family.

If \eqref{little} fails, take centers in \(K_v\) with height
\(d\ge c\ell\) on one of these patches. On balls of radius
\(d/2\), \eqref{clear} gives a positive lower bound for the
quantity in \eqref{mean}. On a ball of fixed small radius
\(\rho\) with the same center, the part \(|y|\le M\ell\)
contributes \(o(1)/\rho^2\) and the remaining part at most
\(C\rho^2\), since \(|y|^2e\le C\) there. Let \(t\to\infty\)
and then \(\rho\to0\). This contradicts \eqref{mean}.

We will use also \(\|\partial_t\chi_i\|_\infty=o(\ell)\).
Indeed, on the fixed annuli used in the fitting procedure
\[
 \frac1t\int_{\text{tube of }P_i(t)} |y| e\,dz=o(\ell).
\]
This follows by \eqref{inner} with \(b_i=0\), the inequality of Cauchy and Schwarz
and the exterior estimate for the first moment. Hence the first derivative
of the fitting objective at \(P_1(t),P_2(t)\) is \(o(\ell)\).
The positive Hessian and \eqref{shift} show that the two fitted
pairs differ by \(o(\ell)\). For the objective at \(P_i^0(t)\)
the same absolute first moment bound now holds. The differentiation
in \eqref{speed0} uses only bounded radial weights on the fixed
annulus multiplying the first derivatives of \(F\), which
are \(O(|y|)\) in these tubes. Outside them the energy is
bounded. This improves that speed to \(o(\ell)\), as required.

The next estimate keeps the dependence on distance to the planes.
Set
\[
 a_*=a_{P_1(t),P_2(t)},\qquad d=\dist(z,P_1(t)\cup P_2(t)).
\]
There are \(b_t^*>0\) with \(t^{-3/4}\le b_t^*=o(\ell)\)
such that on \(1/3<|z|<3\)
\begin{equation}\label{rate}
 |j(v)(z)-a_*(z)|\le C b_t^*/d^2
 \qquad(d\ge b_t^*).
\end{equation}
In fact, \eqref{little} at times \(t+\log r\) and the
\(O(1/t)\) speed of \(P_i\) imply that on \(1/(8t)<|z|<8t\)
the set \(K_v\) lies within distance \(o(\ell)|z|\) of the pair
at time \(t\), uniformly. Choose \(b_t^*\) so the last distance
is \(o(b_t^*)|z|\), increasing it to \(t^{-3/4}\) if necessary.
We can enlarge this range by any fixed factor.

On an annulus \(r/2<|z|<2r\) in that range, for smooth test
forms of degree two \(\eta\) supported there one has
\begin{equation}\label{project}
 \left|\int (J_v-d a_*)\wedge\eta\right|
 \le C b_t^* r^3\|D\eta\|_\infty .
\end{equation}
On a slightly larger annulus the support of \(J_v\) lies in
disjoint tubes. For the projection \(\pi_i\) onto the corresponding
plane \(P_i\), we obtain by Stokes' theorem and \eqref{limj}
\[
 \frac1{2\pi}\int_{D_{cr}^\perp}J_v
   =\frac1{2\pi}\int_{\partial D_{cr}^\perp}b=1,\qquad
 (\pi_i)_\#(J_v\restr\text{tube }i)=2\pi[\![P_i]\!]
\]
over the base annulus. Indeed, at time \(t+\log r\) the frames
differ from those at \(t\) by \(o(1)\), so each normal circle
of fixed small relative radius \(c\) has degree one.
Use the straight homotopy \(H_\lambda\) to the projections,
cut off to the identity outside the enlarged tubes and annulus,
with cutoff one wherever the test meets the moving support. Then
\[
 (H_1)_\#J_v=d a_*,\qquad
 |\partial_\lambda H_\lambda|\le C b_t^*r,\qquad
 |D H_\lambda|\le C
\]
on the relevant sets. Since \(dJ_v=0\), by the homotopy formula
\cite[Chapter 6, (2.25)]{Simon} and \eqref{curl} we get
\[
 \left|\int(J_v-d a_*)\wedge\eta\right|
 \le C b_t^* r\|d\eta\|_\infty\int_{\text{enlarged annulus}}|J_v|\,dz
 \le C b_t^* r^3\|D\eta\|_\infty .
\]

For a test supported on \(B_{2s}(z)\), with \(1/3<|z|<3\)
and \(b_t^*/32\le s\le1/64\), the right side can be replaced by
\(C b_t^* s^2\|D\eta\|_\infty\). To see this, observe that for
large \(t\) only points of the current in \(B_{3s}(z)\) contribute
to the homotopy integral, since the displacement is \(o(b_t^*)\).
Its total variation there is \(O(s^2)\) by \eqref{curl}.

To prove \eqref{rate}, take a first average at scale \(s_0=d/32\).
By \eqref{away} its difference from \(j(v)(z)\) is \(O(\eps/s_0^2)\).
The average of \(a_*\) is exact since this form is harmonic
on the small ball. Use \eqref{dyad} on the two forms, with
\(k=0\) for \(a_*\). The terms involving \(k\) up to scale
\(t\) sum to \(O(\eps\sqrt{t+\log t}/s_0^2)\).
The sum over scales larger than \(t\) is \(O(1/t)\) by the
dyadic bounds and the area estimate for the plane. At scales
\(s\le1/64\) the local form of \eqref{project} applies to
\(K_s(z-\cdot)\) and gives \(C b_t^*/s^2\) per scale.
For \(1/64<s<t\), partition the same kernel on dyadic annuli
about zero. The central ball of radius \(O(1/t)\) contributes
\(Ct^{-2}s^{-3}\) by \eqref{curl}. The remaining annuli have
\(r\lesssim1+s\), and \eqref{project} bounds their contributions by
\[
 C b_t^*(r^3s^{-4}+r^2s^{-3}).
\]
Summation in \(r\), then in \(s\), contributes \(O(b_t^*)\) in this
range. These estimates prove \eqref{rate}.

In the tube of the first plane, \(d=|y|\) near it. For
\(d\ge b_t^*\), by \eqref{away} and \eqref{rate} we have
\[
 |v_t|\le C b_t^*/d^2,\qquad
 |D_xv|\le C(1+b_t^*/d^2),\qquad V\le C\eps^2/d^4 .
\]
Indeed, \(a_*(z)\cdot z=0\), the tangential part of the
first phase vanishes and the second phase has bounded
gradient there. Return to the proof of \eqref{torque}.
The part \(d\le b_t^*\) of its error contributes \(O(b_t^*)\)
by \eqref{bounded}. On the rest the terms involving \(y\)
are bounded by a constant times
\[
 \int_{b_t^*}^{3} s^2
 \left(\frac{b_t^*}{s^2}+\frac{(b_t^*)^2+\eps^2}{s^4}\right)\,ds
 =O(b_t^*).
\]
The two factors of \(d\) come from the weight and the normal
area element. On the support of \(D\chi_i\) the replacement
of \(S\) by \(S_{a_*}\) contributes \(O(b_t^*)\), and
\(\partial_t\chi_i=o(\ell)\) as shown above. By \eqref{flux}
we obtain in the respective adapted coordinates
\begin{equation}\label{sharp}
 (M_1')_{yx}=\mathcal F(D)+o(\ell),\qquad
 (M_2')_{yx}=\mathcal F(D^T)+o(\ell).
\end{equation}

\medskip
\noindent\emph{Convergence of the planes at the required rate.}
Take continuously varying oriented orthonormal frames \(E,F\)
of \(P_1,P_2\) that are parallel in each plane, so
\(E^TE'=F^TF'=0\). They exist by solving the ordinary differential
equation \(E'=\proj_{P_1}'E\), and likewise for \(F\).
Use the normal frame \(G\) from \eqref{flux} for the first
plane and \(\widetilde G=(I-FF^T)E(I-DD^T)^{-1/2}\) for the
second. Put \(Z_1=G^TE'\), \(Z_2=\widetilde G^TF'\).
By \eqref{spec}, \eqref{calc}, and \eqref{sharp}, as \(D\to0\),
\[
 \begin{split}
 tZ_1&=-J D^T J +o(1)|D|+o(\ell),\\
 tZ_2&=-J D J +o(1)|D|+o(\ell).
 \end{split}
\]
Here the term \(o(1)|D|\) denotes a matrix bounded in norm by
a quantity tending to zero times \(|D|\). This form is useful
since the diagonal parts in \eqref{spec} need only converge
after normalization, without a specified rate.
Now \(D'=Z_1^T(I-D^TD)^{1/2}+(I-DD^T)^{1/2}Z_2\). With
\(\tau=\log t\) this gives
\[
 \frac{dD}{d\tau}=-2JDJ+f,\qquad
 |f|\le o(1)|D|+o(\e^{-\tau/2}).
\]
The map \(D\mapsto-JDJ\) is a symmetric involution on real
\(2\times2\) matrices. Since \(D\to0\), variation of constants
on its positive eigenspace can be integrated from infinity,
and on its negative eigenspace from any large \(\tau_0\).
Thus for arbitrarily small fixed \(\gamma>0\), taking \(\tau_0\)
large enough,
\[
 |D(\tau)|\le C_{\tau_0}\e^{-(\tau-\tau_0)/2}
 +\gamma\int_{\tau_0}^{\infty}
        \e^{-2|\tau-\sigma|}|D(\sigma)|\,d\sigma .
\]
Iterate the inequality. The integral operator with coefficient
\(\gamma\) is a contraction in the unweighted supremum norm
and also with weight \(\e^{(\tau-\tau_0)/2}\), since its
weighted norm is at most \(2\gamma/(2-1/2)\).
The remainder tends to zero in the unweighted norm and the
series of inhomogeneous terms is bounded in the weighted norm.
We obtain \(|D|=O(t^{-1/2})\). Substituting this into the
bound for \(f\) gives \(f=o(\e^{-\tau/2})\). Variation of
constants again gives \(|D|=o(t^{-1/2})\). Indeed, the fixed
initial term decays as \(\e^{-2\tau}\) up to a constant,
and convolution of \(o(\e^{-\tau/2})\) on this half line with
\(\e^{-2|\cdot|}\) is \(o(\e^{-\tau/2})\).
Thus \(|E'|+|F'|=o(t^{-3/2})\). Integration gives limiting
orthogonal planes with a position error \(o(\ell)\).
These are \(P,Q\) of \eqref{contra}, up to relabeling.

Choose fixed orthogonal complex coordinates \(x,y\) so that the
planes are \(y=0\) and \(x=0\). Reflect either complex coordinate
as necessary so the two meridian degrees are \(+1\).
Write
\[
 r=|x|,\ s=|y|,\ m=\max(r,s),\ d=\min(r,s),\qquad a_0=d\ar x+d\ar y.
\]
In these fixed coordinates there is a positive number
\(\alpha_t=o(t^{-1/2})\), with \(\alpha_t\ge t^{-3/4}\), such that
for \(1/(4t)\le m\le4t\),
\begin{equation}\label{fixed}
 \begin{split}
 K_v&\subset\{d\le\alpha_t m\},\\
 |j(v)-a_0|&\le C\alpha_t m/d^2,\qquad
 1-|v|\le C\eps^2/d^2,\quad \big|D|v|\big|\le C\eps/d^2
       \quad (d\ge 4\alpha_t m).
 \end{split}
\end{equation}
In fact on the unit annulus the derivative of the form of
a plane with respect to a smooth change of frame is
\(O(1/d^2)\) at distance \(d\) from it. Apply \eqref{little},
\eqref{rate} and \eqref{away} in the limiting frames and then
at times \(t+\log m\), taking a uniform upper bound for the
errors over \(|\log m|\le2\log t\). For \eqref{away} at small
distances one uses balls of radius a small multiple of \(d\)
on this rescaled annulus. Increasing \(\alpha_t\) by a fixed
factor takes care of the changes of frame. For every fixed
\(0<c<C<\infty\) and \(0<\rho<c/2\) one also has
\begin{equation}\label{tan}
 \int_{c<r<C,\ s<\rho}|D_xv|^2\,dx\,dy\le C_{c,C,\rho}
\end{equation}
and the analogous estimate with the coordinates interchanged.
This follows from \eqref{bounded} on a finite covering near
the plane, since the square of the frame error times \(t\)
is bounded. The rest is a compact region away from the planes.

\medskip
\noindent\emph{Smoothing the intersection.}
Let us compare the energies on a bidisk, where we can estimate
the derivatives in the two complex coordinates separately. For \(L>1\) put
\[
 Q_L^*=D_L\times D_L,\qquad
 B(t,L)=2\pi L^2\big(\pi\log(L/\eps)+\gamma\big).
\]
We use \(U^H,\gamma_H\) and \eqref{cdisk} from
Section~\ref{prelim}. We first let \(t\to\infty\) with \(L\)
fixed. The terms of order \(t/L^2\) must therefore be kept.

Take a radius \(b=b(t)\) with
\[
 \alpha_t=o(b),\qquad b=o(t^{-1/2}),
 \qquad\text{for instance } b=(\alpha_t t^{-1/2})^{1/2}.
\]
For fixed \(L\), on \(\{b\le r,s\le 3L\}\) all normal circles
have degree one in their respective variables. Indeed, by
\eqref{fixed} the modulus is positive there, so we can move
each circle to a fixed one. On \(s=b\), \(b\le r\le 3L\),
\eqref{fixed} gives the hypotheses of \eqref{cdisk} uniformly
on the slice in the \(y\) variable. For the phase derivative the error is
\(O_L(\alpha_t/b+\eps^2/b^2)\), and one can subtract a constant
phase on each circle. For \(b\le s\le L\), by the degree and
the inequality of Cauchy and Schwarz we have
\[
 \int_{b\le s\le L}\tfrac12|D_y v|^2\,dy
 \ge (1-C\eps^2/b^2)\pi\log(L/b)
 \quad (b\le r\le L).
\]
Integrate in \(x\), then interchange \(x,y\) and add.
Note that we use the potential only in the two disjoint regions
\(s<b\le r\) and \(r<b\le s\). The two gradient terms in the common
region use different variables. The missing base disks have
area \(\pi b^2\), and \(tb^2\to0\). Thus
\begin{equation}\label{lowbid}
 E_\eps(v,Q_L^*)\ge B(t,L)-o_L(1),
\end{equation}
where \(o_L(1)\) tends to zero as \(t\to\infty\) for fixed \(L\).

The following details allow the trace to be arbitrary near the
two planes. On fixed bounded regions with \(m\) bounded away
from zero and \(d\ge b/2\), we may write, after multiplication
of \(v\) by a constant unit complex number,
\begin{equation}\label{q}
 v=\rho\,\frac{xy}{|xy|}\exp(\mathrm i q),\qquad
 |q|\le C\alpha_t/d,\qquad
 |Dq|\le C\alpha_t/d^2 .
\end{equation}
Take a connected annulus \(c\le m\le C'\) containing the regions
in question. The quotient of the phases has a lift since its
two periods vanish. This also follows by fixing a lift on
the central torus and continuing it on the contractible
domain of the radii. The derivative bound follows from
\eqref{fixed} after division by \(\rho^2\). To bound the lift,
first join points where both radii are bounded below by \(c\)
by paths of bounded length, and then decrease the smaller
radius, integrating \(C\alpha_t/d^2\). This gives a single
choice of constant for the whole annulus.

Consequently on such a region one can replace the map by
\(xy/|xy|\) with a smooth or Lipschitz cutoff \(\zeta\), using
\[
 \big(1+(1-\zeta)(\rho-1)\big)
 \frac{xy}{|xy|}\exp\big(\mathrm i(1-\zeta)q\big).
\]
For \(0\le\zeta\le1,\ |D\zeta|\le C/d\), the integrated
absolute difference of the energy densities is \(o(1)\).
Indeed, \(V\) can only decrease, and both the old and new
densities differ from \(|a_0|^2/2\) by at most
\[
 C\left(\frac{\alpha_t}{d^3}
       +\frac{\alpha_t^2+\eps^2}{d^4}\right)
\]
by \eqref{fixed} and \eqref{q}. In normal polar coordinates
the area element has an extra factor of the radius \(d\).
Constants may depend on a fixed annulus or a fixed cutoff width.

Consider now \(c<r<C'\), \(s<b\). Arrange the preceding change
on \(b/2\le s\le b\) so the map, denoted by \(w\), has trace
\(xy/|xy|\) on \(s=b\) throughout the base interval on which
we will change the vortex. At the two ends of this interval
the cutoff in \(r\) can be tapered in adjoining strips while
leaving the inner disk itself unchanged. The extra energy is \(o(1)\),
and
\[
 \int_{c<r<C',\,s<b}|D_xw|^2\,dx\,dy\le C,\qquad
 \int_{c<r<C',\,s<b}|D_yw|^2\,dx\,dy\le Ct.
\]
The first estimate uses \eqref{tan} and the fact that the
change of the derivatives in the cutoff region tends to zero
in \(L^2\), by the same estimates. The second follows from
the energy growth. On the interval of canonical trace every
normal disk for \(w\) satisfies \eqref{cdisk}.

For a map \(W\) with the canonical trace on the tube and
\(0<\lambda=\lambda(r)\le1\), replace \(W(x,y)\) by
\[
 \begin{cases}
 W(x,y/\lambda),&s<\lambda b,\\
 xy/|xy|,&\lambda b\le s<b.
 \end{cases}
\]
We use either \(W=w\) or \(W=W_H=(x/r)U^H(y/\eps)\).
The normal Dirichlet energy on the smaller disk is unchanged
by the compression and the potential is multiplied by
\(\lambda^2\). The outer annulus contributes exactly
\(\pi\log(1/\lambda)\) in normal energy. Inside the smaller
disk the tangential derivative is
\[
 D_xW(x,y')-(D_yW(x,y')\,y')\otimes D_x\lambda/\lambda,
 \qquad y'=y/\lambda .
\]
The first term contributes at most its original squared
integral. After changing variables the squared integral of
the second is at most \(C\|D\lambda\|_\infty^2 b^2t=o(1)\)
for any fixed Lipschitz constant. The mixed term is \(o(1)\)
by the tangential bound. Outside the smaller disk the tangential
energy is \(O(b^2)\). The same bounds apply to \(W_H\), whose
tangential energy is \(O(b^2)\) on the tube.

On a strip of width \(h\) in the base radius, decrease
\(\lambda\) linearly from one to zero on the first half
using \(w\), then increase it from zero to one on the
other half using \(W_H\). At the middle slice both traces
are \(xy/|xy|\) almost everywhere. This gives an \(H^1\) map.
Indeed, the integrals just estimated are finite since
\(\int_0^1\log(1/\lambda)\,d\lambda=1\).
The traces agree in \(L^2\) by bounded convergence as
\(\lambda\downarrow0\), so the two Sobolev maps glue.
The increase on this whole strip, compared to the original map,
is at most
\begin{equation}\label{cost}
 C(1+|\gamma_H-\gamma|)\,|\{x:\ r\text{ in the strip}\}|+o(1).
\end{equation}
On the expanding half we used \eqref{cdisk} for \(w\)
and \(\pi\log(b/\eps)+\gamma_H\) for the normal energy of
\(W_H\). The constant in front of the area is absolute when
the two bounding radii have ratio at most two. The terms
tending to zero may depend on \(h,H\) and the annulus. Reversing
the strip gives the opposite interpolation.

For a map \(w\), set
\[
 N_w(x)=\int_{s<r/2}\big(\tfrac12|D_yw|^2+V_\eps(w)\big)\,dy.
\]
We need a bounded error in a weighted version of the leading
energy, since an error of order \(o(t)\) may be too large.
We show that for all \(A\ge1\) and large \(t\),
\begin{equation}\label{cnormal}
 \int_{A<r<2A}
       \big(N_v(x)-\pi\log(A/\eps)\big)_+\,dx\le C A^2 .
\end{equation}
First take \(A=1\). Use the preceding changes on \(1/2<r<3\).
To specify the cutoffs, take a radial base cutoff equal to one
on \([3/4,5/2]\), supported in \((1/2,3)\), multiplied by
a cutoff of \(s/b\) equal to one near \(1\) and supported
in \((1/2,2)\). Thus the trace at \(s=b\) is canonical
where required, while the contribution on \(s\ge b\) is \(o(1)\).
Interpolate on \([3/4,1]\) and \([2,5/2]\) with \(H\)
fixed large, and use \(W_H\) on \(1<r<2,\ s<b\).
This is a compact perturbation. By minimality, \eqref{cost}
and the energy of \(W_H\), we obtain
\[
 \int_{1<r<2}\left[
  \int_{s<b}(\tfrac12|D_yv|^2+V_\eps(v))\,dy
                 -\pi\log(b/\eps)\right]\,dx\le C.
\]
By \eqref{cdisk} the bracket is uniformly bounded below.
On \(b<s<r/2\), \eqref{fixed} gives the normal energy
\(\pi\log(r/(2b))+o(1)\) on each disk annulus, uniformly
in the base. This follows by the same integration of the
error as in \eqref{q}. This proves \eqref{cnormal} for \(A=1\).
The result for any \(A\) follows by using this unit estimate
at time \(t+\log A\). Thus the constant is independent of \(A\).
The same argument applies to the other end.

Fix \(L\ge 16\), \(0<h<1/4\) and a large \(H\) with
\(|\gamma_H-\gamma|\le1\). On the exterior \(m\ge L\) we first produce
a map \(\widetilde v\) equal to \(v\) for \(m\ge L+2h\).
Use the same constant phase in \eqref{q} on the whole annulus.
On \(r=L,\ s\le L\) its trace is
\((x/r)U^H(y/\eps)\), and on \(s=L,\ r\le L\)
the analogous formula with \(x,y\) interchanged.
Indeed, take a cutoff of \(m\) that equals one from \(L\) to
\(L+h\), and vanishes by \(L+2h\). Multiply it by a cutoff
in \(d/b\) equal to one for \(d/b\ge1\) and zero for
\(d/b\le1/2\), and apply \eqref{q}. In the two tubes \(d<b\)
use the interpolation above on \(L\le m\le L+h\), beginning
at \(W_H\) on the face. The tubes are disjoint. Thus
\begin{equation}\label{face}
 E_\eps(\widetilde v,\{m\ge L\})-E_\eps(v,\{m\ge L\})
 \le C L h+o(1).
\end{equation}
All differences on unbounded sets in this proof denote
integrals of the difference of densities over the bounded
region where the maps differ.

Estimate \eqref{cnormal} also holds for \(\widetilde v\)
on the exterior with a uniform constant for \(A\ge L\),
for sufficiently large \(t\) depending on \(L,h,H\). Here
is the verification. For \(s<b\) on a compressed original
slice, the normal energy is at most that of the original
slice plus \(\pi\log(1/\lambda)\) and an error due to the
preliminary cutoff. On a compressed model slice it is at most
\(\pi\log(b/\eps)+\gamma_H+\pi\log(1/\lambda)\).
Use \eqref{cdisk} on the original slice. The preliminary
cutoff changes the normal energy by \(o(1)\) in integrated
absolute value, both inside and outside \(s=b\), by the
estimates for \eqref{q} applied to the normal derivatives.
It follows that
\[
 \int_{L\le r\le L+2h}(N_{\widetilde v}-N_v)_+\,dx
 \le C L h+o(1).
\]
This proves the assertion. On \(s\) comparable to \(r\)
the energy density of the prepared map is bounded by \(C/r^2\)
on \(L\le m\le 3t\). The uniform constant follows from
\eqref{fixed} off the transition region. Within it, for
fixed \(L,h\), the errors in the cutoff construction on
this region converge uniformly to zero.

Fix smooth cutoffs \(\eta,\kappa\) on the nonnegative real
axis taking values in \([0,1]\). Choose \(\eta=1\) on
\([0,1/4]\) and \(\eta=0\) on \([1/2,\infty)\), and
\(\kappa=1\) on \([0,1]\), \(\kappa=0\) on \([2,\infty)\).
For \(\sigma=1,-1\) define a change of variables on the exterior
by
\[
 G_\sigma(x,y)=
 \left(x,y-\frac{\sigma}{x}\eta(s/r)\kappa(r/t)\right)
 \qquad(r\ge L,\ s\le r),
\]
and by interchanging the variables on the other part.
Put \(v_\sigma^{\rm out}=\widetilde v\circ G_\sigma\).
The change is the identity near the common edge \(r=s\),
and preserves \(m\). In each normal disk the displacement
has derivative \(O(r^{-2})\) and vanishes near its boundary.
For large \(L\) these are diffeomorphisms, and the maps
are unchanged for \(m\ge2t\).

Write \(\av_\sigma\) for the mean over the two signs. We show that
\begin{equation}\label{out}
 \begin{split}
 \av_\sigma\big[E_\eps(v_\sigma^{\rm out},\{m\ge L\})
       - E_\eps(\widetilde v,\{m\ge L\})\big]
 \le \frac{2\pi^2 t}{L^2}
       + C\frac{1+\log L}{L^2}+o(1).
 \end{split}
\end{equation}
Work on the first end, and change variables to the old point
\(z'=G_\sigma(z)\) before taking the average. On
\(|y'|<r/8\) the change is a pure translation on the fiber,
with unit Jacobian. When \(L\le r\le t\), the real derivative
of \(x\mapsto1/x\) is \(r^{-2}\) times an orthogonal matrix.
Observe that the mixed terms in the tangential energy cancel
upon averaging. The change in density at the old point is exactly
\[
 \tfrac12 r^{-4}|D_y\widetilde v(z')|^2 .
\]
On \(t<r<2t\) it is at most \(Cr^{-4}|D_y\widetilde v(z')|^2\).
By the exterior version of \eqref{cnormal}, the first contribution
is bounded by
\[
 \begin{split}
 \int_{L<r<t} r^{-4}N_{\widetilde v}(x)\,dx
 &\le \pi t\int_{r>L} r^{-4}\,dx
       + C\sum_{k\ge0}\frac{1+\log(2^k L)}{(2^kL)^2}\\
 &\le \frac{\pi^2 t}{L^2}+C\frac{1+\log L}{L^2}.
 \end{split}
\]
The second contributes \(O((t+\log t)/t^2)=o(1)\).

On the remaining part of the end write
\(G_\sigma=I-\sigma X\), where
\(|D^j X|\le C r^{-1-j}\) for \(j=0,1,2\).
At the inverse image of \(z'\),
\[
 DG_\sigma=I-\sigma DX(z')+O(r^{-4}),\qquad
 |\det DG_\sigma|^{-1}=1+\sigma\Div X(z')+O(r^{-4}).
\]
This uses the bound \(C/r\) on the displacement. In the
transformed energy, all first order terms are odd in \(\sigma\),
including the one from the potential. The averaged error is
bounded by \(Cr^{-4} e_\eps(\widetilde v)(z')\).
Since \(|y'|\ge r/8\) this contributes at most
\(C\int_L^\infty r^{-6}r^3\,dr=O(L^{-2})\).
The other end gives the same bounds, proving \eqref{out}.

We will fill the trace just produced. Use the same \(\eta\)
and put
\[
 \zeta_L(r,s)=1-(1-\eta(r/L))(1-\eta(s/L)).
\]
Choose a positive smooth function \(W=W_L\) which agrees with
\(\sqrt{r^2+s^2}\) near \(rs=1\) except near the two ends,
and satisfies \(W(L,s)=L\) for \(s\le L/4\) and the symmetric
condition. More explicitly, take
\[
 W^2=r^2+s^2-\nu(r/L)\eta(s/L)s^2
               -\nu(s/L)\eta(r/L)r^2
\]
with \(0\le\nu\le1\) smooth, zero on \([0,1/2]\) and one
on \([3/4,\infty)\). Smooth \(W\) to a positive function in
\(r^2+s^2<1/4\), which is disjoint from the curve. Near the
curve \(W\le\sqrt{r^2+s^2}\), and this formula extends beyond
the bidisk. Set
\[
 v_\sigma^{\rm in}(x,y)=U^H\left(
       \frac{xy-\sigma\zeta_L(r,s)}{\eps W(r,s)}\right).
\]
On the face \(r=L\), the factor \(\zeta_L\) equals \(\eta(s/L)\).
For \(s\le L/4\) we have \(W=L\). By equivariance of the 2d vortex
the trace is
\((x/r)U^H((y-\sigma/x)/\eps)\). For \(s>L/4\) both traces
are pure phases and agree because the numerator is
\(xy-\sigma\eta(s/L)\). Here \(t>L\) and \(H,L\) are fixed
as \(\eps\downarrow0\). The second face is identical after
interchange of the variables. Thus the inside and outside
maps agree on their common trace and define a compact perturbation of \(v\).

We prove the following upper bound with an absolute constant
for sufficiently large \(H,L\),
\begin{equation}\label{in}
 \begin{split}
 \av_\sigma E_\eps(v_\sigma^{\rm in},Q_L^*)
 \le B(t,L)-\frac{2\pi^2t}{L^2}-\pi^3
      +C\frac{1+\log L}{L^2}+C L^2|\gamma_H-\gamma|+o(1).
 \end{split}
\end{equation}
First set \(\zeta_L=1\). The contribution of restoring it after
averaging is \(O(L^{-2})\). Indeed, its change is supported
where both radii exceed \(L/4\). The involved maps are pure
phases there. For either \(\zeta=1\) or \(\zeta=\zeta_L\)
the gradient of the phase is
\[
 a_0-\sigma\,\operatorname{Im}d\left(\frac{\zeta}{xy}\right)
             +O(L^{-5}).
\]
This follows by expanding the logarithmic derivative of
\(1-\sigma\zeta/(xy)\). The middle term is \(O(L^{-3})\),
so the averaged densities differ by \(O(L^{-6})\) on a
region of volume \(O(L^4)\).

For the original numerator \(xy-\sigma\), split the energy
into the two terms
\[
 \tfrac12|D_y v_\sigma^{\rm in}|^2+
       \frac{r^2}{r^2+s^2}V_\eps(v_\sigma^{\rm in}),\qquad
 \tfrac12|D_x v_\sigma^{\rm in}|^2+
       \frac{s^2}{r^2+s^2}V_\eps(v_\sigma^{\rm in}).
\]
The integrals are equal by symmetry. Consider the first
on the disk \(s<L\) at fixed \(x\). For \(r\ge1/L\)
the center is \(y_0=\sigma/x\). Put
\[
 \lambda(r)=\frac{W(r,1/r)}r,\qquad
 \lambda_0(r)=\sqrt{1+r^{-4}}.
\]
The coefficient of the potential at the center is
\(\lambda_0^{-2}\), and \(\lambda\le\lambda_0\).
The normal slice has energy at most
\begin{equation}\label{slice}
 \pi\log(L/\eps)+\gamma_H-\pi\log\lambda(r)+o(1)
 \qquad(1/L\le r\le L).
\end{equation}
Here is a uniform proof, including centers near the edge.
Replace \(W\) and the potential coefficient by their values at
\(y_0\). Outside a disk of radius \(C_{L,H}\eps\) centered at
\(y_0\) both maps equal the same pure phase. In coordinates
\(y=y_0+\eps \xi\) on the disk, the maps differ by \(o(1)\)
in \(C^1\), uniformly for the indicated \(x\), by the smoothness
and positivity of \(W\) there. The weighted potential terms
in these coordinates differ by \(o(1)\) as well. Restricting
to any part of this disk keeps the error \(o(1)\).
For the vortex at the fixed scale the disk \( |y-y_0|\le H\eps\lambda\)
contributes at most \(\pi\log H+\gamma_H\), since the coefficient
multiplying the rescaled potential is \(\lambda^2/\lambda_0^2\le1\).
Outside, the integral of \(1/(2|y-y_0|^2)\) over the remaining
set of area at most \(\pi L^2\) is at most
\[
 \pi\log\left(\frac{\sqrt{L^2+(H\eps\lambda)^2}}{H\eps\lambda}\right).
\]
Indeed, the concentric annulus starting at radius \(H\eps\lambda\)
with the prescribed area maximizes the integral of this
decreasing function. This gives \eqref{slice}.

When \(0<r<1/L\), the center is outside the disk. The inner disk
can meet it only if \(1-rL\le C_{L,H}\eps\), since
\(|xy-\sigma|\ge1-rL\). This base strip has area \(O_{L,H}(\eps)\).
The same argument with the scale held fixed on the annulus \(r\ge1/(2L)\)
bounds each such slice by \(O_{L,H}(1+t)\). Its integrated
contribution tends to zero. Elsewhere the pure phase gives
\[
 \frac12\int_{D_L}|y-y_0|^{-2}\,dy
      =-\frac\pi2\log(1-L^2r^2).
\]
This follows by integrating in the polar angle first. Its
integral over \(r<1/L\) is \(O(L^{-2})\).

It remains to evaluate the logarithm of the normal scale. The
replacement of \(\lambda\) by \(\lambda_0\) changes its integral
over \(1/L<r<L\) by \(O(L^{-2})\). Indeed, where \(r>L/2\)
the difference of logarithms is \(O(r^{-4})\), and where
\(r<2/L\) it is \(O(r^4)\), by the formula for \(W\). Elsewhere
there is equality. The integral of \(\log\lambda_0\) outside
this base annulus is \(O((1+\log L)/L^2)\). On the whole plane,
\[
 \int_\C\log\sqrt{1+|x|^{-4}}\,dx
   =\frac\pi2\int_0^\infty\log(1+u^{-2})\,du
   =\frac{\pi^2}{2}.
\]
Integration by parts gives the last equality, since the integral
without the prefactor is \(2\int_0^\infty(1+u^2)^{-1}\,du\).
The base annulus has area \(\pi(L^2-L^{-2})\).
Integrating \eqref{slice} and doubling, the leading change from
the missing disk is \(-2\pi^2 t/L^2\) and the change from the
normal scale is \(-2\pi(\pi^2/2)=-\pi^3\). The remaining terms,
including the change of \(\gamma_H\) to \(\gamma\), satisfy the
bounds in \eqref{in}.

For each sign, let \(v_\sigma\) be the map obtained by gluing.
It equals \(v\) for \(m\ge2t\). By minimality for each \(t\) and
\eqref{lowbid}, \eqref{face}, \eqref{out}, \eqref{in}, we obtain
\[
 \begin{split}
 0&\le\av_\sigma\int_{\R^4}
      (e_\eps(v_\sigma)-e_\eps(v))\,dx\,dy\\
  &\le -\pi^3+C\frac{1+\log L}{L^2}
             +C L^2|\gamma_H-\gamma|+C L h+o_{L,H,h}(1).
 \end{split}
\]
The two terms of size \(t/L^2\) have canceled with exactly
the same coefficient. First choose \(L\) large, then \(H\)
large and \(h>0\) small depending on \(L\), and finally \(t\)
large. The right hand side is strictly negative. This
contradicts \eqref{contra} under the assumption of minimality.
The density assertion follows from Proposition~\ref{entire}.
This completes the proof of Proposition~\ref{main}.

It is worth pointing out that this variation changes the topology
of the zero set. The strict inequality concerns minimality. The sign
of the second variation at a given solution remains a separate question.
In particular, the argument applies to either a conical intersection
or a smooth surface with the same limiting measures in \eqref{contra}.

\subsection{Separation and rotation of nearby planes}\label{broad}

We return to the height \(h(R)\) of the original low modulus
set over a single linear plane as defined in Section~\ref{multi}.
The letter \(h\) here refers only to this height.
We derive an upper bound independently of Proposition~\ref{double}.

\begin{prop}\label{wide}
Let \(u\) be a global minimizer in \(\R^4\) such that
\[
 \lim_{R\to\infty}D(R)=2,\qquad h(R)=o(R).
\]
Then \(h(R)=O(R/\sqrt{\log R})\).
\end{prop}

Combining this with Proposition~\ref{double} rules out the two
hypotheses together. The main issue in proving the estimate
is to resolve two nearby planes with an error smaller than
their angle. We will first use a variational limit at the
scale of the height. A local variation then gives uniform
control of the set of small modulus. Once the two sheets are
separated on annuli, a second estimate of the height gives
the precision needed to differentiate the angle.

Translate the origin to a point of the set of small modulus. This
preserves the hypotheses and the desired estimate, by
inclusion of balls and the bounded translation error. Such a
point exists by the global phase argument of Section~\ref{one}. Write
\[
 t=\log R,\quad b(t)=h(R)/R,\quad W(t)=\sqrt{t}\,b(t),
 \quad \widehat W(t)=\sup_{s\ge t_0} W(s)\e^{-\alpha|s-t|},
 \quad 0<\alpha<1/2 ,
\]
where \(t_0>1\) is fixed. Since \(h\) uses closed balls, it is
upper semicontinuous. Indeed, for a fixed plane the maximum
has this property by compactness, and one then takes the
infimum. The supremum defining \(\widehat W\) is attained since
\(W(s)\le\sqrt{s}\). Also \(\widehat W\) is continuous and
\(\widehat W(t+\sigma)\le\e^{\alpha|\sigma|}\widehat W(t)\).
If \(s\) attains the supremum at \(t\), then \(W(s)=\widehat W(s)\)
by the triangle inequality.

Suppose \(W\) is unbounded. Start with sequences \(t_j\)
satisfying \(W(t_j)=\widehat W(t_j)\to\infty\). The argument below
will show that the same analysis holds whenever \(\widehat W(t_j)\to
\infty\). Until otherwise specified omit the index and let
\[
 b=b(t),\quad B=t b^2\to\infty,\quad \eps=\e^{-t},\quad
 a=\eps/b,\quad v(x,y)=u(R O_t(x,y)),\quad w(x,z)=v(x,bz).
\]
The orthogonal map \(O_t\) takes the base plane to an optimal
plane for \(h(R)\). At every fixed multiple of \(R\) the
set of small modulus lies within \(O(b R)\) of this same plane.
More precisely in the coordinates of \(v\), for every fixed
\(l>0\) and large \(j\) depending on \(l\),
\begin{equation}\label{wslab}
 |y|\le C b\max(l^{1-\alpha},l^{1+\alpha})
                   \qquad ((x,y)\in K_v\cap B_l).
\end{equation}
Here \(C\) is independent of \(l\). Indeed, the contact condition gives
\(b(t+s)\le 2b\,\e^{\alpha |s|}\) on any fixed bounded
time interval, eventually. At radii \(r\le r'\le2r\)
optimal planes differ by at most \(C h(r')/r\) in projection
norm. To see this, use two well separated directions in
the set of small modulus in \(B_r\), as in the proof of
Proposition~\ref{height}. They exist since every limiting
cone at the origin is a double plane, by Proposition~\ref{entire},
the height assumption and the phase estimate off the slab.
More explicitly the degree on central normal circles is two
in absolute value by Section~\ref{multi}, so all disks over
a fixed smaller base disk contain zeros. Summing the angle
bounds up or down in factors of two gives \eqref{wslab}.
We choose the normal orientation with degree two.

Fix a bounded base disk, using slightly larger disks for
interior estimates. First restrict to \(|y|\le1\) in the
coordinates of \(v\). All points of small modulus over these base
coordinates then lie in \(|z|\le M\) by \eqref{wslab}. Fix \(D\) sufficiently large
compared to \(M\). Set
\[
 N=E_a(w(x,\cdot),D_D),\qquad
 T=b^2\int_{D_D}|D_xw|^2\,dz,\quad
 L=2\pi\log(1/a),
\]
\[
 F(E)=\frac1B\int_E (N-L+C_D+T/2)\,dx .
\]
Use \(C_D\) large enough that \(N-L+C_D\ge1\).
As in \eqref{uniform2}, the 2d bound and \eqref{disccomp} with
normal radius \(Db\) imply, on each fixed base disk \(D'\),
\[
 F(D')\le C_{D,D'} .
\]
Choose \(P_j(x)\) to realize the diameter of the set of small modulus
on each normal disk. Since \(\log(1/a)/t\to1\) and the upper density
bound is two, the isotropic argument of Section~\ref{dscale} at
scale \(Rb\) gives, along every sequence of base points, two horizontal
planes counted with multiplicity. Hence \eqref{pairform},
\eqref{slow} and the uniform approximation by \(P_j(x)\) hold with
\(b\) in place of \(\delta\), including coincident centers.

The following coordinates for an unordered pair are invariant
under a change of sign of \(f\). Put
\[
 P=\{m+f,m-f\},\qquad g=f^2/|f|\quad(f\ne0),\qquad g=0
 \quad(f=0).
\]
The coordinate map \(P\mapsto(m,g)\) and its inverse are Lipschitz
for the metric \(\operatorname{dist}_2\). Indeed, the smaller angle between
two half differences up to sign lies in \([0,\pi/2]\).
Doubling it changes the angular chord by a factor between
one and two. The sum of the squared derivatives of the two
points, written \(|DP|^2\), is
\begin{equation}\label{paird}
 |DP|^2=2|Dm|^2+\tfrac12|Dg|^2+\tfrac32|D|g||^2 .
\end{equation}
This follows by polar coordinates off \(g=0\). On the zero
set \(Dg=0\) almost everywhere, and the center derivative
is counted twice. Sobolev pairs are defined by
\(m,g\in H^1\). By \cite[Propositions 1.2 and 2.17]{DLS}
this agrees with the Sobolev definition for unordered pairs
and \eqref{paird} is their Dirichlet density. On an interval the
pair admits \(H^1\) labels. On cutting a circle the labels at
its ends agree up to permutation.

Along a subsequence the pairs \(P_j\) converge almost everywhere
on the base to a locally Sobolev pair \(P\) and, for open
base disks \(E\),
\begin{equation}\label{wlb}
 \liminf_j F(E)\ \ge\ \frac{\pi}{2}\int_E |DP|^2\,dx .
\end{equation}
Here and below disk statements use a sufficiently large
normal radius \(D\) for the relevant compact set.
We verify the changes to the argument of
Section~\ref{dscale}. Use \(M_\xi\) from that section,
with \(e^*\) the integrand of \(N+T/2\), and convolve at
base radius \(b\). In \eqref{mom2} the differentiated
coefficient is \(O(b^2)\) in \(L^1\), and the remaining
term is bounded by
\[
 C_\xi\sqrt{T/B}\left(1+\sqrt{(N-L+C_D)/t}\right).
\]
This is a sum of terms bounded in \(L^2\) and of size \(O(b)\)
in \(L^1\), respectively. Thus the mollified moments are
bounded locally in \(H^1\), and \eqref{smom} holds uniformly.
Using the moments of \(z,z^2\) with a fixed cutoff, we obtain
almost everywhere convergence of the pairs and \(m,f^2\)
locally in \(H^1\) for the limit. Distributional convergence
of the unmollified moments follows by testing and using
bounded total variation. This proves \eqref{mu2} for the new sequence.
The normal stress argument of \eqref{isom} is unchanged,
since its mixed coefficient divided by \(t\) is \(O(b^2)\)
in \(L^1\). The proof of \eqref{kin2} and \eqref{trans} by testing the stress
then gives
\[
 \liminf_j\int_E T/B\,dx\ge
   \pi\int_E\sum_{p\in P(x)}\sum_i|V_i(x,p)|^2\,dx,\qquad
 \partial_i\sum_{p\in P}\xi(p)=\sum_{p\in P}D\xi(p)\cdot V_i(x,p).
\]
Here \(T/B=t^{-1}\int|D_x w|^2\,dz\).
At distinct points the velocities are their derivatives
as before. At a repeated point the equation for the first
moment gives its common velocity \(\partial_i m\).
To justify \(g\in H^1\), put \(H=f^2\) and use
\(H/\sqrt{\max(|H|,\eta)}\). On \(H\ne0\) its squared
gradient is bounded by \(C|DH|^2/|H|\), integrable by the
velocity estimate at distinct points. On \(H=0\) the
gradient vanishes almost everywhere. Let \(\eta\downarrow0\)
to get the assertion and \eqref{wlb}. A diagonal choice
gives a pair on all of \(\R^2\). This pair is independent of the
choice of larger \(D\) since all the relevant points already
lie in the inner disk.

For almost every circle about zero we can use a subsequence
on which the integrals on the circle of the density of \(F\)
and the squared angular derivatives of the four mollified
moments are bounded, and these moments converge uniformly.
As in the choice of traces before \eqref{abcost}, we use strong local
\(L^2\) convergence, Fubini, Fatou's lemma and the Sobolev estimate
on an interval. Note that the same argument works for any finite
extra list of moments. By \eqref{smom} we obtain uniform convergence
of \(P_j\) on the selected circle. We take radii
where \(m,g\) have \(H^1\) traces on the circle. We may
also choose the boundary to have measure zero for any fixed weak
limit of \(F\). We will prove that the limit minimizes
Dirichlet energy and that on smaller disks, as measures,
\begin{equation}\label{wconv}
 F\weak \frac{\pi}{2}|DP|^2\,dx .
\end{equation}
To compare on such a circle we may take its radius to be
one by a fixed rescaling of \(x,z\), as in
Section~\ref{dscale}, now also scaling the limiting points.
The constant change per unit base area in \(L\) is negligible
after division by \(B\). The following details justify use
of the boundary construction even if the limit has repeated
points on a set of positive measure.

Consider any bounded Sobolev trial pair \(Q\) with the
same trace. We may restrict to bounded pairs for minimality,
since one may truncate the center and the modulus of \(g\)
above the boundary range, decreasing \eqref{paird}.
Take \(\ell=2\pi/n\downarrow0\) as in Lemma~\ref{coll}.
Approximate the boundary coefficients \(m,g\) by smooth periodic
maps with errors \(o(\ell^3)\) in \(H^1\) and \(C^0\).
For the image \(\Gamma\) of the second map, covering by arclength gives
\[
 \Hs^1(\Gamma)\le C,\qquad
 \area\{\dist(\cdot,\Gamma)<s\}\le C(s+s^2)<\pi c^2\ell^6
 \qquad(s=c'\ell^6,\ c'\ll c^2).
\]
A translation by at most \(c\ell^3\) therefore gives traces
\((m^\partial_\ell,g^\partial_\ell)\) with
\(\min|g^\partial_\ell|\ge c'\ell^6\). For small \(c\), the Lipschitz
bound for the inverse coordinates gives \eqref{appair}.

Let \(H\) denote harmonic extension, \(f=(m,g)\),
\(f^\partial_\ell=(m^\partial_\ell,g^\partial_\ell)\), and
\(f_0=f-H(\tr f)\). By dilation of the zero extension and convolution,
choose \(h_\ell\in C_c^\infty(D_1)\) with
\[
 \sup_\ell\|h_\ell\|_\infty<\infty,\qquad
 \|h_\ell-f_0\|_{H^1}+
 \|H(f^\partial_\ell-\tr f)\|_{H^1\cap L^\infty}=o(1).
\]
Write \((\tilde m_\ell,\tilde g_\ell)=Hf^\partial_\ell+h_\ell\),
\(\psi=1-|x|^2\). By Sard's theorem choose regular values
\(q_\ell\to0\) of \(\tilde g_\ell/\psi\) in \(D_1\). Then
\[
 (m_\ell,g_\ell)=(\tilde m_\ell,\tilde g_\ell-\psi q_\ell)
 \longrightarrow(m,g)\quad\text{in }H^1,\qquad
 \#g_\ell^{-1}(0)<\infty,\quad \log|g_\ell|\in L^1 .
\]
The zeros are regular and the boundary values are nonzero. By
\eqref{paird} and the chain rule,
\[
 Dg=0\ \text{a.e. on }\{g=0\}
 \quad\Longrightarrow\quad D|g_\ell|\to D|g|\ \text{in }L^2
 \quad\Longrightarrow\quad
 \int|DQ_\ell|^2\,dx\to\int|DQ|^2\,dx ,
\]
where \(Q_\ell\) is the pair with coefficients \(m_\ell,g_\ell\).

Insert the product of two fixed approximate vortices for
\(Q_\ell\) as in \eqref{recovery}. The product is globally defined
and extends in \(H^1\) over the finitely many coincidences.
The kinetic term divided by \(B\) has limit
\(\frac{\pi}{2}\int|DQ_\ell|^2\,dx\), since \(b^2/B=1/t\)
and \(\log(1/a)/t\to1\). The normal excess divided by \(B\)
tends to zero, by the same bound
\(C_{D,\ell}(1+\log^+(1/|g_\ell|))\) and the disk lower bound.
We use \(D\) large enough for the competitors as well.
It can be held fixed throughout the approximation of a bounded
pair, and chosen using only the bound on the original trace
if we truncate as above. The changes of external normal trace
preceding \eqref{abcost} contribute \(o(1)\) after division by \(B\).
Indeed, \(b|D_x\beta_j|=o(1)\) and the scaled tangential
energy \(\int T/B\,dx\) is bounded. The outer annulus contributes
\(O_D(1)\) in normal energy before division for each fixed
variation in the limit in \(j\).

Compress to \(D_{1-\ell}\) and apply Lemma~\ref{coll} in the collar.
By invariance of the 2d Dirichlet integral under dilation,
\[
 \int_{D_{1-\ell}}\left|D_x\!\left[Q_\ell\left(\frac{x}{1-\ell}\right)\right]\right|^2\,dx
       =\int_{D_1}|DQ_\ell|^2\,dx,
 \qquad \frac{b^2}B=\frac1t .
\]
Use \((N-L)_+/B\) and \(t^{-1}|D_x Z|^2\) in \eqref{abcost}.
Averaging the normalized excess over the angular grid, we obtain
\[
 \begin{aligned}
 N_{\rm end}&\le L+C_{\ell,D}B,\qquad
 N_{\rm end}/t\le 2\pi+o_j(1),\\
 \frac1t\int_{\rm side}\int_{D_D}|\partial_l Z|^2\,dz\,dl
 &\le C_Dk^2/\ell+o_j(1)
 \end{aligned}
\]
by \eqref{edgeb}. Divide the added normal energies in \eqref{edgea}
and \eqref{fanN} by \(B\). Using \eqref{sumk} for the \(H^1\) lift
of the boundary half difference, including its zeros, we get
\[
 \sum_I\frac{k_I^2}{\ell}\int_{\partial Q_I}\frac{1+N}{t}\,dp
 \le C\sum_I k_I^2+C_{\ell,D}\frac Bt
 \le C\ell+o_j(1).
\]
Hence the normalized collar energy tends to zero as
\(j\to\infty\), then \(\ell\downarrow0\).

Minimality proves that the limiting integral of \(F\) in the
selected disk is at most \(\frac{\pi}{2}\int|DQ|^2\,dx\). First
use \(Q=P\) and \eqref{wlb} to get \eqref{wconv}, then
use the other competitors. We can first take a weak limit of
the measures on a larger disk and select the circles afterwards.
We obtain the assertion on an exhaustion, with minimality
against arbitrary compact perturbations by choosing a good
circle outside their support. For different fixed sufficiently
large \(D\) the additional annulus contributes \(O_D(1)/B\) on
compact base sets by the exterior estimates. In particular
\eqref{wconv} holds for any such fixed \(D\).

\medskip
\noindent\emph{Linearity of the limit.}
The coordinates in \eqref{paird} allow us to apply the frequency
theorem for Dirichlet minimizers. Since the points above each
fixed disk satisfy \(|y|=O_l(b)\), \eqref{wslab} at radius \(2l\)
implies, for \(l>0\),
\begin{equation}\label{wexp}
 \sup_{D_l}|P|\le C\max(l^{1-\alpha},l^{1+\alpha}),
 \qquad |P|^2=\sum_{p\in P}|p|^2 .
\end{equation}
We state the argument for \(m\) values, since we use it again
in Section~\ref{groups}. Suppose \(P\) minimizes Dirichlet energy
on every disk of \(\C\), obeys \eqref{wexp} with \(0<\alpha<1/m\)
and is nonzero. Use the continuous representative of
\cite[Theorem 3.9]{DLS}. Put
\[
 H(r)=\int_0^{2\pi}|P(r,\theta)|^2\,d\theta,\qquad
 I(r)=\frac{1}{H(r)}\int_{D_r}|DP|^2\,dx .
\]
By De Lellis--Spadaro \cite[Theorem 3.15 and Corollaries 3.16, 3.18]{DLS},
on each interval where \(H>0\) we have
\[
 (\log H)'=\frac{2I}r,\qquad I'\ge0,\qquad
 H(s)\ge H(r)(s/r)^{2I(r)}\quad(0<s<r).
\]
By continuity, each such interval extends down to zero. Since \(H\) is nondecreasing and \(P\) is nonzero,
\(H>0\) on \((0,\infty)\). The equality case in the same
frequency theorem reads
\begin{equation}\label{freq}
 I\equiv\lambda\quad\Longleftrightarrow\quad
 P(r,\theta)=r^\lambda P(1,\theta)\quad\text{for every }r>0 .
\end{equation}
For fixed \(r>0\), monotonicity and \eqref{wexp} imply
\[
 \begin{aligned}
 H(r)(s/r)^{2I(r)}
   &\le H(s)\le Cs^{2(1-\alpha)} &&\text{for }0<s<\min\{1,r\},\\
 H(r)(s/r)^{2I(r)}
   &\le H(s)\le Cs^{2(1+\alpha)} &&\text{for }s>\max\{1,r\}.
 \end{aligned}
\]
Taking the two limits, we obtain
\(1-\alpha\le I(0+)\le I(\infty)\le1+\alpha\).

To apply the classification of homogeneous limits at both ends,
let \(s_j\to0\) or \(s_j\to\infty\), and let \(\lambda\) be the
corresponding limit of \(I\). For \(P_j(x)=P(s_j x)/\sqrt{H(s_j)}\),
\[
 H_j(r)=\exp\!\left(2\int_1^r I(s_j t)t^{-1}\,dt\right)
       \longrightarrow r^{2\lambda},\qquad
 \int_{D_r}|DP_j|^2\,dx=I(s_jr)H_j(r)\longrightarrow\lambda r^{2\lambda}.
\]
By these bounds and \cite[Theorem 3.9 and Proposition 3.20]{DLS},
we obtain a subsequence converging locally uniformly to a Dirichlet
minimizer, with convergence of the energies on interior disks.
It has height one at \(r=1\), hence is nonzero, and is homogeneous
by \eqref{freq}. By \cite[Lemma 3.23]{DLS} its mean is harmonic,
and subtracting the mean preserves minimality. A nonzero mean
has integer degree. For a nonzero centered part,
by \cite[Proposition 5.1]{DLS} we have
\[
           \lambda=\frac{k}{d},\qquad k,d\in\mathbb N,\qquad d\le m .
\]
Since \(|\lambda-1|\le\alpha<1/m\), both limiting frequencies
are one. Applying \eqref{freq} and the same classification to
\(P\) itself, we find linear maps whose pairwise differences
are zero or injective. This conclusion includes \(P\equiv0\).
For \(m=2\),
\begin{equation}\label{linpair}
 P(x)=\{A_1 x,A_2 x\}
\end{equation}
where \(A_1=A_2\) or \(A_2-A_1\) is invertible.

We rule out \(A_1=A_2=A\) using the weighted monotonicity
\eqref{mean}. Indeed, in this case \eqref{mu2} at scale \(b\) implies
\[
 \int_{B_2}\operatorname{dist}^2((x,y),\{y=bAx\})\,
                         e_\eps(v)\,dx\,dy=o(tb^2).
\]
Inside \(|y|\le D b\) use the limiting moments. Outside this
tube the integral is \(O(1)\) by \eqref{away}, increasing
\(D\) for the given base disk. A low modulus point of \(B_1\)
at distance \(d\ge c b\) from the graph contradicts this
bound. Use \eqref{clear} on its ball of radius \(d/2\) and
\eqref{mean} out to radius \(1/2\), since
\(\log(d/\eps)\sim t\) and \(d=o(1)\). Thus the graph would
have height error \(o(b)\) in \(B_1\), contrary to the
definition of \(b\). We have proved that the pair is distinct
at every nonzero base point.

\medskip
\noindent\emph{Uniform separation on annuli.}
The rotation test requires uniform separation. We strengthen the
almost everywhere convergence in \eqref{linpair} by proving
\begin{equation}\label{unifp}
 P_j(x)\longrightarrow\{A_1x,A_2x\}
       \quad\text{uniformly on compact subsets of }\R^2\setminus\{0\}.
\end{equation}
The proof gives quantitative control of the change of the
averaged moments on successive circles. In particular, the
qualitative error of the isotropic convergence will only be
used to keep the two centers in separate disks. It will
never be added over the sequence of radii.

Fix a nonzero base point \(x_*\), and write \(p_i=A_i x_*\).
Take \(\rho>0\) small enough that the disks of radii
\(20\rho\) about \(p_i\) are disjoint and in \(D_{D/2}\).
We may increase \(D\) first. Use finitely many tests \(\xi\),
including real and imaginary parts of \(z,z^2\) cut off
outside the possible center range, and the two coordinates
of \(z\) localized to each of these disks, equal to those
coordinates on the disk of radius \(10\rho\) and zero outside
the disk of radius \(15\rho\). For all tests denote the
mollified moments by
\(\widetilde M_\xi=\kappa_b*M_\xi\). They are uniformly
bounded on our base patch by \eqref{smom}. Their prescribed
values at \(x_*\) are \(m_\xi^*=\xi(p_1)+\xi(p_2)\).
If these moments are all sufficiently close to the prescribed values
at a point, the set of small modulus on that fiber lies inside
the two disks of radii \(\rho/10\), with degree one in each
disk, for all large \(j\). This is immediate by the uniform
isotropic convergence and the injectivity of the two complex
power sums. The same argument gives the exterior phase
and modulus estimates used in Lemma~\ref{coll} for these
separated disks.

Let \(x_0\) be any nearby center. For \(r\ge32b\), with
\(D_r(x_0)\) in the patch, put
\[
 {\cal A}=\{1/4<|X|<1\},\quad
 {\cal A}'=\{3/8<|X|<7/8\},\quad
 x=x_0+rX,\;\lambda=b/r,\;
 e_r=F(x_0+r{\cal A}).
\]
Assume \(e_r\le1\). In this paragraph the functions of \(x\)
are evaluated at \(x_0+rX\). We show that
\begin{align}
 \int_{{\cal A}'} |D_X\widetilde M_\xi|^2\,dX&\le C e_r,
                                                    \label{mg}\\
 \int_{{\cal A}'}\min(1,|M_\xi-\widetilde M_\xi|)^2\,dX
                           &\le C e_r .             \label{md}
\end{align}
On \({\cal A}\) the equation \eqref{mom2} takes the form
\[
 D_X M_\xi=\Div_X H+g_1+g_2,\qquad
 \|H\|_1\le C\lambda^2 e_r,\quad
 \|g_1\|_2\le C\sqrt{e_r},\quad
 \|g_2\|_1\le C\lambda e_r .
\]
In fact
\[
 r^2 T/B=t^{-1}\int |D_X w|^2\,dz,\qquad \int_{\cal A}(N-L+C_D)/t\,dX\le\lambda^2 e_r.
\]
Convolving in \(X\) at radius \(\lambda\), we obtain \eqref{mg}
from
\[
 \begin{aligned}
 \|D_X\widetilde M_\xi\|_{L^2({\cal A}')}
 &\le \|D\kappa_\lambda\|_2\|H\|_1+\|g_1\|_2+
                      \|\kappa_\lambda\|_2\|g_2\|_1\\
 &\le C(\lambda^{-2}\lambda^2e_r+\sqrt{e_r}
                           +\lambda^{-1}\lambda e_r).
 \end{aligned}
\]

For \eqref{md} take a radial mollifier. Write
\(\delta_0-\kappa_\lambda=\Div K_\lambda\), where in two
dimensions
\[
 K_\lambda(X)=\frac{X}{2\pi|X|^2}
           \left(1-\int_{D_{|X|}}\kappa_\lambda\,dY\right).
\]
Let \(\Phi\) be the fundamental solution of \(\Delta\). By the
weak \((1,1)\) estimate of Calder\'on and Zygmund,
\[
 \begin{gathered}
 \spt K_\lambda\subset\overline D_\lambda,\qquad
 \|K_\lambda\|_1\le C\lambda,\qquad
 DK_\lambda=D^2\Phi*(\delta_0-\kappa_\lambda),\\
 \|(DK_\lambda)*f\|_{L^{1,\infty}}\le C\|f\|_1 .
 \end{gathered}
\]
On \({\cal A}'\) all convolutions use only points of \({\cal A}\).
Contracting the indices in the moment equation, we get
\[
 \begin{aligned}
 M_\xi-\widetilde M_\xi
 &= (DK_\lambda)*H+K_\lambda*g_1+K_\lambda*g_2,\\
 \|(DK_\lambda)*H\|_{L^{1,\infty}}+\|K_\lambda*g_2\|_1
 &\le C\lambda^2 e_r,\qquad
 \|K_\lambda*g_1\|_2\le C\lambda\sqrt{e_r}.
 \end{aligned}
\]
Thus \eqref{md} follows from
\[
 \int\min\{1,|f|\}^2\,dX
 =2\int_0^1 s\,\area\{|f|>s\}\,ds\le2\|f\|_{L^{1,\infty}} .
\]

Write \(m_\xi(r)\) for the mean of \(\widetilde M_\xi\)
over \(x_0+r{\cal A}'\). Assume
\begin{equation}\label{assmall}
 e_r\le c_0,\qquad |m_\xi(r)-m_\xi^*|\le c_0
                           \quad\text{for every test}
\end{equation}
for a sufficiently small fixed \(c_0>0\).
By \eqref{mg}, \eqref{md}, Poincar\'e and averaging, there
is \(s\in[1/2,3/4]\) such that on
\(x=x_0+rs\e^{i\theta}\) one has
\begin{align}
 \sup_\theta|\widetilde M_\xi-m_\xi(r)|^2+
   \int_{S^1}\min(1,|M_\xi-\widetilde M_\xi|)^2
                   \,d\theta &\le C e_r,\label{goodmom}\\
 \frac{r^2}B\int_{S^1}(N-L+C_D+T/2)\,d\theta
                   &\le C e_r .\label{gooden}
\end{align}
For the supremum use the Sobolev estimate on an interval
after selecting the circle for the integral of the squared
function and its squared angular derivative.
In particular
\[
 t^{-1}\int_{S^1\times D_D}
|\partial_\theta w|^2\,dz\,d\theta\le C e_r.
\]
Use the means of the two localized coordinate tests for
each disk as a vector \(c_i\). By \eqref{assmall} they are
within \(\rho/10\) of \(p_i\). The two clusters on this
circle are in the inner quarters of \(D_{\rho}(c_i)\).
We emphasize that \(c_0\) is independent of \(r\) and \(j\).
We show that
\begin{equation}\label{wmom}
 \frac1t\int_{S^1}\sum_i\int_{D_{2\rho}(c_i)}
    |z-c_i|^2 e^*\,dz\,d\theta
                    \le C e_r+C\frac{\log t}{t}.
\end{equation}

Put \(G=N-L+C_D+T/2\). By \eqref{gooden},
\[
 \int_{S^1}G/t\,d\theta\le C\lambda^2 e_r,\qquad
 \int e^*\,dz\le CG\quad\text{on }\{G>t\}.
\]
For \(G\le t\) apply Sandier--Serfaty \cite[Proposition 2.1]{SaSe}
on each \(D_\rho(c_i)\) with zero magnetic potential,
\(\beta=1/2\), radius sum at most \(1/t\) and parameter \(t\) in part (3).
Indeed, for large \(t\),
\[
 \begin{gathered}
 C\sqrt a<t^{-1}<1/2,\qquad 2\le t\le(ta)^{-1/2},\\
 E_a(w,D_\rho(c_i))\le N\le Ct
 <\min\{a^{-1/2},\,t\log(1/(ta))\}.
 \end{gathered}
\]
Thus the first alternative in part (3) is excluded. All disks
meeting the zeros of this cluster lie in \(D_{\rho/2}(c_i)\).
Their degrees sum to one, so some disk \(D_i=D_{r_i}(z_i)\) satisfies
\[
 r_i\le t^{-1},\qquad
 E_a(w,D_i)\ge\pi\left(\log\frac1{t^2a}-C\right)
 \ge\pi\log(1/a)-C\log t .
\]

Since the two disks are disjoint, their integrals of \(e^*\)
differ from \(\pi t\) by at most \(C(G+\log t)\), and the
remaining integral is at most the same bound. We used here
\(|\log b|\le C\log t\). Thus the localized moment vector
for disk \(i\) differs from \(z_i\) by at most
\(C(G+\log t)/t\), using also the radius \(1/t\).
The moments at these angles are bounded, so the truncation
in \eqref{goodmom} may be removed there at a fixed factor.
Using \(G/t\le1\) and then \eqref{goodmom} gives
\[
 \int_{\{G\le t\}}\sum_i|z_i-c_i|^2\,d\theta
             \le C e_r+C(\log t)/t .
\]
Equivalently these pointwise estimates can be used directly
with the localized moments in place of the \(z_i\). Thus the
inequality involves only measurable quantities.
Multiplying by the bounded normalized integrals, adding the
remainder and the \(G>t\) angles proves \eqref{wmom}.

Under \eqref{assmall} we prove
\begin{equation}\label{hole}
 F(D_{r/4}(x_0))\le C e_r+C\frac{r^2}{B}
                                      +C\frac{\log t}{t}.
\end{equation}
Use the actual trace on the circle selected in
\eqref{goodmom}--\eqref{gooden}. The construction is a
version of the square filling in Lemma~\ref{coll} on a
disk, with the factor \(d^2 N\) in the contraction estimate
replaced by the weighted integral \eqref{wmom}.

Normalize the outer trace to \(\e^{2i\arg z}\) as in the
construction of \eqref{abcost}, and denote the circle data by
\(Z(\theta,z)\). By \eqref{away}, isotropic convergence and the
product rule, with \(b^2t=B\), we have
\[
 \begin{gathered}
 b|D_x\beta_j|\le C_D,\qquad N(Z)\le N+C_D,\\
 \frac1t\int_{S^1}\int_{D_D}|\partial_\theta Z|^2\,dz\,d\theta
 \le Ce_r+C_D r^2/B .
 \end{gathered}
\]
The removed phase is constant in \(z\), so \eqref{wmom} still holds
for the normal energy in the two disks. The outer correction and its
inverse have bounded scaled derivatives on the outer annulus \(A\).
For a trial map \(W\) and its inverse transform \(\widetilde W\),
over the selected base disk \(D'\) we obtain
\[
 \begin{aligned}
 \frac1t\int_{D'\times D_D}|D_x\widetilde W|^2\,dx\,dz
 &\le\frac Ct\int_{D'\times D_D}|D_x W|^2\,dx\,dz+C_Dr^2/B,\\
 \frac1B\int_{D'}|N(\widetilde W)-N(W)|\,dx
 &\le C_Dr^2/B
 \quad\text{if }\ \sup_{x\in D'}E_a(W(x,\cdot),A)\le C_D .
 \end{aligned}
\]
Choose
\(d_i\in[\rho,2\rho]\) about \(c_i\) by the averaging in
\eqref{circle}, using \(\theta\) as the boundary parameter.
Outside these disks the modulus is \(1+O_\rho(a^2)\) with
normal derivative \(O_\rho(a)\). There is a bounded lift
of the phase difference from the product phase at \(c_1,c_2\)
adjusted to the prescribed outer trace. Indeed, all the
actual points on the boundary circle are in the inner
quarters, with room to spare. Uniform isotropic convergence
off the disks and the estimate for the lift of the phase in
Lemma~\ref{coll} apply, with \(D\) large fixed. Normal
gradients are bounded there and on the outer halves of the
two disks. The estimates are independent of the rate of convergence.

In base polar coordinates about \(x_0\) use relative radius
\(0<q<1\), with actual radius \(rsq\). On the exterior
interpolate the modulus from one and the phase from the
reference product, multiplying both differences by \(q\).
Compress each interior map about \(c_i\) by \(q\), making
the correction \eqref{adjust} before compression and using
the interpolated circle value on the remaining normal radial
annulus. The resulting map \(Y\) has
\[
 N(Y)-L+C_D\le (N(Z)-L+C_D)_+
                                +C(1+|\log q|).
\]
Recall that compression preserves the normal Dirichlet integrals
and decreases the potential integrals. The correction and the exterior
have bounded normal energies. For the base energy
the angular derivative after compression has squared normal
integral bounded by \(Cq^2\) times that of
\(\partial_\theta Z\) plus the corresponding circle terms
in \eqref{circle}. This holds also outside and on radial
annuli due to the factor \(q\) in the interpolation.
For the radial derivative the squared integral is at most
\[
 C+C\sum_i\int_{D_{d_i}(c_i)}
                     |z-c_i|^2 |D_z Z|^2\,dz .
\]
Observe that the change of variables \(z=c_i+q(z'-c_i)\)
cancels the factor \(q^{-2}\) in the squared derivative.
The derivative of the correction itself and its weighted
normal gradient contribute at most \(C\) since they use the outer
halves of the disks. These finite integrals justify extension
at the base center by a logarithmic cutoff.
The normalized base energy equals
\[
 \frac1{2t}\int_0^1\!\int_{S^1\times D_D}
 \big(q|\partial_q Y|^2+q^{-1}|\partial_\theta Y|^2\big)
                     \,d\theta\,dz\,dq .
\]
Use \eqref{gooden}, \eqref{wmom} and the circle averaging
estimate to bound it by the right side of \eqref{hole}.
The normal excess carries the area factor \((rs)^2/B\),
and has the same upper bound. Undo the trace changes.
Minimality on the cylinder, subtracting the identical
constant per base area, bounds \(F(D_{rs}(x_0))\) by this
quantity. The integrand defining \(F\) is nonnegative, so
\eqref{hole} follows.

For \(r, r/2\ge32b\) the two averaging annuli overlap
in an annulus of comparable area. By \eqref{mg} and
Poincar\'e, whenever \(F(D_r(x_0))\le1\),
\begin{equation}\label{dm}
 |m_\xi(r)-m_\xi(r/2)|\le C\sqrt{F(D_r(x_0))}.
\end{equation}
To prove \eqref{unifp} it suffices to take any sequence
\(x_0=x_j\to x_*\). Put \(r_k=2^{-k}r_0\), stopping at
the last \(k\) with \(r_k\ge32b\), and
\(E_k=F(D_{r_k}(x_0))\). For fixed small \(r_0\), by
\eqref{wconv} and linearity of the limit we have
\[
 E_0\le C r_0^2+o_j(1),\qquad
 |m_\xi(r_0)-m_\xi^*|\le C r_0+o_j(1).
\]
The second bound uses local \(L^2\) convergence of the
mollified moments. For the first one can use a larger
fixed disk about \(x_*\). Since \(E_k\le E_0\), the
smallness of \(e_{r_k}\) is automatic. As long as the means
satisfy the smallness condition in \eqref{assmall}, \eqref{hole}
gives, with some \(\theta_0<1\),
\[
 E_{k+2}\le\theta_0 E_k+
                   C r_k^2/B+C(\log t)/t .
\]
Indeed, \(e_{r_k}=E_k-E_{k+2}\). We sum the square roots of
this recursion separately for even and odd indices. Since
\(E_1\le E_0\), we get
\[
 \sum_{k\le k_*}\sqrt{E_k}\le
 C\left(\sqrt{E_0}+r_0/\sqrt B+
                  (1+|\log b|)\sqrt{(\log t)/t}\right)
\]
until the mean bound is violated or the last scale is reached.
The final term tends to zero since \(b\ge t^{-1/2}\).
Together with \eqref{dm} this excludes a first violation by
choosing \(r_0\) small and \(j\) large. In particular the
last means differ from their prescribed values by at most
\(C r_0+o_j(1)\). At that radius, between \(32b\) and
\(64b\), \eqref{slow} and \eqref{smom} show that the means
differ from the moments of \(P_j(x_j)\) by \(o_j(1)\).
Send \(r_0\) to zero. The two power sums determine the
pair, proving \eqref{unifp}.

In the original rescaling, on every fixed compact annulus
the set of small modulus is within \(o(b)\) of the union of the
two planes \(y=bA_i x\). Both graphs are approached on all
fibers there. These assertions follow from \eqref{unifp} and
the isotropic convergence. For any fixed \(l>0\) they imply
\begin{equation}\label{widthid}
 \frac{h(l R)}{l R b}\longrightarrow
                    \frac12\|A_2-A_1\|_{\rm op}.
\end{equation}
Testing with the graph of \(b(A_1+A_2)/2\)
and using \eqref{wslab} on \(B_\eta\), we have
\[
 \limsup\frac{h(lR)}{lRb}
 \le \tfrac12\|A_2-A_1\|_{\rm op}+ C\eta^{1-\alpha}/l .
\]
Conversely an optimal plane \(P\) for \(lR\) has slope \(O_l(b)\)
by the argument for \eqref{wslab}. For \(0<|x|<l\), take the two
points \(Z_i=(x,bA_ix+o(b))\in K_v\cap B_l\). Then
\[
 \frac{h(lR)}R
 \ge\max_i\dist(Z_i,P)\ge\tfrac12|\proj_{P^\perp}(Z_2-Z_1)|
 \ge\tfrac b2|(A_2-A_1)x|-o(b).
\]
Take the supremum over \(x\) and let \(\eta\downarrow0\).
At \(l=1\) the left side of \eqref{widthid} is one. Hence
\begin{equation}\label{flatW}
 \|A_2-A_1\|_{\rm op}=2,\qquad
 W(t+\sigma)/W(t)\longrightarrow1
                 \quad\text{uniformly for bounded }\sigma .
\end{equation}
Uniformity follows by letting \(\eta\downarrow0\) in
\[
 h((l-\eta)R)\le h(l_jR)\le h((l+\eta)R)\qquad(l_j\to l>0).
\]

For \(t_j\to\infty\), \(\widehat W(t_j)\to\infty\), choose \(s_j\) with
\(\widehat W(t_j)=W(s_j)\e^{-\alpha|s_j-t_j|}\). If \(|s_j-t_j|\ge c>0\),
put \(s'_j=s_j+c\,\operatorname{sign}(t_j-s_j)\). By maximality
and \eqref{flatW} at \(s_j\) we get the contradiction
\[
 1\longleftarrow\frac{W(s'_j)}{W(s_j)}
 \le \e^{-\alpha c}<1 .
\]
Thus
\[
 |s_j-t_j|\to0,\qquad
 \frac{W(t_j)}{\widehat W(t_j)}=\frac{W(t_j)}{W(s_j)}
                 \e^{\alpha|s_j-t_j|}\to1,\qquad
 \frac{b(s_j)}{b(t_j)}\to1 .
\]
Dilation by \(\e^{t_j-s_j}\to1\) now gives \eqref{flatW} at \(t_j\).
Uniformly over the limiting pairs,
\[
 \|A_1\|+\|A_2\|\le C,\qquad \min_{|x|=1}|(A_2-A_1)x|\ge c_0>0 .
\]
The first bound follows from \eqref{wslab}. If the second failed, a diagonal
sequence on compact annuli would have a limit with singular
difference, contradicting the invertibility proved above.

We will call estimates along \(\widehat W(t)\to\infty\) uniform if
they hold along every such sequence. A bounded estimate
then holds for some fixed constant on \(\widehat W(t)>K\) with
\(K\) sufficiently large, and a quantity tending to zero
is uniformly small there. This is the sequential criterion
for the corresponding bounds. In particular, we only require
\(\widehat W(t)\to\infty\) along the sequence in question.

The information so far gives an error \(o(b)\). We improve
it to \(O(t^{-1/2})\) before computing the angle derivative.
This time the two tubes in the height estimate have radii
comparable to \(b\). Thus the separation estimate \eqref{unifp} and the estimates in
Section~\ref{distinct} involve different cutoff errors.

Use the radial weight \(\beta\) from the case of distinct planes and define
\[
 a_0(t)^2=\frac1t\min_{P_1,P_2}
     \int\beta(|Z|)\operatorname{dist}(Z,P_1\cup P_2)^2
                    e_\eps(v)(Z)\,dZ,\qquad Z=(x,y).
\]
The planes pass through zero. This continuous function
of \(t\) is independent of the choice of coordinates.
Use \(A_i^0(t)\) for any minimizing planes here.
We continue to use \(b=b(t)\), \(B=tb^2\), and write \(e,V,S\)
for the density, potential and stress of \(v\).

Suppose \(\widehat W(t)\to\infty\). Along the subsequence in
\eqref{linpair}, use \(L_i=\operatorname{graph}(bA_i)\) as trial
planes. By \eqref{mu2} on \(|y|\le Db\) and \eqref{away} outside,
\[
 \begin{aligned}
 t a_0(t)^2
 &\le\int_{|y|\le Db}\beta\,\dist(Z,L_1\cup L_2)^2 e\,dZ
   +C\int_{|y|>Db}\beta\,|y|^2|y|^{-2}\,dZ\\
 &=o(tb^2)+O(1),\qquad a_0(t)=o(b).
 \end{aligned}
\]
For a minimizing plane \(P\) let \(\lambda\) be the largest
singular value of the projection of the base onto \(P^\perp\)
and \(v_1\) a corresponding unit vector in the base. Then
\[
 |z|\le D,\quad\dist((x,bz),P)\le Cb
 \quad\Longrightarrow\quad
 \lambda|x\cdot v_1|\le (C+D)b.
\]
If \(\lambda/b\to\infty\), the strip shrinks to a line after
passing to a subsequence. Otherwise write \(P=\operatorname{graph}(bA_t)\)
with \(A_t\to A\) along a subsequence. Denote the list of these
limits by \(\mathcal L\). Off the exceptional lines, the integrand
\[
 \min\{1,b^{-2}\dist((x,bz),A_1^0(t)\cup A_2^0(t))^2\}
 \ \longrightarrow\ \min\{1,\min_{A\in\mathcal L}|z-Ax|^2\}
\]
locally uniformly, with value one for an empty list. Its integral
against \(\beta e^*\,dx\,dz/t\) tends to zero. By \eqref{mu2},
\(A_i x\in\{Ax:A\in\mathcal L\}\) for both \(i\) almost everywhere
on the base annulus where \(\beta>0\). Since distinct linear maps
agree only on a null set, after matching we have
\[
 \mathcal L=\{A_1,A_2\},\qquad
 \max_i\|\proj_{A_i^0(t)}-\proj_{L_i}\|=o(b).
\]

For times differing by at most one with \(\widehat W\) large, the
minimizing pairs can therefore be matched and satisfy
\begin{equation}\label{wover}
 \max_i\|\proj_{A_i^0(t)}-\proj_{A_i^0(t+s)}\|
          \le C(a_0(t)+a_0(t+s)).
\end{equation}
Indeed, use the common coordinates after dilation on the
overlap of the annuli. By \eqref{flatW} and the linear limit
the planes agree to \(o(b)\) in these coordinates. A tube
of radius \(c b\) on the overlap about each fitted plane,
with \(c\) sufficiently small, measures distance to that
plane for both minima. Its base second moment divided by
\(t\) is bounded below as a quadratic form by a positive
constant, by \eqref{mu2}. Integrate the graph inequality
in the proof of \eqref{over} to get \eqref{wover}.

We show that
\begin{equation}\label{afit}
                       \sqrt t\,a_0(t)\le C
                      \qquad\text{for all large }t .
\end{equation}
Indeed, if \(\sqrt t\,a_0(t)\to\infty\) along a sequence,
then \(\widehat W(t)\to\infty\). For otherwise use the single plane
for \(h(\e^{t+5})\) twice in the definition of \(a_0\).
In a tube of width \(C h(\e^{t+5})/\e^t+C/\sqrt t\)
use the local total energy bound \(O(t)\), and outside
the tube use \eqref{away}. This gives
\(t a_0(t)^2\le C(1+\widehat W(t)^2)\).
Maximize \(\sqrt{s}a_0(s)\e^{-|s-t|/2}\) for \(s\ge t_0\)
and replace \(t\) by such a maximizing time. This is
possible since \(a_0\) is bounded. We now have, writing
\(d=a_0(t)\),
\[
 td^2\to\infty,\qquad d=o(b),\qquad
             a_0(t+s)\le 2d\e^{|s|/2}
\]
for fixed bounded \(s\) and all sufficiently large indices.
At each fixed shift \(\widehat W\) still tends to infinity.
Sum \eqref{wover} in unit steps. On the annulus
\(\e^{k-1}\le |Z|\le \e^{k+1}\), in an angular tube of
aperture \(c b\) about either plane \(A_i^0(t)\), use
\(x,y\) along and normal to that plane. We have
\begin{equation}\label{fmom}
 \int_{\rm tube}|y|^2 e\,dZ\le C t d^2\e^{4k+|k|}.
\end{equation}
The constant is independent of the fixed integer \(k\), for
\(j\) large depending on \(k\). For each fixed \(k\), the change in plane
is \(O(d\e^{|k|/2})=o(b)\), and the change in scale in the second
moment gives \(\e^{4k}\).
Take \(c\) small using the uniform lower separation and
\eqref{flatW}. The tube is contained in the region assigned
to this same plane at time \(t+k\), with room to enlarge it.
All points of small modulus on a fixed annulus are within \(o(b)\)
of one of the planes by \eqref{unifp}.

On a compact base patch away from zero take nested normal tubes of radii \(c_i b\) in
which \eqref{fmom} holds and all points of small modulus are in
the innermost half. Constants on the patch may depend on
its distance from zero. On cutoff annuli between the tubes
\(e\le C/b^2\) by \eqref{away}. The stress calculation of
\eqref{cacc} therefore gives
\begin{equation}\label{caccb}
              \int_{\rm smaller}(|D_xv|^2+2V)\,dZ
                      \le C+C\int_{\rm larger}|y|^2 e\,dZ .
\end{equation}
A normal cutoff contributes \(O(1)\) because its derivative of
size \(C/b\) is multiplied by \(|y|\le C b\), and the
normal area is \(O(b^2)\).

For a pointwise estimate apply the identity preceding
\eqref{cacc} to \(f=|y|^2\chi(y/b)\) with \(\chi\) equal
to one on an inner tube and supported in a larger one.
Here we mean the divergence computation for
\eqref{mean}. Since \(\Div(S Df)=S:D^2 f\), this quantity
is nonnegative in the inner tube and at least \(-C/b^2\)
on the cutoff annulus, and is zero outside. Its negative
part integrates to at most \(C r^2\) on any ball of radius
\(r\) in the base patch times the full normal space, by
projecting that ball to the base. Consequently on concentric
balls of radii \(0<r<s\) with base projections in the patch,
\begin{equation}\label{locmean}
 r^{-2}\int_{B_r} f e\,dZ\le s^{-2}\int_{B_s} f e\,dZ+C s^2 .
\end{equation}
In fact the derivative in radius of the left expression
is bounded below by \(-C r\), since the error integral in
the divergence identity carries the factor \(r^2/2\)
before division by \(r^3\).
At a low modulus point of height \(d'\ge d\) we have
\(d'=o(b)\). Use \(r=d'/2\) and fixed small \(s\) in \eqref{locmean}, and
\eqref{clear} on \(B_r\). This gives
\(c t(d')^2\le C t d^2+C\), so all these points have
height \(O(d)\) on smaller patches.

Take \(\chi_b(y)=\chi(y/b)\) with smaller radii in
Lemma~\ref{harm} and set
\[
 m_t(x)=\frac1{\pi t}\int\chi_b e\,dy,\qquad
 l_t(x)=\frac1{\pi t}\int\chi_b\frac{y}{d}e\,dy .
\]
For large \(M\), by \eqref{away} and the height bound we have
\[
 e\le C|y|^{-2}\quad (|y|\ge Md),\qquad
 \int_{|y|\ge Md}\chi_b|y|^k e\,dy\le C b^k\quad(k=1,2).
\]
Under the rotation the base coordinate changes by \(o(1)\)
and \(y/b\) changes by subtraction of the linear graph up to
\(o(1)\). Thus \eqref{mu2} gives \(m_t\weak1\). By \eqref{caccb}
and \(\int|D_y\chi_b|e\,dy\le C/b\), the coefficients in
\eqref{cz} satisfy
\[
 \begin{array}{c|ccc}
 f_t &\|H^t\|_1&\|g_t\|_\infty&\|\ell_t\|_\infty\\ \hline
 m_t&O(d^2)&O(1/(tb))&0\\
 l_t&O(bd)&O(1/(td))&O(1/(tdb))
 \end{array}
\]
componentwise. All entries tend to zero since \(td^2\to\infty\)
and \(d=o(b)\). The argument after \eqref{cz} gives convergence
in measure on smaller patches. Since \(m_t\ge0\), its integrals
converge and \(|l_t|\le M m_t+Cb/(td)\), we have
\[
 (m_t,l_t)\longrightarrow(1,l_i)\quad\text{in }L^1_{\rm loc},
 \qquad \Delta l_i=0 .
\]

For a sequence of base points \(x_t\), the isotropic limit at
scale \(b\) has just one plane in \(B_c\) for small fixed \(c\).
For fixed \(L>0\), by \eqref{monoGL} we obtain
\[
 \frac{E_\eps(v,B_{Ld}(x_t,0))}{\pi^2(Ld)^2\log(Ld/\eps)}
 \le\frac{E_\eps(v,B_{cb}(x_t,0))}{\pi^2(cb)^2\log(cb/\eps)}
       \frac{\log(cb/\eps)}{\log(Ld/\eps)}
 \longrightarrow1 .
\]
Let us identify the limit at scale \(d\). Set
\[
 V_t(X,Y)=v(x_t+dX,dY),\qquad
 \eta_t=\eps/d,\qquad |\log\eta_t|/t\to1 .
\]
By Proposition~\ref{local} and the preceding estimate, along a
subsequence we have
\[
 \mu_{\eta_t}(V_t)\weak\mu=\|T\|+\frac{|H|^2}{2\pi}\,dX\,dY,
 \qquad \mu(B_L(0))\le\pi L^2\quad(L>0).
\]
For \(Z=(X,Y)\) and \(L>|Z|\), the mean value inequality gives
\[
 |H(Z)|^2\le C L^{-4}\int_{B_{2L}(0)}|H|^2\le C L^{-2}.
\]
Thus \(H=0\). By the degree on \(\partial D_{cb}\) and the height
bound, we may assume that \(V_t(0,p_t)=0\) and \(p_t\to p\).
Put \(P=(0,p)\). For \(0<r<s<\rho\), we have
\(B_r((0,p_t))\subset\overline B_s(P)\) for all large \(t\).
By \eqref{clear} and the upper bound for closed sets under weak
convergence, we have
\[
 \pi r^2\le\limsup_{t\to\infty}
 \mu_{\eta_t}(V_t)(\overline B_s(P))
 \le\mu(\overline B_s(P))\le\mu(B_\rho(P)).
\]
Letting \(r,s\uparrow\rho\) and applying monotonicity to \(T\),
we obtain
\[
 1\le\frac{\mu(B_\rho(P))}{\pi\rho^2}
 \le\lim_{L\to\infty}\frac{\mu(B_L(P))}{\pi L^2}
 \le\lim_{L\to\infty}\frac{(L+|P|)^2}{L^2}=1 .
\]
Hence \(T\) is a minimizing cone with vertex \(P\) and density one.
By Proposition~\ref{planes} it is a plane of multiplicity one.
The height bound and \eqref{away} give
\(\spt\mu\subset\{|Y|\le C\}\), so this plane is horizontal.
Since the sequence of base points was arbitrary, on squares \(Q\)
of side \(d\) in a compact patch we have
\[
 \sup_Q\inf_{|p|\le M}\frac1{td^2}
 \int_{Q\times D_{Md}}|y/d-p|^2 e\,dZ=o(1).
\]
The minimizing constants converge as step functions to \(l_i\)
in \(L^1\) by the moment convergence. Summing over \(Q\) and
using the second moment estimate outside \(D_{Md}\), we obtain
\[
 \frac1t\int\chi_b|y/d-l_i(x)|^2e\,dZ
      \le o(1)+O\big(b^2/(td^2)\big)\longrightarrow0 .
\]

Along a diagonal subsequence we obtain harmonic maps on the two
punctured base planes in the adapted frames. From \eqref{fmom}
each satisfies
\[
 \int_{\e^{k-1}<|x|<\e^{k+1}} |l_i(x)|^2\,dx
                      \le C\e^{4k+|k|}.
\]
Hence \(l_i\) is \(O(|x|^{1/2})\) at zero and
\(O(|x|^{3/2})\) at infinity, by interior estimates.
It extends harmonically and is linear. Take the two graphs
\(y=d l_i(x)\) in the respective frames in the definition
of \(a_0(t)\). The inner tubes contribute \(o(td^2)\) to
the unnormalized integral. In their complement on this
annulus the distance \(s\) to the nearer original fitted
plane is at least \(c b\). There \(e\le C/s^2\) by
\eqref{away} and the distance to the new pair is at most
\(s+C d\). Thus the complementary integral is \(O(1)\).
This contradicts \(t a_0(t)^2=td^2\to\infty\) and proves
\eqref{afit}.

\medskip
\noindent\emph{Rotation of the two planes.}
We select a differentiable pair of planes using moments of
the energy. This avoids differentiating either a best fit or the
height. As in Section~\ref{distinct}, let \(w=\psi'/r\) be the
radial weight. Write \(P_i\) also for orthogonal
projections when they occur in matrix operations. Put
\[
 d(P_1,P_2)=\big(1-\tfrac12\tr(P_1 P_2)\big)^{1/2}
                               =\tfrac12|P_1-P_2|_{\rm F},
\]
where \({\rm F}\) denotes the Frobenius norm.
For a pair close to the fitted planes \(A_i^0\), take
\[
 \chi_i(Z)=\chi_0\left(
       \frac{|\proj_{P_i^\perp}Z|^2}{d(P_1,P_2)^2 |Z|^2}\right),
 \qquad M_i=\int w(|Z|)\chi_i(Z)\, Z\otimes Z\,e(Z)\,dZ .
\]
The smooth function \(\chi_0\) equals one near zero and
vanishes from a small positive constant onwards. Its support
is chosen so that the tubes are disjoint with room to enlarge
them. This is possible uniformly by the least singular value
bound after \eqref{flatW}. We use only times with \(\widehat W(t)\)
sufficiently large.

There is a pair \(P_i(t)\) such that \(P_i\) is the top
eigenspace of dimension two for \(M_i\) computed at this same
pair. The pair is locally smooth up to permutation and
\begin{equation}\label{pmove}
 \|P_i-A_i^0\|\le C t^{-1/2},\qquad
                c b\le d(P_1,P_2)\le C b .
\end{equation}
To prove this, use graphs in a product of coordinate balls
of radius \(\eta b\) about \(A_i^0\), for fixed \(\eta>0\)
small compared to the tube apertures. On this product the
support of each cutoff derivative stays a distance at least
\(c b\) from the set of small modulus. This follows from
\eqref{unifp}, \eqref{flatW} and the characterization of
the minimizing planes following the definition of \(a_0\).
Thus there \(e\le C/b^2\), the relevant volume is \(O(b^2)\),
and the derivative of the cutoff in the plane variables is
\(O(1/b)\). In particular the differential of each moment
matrix with respect to the plane pair is \(O(1/b)\).
Uniformly on this product,
\[
               M_i/t=\pi^2 A_i^0+o(1),
\]
by \eqref{mu2} at scale \(b\) and \(\int w(r)r^3\,dr=1\).
The mixed part in the frame of \(A_i^0\) is \(O(\sqrt t)\)
by the inequality of Cauchy and Schwarz and \eqref{afit}, since the cutoff is
supported in the region measuring distance to \(A_i^0\)
and \(\beta\) is positive on the support of \(w\).
Consequently the two spectral projections lie within
\(C/\sqrt t\) of these planes, and their map has differential
\(O(1/(tb))\) by spectral separation of order \(t\), or directly
by \eqref{spec} in plane coordinates. It is a contraction
into the product for all sufficiently large \(\widehat W\), since
\(\sqrt t\,b\to\infty\). This proves existence and local
uniqueness.

All minimizing pairs for the original distance integral
are within \(o(b)\) of one another up to permutation,
so the fixed point is independent of that choice for
\(\widehat W\) large. The fixed point is smooth locally by the
implicit function theorem, keeping the frames in the
original unrotated space. Indeed, minimizers at converging
times have limit points among minimizers at the limiting
time by compactness. Also \(b\) is comparable to
\(\widehat W(t)/\sqrt t\) uniformly on this open range. Thus nearby
fixed points can be compared in the same contraction
neighborhood, and their labels can be chosen continuously.
This justifies \eqref{pmove} and smoothness of the symmetric
quantity \(d^2\).

Return to the original rescaled map in fixed Euclidean
coordinates when differentiating. At the time of evaluation
fix orthogonal coordinates \((x,y)\) along and normal to
\(P_i(t)\). In the indicated tubes on the supporting annulus,
\begin{equation}\label{wtbound}
       \int\big(|y|^2 e+|D_xv|^2+V+|v_t|^2\big)\,dZ\le C,
       \qquad v_t=Dv\,Z .
\end{equation}
In view of \eqref{afit} and \eqref{pmove} on a slightly larger tube,
we obtain the bound for the first term. The cutoff
calculation of \eqref{caccb} gives the next two terms,
and the last follows from the first two.
For a real matrix \(H\) with \(|H|\le1\) use
\(K_H Z=(-H^T y,Hx)\). Let \(M_i^\circ\) denote the time
derivative with the planes in the cutoff held fixed.
As \(\widehat W(t)\to\infty\) we have
\begin{equation}\label{wtorque}
 (M_i^\circ)_{yx}:H
        =-\int\psi S(D\chi_i,K_H Z)\,dZ+o(1/b).
\end{equation}
The calculation in \eqref{torque} is exact before the
error estimates. In this tube \(|y|\le C b\). The terms
from the weight derivative, the potential and
\(v_t\cdot D_xv\,H^T y\) are \(O(b)\) by \eqref{wtbound}.
On the transition region \(|D\chi_i|\le C/b\) and
\(\int e\,dZ\le C\). Its derivative term from the test
\(w\chi_i y\cdot Hx\) is \(O(1)\) by the inequality of Cauchy and Schwarz and
\eqref{wtbound}. This proves \eqref{wtorque}, with the main
integral itself of size \(O(1/b)\).

The additional derivative of the cutoff contributes at
most \(C\sum_k\|P_k'\|\) to the mixed part, by its plane
derivative bound, the bounded transition energy and the
factor \(|y|\le C b\). Differentiating the spectral
equation \eqref{spec} and absorbing this term by spectral separation
therefore gives \(\sum\|P_k'\|\le C/(tb)\).
In particular \eqref{wtorque} also holds with the full
derivative \(M_i'\).

We compute the leading term along any sequence \(\widehat W(t)\to
\infty\) along a subsequence. In the frame of the first
plane, write the second as \(y=b A_t x\), where \(A_t\to A\)
along a subsequence, and \(A\) is invertible by
\eqref{linpair}, \eqref{unifp} and \eqref{pmove}.
This bounded representation uses the value of \(b\)
only at the time of evaluation. With \(y=b z\) the two
centers in these coordinates tend uniformly to \(0,Ax\)
on the compact base annulus. In the transition region the
isotropic phase convergence of Section~\ref{dscale} gives
\[
 b\,j_y(v)(x,bz)\to G_x(z)=\frac{Jz}{|z|^2}
                      +\frac{J(z-Ax)}{|z-Ax|^2},\qquad
 b\,j_x(v)(x,bz)\to0
\]
up to a common sign. Here \(J\) is the positive rotation through \(\pi/2\)
in the normal coordinates. Indeed, a change of frame by
\(O(b)\) preserves the horizontal limit of the isotropic
dilations. It subtracts the first graph from the two center
positions in the new coordinates. Both degrees have the
same sign by the degree two on the enclosing circle and
the two unit weights. The scaled modulus gradients and
\(b^2 V\) tend to zero by \eqref{away}. In particular
\(b^2 S_{yy}\to S_G=|G_x|^2 I/2-G_x\otimes G_x\).
After a subsequence \(d(P_1,P_2)/b\to d_*>0\).
Then \(\chi_1(x,bz)\) converges with its \(z\) derivatives
to \(\chi_*(x,z)=\chi_0(|z|^2/(d_*^2|x|^2))\).
The \(x\) derivatives at fixed \(y\) are \(O(1)\) on
the transition, while the tangential component of
\(K_H Z\) is \(O(b)\). Changing variables in \eqref{wtorque}
therefore gives
\begin{equation}\label{wflux}
 \begin{split}
 \lim b (M_1')_{yx}:H
 &=-\int\psi(|x|)\int S_G(D_z\chi_*,Hx)\,dz\,dx\\
 &=-2\pi\int\psi(|x|)\frac{Ax\cdot Hx}{|Ax|^2}\,dx .
 \end{split}
\end{equation}
All limits here are on transition regions at fixed positive
distance from both centers in the \(z\) coordinates and in
a bounded set, so the stated uniform convergence suffices.

We check the sign in the last equality. At fixed \(x\)
the stress \(S_G\) is divergence free away from the two
points. Integrate the divergence of \(\chi_* S_G\) outside
a small disk about zero. The second singularity is outside
the support. On \(z=\rho n\) the outer normal of the
remaining region is \(-n\), and
\[
 G_x(\rho n)=Jn/\rho+g+O(\rho),\qquad
                    g=-J A x/|Ax|^2 .
\]
The singular self term of \(\rho S_G(-n)\) has vanishing
mean. Its constant term is
\(-n(Jn\cdot g)+Jn(n\cdot g)=Jg=Ax/|Ax|^2\).
Integration over the unit circle gives \eqref{wflux}.
In particular, taking \(H=A\) by linearity,
\[
              \lim b(M_1')_{yx}:A
                 =-2\pi\int_{\R^2}\psi(|x|)\,dx=2\pi^2 .
\]
The argument allows unequal singular values of \(A\).

Write \(p(t)=\tr(P_1P_2)/2=1-d^2\). The diagonal parts of
\(M_1/t\) in its eigenframe tend to \(\pi^2 I,0\), while
\((P_2)_{yx}=b A+o(b)\). For
\(Z_1=(P_1')_{yx}\), \eqref{spec} now gives
\[
 \tfrac t2\tr(P_1'P_2)= t Z_1:(P_2)_{yx}\longrightarrow2 .
\]
Indeed, \(t b Z_1\) is bounded and differs from
\(b(M_1')_{yx}/\pi^2\) by \(o(1)\).
Interchanging the two planes gives the same answer, since
the calculation with the relative graph always pairs the
boundary integral with that same graph. Thus
\begin{equation}\label{wdrift}
                 t p'(t)=4+o(1)\qquad(\widehat W(t)\to\infty).
\end{equation}
The coefficient is actually independent of the subsequential
graphs, so the conclusion is uniform in the stated sense.

By \eqref{pmove}, \eqref{flatW} and the removal of the contact
restriction, for \(\widehat W(t)>K\) and large fixed \(K\) we have
\[
 c\widehat W(t)^2\le t d(t)^2\le C \widehat W(t)^2.
\]
Since \(b(t)\to0\), we have \(d^2=o(1)\) as \(\widehat W\to\infty\).
By \eqref{wdrift} choose \(K>\widehat W(t_0)\) so large that
\[
 \widehat W(t)>K\quad\Longrightarrow\quad
 (td^2)'=d^2-tp'(t)\le-2 .
\]
For any component \((a,b')\) of \(\{t>t_0:\widehat W(t)>K\}\), continuity
gives \(\widehat W(a)=K\). For \(a<t<b'\) we get
\[
 c\widehat W(t)^2\le td(t)^2\le
     \limsup_{s\downarrow a}sd(s)^2-2(t-a)\le CK^2 .
\]
This contradicts the unboundedness of \(W\) and proves
Proposition~\ref{wide}. \hfill\(\square\)

\medskip
\noindent\emph{Conclusion of the proof of Proposition~\ref{three}.}
Proposition~\ref{entire} gives an integer limit \(q<3\).
For \(q=0,1\) use Proposition~\ref{first}. If \(q=2\), a
subsequence with two distinct limiting planes is excluded
by Proposition~\ref{main}. Thus every subsequential limit is
a double plane, whose direction could initially depend
on the subsequence. By \eqref{clear} this gives \(h(R)=o(R)\).
Indeed, a sequence violating this estimate has a subsequence
converging on \(B_2\) to a double plane and low modulus
points at positive distance from it in \(\overline B_1\),
which is impossible. Apply Proposition~\ref{wide} to obtain
\(h(R)=O(R/\sqrt{\log R})\). This contradicts
Proposition~\ref{double}. The proof is complete.
\hfill\(\square\)

In view of Proposition~\ref{geom}, sublinear height suffices to
define the eventual absolute normal degree. The preceding argument
excludes the value two for this degree.

\section{Finite multiplicity and geometric criteria in dimension four}\label{manysec}
\rh{Finite multiplicity in dimension four}

In view of Propositions~\ref{entire} and~\ref{three}, it remains
to exclude \(q\ge3\). We vary the roots of a polynomial in each group of
nearby planes. In Section~\ref{scales} we estimate the angles
between the groups and smooth the intersections. This proves
Theorem~\ref{finite}.

In Section~\ref{growthsec} we study the growth hypothesis.
The energy bound and Proposition~\ref{tests} lead to two
geometric criteria in terms of the height of the set of small
modulus and the limiting directions of the zeros.

\subsection{Groups of vortices and their limiting energy}\label{groups}

For two points we used the square of their difference in
Section~\ref{twosec}. For \(m\) points we use the monic polynomial
with these points as roots. Its coefficients are single valued
even when the roots are permuted along a circle.

We use the matching distance and the Sobolev space of \cite{DLS}
for unordered lists of \(m\) complex numbers, allowing repetitions.
The squared gradient is the sum over the sheets, with multiplicity.
On almost every coordinate line one can label by absolutely
continuous functions with the corresponding sum of squared
speeds. Products or sums symmetric in the entries are evaluated
without choosing a global ordering. For bounded lists put
\[
 \mathcal I_O(P)=\frac{\pi}{2}\int_O|DP|^2\,dx
                  -2\pi\int_O\sum_{i<k}\log|p_i-p_k|\,dx,
         \qquad P=\{p_1,\ldots,p_m\}.
\]
For \(m=2\) this agrees with \eqref{eff}. Finite local energy
requires local integrability of the logarithms.

\begin{prop}\label{nocon}
Let \(m\ge2\) and let \(P(r,\theta)=rF(\theta)\) have finite
local energy. There is a bounded Sobolev variation supported in
a compact subset of \(\C\setminus\{0\}\) that preserves local
integrability of the logarithms and strictly decreases \(\mathcal I\).
\end{prop}

We will need a sign for a family of rational integrals.
The constant subtracted in the integral is determined by the
unordered roots of the original polynomial.

\begin{lemma}\label{fp}
Let \(A\) be monic of degree \(m\ge2\), with simple roots
\(a_i\), and let \(Q\) have degree at most \(m-1\). Set
\[
 H(w)=\sum_{A(z)=w}\left|\frac{Q(z)}{A'(z)}\right|^2
\]
at regular values. If \(A\) has only regular values in the closed
disk \(\overline D_d\), then
\begin{equation}\label{sign}
 \int_{|w|>d}\frac{H(w)-H(0)}{|w|^{2+2/m}}\,d\area(w)
                                      \le0 .
\end{equation}
\end{lemma}

\begin{proof}
Compactify \(s^m=A(z)\) by adding its \(m\) points at infinity.
This is a smooth compact Riemann surface \(X\). At a root use
\(s\) as coordinate, and at infinity use \(1/z\) and the
\(m\) different limiting values of \(s/z\). The surface is
connected by the monodromy about a simple root. The form
\[
               \omega=\frac{Q(z)}{s^{m+1}}\,dz
\]
is regular at infinity. At the point above \(a_i\) we have
\[
 \omega=\left(\frac{c_i}{s^2}+O(s^{m-2})\right)\,ds,
       \qquad c_i=m Q(a_i)/A'(a_i).
\]
Choose disjoint radial cutoffs equal to one near these points,
let \(f\) be the sum of the corresponding cutoffs times
\(-c_i/s\), and put \(\eta=\omega-d f\). This is a smooth
closed form. Both forms transform by the character
\(\xi^{-1}\) under \(s\mapsto\xi s\), with
\(\xi=\exp(2\pi i/m)\).

The class of \(\eta\) has an antiholomorphic representative.
Indeed, the Hodge decomposition of a complex de Rham class on
a compact Riemann surface into holomorphic and antiholomorphic
forms is unique \cite[Theorem 8.12]{Hodge}. It respects the
automorphism. A holomorphic form of this character divided
by \(d z/s\) would be an invariant meromorphic function,
hence a rational function of \(z\). It is regular at the
branch points since the denominator has order \(m-2<m\)
there, whereas a pole pulled back from the sphere has order
at least \(m\). Elsewhere at finite points it is regular,
and at infinity it vanishes. Thus it is zero. It follows by
Stokes' theorem that
\[
                  \frac{i}{2}\int_X\eta\wedge\bar\eta\le0.
\]
For an antiholomorphic form the integrand in this last formula
is minus its squared coefficient times 2d area.

On removing the disks \(|s|\le h\) at the poles we have
\[
 \frac i2\int_{|s|>h}\omega\wedge\bar\omega
  =\frac{\pi}{h^2}\sum_i|c_i|^2+
               \frac i2\int_X\eta\wedge\bar\eta+o(1).
\]
In fact the difference before multiplication by \(i/2\)
is the boundary integral of
\(f\,d\bar f+ f\bar\eta-\bar f\eta\), up to the omitted
smooth integrals. The inner circles are clockwise. The first
term gives the displayed positive divergence. The mixed
terms tend to zero by the expansion, including for \(m=2\)
when their possible constant orders have zero angular mean.

By change of variables first under \(z\) and then under
\(w=A(z)\), the left side equals
\[
          m\int_{|w|>h^m}H(w)|w|^{-2-2/m}\,d\area(w).
\]
The first term on the right is the same integral with \(H(0)\)
in place of \(H(w)\). The integrals on truncated domains are
finite by the change of variables, including near critical
values. In \(D_d\), \(H\) is a sum of squared moduli of
holomorphic functions, so its circular means are at least
\(H(0)\). Removing the part \(h^m<|w|<d\) can only decrease
the difference. This proves \eqref{sign}.
\end{proof}

\begin{proof}[Proof of Proposition~\ref{nocon}]
Suppose that \(P\) minimizes \(\mathcal I\) under the stated
variations. Take an \(H^1\) labeling of \(F\) on an interval of
length \(2\pi\), allowing a permutation at its ends
\cite[Proposition 1.2]{DLS}. If \(F_i(\theta_0)=F_k(\theta_0)\),
vary \(p_i\) in a sector \(S\subset\{1<r<2\}\) by
\[
 p_i^\lambda=p_i+\lambda\zeta\chi,\qquad
 \zeta\ \text{uniform on }S^1,\qquad \chi\in C^\infty_c(S),
\]
where \(\chi=1\) near a segment of the ray \(\theta=\theta_0\).
By the circular mean formula and \(\mathbb E\zeta=0\),
\[
 \begin{aligned}
 \mathbb E\int_S(|Dp_i^\lambda|^2-|Dp_i|^2)\,dx
      &=\lambda^2\int_S|D\chi|^2\,dx,\\
 \mathbb E\log\frac{|p_i^\lambda-p_j|}{|p_i-p_j|}
      &=\log^+\frac{\lambda|\chi|}{|p_i-p_j|}\ge0
                 \qquad(j\ne i).
 \end{aligned}
\]
The upper bound on the logarithms and the mean formula justify
integration. For \(I_\lambda=(\theta_0-\lambda^2,\theta_0+\lambda^2)\),
\[
 \sup_{I_\lambda}|F_i-F_k|
 \le\lambda\|F_i'-F_k'\|_{L^2(I_\lambda)}=o(\lambda),\qquad
 \lambda^{-2}\int_S\log^+\frac{\lambda|\chi|}{|p_i-p_k|}\,dx
        \longrightarrow\infty .
\]
This contradicts minimality. Thus \(\min_{\theta,i\ne k}|F_i-F_k|>0\).
Varying the entries separately, we obtain a smooth system of ordinary differential
equations for the local labels. Set
\[
 A_\theta(z)=\prod_{i=1}^m(z-F_i(\theta)).
\]
Its coefficients are smooth periodic functions. All critical
values are bounded away from zero uniformly in \(\theta\).
Choose a smooth radial cutoff \(\chi\), one on \(r\le1/2\)
and zero on \(r\ge3/4\). The new list consists of the roots
in \(y\) of
\begin{equation}\label{pvar}
             r^m A_\theta(y/r)=\lambda\zeta\chi(r).
\end{equation}
Recall that \(\zeta\) is uniformly distributed on \(|\zeta|=1\).
We take \(\lambda>0\) small. On \(r<1/2\) write
\(y=rz,\ w=\lambda\zeta/r^m\). The radial and angular
derivatives, the latter divided by \(r\), are
\[
 \frac{z A_\theta'(z)-m A_\theta(z)}{A_\theta'(z)},
 \qquad
 -\frac{\partial_\theta A_\theta(z)}{A_\theta'(z)} .
\]
Both numerators have degree at most \(m-1\). For each of the
two sums of squares, at a fixed \(\theta\) the mean change
integrated against \(r\,dr\) on \((0,1/2)\) is exactly
\[
 \frac{\lambda^{2/m}}{2\pi m}
       \int_{|w|>2^m\lambda}(H(w)-H(0))|w|^{-2-2/m}\,d\area(w)
 \le0
\]
by Lemma~\ref{fp}. The cutoff region adds \(O(\lambda^2)\)
in mean, by Taylor expansion at the simple roots and
\(\mathbb E\zeta=0\).

Let \(z_i\) be the roots of \(A_\theta-w\) and \(c_l(\theta)\)
the critical values of \(A_\theta\), counted with multiplicity. The
resultant with \(A_\theta'\) gives
\[
 \prod_{i<j}(z_i-z_j)^2=C_m\prod_{l=1}^{m-1}(w-c_l(\theta)),
 \qquad C_m\ne0 .
\]
For the roots \(y_i\) in \eqref{pvar}, by the circular mean formula we have
\[
 \mathbb E\sum_{i<j}\log\frac{|y_i-y_j|}{|p_i-p_j|}
 =\frac12\sum_{l=1}^{m-1}\log^+\frac{\lambda\chi(r)}
                                      {r^m|c_l(\theta)|}
 \ge c\,\mathbf1_{\{r<c\lambda^{1/m}\}} .
\]
The two estimates therefore imply
\[
 \mathbb E\big(\mathcal I_{D_1}(\{y_i\})-\mathcal I_{D_1}(P)\big)
          \le C\lambda^2-c'\lambda^{2/m}<0 .
\]

To justify the Sobolev variation, also average the radius of
the complex parameter over \([\lambda,2\lambda]\). The estimates
hold for each radius. The polynomial bounds the roots, and
by Fubini we have integrable logarithms and square integrable
derivatives on the set of simple roots for almost every parameter.
On any polar coordinate segment \(\gamma(s)=(r(s),\theta(s))\)
away from zero, define on \(\{\chi>0\}\)
\[
 \Phi(s,z)=\frac{r(s)^m A_{\theta(s)}(z)}{\chi(r(s))}.
\]
A multiple root requires
\[
 a=\Phi(s,z),\qquad D_z\Phi(s,z)=0,\qquad
 \operatorname{rank}D\Phi(s,z)\le1 .
\]
By Sard's theorem the exceptional parameters have area zero.
On \(\{\chi=0\}\) the roots are simple. Fubini and the Sobolev
criterion on lines therefore allow a choice of \(a\) giving a
strict decrease.

Near the origin the new list \(Q\) tends to the simple roots of
\(y^m=a\). Its derivatives are bounded since the other coefficients
are \(r^k\) times smooth angular functions, \(k\ge1\). To localize
the variation away from zero, set
\[
 Q_h=\begin{cases}
 P,&r\le h^2,\\
 (2-r/h^2)P,&h^2<r\le2h^2,\\
 \dfrac{\log(r/(2h^2))}{\log(1/(2h))}\,Q,&2h^2<r<h,\\
 Q,&r\ge h .
 \end{cases}
\]
Note that both traces at \(2h^2\) are the zero list.
By radial integration, the logarithms of the two factors have
integrals in absolute value \(o(1)\), and
\[
 \int_{D_h}|DQ_h|^2\,dx
 \le C\left(h^4+h^2+\frac1{\log(1/(2h))}\right)\longrightarrow0 .
\]
Hence \(\mathcal I_{D_1}(Q_h)\to\mathcal I_{D_1}(Q)<\mathcal I_{D_1}(P)\),
a contradiction.
\end{proof}

\medskip
\noindent\emph{Compactness in a group of planes.}
Let us prove the compactness required for Proposition~\ref{nocon}.
We work locally over the punctured base plane. All constants
may depend on \(q\) and on a
fixed compact base set. We use \(R=\e^t,\ \eps=1/R\),
\(v(Z)=u(R O_t Z)\) and
\[
 \delta=t^{-1/2},\qquad
 \delta\le b\to0,\qquad B=t b^2,\qquad a=\eps/b,
 \qquad w(x,z)=v(x,bz).
\]
Allow the frames to vary with \(t\). On each compact base annulus
assume, for every sufficiently large fixed \(D\),
\[
 K_v\cap\{|y|\le Db\}\subset\{|y|\le Mb\},\qquad
 \deg(w(x,\cdot),\partial D_D)=m\ge1 ,
\]
after orientation, with \(M\) independent of \(D\). Other groups
may occur at distances \(\gg b\). We check these conditions in
each application.

By \eqref{allballs}, \(\sup_p D_p(R)\to q\), so Lemma~\ref{phase}
applies. In the bounded slab, the argument of
Section~\ref{dscale} gives horizontal planes at scale \(Rb\).
Two oppositely oriented planes at distance \(d\) would contradict
area minimality on large cubes, since replacing disks of radius \(r\)
by their joining cylinder changes the area by
\[
 2\pi r d-2\pi r^2<0\qquad(r>d).
\]
Thus all signs agree and the total multiplicity is \(m\).
Along any sequence of base points, pass to a subsequence with
limiting positions \(p_1,\ldots,p_m\), counted with multiplicity.
For the isotropic rescalings \(V_j\) we have, locally on each fiber,
\[
 \begin{gathered}
 K_{V_j}(x)\longrightarrow\{p_1,\ldots,p_m\}
 \quad\text{in Hausdorff distance},\\
 \deg(V_j(x,\cdot),\partial D)=\#\{i\colon p_i\in D\}
 \quad\text{eventually if }\partial D\cap\{p_i\}=\varnothing,\\
 j(V_j)\longrightarrow\sum_{i=1}^m d\arg(z-p_i)
 \quad\text{locally uniformly off the planes}
 \end{gathered}
\]
as in \eqref{pairform}.

Use \(N,T,e^*\) as in Section~\ref{broad}, with \(L=m\pi\log(1/a)\).
For sufficiently large fixed \(D\) we have
\begin{equation}\label{Fmany}
 G=N-L+C_D+T/2\ge1+T/2,\qquad
 F(E)=B^{-1}\int_E G\,dx,\qquad F(E)\le C_{D,E}
\end{equation}
for compact base sets. For the last bound cover by finitely
many disks with doubled disks away from zero and apply
\eqref{disccomp} there with normal radius \(Db\). Use
\eqref{away} at that boundary and \(E_\eps(v,B_C)=O_C(t)\).
The first bound is the 2d estimate of Section~\ref{multi}.
The points of small modulus lie in a fixed inner
fraction of the disk, and the degree on the outside is \(m\).

Use the moments of \eqref{mom2} with \(b\) in place of
\(\delta\), convolved at base radius \(b\). The calculation
following \eqref{wlb} gives local \(H^1\) bounds for every
fixed smooth normal test. At any sequence of base points
the first \(m\) complex power sums, cut off outside the center
range, converge along a subsequence to the power sums of the
isotropic centers there. They determine the list including
multiplicities by Newton's identities. The inverse on bounded
lists is continuous by compactness. Thus along a
subsequence the mollified moments converge almost everywhere
to those of a bounded list \(P(x)\), locally on the punctured
plane. Here and below boundedness of positions on this plane
is local. The limits for other tests follow pointwise by the
same observation. The product test argument of \eqref{mu2}
removes mollification in distributions. We have
\[
 \frac{e^*}{\pi t}\,dx\,dz\weak
          d x\sum_{p\in P(x)}\delta_p.
\]
As in \eqref{isom}--\eqref{trans}, the normal stress vanishes
in the limit since it is atomic and divergence free on almost
every fiber. From the mixed terms we obtain velocities \(V_i\) satisfying
\[
 \partial_i\sum_{p\in P(x)}\xi(p)=
       \sum_{p\in P(x)}D\xi(p)\cdot V_i(x,p),\qquad
 \liminf\int_E T/B\,dx\ge\pi\int_E\sum_{p\in P(x)}\sum_{i=1}^2
                                               |V_i(x,p)|^2\,dx
\]
on open subsets, since \(T/B=t^{-1}\int|D_xw|^2\,dz\).
For \(B\to\infty\) the differentiated coefficient in
\eqref{mom2} is \(O(b^2)\) in \(L^1\), still tending to zero.
These arguments are local, so velocities can first be obtained
on a countable exhaustion.

To include repetitions, restrict to almost every coordinate line
and set \(\mu_t=m^{-1}\sum_{p\in P(t)}\delta_p\). The power sums
are absolutely continuous there. Continuity of the roots gives a
narrowly continuous curve. Using a countable dense family of
spatial tests in the moment identity, we obtain on each compact
interval \(I\)
\[
 \partial_t\mu_t+\operatorname{div}(V\mu_t)=0,\qquad
 \int_I\int_\C |V(t,z)|^2\,d\mu_t(z)\,dt<\infty .
\]
Since the lists are bounded, we have \(\mu_t\in\mathcal P_2(\C)\).
By Ambrosio--Gigli--Savar\'e \cite[Theorem 8.3.1]{AGS},
\(|\mu'|(t)\le\|V(t,\cdot)\|_{L^2(\mu_t)}\) for the quadratic
transport distance \(W_2\). For \(s<r\), put \(P(s)=\{a_i\}\),
\(P(r)=\{d_i\}\). By the optimal assignment formula for equally
weighted atoms \cite{Vill}, we have
\begin{equation}\label{matchm}
 \frac{\min_\sigma\sum_i|a_i-d_{\sigma(i)}|^2}{r-s}
 =\frac{mW_2^2(\mu_s,\mu_r)}{r-s}
 \le\int_s^r\sum_{p\in P(t)}|V(t,p)|^2\,dt .
\end{equation}
By \eqref{matchm} and \cite[Propositions 1.2 and 2.17]{DLS},
the squared speed in the matching metric bounds the sum of the
squared speeds of the labels, with equality almost everywhere.
Integration in the other variable gives
\begin{equation}\label{FmLB}
            \liminf F(E)\ge\frac{\pi}{2}\int_E|DP|^2\,dx .
\end{equation}

When \(b=\delta\), almost every limiting list has distinct
entries. Otherwise at a repeated position of weight \(k\)
the set of small modulus in a small fixed normal disk is contained
in a concentric disk of radius \(s_j\to0\), with degree \(k\).
The proof of \eqref{planlow} gives the extra lower bound
\(\pi(k^2-k)\log(1/s_j)-O_x(1)\) above the leading
\(k\pi\log(1/a)\), increasing \(s_j\) to at least a suitable
multiple of \(a\) if necessary. Use disjoint disks for all
positions and apply Fatou and \eqref{Fmany}. The fiber
statements hold at every point of convergence of the mollified
power sums by isotropic compactness. For distinct positions,
by the estimates on the inner circles and the integration by
parts in the proof of \eqref{sharpn}, we obtain
\[
 \liminf\int_E(N+T/2-c_j)\,dx\ge
          \mathcal I_E(P)-C_{M,E}/D,\qquad
 c_j=L+m\gamma+\pi m^2\log D .
\]
Each inner circle gives one vortex constant, and each pair
contributes twice to the inner boundary sum for
\(\sum_i\log|z-p_i|\). In particular the logarithms are
locally integrable.

The following two conclusions will be used.
\begin{itemize}
\item If \(B\to\infty\), \(P\) minimizes the Dirichlet integral
on the punctured plane. On compact subsets, as measures,
\begin{equation}\label{Fconv}
             F\weak\frac{\pi}{2}|DP|^2\,dx .
\end{equation}
\item If \(b=\delta\), \(P\) minimizes \(\mathcal I\) against
bounded compactly supported changes there with finite
logarithmic integrals.
\end{itemize}
For the traces in Lemma~\ref{coll} choose two compact radial
intervals on opposite sides of the support of the change.
By the trace argument following \eqref{wlb}, Fubini and Fatou
on their product, we can choose \(r_-<r_+\) and a common
subsequence with
\[
 \begin{gathered}
 \sup_j\sum_{\pm}\int_{\partial D_{r_\pm}}G/B\,ds<\infty,\qquad
 F_\infty(\partial D_{r_\pm})=0,\quad F\weak F_\infty,\\
 \widetilde M_{z^k}\longrightarrow\sum_i p_i^k
 \quad\text{uniformly on }\partial D_{r_\pm},\qquad 1\le k\le m .
 \end{gathered}
\]
Here the power tests are cut off as above. We use strong \(L^2\)
trace convergence for almost every radius. The angular labels
are in \(H^1\), with integrable logarithms when \(B=1\).
To allow winding on the annulus, we use the factor
\[
 \lambda_j(x)=\frac{w(x,D)}{|w(x,D)|},\qquad
 b|D_x\lambda_j|=o(1).
\]
On \(D/2<|z|<D\) the short real lift with reference phase
\(m\arg z\) gives, as in Lemma~\ref{coll}, a normalized error at most
\[
 \begin{cases}
 C_M/D+o_j(1)& B=1,\\
 o_j(1)& B\to\infty,\ D\ \text{fixed}.
 \end{cases}
\]
The same bounds hold for the inverse change by boundedness of the
normalized base energy and the normal energy on this annulus.

For a bounded Sobolev trial list \(Q\) having finite
logarithmic integrals, take the symmetric product of the
\(m\) approximate 2d vortices of Section~\ref{dscale}
at its entries, with the phase adjustment on \(D/2<|z|<D\).
For fixed \(a\) this is a Lipschitz function of the list
with values in maps on the normal disk. One can use the
line labels to take the base derivatives. By \eqref{recovery}
we obtain the upper bound
\[
 \frac{\pi}{2}\int |DQ|^2\,dx
 -\frac{2\pi}{B}\int\sum_{i<k}\log|Q_i-Q_k|\,dx
                  +\frac{C}{B}(\nu+D^{-1})+o_j(1)
\]
for the integral after subtracting \(c_j\) and dividing by
\(B\), with \(\nu\) the error in a single vortex. Indeed, all
mixed integrals are bounded by sums of
\(C(1+\log^+(1/|Q_i-Q_k|))\) for the normal derivatives.
The modulus part of the potential is bounded in integral
by the sum for the individual vortices times \(m\), by the
product rule for deficits. For fixed distinct centers the
vortex disks are eventually disjoint and the sharp calculation of
\eqref{sharpn} applies from above. For the base derivatives
after division by \(t\) use the majorant \(C_\nu |DQ|^2\)
and the pointwise limit at distinct centers. The constants
in the final error use the common position bound and base
area. In particular, the error \(C/D\) comes from the outer
circle and is independent of lower bounds on the separations.

For \(B=1\) use \(Q\) itself. When \(B\to\infty\), project each
entry to a fixed large disk. On a slightly larger annulus,
\cite[Proposition 4.4]{DLS} gives bounded Lipschitz lists, projected
back to the disk, with
\[
 \begin{gathered}
 \operatorname{Lip} Q_\lambda\le C\lambda,\qquad
 \area\{Q_\lambda\ne Q\}=o(\lambda^{-2}),\\
 Q_\lambda\to Q\quad\text{in }L^2,\qquad
 \int|DQ_\lambda|^2\,dx\to\int|DQ|^2\,dx .
 \end{gathered}
\]
Fix one such list \(Q_\lambda\). On a regular triangular mesh
of size \(h\), perturb vertex entries by at most \(h^2\) to make
them distinct. Match optimally and interpolate on edges. On each
triangle with vertices \(v_1,v_2,v_3\) continue the labels around
the boundary. For a cycle \(I\) of the resulting permutation take
the values at the barycenter \(v_*\) to be
\[
 Q_{h,i}(v_*)=\frac1{3|I|}\sum_{j\in I}\sum_{\nu=1}^3 Q_{h,j}(v_\nu)
 \qquad(i\in I).
\]
Extend affinely over each subtriangle \(T\). These unordered lists
agree on the edges. Since each difference is affine and nonzero
at a boundary vertex, we have
\[
 \log|Q_{h,i}-Q_{h,j}|\in L^1(T)\quad(i\ne j),\qquad
 \operatorname{Lip}Q_h\le C_m(1+\operatorname{Lip}Q_\lambda)
\]
by the cycle diameter bound \(C_m h(1+\operatorname{Lip}Q_\lambda)\).
At a differentiability point of \(Q_\lambda\), coincident entries
have the same derivative \cite[Theorem 1.13]{DLS}. Matching keeps
distinct groups separate. The affine approximation has error \(o(h)\)
at the vertices and hence at the cycle means. Consequently
\[
 |DQ_h|^2\longrightarrow |DQ_\lambda|^2\quad\text{a.e.},\qquad
 \int |DQ_h|^2\,dx\longrightarrow\int|DQ_\lambda|^2\,dx .
\]
It suffices to mesh an interior annulus before choosing the radii.

Take a subsequence of these approximations converging in
\(L^2\) on almost every circle. Select the two good radii
also with bounded angular energies of the approximations
along a subsequence by Fatou, independently of the selection
of the subsequence of minimizers. On both circles the approximations
converge uniformly to the original trace, and their logarithms
are integrable for each fixed approximation. By using smaller
mesh and further indices the uniform matching errors may
be made \(\le\ell^3\) for the collar width \(\ell\) below.
We may choose these radii after fixing \(D\), since the
position bounds can be fixed in advance. They lie outside
the support of any variation of the limit under consideration.

Compress the inner annulus by moving its two boundary
circles towards the center by \(O(\ell)\) in the annulus, using an affine
change of radius with derivative \(1+O(\ell)\). This changes
the limiting energies by \(o(1)\) as \(\ell\to0\). Fill the
two remaining collars as in Lemma~\ref{coll}, with the
following details for \(m\) points.
\begin{enumerate}
\item For the new trace \(Q\), average
\[
 \frac1B\left(G+\sum_{i<j}\big|\log|Q_i-Q_j|\big|\right)
\]
over rotations of the angular grid. For \(B\to\infty\) the
logarithmic term divided by \(B\) tends to zero in \(L^1\)
for each fixed approximation. By the product estimate the
scaled base derivative integral is bounded by a constant times
the trace energy. At every selected vertex,
\[
 \max\{N_{\rm inner},N_{\rm outer}\}\le L+C_{\ell,D}B .
\]

\item Let \(A>10^4(m+1)^3\). For each length \(k\) some
\(s=A^j k\), \(0\le j\le\binom m2\), satisfies
\[
 [s,As)\cap\{|p_i-p_l|:i<l\}=\varnothing .
\]
Join points at distance \(<s\). For distinct components \(U,V\),
and disks centered at one point of each component, take
\[
 \diam U\le ms,\qquad \dist(U,V)\ge As,\qquad
 100(m+1)^2s\le r_U\le200(m+1)^2s .
\]
The doubled disks are disjoint. On their outer halves the sum
of angle errors is less than one even for displacements \(\le k/10\).
Use \(k=\ell^2\) on vertical sides and \(k=k_I\) on squares,
with all the boundary speeds of both lists in \eqref{sumk}.
Choosing its constant large in terms of \(m\) ensures inclusion
of the smaller disks. By the trace bounds we have
\(\sum_I k_I^2\le C_m\ell\).
\item Use \eqref{adjust} in each disk and the product of
the angular maps with the component multiplicities outside.
The absolute phase bound follows from the angle errors and
the normalized trace at \(D\), by taking \(D\) large first.
For fixed \(\ell,D\), isotropic convergence gives uniform
exterior estimates in these disks' outer halves and in the
complement, by the uniform convergence of the power sums.
The constants in the inverse distance gradient bound depend
only on the position bound and \(m\) for large \(j\).
Apply \eqref{edgea}, \eqref{edgeb}, \eqref{circle} and
\eqref{fanN} with excess divided by \(B\) and base derivatives
squared weighted by \(1/t\). For fixed \(\ell\), \(B/t=b^2\to0\).
Thus the compression terms satisfy
\[
 \sum_I\frac{k_I^2}{\ell t}\int_{\partial Q_I}(1+N)\,dp
 \le C\sum_I k_I^2+o_j(1)\le C_m\ell+o_j(1).
\]
The metric factors on the collars are uniformly bounded. The
total normalized excess is at most \(C_D\ell(1+|\log\ell|)+o_j(1)\).
\end{enumerate}
This construction uses only bounded position ranges and trace
energies, with integrable logarithms on the selected traces
in the case \(B=1\). We point out that the argument also applies
at multiple points of the limiting list without any regularity
assumption at those points.

In the case \(B\to\infty\), compare first with the limit
itself and its approximations. Inequality \eqref{FmLB} and
the matching upper bound on an exhausting family of good
annuli imply \eqref{Fconv}, by taking any local weak limit
of the measures first. For any other compact variation we
can take enclosing good circles anew, giving minimality.
For \(B=1\) compare directly with any compact change and let
\(j\to\infty,\ \ell\downarrow0,\ \nu\downarrow0\), then
\(D\to\infty\). The energy difference of the limiting lists
is independent of the chosen circles. The lists are unchanged
on increasing \(D\) by isotropic convergence. This proves
both conclusions.

We strengthen \eqref{Fconv} when \(B\to\infty\) and \(P\)
is locally a sum of linear graphs. We show that, uniformly
on compact base sets, the points of small modulus converge on
each fiber to the support of this list, with the correct
degrees near separate groups. For us the distinct linear
maps have invertible differences. The proof below also works
at a repetition of graphs. A normalized first moment alone
could miss a point in a small region, so we include the details.

In the notation of Section~\ref{broad}, on a compact patch
with slightly larger patch available, take
\[
 32b\le r\le r_0<1,\quad E=F(D_r(x_0))\le1,\quad e_r=F(D_r(x_0)\setminus\overline D_{r/4}(x_0)).
\]
We show that for \(\gamma_0=1/100\) there is a uniform
constant such that, for all sufficiently large indices,
\begin{equation}\label{mhole}
                E\le C(e_r+r^{\gamma_0}).
\end{equation}
Suppose to the contrary that the ratio tends to infinity
on a sequence. Thus \(r\to0,\ e_r=o(E)\) and
\(r^{\gamma_0}=o(E)\). Set
\[
       \lambda=b/r,\qquad
       s=\sqrt E\left((e_r+r^{\gamma_0})/E\right)^{1/4}.
\]
In particular
\[
 s^2=o(E),\quad e_r+r^{\gamma_0}=o(s^2),\quad t^{-1}\le b^2\le r^2.
\]
All limits in this
contradiction argument are along this sequence.

Rescale the base by \(x=x_0+rX\) and use the annuli
\({\cal A},{\cal A}'\) of Section~\ref{broad}. Convolve
the moments now at radius \(\lambda s\) in \(X\), using
a nonnegative radial kernel positive on \(D_{1/2}\) before
scaling. For every Lipschitz test with
\(\|\xi\|_\infty\le1,\ \|D\xi\|_\infty\le C/s\) supported
inside \(D_D\), the gradients of the resulting moments have
a common pointwise majorant on \({\cal A}'\) with \(L^2\)
norm at most
\begin{equation}\label{mgrad}
       C\left(e_r/s^2+\sqrt{e_r}/s\right)=o(1).
\end{equation}
Recall that in the proof of \eqref{mg} the differentiated tensor
is bounded by the same positive function of \(X\) for all these
tests, with integral \(C\lambda^2 e_r\). Take absolute
values also in the other two terms, with the bounds there
multiplied by \(C/s\). Convolution with the absolute kernels
gives respectively \(Ce_r/s^2,\ C\sqrt{e_r}/s,\ Ce_r/s^2\).
Approximation permits Lipschitz tests. Hence there is one
circle \(|X|=\sigma\), \(1/2\le\sigma\le3/4\), on which all
these moments have oscillation \(o(1)\), and
\[
      (r^2/B)\int_{S^1} G\,d\theta\le C e_r,\qquad
      t^{-1}\int_{S^1\times D_D}|\partial_\theta w|^2\,dz\,d\theta
                                                  \le C e_r .
\]
This choice uses the common majorant before fixing the test.

For \(X\) on this circle set \(x_X=x_0+rX\).
By \eqref{Fmany}, for each fixed \(A>0\) and
\(C_X=D_{A b s}(x_X)\times D_{Db}\),
\[
 \frac{E_\eps(v,C_X)}{t(bs)^2}\le C_A\frac Lt+C\frac{e_r}{s^2}=O_A(1),
 \qquad
 \frac{\int_{C_X}|D_xv|^2\,dZ}{t(bs)^2}
        \le C\frac{e_r}{s^2}=o(1),\qquad
 \frac{\log(Rbs)}t\to1 .
\]
Fix \(X_0\) on the circle. Over \(D_{2bs}(x_{X_0})\) extract
points \(Z_l=(x_l,bz_l)\in K_v\) with
\(|z_l-z_{l'}|/s\to\infty\) for \(l\ne l'\).
For any finite selection the balls \(B_{bs}(Z_l)\) are eventually
disjoint. By \eqref{clear},
\[
 c\,\#\{Z_l\}\le\sum_l\frac{E_\eps(v,B_{bs}(Z_l))}{t(bs)^2}
 \le C .
\]
Thus a maximal selection covers the normal positions within
\(O(s)\) along a subsequence. At scale \(bs\) about each point,
the vanishing base energy and the stress equation imply
\(\partial_{x_i}\mu=0\). The bound \eqref{allballs} excludes a
harmonic part. By Proposition~\ref{local} and Section~\ref{dscale},
each limit is a sum of at most \(q\) horizontal planes, counted
with multiplicity. Replacing the centers by their distinct
normal positions and using \eqref{clear}, we obtain a finite
set \(Z_*=\{z_l\}\) with
\[
 \min_{l\ne l'}|z_l-z_{l'}|\ge c s,\qquad
 \sup_{\substack{(x,bz)\in K_v\\|x-x_{X_0}|\le2bs}}\dist(z,Z_*)=o(s).
\]
All positions here and below lie in the given normal cylinder.

Fix \(0\le\chi\le1\) in \(C_c^\infty(D_D)\) with \(\chi=1\)
on \(D_{M+1}\). Let \(M_\xi\) denote the mollified moment for
\[
              \xi(z)=\chi(z)\min\{1,\dist(z,Z_*)/s\}.
\]
Fix \(0<\rho<1/4\). Where \(\dist(z,Z_*)<\rho s\), we have
\(\xi\le\rho\). Since the kernel in the original base variables
is bounded by \(C(bs)^{-2}\), the contribution to \(M_\xi(X_0)\)
is at most
\[
              \frac{C\rho}{t(bs)^2}E_\eps(v,C_{X_0})\le C\rho .
\]
On the remaining support, \(|x-x_{X_0}|\le bs\) and
\(\dist(z,Z_*)\ge\rho s\). A point \((x',bz')\in K_v\) within
\(\rho bs/2\) of \((x,bz)\) would lie in the same cylinder
since \(\spt\chi\Subset D_D\) and \(s\to0\). It would satisfy
\[
 |x'-x_{X_0}|\le2bs,\qquad
 \dist(z',Z_*)\ge\rho s/2,
\]
contrary to the \(o(s)\) bound above for large indices.
As \(\rho bs/\eps\to\infty\), \eqref{away} gives
\(e_\eps(v)(x,bz)\le C/(\rho bs)^2\).
Integrating over the normal disk of area \(\pi D^2b^2\) and using
that the kernel has integral one, we obtain
\[
 0\le M_\xi(X_0)\le C\rho+\frac{C_D}{t\rho^2s^2},
 \qquad \frac1{ts^2}\le\frac{r^2}{s^2}=o(1).
\]
Letting the index tend to infinity and then \(\rho\downarrow0\),
we obtain \(M_\xi(X_0)=o(1)\).
Since \(\|D\xi\|_\infty\le C/s\), the oscillation estimate
following \eqref{mgrad} gives
\[
                    \sup_{|X|=\sigma} M_\xi(X)=o(1).
\]
If \((x,bz)\in K_v\), \(|x-x_X|\le bs/4\) and
\(\dist(z,Z_*)\ge c s\), then for small \(c'>0\), kernel positivity
and \eqref{clear} imply
\[
 M_\xi(X)\ge c''\frac{E_\eps(v,B_{c'bs}(x,bz))}{t(bs)^2}
 \ge c'''>0 .
\]
Hence \(\dist(z,Z_*)=o(s)\) throughout this neighborhood of the circle.

For the filling take disjoint normal
disks centered at \(z_l\) with radii in \([c s,2c s]\)
for a sufficiently small fixed \(c>0\), with disjoint
doublings. On the exterior and on their outer halves the
normal phase gradient is \(O(1/s)\) and the modulus error
and normal modulus gradient are \(O(a^2/s^2)\) and \(O(a/s^2)\)
by \eqref{away}. Make the external trace \(\e^{im\arg z}\)
as before on this base disk. The change and its inverse
contribute at most \(C_D r^2/B\) in normal excess on maps with
bounded outer energy per point. More generally on the
constructed maps an upper bound \(C_D r^2s^{-4}/B\) suffices.
For the base energy one may multiply by a fixed constant
and add \(C_D r^2/B\), by the product rule and the bound
\(b|D_x\beta_j|\le C_D\) for the removed phase. On the
selected circle this also gives an upper bound
\(C(e_r+r^2/B)\) for the normalized angular energy.

Write \(Z\) for the normalized trace. For the product phase at the disk centers use the corresponding
circle degrees and adjust near \(D\). By the gradient bound,
\[
 |d_i|\le C s\sup_{\partial D_i}|D_z\arg Z|\le C .
\]
All meridian degrees of the quotient vanish. Its lift \(\chi\)
with \(\chi(D)=0\) satisfies, on the exterior and outer halves,
\[
 |D_z\chi|\le C_D/s,\qquad
 |\chi(z)|\le\int_{\gamma_z}|D_z\chi|\,dl\le C_D/s ,
\]
using paths \(\gamma_z\) of bounded length from \(D\) avoiding
the inner halves.

Apply the disk filling used for \eqref{hole}, choosing
the radii by \eqref{circle}. We get
\begin{equation}\label{mfill}
 F(D_{\sigma r}(x_0))\le C\left(e_r+s^2+
                 (r^2/B+1/t)s^{-6}\right).
\end{equation}
The constants may depend on \(c\). For relative radius \(p\)
use \eqref{adjust} in the compressed disks. Outside, multiply
the phase and modulus differences by \(p\). For the resulting
map \(Y(p,\theta,z)\) we have
\[
 \begin{aligned}
 N(Y)&\le N(Z)+Cs^{-4}(1+|\log p|),\\
 \int_{D_D}|\partial_pY|^2\,dz&\le Cs^2N(Z)+C_D s^{-4}.
 \end{aligned}
\]
Indeed, compression leaves the coefficient of the original gradient
integral equal to one. Its derivative in \(p\) contributes the
squared disk radius. On the outer halves the correction gradient is
\(O(s^{-2})\), the circle phase has bounded angular derivative,
and the modulus terms before compression are \(O(a^2s^{-4})\)
per unit area. Since \(|\partial_\theta\chi|\le C|\partial_\theta Z|\)
where the lift is used, the angular estimate of \eqref{hole} and
the radial estimate above imply
\[
 \begin{aligned}
 \frac1t\int_0^1\int_{S^1}\int_{D_D}
    |\partial_\theta Y|^2\,dz\,d\theta\,\frac{dp}{p}
 &\le C(e_r+r^2/B),\\
 \frac1t\int_0^1\int_{S^1}\int_{D_D}
    |\partial_p Y|^2\,dz\,d\theta\,p\,dp
 &\le Cs^2(1+\lambda^2 e_r)+C_Ds^{-4}/t ,
 \end{aligned}
\]
where \(\int_{S^1}N(Z)/t\,d\theta\le C+C\lambda^2 e_r\).
The added normal energy is bounded by
\[
 C_D\frac{(r\sigma)^2}B s^{-4}\int_0^1(1+|\log p|)p\,dp .
\]
The phase gradient on the outer annulus is at most \(C_D/s\).
Undoing the change there and subtracting the same constant on
both sides of the minimizing inequality proves \eqref{mfill}.

Since \(t^{-1}\le r^2\), we have
\[
 B\ge1,\quad s^2,E\ge r^{\gamma_0}
 \quad\Longrightarrow\quad
 (r^2/B+1/t)s^{-6}\le2r^{2-3\gamma_0}=o(E).
\]
The right side of \eqref{mfill} is \(o(E)\), whereas the
left side is at least \(E-e_r\). This proves \eqref{mhole}.

For dyadic radii \(r_k=2^{-k}r_0\) the estimate gives
\(E_{k+2}\le\theta E_k+C r_k^{\gamma_0}\) with
\(\theta<1\) and \(E_k=F(D_{r_k}(x_0))\). Thus
\[
       \sum_{r_k\ge32b}\sqrt{E_k}
                 \le C(\sqrt{E_0}+r_0^{\gamma_0/2})
\]
when \(E_0\le1\), by geometric summation. Apply \eqref{mg}
and \eqref{dm} to the first \(m\) power sums with the
original mollification radius \(b\). For \(x_0\to x_*\)
the initial energy is \(O(r_0^2)+o(1)\) by \eqref{Fconv}
and the linear graphs. The initial averages approach the
power sums at \(x_*\) up to \(O(r_0)+o(1)\). At the last
radius between \(32b\) and \(64b\), isotropic convergence
shows that the averages equal the power sums of the centers
at \(x_0\) up to \(o(1)\), as in \eqref{slow}. Let \(r_0\)
tend to zero. This proves the asserted uniform convergence,
including multiplicities and the fiber degrees by the
isotropic limits.

Fix \(0<\alpha<1/(2q)\). Suppose the slab bounds above
can be chosen so that
\begin{equation}\label{mgrow}
 |P(x)|\le C\max(|x|^{1-\alpha},|x|^{1+\alpha}).
\end{equation}
For \(B\to\infty\) the limiting list is a sum of linear maps
and any two of these are identical or have invertible
difference. Indeed, the limit is minimizing off zero. Its
energy is finite near zero by the Caccioppoli inequality
obtained by varying \(P\) to \((1+s\chi^2)P\).
In detail \(\int\chi^2|DP|^2\,dx\le4\int|D\chi|^2|P|^2\,dx\)
by the scalar variation and the inequality of Cauchy and Schwarz. A cutoff at
radius \(\eta\) contributes \(O(\eta^{2-2\alpha})\) there.
Extend it by zero at the origin. The extended map is minimizing
there as well. A competitor can be truncated by projection
to a large disk, and joined through the zero list to the
original map in shrinking annuli using the two scalar cutoffs
at the end of the proof of Proposition~\ref{nocon}. Their
contribution tends to zero by boundedness and the finite Dirichlet
integrals.

The extended list satisfies \eqref{wexp} by \eqref{mgrow},
with \(\alpha<1/(2q)<1/m\). The conclusion following
\eqref{freq} therefore applies. For \(b=\delta,\ m=1\), the
interaction sum is empty and the same argument applies.

\subsection{Separation of the planes and smoothing of the cone}\label{scales}

The number of available planes is bounded by \(q\), but the
ratios of their mutual angles may tend to zero. We first work
without differentiating the approximating planes. All projections
and angles in this subsection are for unoriented planes. We write
\(\|\Pi_A-\Pi_C\|\) for the operator norm of the difference
of projections. Recall that this norm equals the sine of the
larger principal angle. The sine of the smaller angle is
\(\min_{Z\in A,\ |Z|=1}\dist(Z,C)\).

In a fixed frame, with \(R=\e^t\), set
\[
 h_k(t)=\min_{A_1,\ldots,A_k}
       \max_{Z\in K_{u_R},\ \e^{-3}\le |Z|\le\e^3}
            \frac{\dist(Z,\bigcup_i A_i)}{|Z|},
 \qquad
 B_k(t)=\sup_{s\ge t_0}
          \max(h_k(s),s^{-1/2})\,\e^{-\alpha|s-t|}.
\]
The planes are linear, repetitions are allowed, and an empty
maximum is zero. These heights are upper semicontinuous by
compactness on the closed annulus as in Section~\ref{broad}. The envelopes
are continuous with \(B_k(t+\sigma)\le\e^{\alpha|\sigma|}B_k(t)\)
when both times are in range. The supremum is attained.
Set \(B_0=1\), with \(t_0>1\) fixed.

Here is the precise assertion at the scales above \(\delta\).
It includes both the geometry and the control of the scales
at nearby times.

\begin{lemma}\label{stages}
For \(1\le k\le q\), along any sequence
\(B_k(t)/\delta\to\infty\) one has
\begin{equation}\label{flatk}
           h_k(t+\sigma)/B_k(t)\longrightarrow1
                 \qquad\text{uniformly for bounded }\sigma .
\end{equation}
Along a subsequence there are \(l>k\) planes \(A_i(t)\) with
positive integer weights of sum \(q\), with the following
properties on every compact annulus about zero.
\begin{enumerate}
\item The set of small modulus lies within \(o(B_k(t))\) of their
union. Each plane is approached on every normal fiber over
compact base annuli with the same error.
\item The least pairwise projection distance is comparable to
\(B_k(t)\). For each pair the smaller angle has sine at least
a positive constant times the projection distance.
\item In the coordinates of each plane the absolute degree on
normal circles of small fixed radius times \(B_k(t)\) on
a compact base annulus equals its weight. The radius factor
is chosen sufficiently small for that annulus.
\end{enumerate}
In particular \(B_q(t)=O(\delta)\).
\end{lemma}

\begin{proof}
Pass to subsequences in what follows. For the initial scale
\(B_0=1\), by Propositions~\ref{entire} and~\ref{planes},
\eqref{clear} and \eqref{limj} we obtain the three geometric
properties with \(l\ge1\), omitting the least distance
condition for a single plane. Here the phase statement follows
by the proof of \eqref{phase0} for each weighted sum, since
the sum of the angular forms has the indicated curl, is
coclosed, and has the required integral bound. By the degrees on normal
circles we obtain convergence on all the indicated fibers. A fixed bounded
change of time simply dilates the same configuration.

We use two elementary observations about the fit. If there
are \(l\) planes with the three geometric properties at scale
\(d\) and \(k<l\), then \(h_k\ge c d\). Indeed, over a thick
base annulus on each plane every base point has a nearby low
modulus point. A plane with projection distance \(a>0\)
covers within distance \(h\) of it only a strip of relative
area at most \(C h/a\) there, by the largest singular
direction. Thus some fitting plane is within
\(C_q(h_k+o(d))\) of each plane. When \(h_k=o(d)\) this
would require \(l\) distinct planes. The same argument for
\(k=l\) matches all fits of error \(o(d)\) to the given
planes up to \(o(d)\). These statements apply to any fixed
smaller thick annulus.

Second, if \(h_k(t)\) is comparable to \(d\) in this
description, then \(h_k(t+\sigma)=h_k(t)+o(d)\) uniformly
for bounded \(\sigma\). To see this, replace the set of small modulus
by the union of planes in the minimax defining \(h_k\). Observe
that the resulting value is independent of the annulus. The
replacement contributes \(o(d)\) uniformly in the trial planes by
the two inclusions, testing the lower bound just on the unit
circle of each plane in its base. This argument only requires
the first geometric property. If \(k=l\) it gives \(h_k=o(d)\).

Prove the lemma by induction, first at contact times
\(h_k(t)=B_k(t)\gg\delta\), where \(\gg\) here means a
ratio tending to infinity. The preceding stage applies since
\(B_{k-1}\ge B_k\). Write \(d=B_{k-1}(t)\) and
\(b=B_k(t)\). If \(b/d\) stays bounded below, the preceding
description must have \(l>k\) by the second observation.
It already gives the geometry at scale \(b\) and
\eqref{flatk}. Otherwise \(b/d\to0\), and the preceding
description has exactly \(k\) planes by the first observation
and the induction hypothesis \(l>k-1\).

Denote the matched optimal planes at \(t+j\) by \(P_i(j)\).
For each fixed integer \(j\), contact and separation imply
\[
 h_k(t+j)\le b\e^{\alpha|j|}=o(d),\qquad
 \|\proj_{P_i(j)}-\proj_{P_i(0)}\|=o(d).
\]
On the overlap of consecutive annuli, points of this group are
at distance at least \(cd\) from the other groups after scaling.
Choose points \(z_1,z_2\) of small modulus near two orthogonal
unit directions of the preceding plane. In units of the common
radius we have
\[
 |z_1\wedge z_2|\ge c,\qquad
 \max_{\nu=1,2}\sum_{l=j}^{j+1}\dist(z_\nu,P_i(l))
 \le Cb\e^{\alpha(|j|+1)} .
\]
Their projections form bases with uniformly bounded inverses. Hence
\[
 \begin{aligned}
 \|\proj_{P_i(j+1)}-\proj_{P_i(j)}\|&\le Cb\e^{\alpha(|j|+1)},\\
 \|\proj_{P_i(j)}-\proj_{P_i(0)}\|&\le C_\alpha b\e^{\alpha|j|}.
 \end{aligned}
\]
The constants are independent of fixed \(j\) for \(t\) sufficiently
large depending on \(j\). In the frame at \(t\) this gives
\begin{equation}\label{mslab}
       |y|\le C b\, |x|\max(|x|^{-\alpha},|x|^\alpha)
\end{equation}
for its group on every fixed compact base annulus, eventually.
Other groups are at normal distances divided by \(b\)
tending to infinity. The same arguments with fixed bounded
real shifts use the enlarged overlapping annuli.

For small fixed \(c\) the circle of radius \(cd\) in the old
normal plane moves by \(o(d)\) under the change of frame. By
\eqref{mslab} and separation it avoids \(K_v\) during the rotation
and contraction to radius \(Db\). Thus, uniformly on compact annuli,
\[
 |\deg_{\rm old}(cd)|=|\deg_{\rm new}(cd)|=|\deg_{\rm new}(Db)|=m .
\]

Since \(tb^2\to\infty\) and \eqref{mslab} implies \eqref{mgrow},
Section~\ref{groups} gives, for each group of weight \(m\),
\[
 P(x)=\{C_1x,\ldots,C_mx\},\qquad
 A_i=\{(x,b C_i x)\},\qquad
 C_i\ne C_j\ \Longrightarrow\ \det(C_i-C_j)\ne0 .
\]
Combine equal maps and count their multiplicities. Uniform convergence
on compact annuli gives the first inclusion. For small fixed \(c>0\),
rotating the circle of radius \(cb\) about the graph to the true
normal plane moves it by \(O(cb^2)\) and preserves its degree.
Letting \(c\downarrow0\) gives the fiber error \(o(b)\).
For distinct maps in one group,
\[
 c_1 b\le\min_{Z\in A_i,\ |Z|=1}\dist(Z,A_j)
 \le\|\proj_{A_i}-\proj_{A_j}\|\le C_1 b .
\]
For different groups the distances change by \(O(b)=o(d)\).
If every group remained single, the new \(k\) planes would give
\(b=h_k(t)=o(b)\). Thus at least one group splits, the least
distance is comparable to \(b\), and the second observation proves
\eqref{flatk} at contact.

For a general sequence choose \(s\) attaining \(B_k(t)\).
Since
\[
 s^{-1/2}\e^{-\alpha|s-t|}
 \le\begin{cases}
 t_0^{-1/2}\e^{-\alpha t/2}&s\le t/2,\\
 (2/t)^{1/2}&s>t/2 ,
 \end{cases}
 \qquad \sqrt t\,B_k(t)\to\infty ,
\]
we have
\[
 s\to\infty,\qquad B_k(t)=h_k(s)\e^{-\alpha|s-t|},\qquad
 h_k(s)=B_k(s)\gg s^{-1/2}.
\]
If \(|t-s|\ge c>0\) along a subsequence, take
\(s'=s+c\,\operatorname{sign}(t-s)\). By the choice of \(s\),
\[
 h_k(s')\le h_k(s)\e^{-\alpha c},
 \qquad h_k(s')/h_k(s)\to1
\]
by \eqref{flatk}, a contradiction. Thus \(|t-s|\to0\).
Transfer the geometry by dilation and use the uniform statement
at \(s\). This completes the induction. The conclusion for
\(k=q\) follows because \(l>q\) is impossible.
\end{proof}

We describe two consequences for all sequences \(t\to\infty\).
Extract so that each \(B_k/\delta\) has a limit in
\([1,\infty]\), and choose the first \(k\) with finite limit.
The preceding scale \(d=B_{k-1}\) gives exactly \(k\) planes
by the strip argument, with pairwise distances much larger
than \(\delta\) if \(k>1\). Matching optimal families of \(k\) planes
and summing over overlaps as above gives \eqref{mslab}
with \(b=\delta\) and a possibly larger fixed constant,
since \(h_k(t+j)\le B_k(t)\e^{\alpha|j|}\). The degrees
sum in absolute value to \(q\). Thus the compactness at
\(b=\delta\) in Section~\ref{groups} applies to every group.

First, on every sequence of times we have the potential
estimate
\begin{equation}\label{mpot}
       \liminf_{t\to\infty}2\int_{B_1}V_{1/R}(u_R)\,dZ\ge q\pi^2 .
\end{equation}
Recall that the limiting lists at scale \(\delta\) are simple
almost everywhere. At each such base point of convergence
take zeros near the separate limiting positions on its fiber.
At a ball of radius \(cR\delta\) about each zero, with
\(c>0\) fixed sufficiently small at that base point, the
normalized energy tends to one by isotropic convergence.
The choice of the first radius and 2d vortex argument of
\eqref{pot2} therefore gives at least \(\pi/2\) per position
in the lower limit of the potential integral on that fiber.
Integrate by Fatou on \(\eta<|x|<1-\eta\) in each frame,
where the fixed \(D\delta\) cylinders are disjoint and
inside \(B_1\) for large indices. Let \(\eta\downarrow0\).
The argument applies to any subsequence along a subsequence.

Second, there are arbitrarily large times with
\(B_{q-1}/\delta\) arbitrarily large. To prove this, use
\(\Theta(t)=\e^{-2t}E(u,B_{\e^t})=q\pi^2t+o(t)\).
Its derivative is the sum of the potential term in
\eqref{mpot} and the nonnegative radial term in Section~\ref{dscale}.
The latter therefore has vanishing mean on \([T,2T]\)
as \(T\to\infty\). As in \eqref{rsmall}, choose times
with vanishing integrated radial energy on every fixed
annulus. On any such sequence the limiting lists of all
the \(\delta\) groups are homogeneous of degree one. Indeed, by
\eqref{trans} and the subsequent test we have
\(x_i V_i(x,p)=p\) almost everywhere, and the first \(m\)
power sums are homogeneous of degrees \(1,\ldots,m\) by
integration on rays. This implies the assertion by Newton's
identities. By Proposition~\ref{nocon} and the punctured
base variation each group has weight one. Thus \(k=q\)
and \(B_{q-1}/\delta\to\infty\) along the selected times.

Write \(D_*(t)=B_{q-1}(t)\), \(W(t)=\sqrt t\,D_*(t)\).
Whenever \(W\to\infty\), Lemma~\ref{stages} gives \(q\)
simple planes at scale \(D_*\). At the next scale \(b=\delta\)
the single graphs in the \(q\) matched optimal frames
are linear by Section~\ref{groups}. Tilt each plane by
\(\delta\) times its linear map. Since \(t\delta^2=1\), for large fixed
\(M\) we obtain from the graph limit on compact patches
\[
 \sup_{K_v\cap\{|y|<cD_*\}}|y|\le M\delta,\qquad
 \int_{|y|\le M\delta}|y|^2 e\,dZ=o(1),\qquad
 |y|^2e\le C\quad\text{for } M\delta<|y|<cD_* .
\]
The last estimate uses \eqref{away} and separation. Apply
\eqref{locmean} to \(f=|y|^2\chi(y/D_*)\), supported in the
tube and equal to \(|y|^2\) in its inner half. On the support of
the cutoff derivatives \(e\le C/D_*^2\). If a point of \(K_v\)
has height \(a'\ge c'\delta\), center the balls there and set
\(s=a'/2\). By \eqref{clear}, for fixed small \(\rho\),
\[
 0<c_0\le s^{-2}\int_{B_s}fe\,dZ
 \le\rho^{-2}\int_{B_\rho}fe\,dZ+C\rho^2
 \le\rho^{-2}o(1)+C'\rho^2 .
\]
Letting \(t\to\infty\) and then \(\rho\downarrow0\) gives a
contradiction. The converse approximation follows from the normal degree.
Thus the error is \(o(\delta)\) in both directions. The subsequence
argument applies whenever \(W\to\infty\), with minimum projection
distance between \(cD_*\) and \(CD_*\) and uniformly bounded
ratios of the two angle sines.

We show first that the simple planes stay uniformly separated
at all large times. We then estimate how close they are to
being complex lines for a common orthogonal complex structure.
We use only subsequential convergence to limiting cones.

For \(W(t)\) large use the \(q\) tilted planes above
and the construction \eqref{pmove} with
\[
 d_{ij}^2=1-\tfrac12\tr(P_iP_j),\qquad
 d=\left(\sum_{i<j}d_{ij}^{-2}\right)^{-1/2}
\]
in place of the plane aperture \(d(P_1,P_2)\).
Here \(P_i\) denotes the fitted plane or its orthogonal
projection. By the separation estimate above, for
all sufficiently large \(W(t)\) there are constants \(c,C>0\)
depending only on the fixed minimizer and \(q\) such that
\[
                         cD_*(t)\le d(t)\le CD_*(t).
\]
Indeed, \(d\) lies between the smallest \(d_{ij}\) divided by
\(\sqrt{\binom q2}\) and that smallest distance.
The absolute values of the plane derivatives of the aperture
are bounded by a constant depending on \(q\), as is seen by
differentiating the sum. Use moment matrices \(M_i\) as in
Section~\ref{broad}, with \(\chi_0\) supported sufficiently
close to zero. The cutoffs are disjoint on this range.
In fixed coordinates let \(v(Z)=u(\e^t Z)\) and
\(\dot v=Dv Z\). Along \(W\to\infty\),
\begin{align}
 &M_i/t=\pi^2P_i+o(1),\qquad
       \|P_i'\|\le C/(td),                                  \label{mfit}\\
 &\int_{\mathrm{tube}}\big(|y|^2e+|D_xv|^2+V+|\dot v|^2\big)\,dZ
          \le C,                                             \label{mbnd}\\
 &\sup_{\mathrm{tube}\cap K_v}|y|=o(\delta).                 \label{mpos}
\end{align}
The tubes here contain the cutoff supports on a compact
annulus in adapted coordinates.

In the tilted frames, fix \(M\) large. On each tube the graph
limit and \eqref{away} imply
\[
 \begin{aligned}
 \int_{|y|\le M\delta}e\,dZ&=O(t),&
 \int_{|y|\le M\delta}|y|^2e\,dZ&=o(1),\\
 \int_{|y|> M\delta}e\,dZ&=O(1+\log t),&
 \int_{|y|> M\delta}(|y|+|y|^2)e\,dZ&=O(1).
 \end{aligned}
\]
By the second moment bound and \eqref{caccb} we obtain \eqref{mbnd}.
For cutoffs centered within \(\eta d\) of the tilted planes
\(P_i^0\), the same bounds in the original frames imply
\[
 M_i/t=\pi^2 P_i^0+o(1),\qquad
 \|(I-P_i^0)M_iP_i^0\|\le O(\sqrt t)o(1)+O(1)=o(\sqrt t).
\]
On the transition regions,
\[
 e\le C/d^2,\quad |\spt D_P\chi|=O(d^2),\quad |D_P\chi|\le C/d,
 \qquad \|D_P M_i\|\le C/d .
\]
By Section~\ref{broad} the map to the spectral projections has
Lipschitz constant \(C/(td)=o(1)\) and moves \(P_i^0\) by
\(o(\sqrt t)/t=o(\delta)\). Thus \eqref{mbnd} and \eqref{mpos}
hold for the fixed point.

For local smoothness one may center the contraction balls
at any optimal choice of \(q\) planes for \(h_q\), using a fixed small
multiple of \(D_*\) for their radii. These tuples all agree
up to \(o(\delta)\) by the strip argument and the mutual
approximation just proved. For nearby times their
centers stay within the uniqueness neighborhood after
relabeling. Indeed, the same strip argument on the overlap
uses both fits, of error \(o(\delta)\) uniformly as \(W\to
\infty\), and \(D_*\) is continuous. The implicit function
theorem applies in fixed Euclidean coordinates. This proves
local smoothness up to permutation on \(W>K\) for some
fixed large \(K\). The calculation of \eqref{wtorque}
gives for fixed cutoffs in their instantaneous frames
\[
 (M_i^\circ)_{yx}:H
          =-\int\psi S(D\chi_i,K_H Z)\,dZ+O(1)
\]
with the error uniform for \(|H|\le1\). The main term is
\(O(1/d)\). The mixed part of the extra cutoff derivative
is at most \(C\sum\|P_j'\|\) by the normal factor \(O(d)\).
Use \eqref{spec} and the separation of eigenvalues to absorb it. This
proves \eqref{mfit}.

Consider a sequence with \(W\to\infty,\ d\to0\). After
taking a subsequence, divide the planes into classes by boundedness
of \(d_{ij}/d\). In a frame of any one plane of a class,
write all its members as graphs \(y=d A_i(t)x\), with
\(A_i(t)\to A_i\). For distinct members \(A_i-A_j\) is
invertible by the two angle bounds in Lemma~\ref{stages}.
All degrees in this class have the same sign when the
frames are chosen close to one another. To see this,
rescale isotropically at \(d\) over any nonzero base point.
The points of small modulus are within \(o(d)\) of the simple
planes. At this scale the other classes leave every compact
set. Thus the limiting support consists of the horizontal
planes at the indicated positions, with unit weights by
the small meridian degrees. The signs must agree by the
parallel disk variation in Section~\ref{groups}.

Write \(Z_i=(P_i')_{yx}\) in each plane's own frame,
choosing the frames to converge together in a class. Then
\begin{equation}\label{mforce}
 td\,Z_i\longrightarrow
       \sum_{j\ne i\ \mathrm{in\ the\ class}} C(A_j-A_i),
 \qquad
 C(A):H=\frac1\pi\int_{S^1}\frac{A x\cdot H x}{|A x|^2}\,d\theta .
\end{equation}
In fact, in \eqref{wflux} replace \(b\) by \(d\). The
background field on the first small circle is the sum of
the fields of the other positions in the class. The constant
term of the boundary integral is linear in this background field, and
the contribution of the classes escaping to infinity tends to
zero by phase convergence in the isotropic limit. The uniform
bound for all centers eliminates the
harmonic term even at the new scales. The weight integral
\(\int\psi(r)r\,dr=-1/2\) gives \eqref{mforce} after
division by the normalized spectral separation \(\pi^2\). The \(O(1)\) errors
disappear upon multiplication by \(d\). In particular
\[
 C(-A)=-C(A),\qquad C(A):A=2,\qquad
                  |C(A)|\le C_q'/|A|
\]
for these limits, by the uniform angle estimate. The
constant \(C_q'\) can depend on the minimizer.

For each subset \(I\) with \(m=|I|\ge2\) put
\[
 S_I=\sum_{i<j,\ i,j\in I} d_{ij}^2,\qquad
 {\cal R}=\min_{|I|\ge2}\lambda_{|I|} S_I,
\]
where \(\lambda_2=1\) and the positive weights decrease
sufficiently rapidly. More precisely, fix a large \(L_0\).
Choose \(\lambda_{m+1}\) so small that
\(\lambda_{m+1}(1+m(1+L_0)^2)<\lambda_m\).
Then a minimizing subset has
\[
       d_{ik}>L_0\sqrt{S_I}\quad(i\in I,\ k\notin I).
\]
Otherwise adjoining \(k\) improves the value, by the triangle
inequality \(d_{ij}=|P_i-P_j|_{\rm F}/2\).
Since the weights decrease, taking a closest pair for the upper
bound and one pair in a minimizing set for the lower bound, we get
\[
        \lambda_qd^2\le {\cal R}\le\binom q2 d^2 .
\]
The constants are fixed once the weights have been chosen.
Along the sequence under consideration we can pass to a
subsequence on which the minimizing set is fixed. It is contained
in a single class.

At such a time differentiation of \(d_{ij}^2\) gives
\[
 \lim t S_I'=
 m\sum_{i\in I}(A_i-\bar A_I):
      \sum_{j\ne i\ \mathrm{in\ the\ class}}C(A_j-A_i),
 \qquad \bar A_I=m^{-1}\sum_{i\in I}A_i .
\]
In the frame of \(i\), observe that the mixed part of \(P_j\)
is \(d(A_j-A_i)+o(d)\) and that the derivative of \(P_i\)
has only mixed entries. Summing the resulting pair differences
gives the formula. The internal contribution is exactly
\(-2m\binom m2\). The absolute external contribution is at
most \(C(q,u)/L_0\). To see this divide the isolation
inequality by \(d\), using
\[
 d_{ij}/d\to |A_i-A_j|_{\rm F}/\sqrt2,\qquad |A_i-\bar A_I|\le\max_{i,j\in I}|A_i-A_j|.
\]
Choose \(L_0\) large before fixing the weights. The same
negative bound holds at every active subset, even in a tie.

Consequently for sufficiently large \(K\) and sufficiently
small fixed \(d_0>0\) we have on
\(W>K,\ D_*<d_0\)
\begin{equation}\label{window}
          t{\cal R}'\le-c,\qquad (t{\cal R})'\le-c/2
                       \quad\text{almost everywhere}.
\end{equation}
The first inequality follows by the sequential criterion just
proved and the positivity of the finitely many weights.
The second follows by decreasing \(d_0\). A minimum of
finitely many smooth functions is locally Lipschitz, so
both inequalities integrate on each component. On \(W>K\)
write \(a D_*^2\le{\cal R}\le A D_*^2\) with fixed
\(0<a<A\).

We show that
\begin{equation}\label{sepd}
                    \liminf_{t\to\infty}D_*(t)>0 .
\end{equation}
If at a sufficiently large time \(D_*<d_0\sqrt{a/(2A)}\)
and \(W>K\), the first inequality in \eqref{window} prevents
exit through \(D_*=d_0\), and its integral implies exit at
\(W=K\) in finite time. If \(W\le K\) already, start there.
After such a time every subsequent excursion above \(K\)
starts with \(D_*=K/\sqrt t\) small. The second inequality
gives \(W^2\le (A/a)K^2\) throughout the excursion and
prevents exit through \(D_*=d_0\) when the initial time
is large. This contradicts the unbounded sequence of \(W\)
obtained from \eqref{mpot}. This proves \eqref{sepd}.
In particular there are \(q\) simple planes uniformly
transverse at all sufficiently large times.

In view of \eqref{mfit}, the planes now have speed \(O(1/t)\).
We use their orientations from the limiting meridian degrees,
choosing continuous frames locally. All subsequential limits
have a common orthogonal complex structure by
Proposition~\ref{planes}. Orient the ambient space so that
these structures are positive. This choice is consistent
for all large times. Indeed, the sign of the determinant of
two concatenated oriented frames is nonzero, constant by
continuity and the same for all pairs by subsequential
compactness. Reversing all plane orientations if necessary
preserves this choice.

Let \(\xi_i\) be the oriented unit area bivector of \(P_i\)
and \(u_i=(\xi_i+*\xi_i)/\sqrt2\) its normalized projection onto the
eigenspace of the Hodge star for the eigenvalue \(+1\). This space has
dimension three. Then \(\max |u_i-u_j|=o(1)\), since
complex lines with their complex orientations have a common
projection onto that eigenspace. We prove the sharper estimate
\begin{equation}\label{aligned}
                   \max |u_i-u_j|=o(t^{-1/2}).
\end{equation}

By \eqref{mpos} and \(\|P_i'\|\le C/t\),
\[
 \sup_{\substack{Z\in K_v\\1/(8t)<|Z|<8t}}
 \frac{\dist(Z,\bigcup_i P_i(t))}{|Z|}
 \le o(\delta)+O((\log t)/t)=o(\delta).
\]
Apply \eqref{project} in the disjoint tubes at each radius.
As in \eqref{rate}, for some \(t^{-3/4}\le b_t^*=o(\delta)\)
we have on fixed annuli
\[
 s=\dist(Z,\textstyle\bigcup_i P_i(t))\ge b_t^*
 \quad\Longrightarrow\quad
 \left|j(v)-\sum_{i=1}^q d\arg_{P_i(t)}\right|
 \le C b_t^*/s^2 .
\]
In the tube about \(P_i\) the other phases are smooth and
\(\partial_t\chi_i=O(1/t)\). In the calculation preceding
\eqref{sharp} the self term integrates to zero, the bounded
quadratic terms tend to zero, and the linear term is the sum
of \eqref{flux} over \(j\ne i\). The error before division by
the eigenvalue difference is \(o(\delta)\).

We also need the two diagonal parts of \(M_i/t\) to be
\(\pi^2 I,0\) up to \(o(\delta)\). In a tube of radius
\(C\delta\), the integral over the base of
\(\big|N-\pi\log(\delta/\eps)\big|+T\) is bounded by
\eqref{Fmany} with \(m=1\), using \eqref{mpos}. Here take
a fixed sufficiently large normal radius in the enlarged
variables. On the complement in the tube \(e\le C/s^2\),
contributing \(O(\log t)\). Replacing the smooth weight and matrix
in the inner part by their values at \(y=0\) contributes \(o(\sqrt t)\)
by the vanishing inner absolute first moment, proved in
the construction of the fitted planes. This gives the
required precision. With \(\tau=\log t\), by \eqref{spec} we obtain
the sum of the pair velocities
\(\mathcal F/\pi^2\) up to \(o(\e^{-\tau/2})\).

Let us compute the projection of the velocities onto this eigenspace.
For each pair choose
oriented frames \(E,F\) making \(D=E^TF=\operatorname{diag}
(c_1,c_2)\), allowing signed entries. Write
\[
 c_i=\cos\theta_i,\ s_i=\sin\theta_i>0,\ 0<\theta_i<\pi.
\]
In the frame \((E,G)\) of \eqref{flux} the second plane
has columns \(c_i E_i+s_i G_i\). The angular integral in
that formula gives
\[
          \mathcal F(D)/\pi^2
        =\frac{2}{s_1+s_2}\operatorname{diag}(c_2,c_1).
\]
In fact the average of \(x_i^2/(s_1^2 x_1^2+s_2^2 x_2^2)\)
on the unit circle is \(1/(s_i(s_1+s_2))\), by integration
with the tangent substitution, and the mixed average is
zero. Write
\[
 N_0=(G_1\wedge E_2-E_1\wedge G_2)/\sqrt2,\qquad
                    \theta=\theta_1-\theta_2 .
\]
The normalized projection of the second plane is
\(u_j=\cos\theta\,u_i+\sin\theta\,N_0\). The pair contribution
to the derivative of \(u_i\) is the difference of the diagonal
velocities times \(N_0\), namely \(2\tan(\theta/2)N_0\).
We have proved
\[
 \frac{d u_i}{d\tau}=
   \sum_{j\ne i}\frac{2(u_j-(u_i\cdot u_j)u_i)}{1+u_i\cdot u_j}
                       +o(\e^{-\tau/2}).
\]
For \(v_i=u_i-q^{-1}\sum_j u_j\), the right side for
\(v_i'\) is \(-q v_i+O(\max |v_j|^2)+o(\e^{-\tau/2})\).
Since \(\max |v_i|\to0\), the Euclidean norm of the list
satisfies an upper differential inequality with coefficient
\(-q+o(1)\) and inhomogeneous term \(o(\e^{-\tau/2})\). Integration
gives \eqref{aligned} because \(q>1/2\).

Replace the \(u_i\) by their normalized mean, keeping the
unit components in the eigenspace for \(-1\) unchanged. This defines
oriented planes at distance \(o(\delta)\) from the fitted
ones, since a bivector whose two components have equal
length is simple in dimension four. They are complex lines
for a common orthogonal complex structure. Indeed, the common
unit form in the eigenspace for \(+1\), multiplied by \(\sqrt2\), is a K\"ahler
form and pairs to one with each of their unit bivectors,
as seen in an oriented orthonormal frame putting the form
in the usual normal form with two skew symmetric matrices of order two.

At each time use unitary coordinates for these adjusted
planes, fixed during the variation below. Let \(L_i\)
be unit complex linear normal forms and put
\[
             A(Z)=\prod_i L_i(Z),\qquad a_0=d\arg A .
\]
Choose the ambient conventions or conjugate the map so
the normal windings are positive. Since the frame changes by
\(O(\log t/t)=o(\delta)\) over the indicated times, on
\(1/(4t)\le |Z|\le4t\) we obtain
with \(s\) the distance to these planes,
\begin{equation}\label{mq}
 K_v\subset\{s\le\epsilon_t|Z|\},\qquad
 |j(v)-a_0|\le C\epsilon_t |Z|/s^2\quad(s\ge4\epsilon_t|Z|),
 \qquad t^{-3/4}\le\epsilon_t=o(\delta).
\end{equation}
Use the same proof as for \eqref{fixed}, increasing the
fixed radial range by any constant as necessary. Estimates
\eqref{away} for the modulus hold as well.

\medskip
\noindent\emph{Variation of the cone.}
To finish the proof of Theorem~\ref{finite}, suppose \(q\ge3\).
We may pass to a subsequence on
which all the unit forms converge, to distinct lines in the
sense of their kernels. All geometric estimates below are
uniform for the resulting compact family of polynomials.
Using the full polynomial varies all the sheets at once and
avoids any intersection with a sheet left in place.

Choose a smooth bounded domain \(\Omega_1\), star shaped about zero,
containing a ball about zero. Near each plane use orthonormal
complex coordinates \((x,y)\) with \(y=L_i(Z)\).
In mutually disjoint angular neighborhoods
\(|y|<4c|x|\) of those planes, require that the boundary be
\(|x|=1\). Such a domain is obtained by making its radial
function on the unit sphere equal to \(1/|x|\) there and
interpolating to one off slightly larger disjoint neighborhoods.
Here \(c>0\) is fixed and small. Write
\[
 \Omega_L=L\Omega_1,\qquad C_\zeta=\{A=\zeta\},
 \qquad f_\zeta=\log|A-\zeta|,\qquad g=\log|\partial A|.
\]
The norm of the complex gradient is the Euclidean norm of
the list of complex derivatives. Its value is the dilation
of the real differential on the real normal plane.
Use \(\zeta=0\) or \(|\zeta|=1\), with the latter averaged
uniformly. The curves for \(\zeta\ne0\) are smooth by Euler's
identity. The gradient of \(A\) is nonzero off the origin,
since on \(C_0\) away from zero the factors are simple.

Define
\[
 \begin{split}
 a_\zeta(L)&=\Hs^2(C_\zeta\cap\Omega_L),\\
 J_\zeta(L)&=\tfrac12\int_{\partial\Omega_L}
                   f_\zeta\,\partial_\nu f_\zeta\,dS
                 -\pi\int_{C_\zeta\cap\Omega_L}g\,d\Hs^2 .
 \end{split}
\]
The boundary integrals are ordinary improper integrals since
the curves are transverse to the boundary for large \(L\).
We will prove
\begin{equation}\label{geogain}
                \mathbb E J_\zeta(L)-J_0(L)\le-c_0<0
\end{equation}
for all sufficiently large fixed \(L\).

First the boundary difference is \(O((1+\log L)L^{2-q})\).
In the variables \(Z=LZ'\), write \(p=\zeta/L^q\).
The scaled functions are \(q\log L+\log|A(Z')-p|\).
On the boundary near each circle \(A\) is a submersion
onto \(\C\). Choose smooth coordinates \((s,w)\) there
with \(w=A\), using compactly supported charts and a partition
of unity. The integrands after factoring out \(L^2\) are
linear combinations of
\[
 (q\log L+\log|w-p|)\operatorname{Re}\frac{b(s,w)}{w-p}
\]
with smooth compactly supported coefficients, including the
coordinate densities. Changing from \(w\) to \(w-p\) moves
the parameter into the smooth coefficients. Thus the
difference is bounded by \(C(1+\log L)|p|\) before multiplication
by \(L^2\). Away from the circles ordinary differentiation
suffices. All chart sizes and bounds are uniform by transversality.

Recall \(\Delta f_\zeta=2\pi\Hs^2\restr C_\zeta\) in
distributions, as follows by integration on normal circles,
or by the sum over linear factors at zero. Put
\[
              h=\mathbb E f_\zeta-f_0=\log^+(1/|A|).
\]
Green's identity gives
\begin{equation}\label{greenm}
\begin{split}
 2\pi\left(\mathbb E\int_{C_\zeta\cap\Omega_L}g\,d\Hs^2
                       -\int_{C_0\cap\Omega_L}g\,d\Hs^2\right)
 =\int_{\Omega_L} h\,\Delta g\,dZ
       +\int_{\partial\Omega_L}(g\,\partial_\nu h-h\,\partial_\nu g)\,dS.
\end{split}
\end{equation}
Surface or volume measure is understood here. To justify it,
use first a smooth cutoff removing the origin and apply
the distributional identity to \(f_\zeta-f_0\), with a
boundary collar tending to zero. In the transverse charts
the boundary values and first derivatives are locally
integrable, with continuous integrals under displacement of
the boundary, by the preceding coordinates. At the origin
\(g=(q-1)\log|Z|+O(1)\), \(|D^k g|\le C|Z|^{-k}\)
for \(k=1,2\). On an annulus of radius \(r\) the integral of
\(|h|\) is \(O(r^4(1+|\log r|))\) by polar integration of
the logarithms of the linear factors. Thus all cutoff
terms there vanish. The cone integral of \(g\) is finite
at zero. This proves \eqref{greenm}.

In the same scaled charts \(h\) is supported in
\(|w|\le L^{-q}\), where it equals
\(\log(L^{-q}/|w|)\). Its normal derivative is bounded
by \(C/(L|w|)\) almost everywhere. Hence the last integral
in \eqref{greenm} is \(O((1+\log L)L^{2-q})\), which
tends to zero. On the other hand, \(\Delta g\ge0\) off the
origin. Indeed, for the holomorphic vector \(F=\partial A\),
the complex second derivative of \(\log|F|\) in each variable is
\[
 \frac{|F|^2|\partial_i F|^2-
            |\langle\partial_i F,F\rangle|^2}{2|F|^4}.
\]
The sum cannot vanish identically on any open annulus.
Otherwise the projective direction of \(F\) is constant,
so \(A\) depends on one linear form only, contrary to its
distinct factors. On a small fixed annulus \(h\ge1\),
and the integral of \(\Delta g\) there has a positive lower
bound by compactness. This proves \eqref{geogain}. The
sign uses the negative coefficient of the curve integral
in \(J_\zeta\).

For sufficiently large \(L\), the exterior of \(C_\zeta\)
has \(q\) graph ends \(y=G_i(x,\zeta)\), \(|x|\ge L\).
Indeed, outside the angular neighborhoods \(|A|\ge c'|Z|^q\).
In neighborhood \(i\) set
\[
 A=x^q a_i(y/x),\qquad a_i(0)=0,\ a_i'(0)\ne0.
\]
The implicit function
at zero gives
\[
 G_i=x\,a_i^{-1}(\zeta/x^q),\qquad
 |\partial_x^k G_i|\le C_k |x|^{1-q-k},\quad k=0,1,2.
\]
These graphs and their derivatives have mean zero in
\(\zeta\), by holomorphicity in the parameter. Put
\[
 J_i^{\rm end}=\int_{|x|>L}|G_i'(x,\zeta)|^2\,d\area(x).
\]
Then
\begin{equation}\label{areaid}
              a_\zeta(L)-a_0(L)=-\sum_i J_i^{\rm end},
       \qquad 0\le J_i^{\rm end}\le C L^{2-2q}.
\end{equation}
To verify the equality, integrate the standard K\"ahler form
on the complex curves cut off by \(\Omega_S\), \(S>L\).
Its primitive is \(\frac12\operatorname{Im}
(\bar x\,dx+\bar y\,dy)\). The boundary integrals
on a graph and the plane at \(|x|=S\) differ by
\(O(S^{2-2q})\). Between \(L\) and \(S\) the area difference
is exactly the integral of \(|G_i'|^2\) on each end.
Send \(S\) to infinity. The identity is exact for each
polynomial and parameter, as required for a term multiplied by \(t\).

For fixed \(L\), the original energy has lower bound
\begin{equation}\label{coneLB}
 E_\eps(v,\Omega_L)\ge
      (\pi t+\gamma)a_0(L)+J_0(L)-o(1).
\end{equation}
A fixed tube radius would lose a term of order \(t\) near
the common intersection. Choose \(b=o(\delta)\) with
\(\epsilon_t=o(b)\), \(b\ge t^{-3/4}\), as in the proof
of \eqref{lowbid}. Remove the disjoint tubes
\(|y|<b|x|,\ 1/t<|x|<L\) on each plane. On their circles
\eqref{mq} gives unit phase winding and angular error at
most \(C(b+\epsilon_t/b)\) after a constant adjustment.
The error \(O(b)\) is the variation of the other phases.
The modulus bounds come from \eqref{away}. Thus each disk
contributes at least \(\pi\log(b|x|/\eps)+\gamma-o(1)\)
by \eqref{cdisk}, uniformly there. On the complement above
radius \(2/t\) use \(\frac12|d\arg A|^2\) as a lower
bound up to integrated error \(o(1)\). Indeed, on an annulus
of radius \(r\) the error is at most
\(C r^2(\epsilon_t/b+\epsilon_t^2/b^2)+C\eps^2/b^2\),
by \eqref{mq} and normal polar integration, and is summable
over these annuli. We may restrict the exterior calculation
to the domain with \(\Omega_{2/t}\) deleted and the full
conical tubes removed, keeping a lower bound.

Since \(|d\arg A|=|Df_0|\), integrate by parts there.
The boundary at \(2/t\) contributes \(O(t^{-2}(1+\log t))\)
by homogeneity. On any inner conical face with \(|x|=r\)
as base radius and \(|y|=br\),
\[
 f_0=\log(br)+g(x,0)+O(b),\qquad
 \partial_\nu f_0\,dS=-(1+O(b))\,d\theta_y\,d\area(x).
\]
These follow from the simple linear factor and the graph
of the tube radius, whose base derivative has size \(b\).
The integral errors are \(O_L(b(1+|\log b|))\).
The portions omitted on the outer boundary tend to zero
by integrability. The inner contribution cancels the disk
logarithms except for \(-\pi\int_{C_0}g\,d\Hs^2\), with the small
base disks of radii \(O(1/t)\) contributing
\(O((t+\log t)/t^2)\). This proves \eqref{coneLB}.

For \(|\zeta|=1\) a trial map with natural normal scale is
\[
      U^H\left(\frac{A-\zeta}{\eps\,|\partial A|}\right),
\]
where \(U^H\) and \(\gamma_H\) are as in Section~\ref{prelim}.
Smooth the positive denominator away
from the curve near the origin, where the map is pure phase.
For fixed \(L,H\) its energy on \(\Omega_L\) is
\begin{equation}\label{curveE}
          (\pi t+\gamma_H)a_\zeta(L)+J_\zeta(L)+o(1).
\end{equation}
Indeed, use orthonormal normal coordinates of the smooth
curve in a fixed neighborhood, extending slightly beyond
the boundary, and let \(\rho\) denote normal distance.
On the tube of radius \(2H\eps\) the rescaled normal map
converges in \(C^1\) in the normal variable to the rotated
vortex, with bounded tangential derivatives in smooth
local frames. The volume factor is \(1+O_{L}(\rho)\).
This gives the energy near the zeros \(\pi\log(2H)+\gamma_H\)
per unit area up to \(o(1)\), including an error \(o(1)\)
from the width \(O_{L,H}(\eps)\) at the transverse boundary.
Outside use \(|Df_\zeta|^2/2\). The inner boundary values
are \(\log(2H\eps)+g+O_{L,H}(\eps)\) and the outward
normal derivative is \(-1/(2H\eps)+O_L(1)\). Integration
by parts gives \eqref{curveE}. All estimates at fixed
\(L,H\) are uniform by compactness, including the harmless
end strips of area \(O_{L,H}(\eps)\) times \(|\log\eps|\).

We keep the coefficients of \(t\) exact. Define a reference map
\(V_0\) near
\(\partial\Omega_L\) by the phase of \(A\) outside the vortex disks,
and near line \(i\) by
\[
               V_0(x,y)=U^H(y/\eps)\frac{A/y}{|A/y|}.
\]
The expressions agree outside the vortex disks. Normalize \(v\)
by a constant phase, which leaves the energies unchanged.
For fixed small \(h>0\) there is an exterior
map \(\widetilde v\) equal to \(V_0\) on \(\partial\Omega_L\)
and to \(v\) off an annulus of thickness \(O(h)\), with energy
\begin{equation}\label{mtrace}
 \int_{\Omega_L^c}\big(e_\eps(\widetilde v)-e_\eps(v)\big)\,dZ
                          \le C_L h+o(1).
\end{equation}
Take \(H\) large with \(|\gamma_H-\gamma|\le1\). In the collar at
distance \(s\ge b/2\) from the lines, equal meridian degrees
allow a lift \(\phi=\arg v-\arg A\). By \eqref{mq}, first
off the link and then by integration along rays,
\[
 |D\phi|\le C_L\epsilon_t/s^2,\qquad
 |\phi|\le C_L\epsilon_t/s,\qquad \epsilon_t/b\to0 .
\]
Thus the interpolation of \eqref{q} changes the energy by \(o(1)\).

In \(s<b\) divide by \(\gamma=(A/y)/|A/y|\), apply \eqref{cost}
on \(L<|x|<L+h\), and restore \(\gamma\). Return to \(v\) by
\(|x|=L+2h\). For either map \(w\) on the tube \(\mathcal T\),
\[
 \begin{aligned}
 |\mathcal T|&=O_L(b^2),\qquad |D\gamma|\le C_L,\qquad
 E_\eps(w,\mathcal T)=O_L(t),\\
 \big|E_\eps(\gamma w,\mathcal T)-E_\eps(w,\mathcal T)\big|
   &\le C_L\left(|\mathcal T|+|\mathcal T|^{1/2}
                            \|Dw\|_{L^2(\mathcal T)}\right)
      \le C_L(b^2+b\sqrt t)=o(1).
 \end{aligned}
\]
The tangential estimate \eqref{mbnd} holds in the adjusted
frames by \eqref{aligned}. Hence \eqref{mtrace} follows from \eqref{cost}.

We need an upper bound for the transported normal energy.
For \(L\le S\le2t\), on end \(i\),
\begin{equation}\label{mnorm}
 \int_{S<|x|<2S}
  \left(\int_{|y|<c|x|}(\tfrac12|D_y\widetilde v|^2+
                            V_\eps(\widetilde v))\,dy
                 -\pi\log(S/\eps)\right)_+\,d\area(x)
      \le C S^2 .
\end{equation}
For the original map, dilate by \(S\) and use \eqref{Fmany}
on the unit annulus for the single group, \(b=\delta\)
at the new time. This applies in the fixed adjusted frames
by the speed bound over \(O(\log t)\). On the exterior of
the \(M\delta\) disk up to radius \(c|x|\) in the new
units, the phase gradient is the unit angular gradient
plus a bounded term from the other planes and
\(O(\epsilon_t/s^2)\) by \eqref{mq}. The normal energy is
therefore at most \(\pi\log(1/\delta)+O(1)\) there, by
integration. This proves the bound for \(v\). On the
changed annulus use the same estimate as after \eqref{face},
since the original normal integral in the disk of radius \(b\) is
bounded below by \eqref{cdisk} and compression adds at most
\(\pi|\log\lambda|+O(1)\) plus an integrated \(o(1)\).
The integrated increase is \(O(Lh)+o(1)\), with a uniform
coefficient for \(L\) large and \(h<1/4\). This proves
\eqref{mnorm} with the required uniform constant, taking
\(t\) large after \(L,h,H\).

On the exterior use disjoint shears
\[
 T_\zeta(x,y)=
 \left(x,\ y-G_i(x,\zeta)\eta(|y|/|x|)\kappa(|x|/t)\right),
 \qquad \widetilde v_\zeta=\widetilde v\circ T_\zeta ,
\]
equal to the identity outside their neighborhoods.
Here \(\eta\) is one up to \(c/2\) and zero at and above
\(c\), and \(\kappa\) is as in Section~\ref{distinct}.
These maps preserve the exterior and the boundary and
are diffeomorphisms for large \(L\), since their derivatives
differ from the identity by \(O(|x|^{-q})\).
We have
\begin{equation}\label{mout}
\begin{split}
 \mathbb E\int_{\Omega_L^c}
       (e_\eps(\widetilde v_\zeta)-e_\eps(\widetilde v))\,dZ
 \le \pi t\,\mathbb E\sum_i J_i^{\rm end}
         +C(1+\log L)L^{2-2q}+o(1).
\end{split}
\end{equation}
Observe that in the old coordinates \((x,y')\) the change is a
pure translation in \(y\) for \(|y'|<c|x|/4\) and \(L\le |x|\le t\).
Its mixed term averages to zero and the remaining
term is exactly \(\tfrac12\mathbb E|G_i'|^2
|D_y\widetilde v|^2\) since a holomorphic derivative is
conformal. Apply \eqref{mnorm} on dyadic annuli and sum
\(C S^{2-2q}(1+\log S)\), keeping the full leading integral
as written. The terminal region \(t<|x|<2t\) contributes
\(O((t+\log t)t^{2-2q})\). Elsewhere the displacement,
its first and second derivatives are \(O(r^{1-q-k})\)
for \(k=0,1,2,\ r=|x|\), and they all average to zero.
The inverse change of variables as in \eqref{out} leaves
only \(O(r^{-2q})e_\eps(\widetilde v)\) in mean. Where
used this density is bounded by \(C/r^2\), including the
transition region for \(t\) sufficiently large at fixed
\(L,h,H\), by the phase estimates. Integration gives
\(O(L^{2-2q})\), proving \eqref{mout}.

\medskip
\noindent\emph{Matching from the interior.}
The required trace is \(V_0\circ T_\zeta\). In the annulus
between \(\Omega_{L/2}\) and \(\Omega_L\) use the same
shears, with \(\kappa=1\), to define this model throughout
the annulus. Its vortex centers agree exactly with \(C_\zeta\).
Outside the vortex disks the quotient of its phase by the phase of
\(A-\zeta\) has a lift of size \(O(L^{-q})\) with gradient
\(O(L^{-q-1})\). Indeed, in the inner angular tube factor
\[
 A(x,y)-\zeta=(y-G_i(x,\zeta))\,H_i(x,y,\zeta).
\]
In variables \(Z/L\) the remaining nonvanishing factor
after division by \(L^{q-1}\) is smooth in \(\zeta/L^q\)
and the coordinates, with bounded derivatives. The
corresponding translated factor of \(A\) agrees at parameter
zero. On the rest both scaled numerators stay bounded
away from zero. This proves the lift estimate, including
a smooth extension near the vortex disks. Interpolate this lift
with a cutoff zero at the inner annulus and one near the
outer boundary, of gradient \(O(1/L)\). This contributes
\(O(L^{2-q})+o(1)\), since the absolute phase gradient
on this annulus has integral \(O(L^3)\), by scaling and
integrating the inverse distance to the graph.

In the inner angular tube also replace the denominator
\(|\partial A|\) in the vortex by \(|H_i|\) near the
outer face, interpolating their logarithms with the same
cutoff, supported where the shear is a pure normal
translation. At \(y=G_i\) one has
\[
        |\partial A|/|H_i|=\sqrt{1+|G_i'|^2}
                                  =1+O(L^{-2q}).
\]
Thus the new normal scale relative to the original one
is \(1+O(L^{-2q})\) on the curve. In the rescaled normal
coordinates of \eqref{curveE}, changing that scale by
\(\lambda\) changes the vortex constant by
\(-\pi\log\lambda+(\lambda^2-1)\int_{\C}V_1(U^H)\,dy\).
This follows by scaling on a normal disk containing both
truncations. The normal variation of the scale away from
the curve gives \(o(1)\) at fixed \(L,H\), as in the
argument with fixed scale in \eqref{slice}. Since the potential
integrals are uniformly bounded, the total additional
energy is \(O(L^{2-2q})+o(1)\). Near the boundary the
resulting modulus is exactly that of
\(U^H((y-G_i)/\eps)\), and the phase adjustment gives
precisely the desired trace. Where the translation is
cut off angularly the maps are pure phases.

Combining \eqref{curveE} with these changes produces a
competitor on \(\Omega_L\) of energy at most
\[
   (\pi t+\gamma_H)a_\zeta(L)+J_\zeta(L)
                         +C L^{2-q}+o(1).
\]
Glue it to \(\widetilde v_\zeta\). The map agrees with
\(v\) outside a bounded set for each \(t\). By minimality,
\eqref{coneLB}, \eqref{mtrace}, \eqref{mout} and
\eqref{areaid}, the two terms with coefficient \(\pi t\)
cancel exactly after averaging. Using \eqref{geogain}
and \(a_\zeta(L)\le C L^2\) we obtain
\[
 0\le -c_0+C L^{2-q}+C(1+\log L)L^{2-2q}
                    +C L^2|\gamma_H-\gamma|+C_L h+o(1).
\]
First choose \(L\) large, then \(H\) large, \(h\) small,
and finally \(t\) large. Since \(q\ge3\), this is a
contradiction. This completes the proof of
Theorem~\ref{finite}. \hfill\(\square\)

\subsection{Energy growth and geometric criteria}\label{growthsec}
\rh{Growth and directions of zeros in dimension four}

Let us return to the growth hypothesis in Theorem~\ref{finite}.
By varying the phase on a thin annulus we obtain a bound in
all dimensions. For \(n=3,4\) we improve it by averaging
opposite translations of a limiting form.

\begin{prop}\label{lsqbound}
Let \(u\colon\R^n\to\C\) be a global minimizer, \(n\ge2\).
There is a dimensional constant \(C_n\) such that
\begin{equation}\label{lsq}
 E(u,B_R(p))\le C_n R^{n-2}(\log R)^2
              \qquad(R\ge2,\ p\in\R^n).
\end{equation}
For \(n=3,4\) one has the stronger conclusion
\[
 \lim_{R\to\infty}\sup_{u,p}
             \frac{E(u,B_R(p))}{R^{n-2}(\log R)^2}=0,
\]
where the supremum is over all global minimizers and centers.
\end{prop}

In dimension four the combination of this estimate and
Theorem~\ref{finite} leaves the possibility
\[
 \frac{E(u,B_R)}{R^2\log R}\longrightarrow\infty,\qquad
 \frac{E(u,B_R)}{R^2(\log R)^2}\longrightarrow0 .
\]
Proposition~\ref{tests} gives a necessary condition on the
vorticity in this range.

Let \(\eps=1/R\), \(t=\log R\), and write \(v(z)=u(p+Rz)\).
We take \(R\) larger than a fixed dimensional constant.
For some \(s\in[1,2]\), with \(g(\omega)=v(s\omega)\),
\[
 A=\int_{S^{n-1}}\big(|D_\omega g|^2+V_\eps(g)\big)\,d\omega
                    \le C_n E_\eps(v,B_2).
\]
Let \(\eta\) be a smooth cutoff equal to one up to \(1/2\)
and zero from \(3/4\) on, with values in \([0,1]\).
For \(b\) uniform on \(D_{1/4}\subset\C\), put
\[
 P_b(z)=\frac{z-\eta(|z|)b}
              {\max(\eps,|z-\eta(|z|)b|)} .
\]
It agrees with \(z/|z|\) for \(|z|\ge3/4\), and for
\(|z|\le1\) it satisfies
\begin{equation}\label{rand}
 \mathbb E\,\operatorname{Lip}_{z}(P_b)^2\le C t,\quad
 \mathbb E\, V_\eps(P_b(z))\le C,\quad
 |P_b(z)-z|\le C(1-|z|^2).
\end{equation}
Here the pointwise Lipschitz constant suffices for the
chain rule. For \(|z|\le1/2\) integrate
\(C/\max(\eps,|z-b|)^2\) over the disk. The potential is
zero unless \(|z-b|<\eps\), with probability at most
\(C\eps^2\). For \(|z|>1/2\) the denominator is bounded
below by \(1/4\). The last estimate follows from the formula
near the unit circle and boundedness elsewhere.

On the first annulus of thickness \(\eps\) just inside the sphere interpolate
linearly from \(g\) to \(P_b(g)\) on each radius. Its expected
energy is at most \(C_n\eps t A\). Indeed, angular derivatives
use \eqref{rand}, while radial energy contributes at most
\(C_n\eps^{-1}\int(1-|g|^2)^2\,d\omega\). The modulus deficit along the
segment is bounded by \(C(1-|g|^2)\), giving the same bound for
the potential. On the next annulus of thickness \(h<1/4\)
use
\[
 P_b\big((1-\tau)g(\omega)+\tau\big),\qquad
                 \tau=(s-\eps-|z|)/h .
\]
Use the constant one further inside. The expected energy in
this second annulus is at most \(C_n t(hA+h^{-1})+C_n h\),
by the first two estimates in \eqref{rand}. All maps have
the required outer trace and are Sobolev for fixed \(\eps\).
Minimality thus gives
\[
 E_\eps(v,B_1)\le C_n t\big((h+\eps) E_\eps(v,B_2)+h^{-1}\big).
\]
Choose \(h=c_n/t\) with \(c_n\) small. Returning to the original
variables, we obtain
\[
 \frac{E(u,B_R(p))}{R^{n-2}}
 \le \frac14\frac{E(u,B_{2R}(p))}{(2R)^{n-2}}+C_n(\log R)^2 .
\]
The bound \(E(u,B_R(p))\le C_n R^{n-1}\) follows by interpolating to one
on the outer annulus of width one in the original coordinates, using the
uniform bounds on \(u,Du\). Iterating the last inequality
therefore proves \eqref{lsq}, since
\[
 \sum_{k\ge0}4^{-k}(\log R+k\log2)^2\le C(\log R)^2.
\]
Bounded radii are covered by the same derivative bounds.

Baldo--Jerrard--Orlandi--Soner \cite[Theorem 2 and Remark 8]{BJOS}
proved the result on fixed domains in dimension three and asked
which norm occurs in higher dimensions. In dimension four we
obtain the norm dual to comass by anisotropic dilations for the
lower bound and two grids for the upper bound. We work on interior
cubes with maps into the closed unit disk.

Let \(n=3,4\). For a real form of degree two \(\omega\), write
\(|\omega|_{\rm m}\) for the sum of the absolute coefficients
in its orthogonal normal form
\(\sum_i\lambda_i e^{2i-1}\wedge e^{2i}\), and use
\(|\omega|_{\rm c}=\max_i|\lambda_i|\) for its comass.
The first norm is equivalently the maximum, over orthonormal
frames, of the sum of the absolute values of the indicated
paired components. Indeed, each such sum is the pairing with
a form of degree two of comass one, choosing the signs of the terms.
Apply this pairing to the normal form to get the upper bound,
which is attained in the normal frame. For a measure the same
subscripts on its variation specify the norm used on the polar.
Write
\[
 {\cal F}(v,D)=\tfrac12\int_D |v|^2\,dx+\tfrac12|d v|_{\rm m}(D)
\]
for a real differential form of degree one \(v\) with distributional differential
a measure.

Let \(\eps_k\downarrow0,\ t_k=|\log\eps_k|\), and
\(|a_k|\le1\), with \(E_{\eps_k}(a_k,D)=O_D(t_k^2)\)
on relatively compact open sets. We take smooth maps, as we
may by approximation on smaller cubes. Along a subsequence
\[
 j(a_k)/t_k\weak v\quad\text{in }L^2_{\rm loc},\qquad
 d j(a_k)/t_k\to d v\quad\text{in }W^{-1,p}_{\rm loc},
 \quad 1<p<n/(n-1).
\]
Note that \(d v\) is a measure. We use \cite[Remarks 6, 8,
Proposition 1 and the proof of (1.7)]{BJOS} at
\(g_\eps=|\log\eps|^2\). We obtain the compactness above
and the local measure lower bound
\[
 \lim_k t_k^{-2} e_{\eps_k}(a_k)\,dx
    \ \ge\ \tfrac12 |v|^2\,dx+\tfrac12|d v|_{\rm c}
\]
along any weakly convergent subsequence of the energy
measures. The current limit in their notation is
\(J=d v/2\). The bound on the modulus upgrades weak
convergence of the forms of degree one to the indicated \(L^2\)
topology by boundedness. In dimension three the two norms
of the differential already agree.

Here is the additional step in dimension four. Denote the
weak measure limits of
\(|\partial_i a_k|^2/(2t_k^2)\) and \(V_{\eps_k}(a_k)/t_k^2\)
by \(\mu_i\) and \(\mu_0\), taking the limit of the full
gradient Gram matrix so any fixed orthonormal frame can be
used. Pick one pair of coordinate indices, say \(1,2\).
Apply the comass lower bound after the change of variables
\(x=L y\), \(L=\operatorname{diag}(1,1,s,s)\), \(0<s<1\),
and use parameter \(\sqrt{2}\eps_k\), which leaves the
logarithmic normalization unchanged in the limit.
The phase and its differential pull back as forms. Returning
to \(x\) gives
\[
 \mu_1+\mu_2+s^2(\mu_3+\mu_4)+\tfrac12\mu_0
 \ge \tfrac12(v_1^2+v_2^2)\,dx
                       +\tfrac12|(d v)_{12}|.
\]
Indeed, test the differentiated form only in the first pair.
This component is independent of \(s\), and the common
Jacobian factor cancels. More explicitly the pulled back
component measure on a set \(B\) equals
\((\det L)^{-1}(d v)_{12}(LB)\).
The other kinetic terms on the right were dropped.
Let \(s\downarrow0\) and add the estimate for the other pair
with the other two directions compressed. Taking a countable
dense set of frames and passing to densities relative to a
common dominating measure gives
\begin{equation}\label{masslow}
 \mu:=\mu_0+\sum_i\mu_i\ \ge\
          \tfrac12|v|^2\,dx+\tfrac12|d v|_{\rm m}.
\end{equation}
In particular the two estimates together charge the potential
only once.

We prove a filling bound for a square of side \(h\le1\).
Suppose the boundary map \(g\) is continuous, piecewise
\(H^1\), with \(1/2\le |g|\le1\), of degree \(d=O_h(t_k)\).
For fixed \(h\) and all sufficiently large \(k\) it has a
filling of modulus at most one with energy at most
\begin{equation}\label{sqfill}
 C h\int_{\partial\mathrm{square}}
       (|\partial_\tau g|^2+V_{\eps_k}(g))\,ds
       + C(1+d^2+|d|t_k),
\end{equation}
with an absolute constant \(C\).
Parametrize the square by the disk with Lipschitz constants
\(Ch\) and \(C/h\) for the map and its inverse. For \(m=|d|>0\),
use the product \(P_a\) of Lemma~\ref{disk}, conjugated for
\(d<0\), with
\[
 a=\eps_k/h,\qquad z_j=(2j-m-1)/(8m),\quad 1\le j\le m.
\]
Since \(m=O_h(t_k)\), the disks \(D_a(z_j)\) are disjoint for
large \(k\). The diagonal terms and potential contribute at most
\(Cm(1+t_k)\). The mixed terms satisfy
\[
 \begin{aligned}
 \sum_{i<j}\int_{D_1}\frac{1}{|z-z_i||z-z_j|}\,dz
 &\le C\sum_{i<j}\left(1+\log\frac{4m}{j-i}\right)\\
 &\le Cm\left(m+\sum_{l=1}^m\log(m/l)\right)\le Cm^2 .
 \end{aligned}
\]
For \(m=0\) take \(P_a=1\). The trace quotient has degree zero.
Choose its phase \(\phi\) with mean in \([-\pi,\pi]\). Then
\[
 \|\phi\|_{H^1(S^1)}^2\le C\left(1+m^2+
                       h\int_{\partial\mathrm{square}}|\partial_\tau g|^2\,ds\right).
\]
The outer interpolation of Lemma~\ref{disk} preserves the bound
\(V_{\eps_k}\le V_{\eps_k}(g)\) along each ray. Scaling back, we get
\eqref{sqfill}.

On a fixed cube \(Q\) we require maps \(b_k\), \(|b_k|\le1\),
such that
\begin{equation}\label{rec4}
 j(b_k)/t_k\weak v,\qquad
 \limsup_k t_k^{-2}E_{\eps_k}(b_k,Q)\le{\cal F}(v,Q).
\end{equation}
Assume \({\cal F}(v,\cdot)\) is finite on a neighborhood of
\(\overline Q\) and \(|dv|_{\rm m}(\partial Q)=0\).
For \(n=3\), apply Baldo--Jerrard--Orlandi--Soner
\cite[Theorem 2(ii)]{BJOS} with \(g_\eps=|\log\eps|^2\) and
\(J=dv/2\). Projection of their sequence \(w_k\) onto the
closed unit disk gives \eqref{rec4}, since
\[
 E_{\eps_k}(\Pi w_k,Q)\le E_{\eps_k}(w_k,Q),\qquad
 t_k^{-1}\|j(\Pi w_k)-j(w_k)\|_{L^1(Q)}
 \le C\eps_k t_k\longrightarrow0 .
\]
The projected currents divided by \(t_k\) are bounded in \(L^2(Q)\).

For \(n=4\), convolution and a diagonal choice reduce the proof
to smooth \(v\). Indeed,
\[
 v*\rho_\delta\to v\ \text{in }L^2(Q),\qquad
 |d(v*\rho_\delta)|_{\rm m}(Q)
 \le|dv|_{\rm m}(Q+B_\delta)\to |dv|_{\rm m}(Q).
\]

For an affine form \(v_0\) on \(\R^4\), write in orthogonal coordinates
\[
 v_0=d f+\sum_i
 \frac{\lambda_i}{2}
       (x_{2i-1}d x_{2i}-x_{2i}d x_{2i-1}).
\]
Here the pairs are from the normal form of \(d v_0\).
The difference is a closed affine form, so \(f\) is quadratic
or of lower degree. For each nonzero \(\lambda=\lambda_i\)
use its two coordinates \(y\), and write \(J(y_1,y_2)=(-y_2,y_1)\).
Let \(G\) be the periodic solution on the unit flat square
torus with
\(\Delta G=2\pi(\delta_0-1)\), of mean zero. By the fundamental
solution in the plane, \(G(y)-\log|y|\) is smooth near zero.
Set
\[
 l=\sqrt{2\pi/(t_k|\lambda|)},\qquad
 \alpha_k(y)=t_k\lambda Jy/2+
             \operatorname{sign}(\lambda) l^{-1}J\nabla G(y/l),
\]
using the Euclidean metric to pass from vectors to covectors. Its curl is
\[
 2\pi\operatorname{sign}(\lambda)\sum_{a\in l\Z^2}\delta_a.
\]
On the punctured plane the form is closed with periods in
\(2\pi\Z\). Hence it is the phase differential of a
map into the unit circle obtained by path integration. Multiply
this map by \(\rho_k\), where
\[
 \rho_k(y)=\min\{1,\dist(y,l\Z^2)/\eps_k\},\qquad
 \zeta_k=\alpha_k-t_k\lambda Jy/2 .
\]
Take the product over the disjoint coordinate pairs and multiply
by \(\exp(i t_k f)\) to obtain \(U_k\).
On a period square \(S_l\)
centered at a lattice point, integration of the singular part gives
\[
 \begin{aligned}
 \int_{S_l}|\zeta_k|\,dy&=O(l),&
 \int_{S_l}\rho_k^2|\zeta_k|^2\,dy&=2\pi\log(l/\eps_k)+O(1),\\
 \int_{S_l}(|D\rho_k|^2+V_{\eps_k}(\rho_k))\,dy&=O(1),&
 \int_{S_l}(1-\rho_k^2)\,dy&=O(\eps_k^2).
 \end{aligned}
\]
Since \(l^{-2}=t_k|\lambda|/(2\pi)\) and
\(\log(l/\eps_k)/t_k\to1\), by Riemann sums we obtain
\[
 \frac{\zeta_k}{t_k}\to0\ \text{in }L^1_{\rm loc},\qquad
 \frac{\rho_k^2|\zeta_k|^2}{2t_k^2}\,dy\weak\frac{|\lambda|}2\,dy .
\]
Different pairs are orthogonal. The other moduli depend on
disjoint coordinates and tend to one in local \(L^1\), so the
last limit is unchanged on product boxes. The mixed terms with
\(t_k v_0\) vanish by the first limit. On compact sets the
modulus gradient and potential contribute \(O(t_k)\). Thus
\begin{equation}\label{affrec}
 \frac{j(U_k)}{t_k}\to v_0\ \text{in }L^1_{\rm loc},\qquad
 \frac{e_{\eps_k}(U_k)}{t_k^2}\,dx
       \weak \tfrac12(|v_0|^2+|d v_0|_{\rm m})\,dx .
\end{equation}
Here the last density uses the norm of a smooth form of degree two.
For each \(k\) one may smooth with arbitrarily small energy
and current errors on any fixed larger cube, preserving the
modulus bound. The \(L^1\) statement, stronger than weak
convergence, will be useful on edges.

Now take \(v\) smooth near \(Q\). Tile a neighborhood of
\(\overline Q\) by cubes \(C\) of side \(\ell\), keeping
the finitely many cubes that meet \(Q\) or are within
\(2\ell\) of it. On each use its affine Taylor polynomial
\(v_C\) at the center and the corresponding maps \(U_{C,k}\)
of \eqref{affrec}. In the cube and a neighborhood of
width \(\ell\),
\[
 |v-v_C|\le C_v\ell^2,\qquad
 |d v-d v_C|\le C_v\ell .
\]
The constants below can depend on \(Q,n\) and this smooth
map. Take a finer cubical grid of side \(h=\ell/N\) for a
large integer \(N\). Inside each \(C\) keep the concentric
cube of side \(\ell-2h\), with faces in the fine grid.
Translate both grids together by a vector in
\((-h/4,h/4)^n\), leaving the affine maps and their centers
fixed. Keep \(U_{C,k}\) on each translated inner cube.
The remaining region is a union of at most
\(C h^{1-n}/\ell\) fine cubes of dimension \(n\). We work with the whole
translated tiling just described and restrict to \(Q\) at
the end. Limits are taken first for \(k\to\infty\) at fixed
\(\ell,h\).

Let \(A_d\) be the sum of tangential energies on prescribed
fine faces of dimension \(d\) on the boundaries of the inner cubes,
where \(A_0\) sums the vertex potentials. We can select one
translation with
\begin{equation}\label{regrid}
 A_d\le C h^{d+1-n}t_k^2/\ell\quad(0\le d\le n-1),\qquad
 \sum_{C,e}\int_e|j(U_{C,k})/t_k-v_C|\,ds=o_{\ell,h}(1).
\end{equation}
The last sum is over prescribed edges. Average over translations
\(\tau\in(-h/4,h/4)^n\). For a face \(S\) of dimension \(d\)
and \(f\ge0\) we have
\[
 \mathbb E_\tau\int_{S+\tau} f\,d\Hs^d
 \le Ch^{d-n}\int_{\dist(x,S)\le C_nh}f\,dx .
\]
For each \(C\) the neighborhoods have bounded overlap and lie
in a strip of volume \(O(h\ell^{n-1})\). By \eqref{affrec},
\[
 \begin{aligned}
 \mathbb E_\tau A_d
 &\le Ch^{d-n}\ell^{-n}t_k^2 h\ell^{n-1}
 =C h^{d+1-n}t_k^2/\ell,\\
 \mathbb E_\tau\sum_{C,e}\int_e|j(U_{C,k})/t_k-v_C|\,ds
 &\le C h^{1-n}\sum_C\|j(U_{C,k})/t_k-v_C\|_{L^1(2C)}
 =o_{\ell,h}(1).
 \end{aligned}
\]
Markov's inequality gives \eqref{regrid}. For the inner cubes
\(C^-_\tau\), convergence in \eqref{affrec} is uniform in \(\tau\)
at fixed \(\ell,h\) by compactness and the continuous limiting
densities. By disjointness and the Taylor bounds,
\[
 \limsup_k t_k^{-2}\sum_C E_{\eps_k}(U_{C,k},C^-_\tau)
 \le {\cal F}(v,Q)+C\ell ,
\]
including the \(O(\ell)\) volume near \(\partial Q\).

We extend to all faces and cubes in the remaining region, leaving
prescribed faces unchanged. Assign value one to free vertices.
On each free edge interpolate the moduli at the vertices linearly
and the phases at constant speed, choosing the total phase
increment closest to \(t_k\int_e v\) among the allowed values.
Its error is at most \(\pi\). The free edge energy is at most
\[
 C(h t_k^2+h^{-1})+C h\big(V_{\eps_k}(g_1)+V_{\eps_k}(g_2)\big)
\]
for the values \(g_1,g_2\) at the vertices. On prescribed edges the
moduli converge uniformly to one, since the restrictions to edges have
energies of order \(O_{\ell,h}(t_k^2)\), by the argument in
Lemma~\ref{join}. Replacing \(j\) by the phase differential
contributes \(O_{\ell,h}(\eps_k t_k^2)\) in \(L^1\) there. By
\eqref{regrid} the phase increment on each prescribed edge
differs from \(t_k\int_e v\) by at most
\(C t_k h\ell^2+o_{\ell,h}(t_k)\).
Consequently each free square has boundary degree \(d\)
with
\[
 |d|\le C t_k(h^2+h\ell^2)+o_{\ell,h}(t_k),
\]
by Stokes' theorem for \(v\). This estimate is the reason to
use the first Taylor polynomial on each cube.

Use \eqref{sqfill} on free squares. For each remaining cube of
dimension \(d\ge3\) extend its boundary values constantly along
rays from its center. By radial integration the contribution
is at most \(C h\) times its boundary energy.
The constructions agree on common faces. Extension multiplies
\(A_d\) by at most \(Ch^{n-d}\). The resulting energy is bounded
by \(Ct_k^2 h/\ell\). The additional terms from free edges and
squares satisfy, respectively,
\[
 \begin{aligned}
 \limsup_k\frac{C}{t_k^2}\frac{h^{1-n}}{\ell}h^{n-1}
                   (h t_k^2+h^{-1})&\le Ch/\ell,\\
 C\frac{h^{1-n}}{\ell}h^{n-2}(h^2+h\ell^2)&=C(h/\ell+\ell),
 \end{aligned}
\]
where \((h^2+h\ell^2)^2\le C(h^2+h\ell^2)\). For the region
\(A\) outside the inner cubes,
\[
 \limsup_k\frac{E_{\eps_k}(b_k,A)}{t_k^2}\le C(h/\ell+\ell),\qquad
 \frac{\|j(b_k)\|_{L^1(A)}}{t_k}
 \le |A|^{1/2}\frac{\sqrt{2E_{\eps_k}(b_k,A)}}{t_k},
 \qquad |A|\le Ch/\ell .
\]
On the inner cubes use \eqref{affrec}. Letting \(h/\ell\to0\)
and \(\ell\to0\) along a diagonal sequence gives \eqref{rec4}
with strong \(L^1\) convergence in dimension four. In both
dimensions we may smooth on smaller cubes, and compactness gives
\(dj(b_k)/t_k\to dv\) in \(W^{-1,p}_{\rm loc}\).

\medskip
\noindent\emph{Minimality at the critical scale.}
Suppose now that \(a_k\) minimize for their own traces locally
on \(\R^n\), with the same local bounds at scale \(t_k^2\).
Along a subsequence as above, we show that
\begin{equation}\label{critical}
 \frac{j(a_k)}{t_k}\weak v\quad\text{in }L^2_{\rm loc},
 \qquad
 \frac{e_{\eps_k}(a_k)}{t_k^2}\,dx
       \weak \nu:=\tfrac12 |v|^2\,dx+\tfrac12|d v|_{\rm m}.
\end{equation}
Moreover \(v\) minimizes \({\cal F}\) against compact changes.
Fix a large continuity cube and a competitor \(v'\) equal to
\(v\) outside a compact set in its interior, with finite
energy on the cube. Take \(b_k\) from \eqref{rec4} for \(v'\).
We can use smooth approximations on slightly smaller cubes.
By \eqref{masslow} and convergence of the total energies,
we have convergence of the energy measures to the
indicated measure for \(v'\) in the interior.

Take \(Q_r=(-r,r)^n\) containing the change and a collar
\(A=Q_{r+2\delta}\setminus\overline Q_{r-2\delta}\)
inside the cube, with \(v'=v\) there. Set
\(\alpha_k=(j(a_k)-j(b_k))/t_k\).
Then \(\alpha_k\weak0\) in \(L^2(A)\) and
\(d\alpha_k\to0\) in \(W^{-1,p}\) on smaller collars.
On \(A'=Q_{r+3\delta/2}\setminus\overline Q_{r-3\delta/2}\)
we can find smooth functions \(\phi_k\) such that
\[
 \|\phi_k\|_{L^1(A')}+\|\alpha_k-d\phi_k\|_{L^1(A')}\to0 .
\]
Indeed, localize \(\alpha_k\) by a compactly supported cutoff
\(\xi\) on \(A\) equal to one near \(\overline{A'}\).
The localized form \(f_k=\xi\alpha_k\) and its differential
tend strongly to zero in \(W^{-1,p}\) on a large flat torus.
For the term \(d\xi\wedge\alpha_k\) use compactness of
\(L^2\) in \(W^{-1,p}\). With \(G\) the inverse Hodge
Laplacian on forms with mean zero, extended by zero on constants,
write
\[
 f_k=\operatorname{avg} f_k+d d^*G f_k+d^*Gd f_k .
\]
Take \(\phi_k=d^*G f_k\) and use the
estimate for \(G\) from \(W^{-1,p}\) to \(W^{1,p}\).

Use the translated grid of Appendix~\ref{append} with
\(h=2r/N\) fixed first. If \(A_d\) is the sum of the two
tangential energies on the faces of dimension \(d\), we may arrange
\[
 A_d\le C_{r,\delta} h^{d+1-n}t_k^2\quad(0\le d\le n-1),\qquad
 \max_{\rm vertices}|\phi_k|+
       \sum_{\rm edges}\int_e|\alpha_k-d\phi_k|\,ds=o_h(1).
\]
For \(d=0\) only the potentials are counted. This follows
by translation averaging as in \eqref{grid}. On each edge
the two moduli tend uniformly to one by the same
estimate along an interval. In particular
\[
 \int_e(d\arg a_k-d\arg b_k)=o_h(t_k).
\]
Note that replacing the two phase differentials by their currents
contributes \(O_h(\eps_k t_k^2)\). The primitive estimate then
applies to the difference of the currents.

On the vertical segment of length \(h\) above each vertex
interpolate the moduli linearly and the phases on a shortest
arc. Thus the boundary map \(g\) of each edge rectangle
\(e\times[0,h]\) has degree \(d=o_h(t_k)\). The sum of the
vertical energies is at most \(C h A_0+O_h(1)\).
Apply \eqref{sqfill} on the edge rectangles.
Consequently the total energy on the edge rectangles is at
most \(C h(A_1+h A_0)+o_h(t_k^2)\) since the grid is fixed
before \(k\to\infty\). Extend on all higher dimensional prisms
along rays as in the proof of Lemma~\ref{join}. This contributes
in total at most
\[
 C\sum_{d=0}^{n-1}h^{n-d} A_d+o_h(t_k^2)
                  \le C_{r,\delta}h t_k^2+o_h(t_k^2).
\]
Placing this layer just inside the translated cube and
contracting \(b_k\) into the remaining cube gives
\[
 \limsup_k t_k^{-2} E_{\eps_k}(a_k,Q_{r-\delta})
 \le \limsup_k t_k^{-2} E_{\eps_k}(b_k,Q_{r+\delta})
\]
after letting \(h\downarrow0\). Let \(\delta\downarrow0\)
through collars of agreement, using continuity cubes.
As in Appendix~\ref{append}, taking \(v'=v\) first gives
the measure equality in \eqref{critical}, and then using
general \(v'\) gives local minimality.

We now use just the minimality for \({\cal F}\) on the whole
space and the bound
\begin{equation}\label{massbd}
 \nu(B_L)\le C L^{n-2}\qquad(L\ge1).
\end{equation}
For fixed \(z\in\R^n\) and a smooth compactly supported real
function \(\eta\) with \(|z|\|D\eta\|_\infty<1/2\) put
\[
 \Phi_\pm(x)=x\pm\eta(x)z,\qquad
 v_\pm=(\Phi_\pm^{-1})^*v .
\]
The maps \(\Phi_\pm\) are diffeomorphisms by the Lipschitz
bound on the displacement. The forms equal \(v\) outside a
large ball \(D\). We show that
\begin{equation}\label{transb}
 \frac{{\cal F}(v_+,D)+{\cal F}(v_-,D)}{2}
     \le {\cal F}(v,D)+C|z|^2\int |D\eta|^2\,d\nu .
\end{equation}
The use of the inverse maps in the pullbacks allows the two
energies to be written at the same original point. Indeed,
write \(H=z\otimes D\eta(x)\). For the kinetic integrals
the two densities are one half of
\[
 \det(I\pm H)\, |(I\pm H)^{-T} v(x)|^2 .
\]
Observe that the linear terms cancel in the mean. By Taylor's
formula the error is at most \(C|H|^2 |v(x)|^2\). For the differential
write \(d v=\sigma|d v|_{\rm m}\).
Under the same change of variables the two factors multiplying
the variation measure are
\[
 \det(I\pm H)
     \left|\big(\Lambda^2 (I\pm H)^{-T}\big)\sigma\right|_{\rm m}.
\]
Here \(\Lambda^2\) is the induced linear map on forms of degree two.
The formula follows by change of variables in distributions
and commutation of smooth pullback with exterior differentiation.
For a simple unit form of degree two \(\sigma\) the transformed form
is still simple, so the displayed norm equals the Euclidean
norm. Taylor's formula again gives a bound \(1+C|H|^2\)
for the mean, uniformly over the simple unit forms. A general
unit form for the norm dual to comass is a convex combination of such
forms by the orthogonal normal form. Apply the triangle
inequality separately for the two signs to obtain the same
upper estimate. This proves \eqref{transb} without differentiating
a norm at a nonsmooth point.

The average \((v_++v_-)/2\) is a valid competitor.
By convexity of the variation and the quadratic identity for
the kinetic energy, we obtain
\[
 \tfrac18\int_D|v_+-v_-|^2\,dx
 \le C|z|^2\int |D\eta|^2\,d\nu .
\]
Take \(\eta=1\) on \(B_L\), zero outside \(B_{L^2}\), with
\(|D\eta|\le C/(|x|\log L)\) in between. Such smooth
cutoffs follow by composing a fixed smooth cutoff with
\(\log|x|/\log L\). By \eqref{massbd} each dyadic annulus
of radius \(s\) contributes at most
\(C s^{n-4}/(\log L)^2\) to the last integral. Thus the
integral tends to zero for both \(n=3\) and \(n=4\).
On each fixed compact set the left integrand equals
\(|v(x-z)-v(x+z)|^2\) for large \(L\). It follows for every
\(z\) that these two translates are equal almost everywhere.
Therefore \(v\) is constant, and \eqref{massbd} implies
\(v=0\).

To apply this argument take any \(R_k\to\infty\), centers
\(p_k\), and global minimizers \(u_k\). Set \(a_k(x)=
u_k(p_k+R_k x)\), \(\eps_k=1/R_k\). Inequality \eqref{lsq}
gives the local energy hypothesis of \eqref{critical}, and
for each fixed \(L\ge1\) gives \eqref{massbd} in the limit,
since \(\log(LR_k)/\log R_k\to1\).
Thus every subsequential limit of the normalized energy
measures in \eqref{critical} is zero. In particular the
normalized energy on \(B_1\) tends to zero, which is the
uniform convergence in Proposition~\ref{lsqbound}. \hfill\(\square\)

\medskip
\noindent\emph{Vorticity on a fixed annulus.}
In dimension four Proposition~\ref{lsqbound} still allows
\(G(R)/\log R\to\infty\), where
\[
 G(R)=R^{-2}E(u,B_R)=\pi^2 D(R)\log R .
\]
We show that this growth requires large vorticity on the fixed
annulus \(\mathcal U=\{1/32<|Z|<1/4\}\subset\R^4\).
We pair forms of degree two by integration of their wedge product.

\begin{prop}\label{tests}
There are finitely many smooth real forms of degree two
\(\eta_1,\ldots,\eta_N\) supported compactly in \(\mathcal U\)
and constants \(c>0,\ C<\infty\), independent of the
minimizer, such that for \(t=\log R\ge C\)
\begin{equation}\label{alt}
 \begin{split}
 G(R)\ge C t,\quad G(R/16)\ge\tfrac14G(R)
 \quad\Longrightarrow\quad
 \max_l\left|\int d j(u_R)\wedge\eta_l\right|
                              \ge c\,G(R)/t .
 \end{split}
\end{equation}
If the conclusion of Theorem~\ref{finite} fails for
some global minimizer, then \(G(R)/\log R\to\infty\)
and the last inequality holds at \(R=16^k,\ 1\le k\le n\),
with at most \(O_u(1+\log n)\) exceptions.
\end{prop}

\begin{proof}
If the first assertion fails, take a countable dense sequence
of smooth compactly supported tests on \(\mathcal U\). For
each \(j\) use its first \(j\) elements with \(C=j,\ c=1/j\).
There are minimizers and radii \(R_j\to\infty\) violating
\eqref{alt}. Write \(a_j(Z)=u_j(R_j Z)\), \(t_j=\log R_j\),
\(\eps_j=1/R_j\) and \(g_j=R_j^{-2}E(u_j,B_{R_j})\).
On \(B_1\) we have
\[
 E_{\eps_j}(a_j,B_1)=g_j,\qquad
 t_j\ll g_j\ll t_j^2,\qquad
 E_{\eps_j}(a_j,B_{1/16})\ge g_j/(4\cdot16^2)
\]
where the two ratios of the smaller to the larger quantity
tend to zero, by Proposition~\ref{lsqbound}. Set
\(\lambda_j=g_j/t_j\), so
\[
 \lambda_j\to\infty,\qquad \lambda_j/\sqrt{g_j}\to0.
\]

Use the compactness of normalized Jacobians in
\cite[Remark 6 and the proof of (1.6)]{BJOS}, valid in
dimension four. Along a subsequence,
\[
 \frac{d j(a_j)}{\lambda_j}\longrightarrow T
   \quad\text{in }W^{-1,p}_{\rm loc}(B_1),\quad 1<p<4/3,
 \qquad \frac{j(a_j)}{\sqrt{g_j}}\weak H
                       \quad\text{in }L^2(B_1).
\]
Here \(T\) is an alternating form of degree two with measure coefficients. The vanishing of the
pairings in the limit implies \(T=0\) on \(\mathcal U\) by density.
Since \(\lambda_j/\sqrt{g_j}\to0\), we have \(d H=0\)
on all of \(B_1\). Also \(d^*H=0\) by the equation for the minimizers.
Write \(H=d f\) for a smooth harmonic function, with
\(\tfrac12\int_{B_1}|H|^2\,dZ\le1\).
We show that one can use the smooth phase
\(b_j=\exp(i\sqrt{g_j}f)\) as a competitor in an inner cube
even though \(T\) was only assumed to vanish on the annulus.

Put \(\alpha_j=j(a_j)-j(b_j)\). On a fixed thin collar
of the cube \(Q_{1/16}\), compactly inside \(\mathcal U\),
there are smooth functions \(\phi_j\) such that
\begin{equation}\label{tworate}
 \|\alpha_j-d\phi_j\|_{L^1}=o(\lambda_j),\qquad
 \|\phi_j\|_{L^1}=o(\sqrt{g_j}).
\end{equation}
On a slightly larger annulus inside \(\mathcal U\), localize
\(d\alpha_j\) with a smooth compact cutoff \(\chi\) equal
to one near the collar and put \(F_j=\chi d\alpha_j\)
on a large flat torus. With \(\mathcal G\) the inverse
Hodge Laplacian on forms with mean zero, zero on constants,
\(\beta_j=d^*\mathcal G F_j\) has \(L^p\) norm
\(o(\lambda_j)\) by the elliptic estimate. On a smaller
annulus surrounding the cube boundary,
\[
 d\alpha_j-d\beta_j=\operatorname{avg}F_j+
              d^*\mathcal G(d\chi\wedge d\alpha_j)
\]
is smooth with each fixed derivative \(o(\lambda_j)\).
Indeed, the kernel in the second term is smooth away from
the support of \(d\chi\). This closed form of degree two has a
primitive of \(C^0\) norm \(o(\lambda_j)\) on a smaller
annulus. For example restrict to an intermediate sphere,
solve there by the inverse Hodge Laplacian since
\(H^2(S^3)=0\), and use the radial homotopy formula for
the remainder. Subtract this primitive and \(\beta_j\)
from \(\alpha_j\). The result is closed on a simply connected
annulus and gives \(d\phi_j\). Choose zero mean there.
Then \(d\phi_j/\sqrt{g_j}\) is bounded in \(L^p\) and
converges weakly to zero. By compactness and Poincar\'e's inequality we get
the second estimate in \eqref{tworate}. The annuli in
this construction can be chosen with inner radii below
\(1/16\) and outer radii above \(1/8\), leaving room for
a fixed cube collar.

Use the translated grid on the boundary of this cube as
in Lemma~\ref{join}, with a translation of size at most
\(\nu\), where \(0<\nu\ll1/16\) is fixed. For each fixed
mesh \(h\) the energies on the faces of dimension \(d\) satisfy
\(A_d\le C_\nu h^{d-3}g_j\) for \(0\le d\le3\).
At the same time one can take
\[
 \sum_e\int_e|\alpha_j-d\phi_j|\,ds=o_h(\lambda_j),\qquad
          \max_{p\ {\rm vertex}}|\phi_j(p)|=o_h(\sqrt{g_j})
\]
by translation averaging. Both moduli tend uniformly to
one on the edges, and the phase increments of
\(a_j\overline b_j\) along each edge differ from the
increments of \(\phi_j\) by \(o_h(\lambda_j)\), using
\(O_h(\eps_j g_j)\) for the current correction.
On each vertical segment above a vertex \(p\), join the
maps by linear modulus interpolation and a phase change
from \(a_j\) to \(b_j\) equal to \(-\phi_j(p)\) up to
a correction of absolute value at most \(\pi\).
The vertical energy summed over this fixed grid is at most
\(C h A_0+o_h(g_j)\). Every edge rectangle now has degree
\(d=o_h(\lambda_j)\). In particular
\[
                  d^2+|d|t_j+1=o_h(g_j).
\]
We emphasize that at this normalization we must also control
the phase increments along the edges. For this reason we use
the longer phase paths at the vertices.

Apply \eqref{sqfill} and the higher dimensional radial
extensions of Lemma~\ref{join}. The total layer energy is
\(C_\nu h g_j+o_h(g_j)\). Place it in the translated cube
as in that lemma, using \(b_j\) on the contracted cube
inside. Let \(j\to\infty\), then \(h\downarrow0\) and
\(\nu\downarrow0\). For a weak limit \(\mu\) of the
energy measures divided by \(g_j\) the result is
\[
                \mu(Q_{1/16})\le\tfrac12\int_{Q_{1/16}}|H|^2\,dZ.
\]
For use on the closed inner ball, apply the same argument
also to cubes with half side length slightly greater than \(1/16\)
and let it decrease to \(1/16\). Thus by subharmonicity,
\[
 \limsup_j \frac{E_{\eps_j}(a_j,B_{1/16})}{g_j}
       \le \tfrac12\int_{B_{1/8}}|H|^2\,dZ
       \le (1/8)^4 <\frac1{4\cdot16^2}.
\]
This contradiction proves the finite test assertion.

If the classification fails, Theorem~\ref{finite} implies
that \(G(R)/\log R\to\infty\). The first condition in
\eqref{alt} holds for all sufficiently large \(k\).
The function \(G\) is nondecreasing by stationarity.
At each index where the second condition fails, \(G\) increases
by a factor greater than four. Since \(G(16^n)\le C n^2\)
by \eqref{lsq}, there are at most \(O_u(1+\log n)\)
such indices. This proves the last assertion.
\end{proof}

There are two consequences. First it suffices that, for
each fixed smooth compactly supported form of degree two \(\eta\)
on \(\mathcal U\), the averages
\[
             \frac1n\sum_{k=1}^n
        \left|\int d j(u_{16^k})\wedge\eta\right|
\]
have finite upper limit. Indeed, any exception
to the classification would require the average of the maximum
over the finite list to tend to infinity, by
Proposition~\ref{tests}. This contradicts the sum of the bounds
for that list. The same argument works if the average of
the potential energies \(16^{-2k}\int_{B_{16^k}}V_1(u)\,dz\)
is bounded. To verify this assertion use the modified phase
form of \eqref{curl} in the unit ball. With \(\eps=1/R\) write
\(j(u_R)=b+k\). On \(K_{u_R}\) we have
\(|d b|\le C/\eps^2\le C V_\eps(u_R)\), and \(d b=0\) elsewhere.
By the Cauchy--Schwarz inequality,
\(\int_{B_1}|k|\,dZ\le C\eps E_\eps(u_R,B_1)\). Testing gives
\[
 \left|\int d j(u_R)\wedge\eta\right|
 \le C_\eta\left(R^{-2}\int_{B_R} V_1(u)\,dz+R^{-1}G(R)\right).
\]

Second, by Proposition~\ref{geom} the condition \(h(R)=o(R)\)
implies the energy bound in Theorem~\ref{finite}. We now replace
this condition by a bound on \(h(R)/R\) with a small fixed constant.

\begin{prop}\label{smallslab}
There is a numerical \(\sigma>0\) such that every global minimizer
in \(\R^4\) with \(h(R)\le\sigma R\) for all sufficiently large \(R\)
satisfies the conclusion of Theorem~\ref{finite}. The planes may
vary with \(R\).
\end{prop}
\begin{proof}
Otherwise take global minimizers \(u_j\) violating the assertion
with \(\sigma_j\downarrow0\). For each one the degree on the
central normal circle of radius \(R/2\) relative to an
optimal plane for \(B_R\) has eventually constant absolute
value \(m_j\). Indeed, use the argument comparing \(R\) and
\(S\in[R,2R]\) in Section~\ref{multi}. The two zeros over
the base points of length \(R/4\) lie within \(C\sigma_jR\)
of the two planes whenever either degree is nonzero. Thus
the rotation is \(O(\sigma_j)\), small enough to preserve
the degree in absolute value. In this construction the normal
radius \(S/2\) can first be decreased to \(R/2\) off the
slab using the plane for \(B_S\).

By Proposition~\ref{tests} choose \(R_j=16^{k_j}\to\infty\).
For \(v_j(Z)=u_j(R_j Z)\) and \(g_j=E_{1/R_j}(v_j,B_1)\)
we may arrange that
\[
 \lambda_j=\frac{g_j}{\log R_j}\ge j(1+m_j),\qquad
 E_{1/R_j}(v_j,B_{1/16})\ge\frac{g_j}{4\cdot16^2}.
\]
Pass to a subsequence on which the planes converge to \(P\).
By \eqref{lsq} and the preceding local estimate,
\[
 \begin{aligned}
 d j(v_j)/\lambda_j&\longrightarrow T
      &&\text{in }W^{-1,p}_{\rm loc}(B_1),\\
 j(v_j)-d\arg v_j&\longrightarrow0
      &&\text{in }L^1_{\rm loc}(B_1\setminus P).
 \end{aligned}
\]
Thus \(T\) is a closed measure form supported on \(P\). In
coordinates \(P=\{y=0\}\), testing closedness on \(y_i\eta\)
gives \(T(dy_i\wedge\eta)=0\) for every test one form \(\eta\).
The associated current is tangential. On the connected 2d
disk, by the constancy theorem \cite[Chapter 6, Theorem 2.34]{Simon}
we have \(T=c[\![P]\!]\) in current notation.

Take \(\phi\in C^\infty_c(D_{1/4})\) of integral one, and radial
\(\chi\in C^\infty_c(D_{1/2})\) equal to one on \(D_{1/3}\).
On \(\spt D\chi\) replace the current of the map by its phase
differential. By Stokes' theorem in the normal variables we have
\[
 |c|=\lim_j\frac{|\langle d j(v_j),\phi(x)\chi(y)\,dx_1\wedge dx_2\rangle|}
                         {\lambda_j}
 \le\limsup_j\frac{2\pi m_j+C R_j^{-1}g_j}{\lambda_j}=0 .
\]
This contradicts \eqref{alt} for the fixed finite list.
\end{proof}

\medskip
\noindent\emph{Directions of the zeros.}
The vorticity estimate can be used with the exact zero set.
For a global minimizer \(u\) in \(\R^4\), let
\[
 K_\infty=\bigcap_{M\ge1}\overline{\{z/|z|:\ |z|\ge M,\ u(z)=0\}}
                                                   \subset S^3.
\]
We use the Hausdorff content \(\Hs^2_\infty\) given by the
infimum of \(\sum_\ell r_\ell^2\) over countable covers by
open balls of radii \(r_\ell\) in the chordal metric.

\begin{prop}\label{angzero}
There is an absolute constant \(c_0>0\) such that every global
minimizer in \(\R^4\) with \(\Hs^2_\infty(K_\infty)<c_0\) has the
classification in Theorem~\ref{finite}. In particular it suffices
that \(K_\infty\) be contained in a countable union of great circles.
The conclusion holds without an energy growth assumption.
\end{prop}

\begin{proof}
Suppose that the classification fails. We will find a family
of translated squares whose boundary curves have unbounded
winding under dilation. Its parameter set will have a positive
lower bound on its volume in \(\R^4\).

By Theorem~\ref{finite} and Propositions~\ref{lsqbound} and~\ref{tests}
there is a sequence \(R_j=16^{k_j}\) with \(k_j\) strictly
increasing such that, writing \(t_j=\log R_j\),
\(g_j=G(R_j)\), \(\lambda_j=g_j/t_j\) and \(a_j=u(R_j\,\cdot)\),
we have
\[
 t_j\ll g_j\ll t_j^2,\qquad
 T_j=d j(a_j)/\lambda_j,\qquad
          \max_\ell\left|\int T_j\wedge\eta_\ell\right|\ge c.
\]
Fix \(1<p<4/3\). By the same compactness used in
Proposition~\ref{tests}, \(T_j\to T\) strongly in
\(W^{-1,p}_{\rm loc}(B_1)\) along a subsequence. Thus \(T\) has
a pairing of absolute value at least \(c\) with one of the
fixed forms. We claim that \(\|T\|_{W^{-1,p}(B_{3/4})}\) is
bounded by an absolute constant. Otherwise, for each \(j\), choose
a sequence whose limit has norm greater than \(2j\). Taking a term
sufficiently far along each sequence, we obtain
\[
 \|T_j\|_{W^{-1,p}(B_{3/4})}>j,\qquad
 t_j>j,\qquad g_j/t_j>j,\qquad g_j/t_j^2<1/j .
\]
This contradicts the same compactness on \(B_1\).

There are smooth forms of degree one \(b_j\) on \(B_{1/2}\) such that
\[
 d b_j=T_j,\qquad b_j\longrightarrow b
       \quad\text{in }L^p(B_{1/2}),\qquad
                 \|b\|_{L^p(B_{1/2})}\le C .
\]
Localize \(T_j\) by a smooth cutoff supported
in \(B_{3/4}\) equal to one near \(\overline B_{5/8}\), and
apply \(d^*\mathcal G\) on the torus as in the proof of
\eqref{tworate}. This gives forms converging in \(L^p\).
The difference between \(T_j\) and their differentials is a
smooth closed form of degree two on \(B_{1/2}\) converging with every
derivative, by separation from the derivative of the cutoff.
Add its primitive from the radial homotopy formula on the ball.
Both operations on the limit are bounded by the preceding
negative Sobolev norm. Since \(B_{1/2}\) is simply connected,
\(j(a_j)/\lambda_j-b_j\) is exact there.

For \(i<k\) let \(S_{ik,h}\) be the oriented square
\([0,h]e_i+[0,h]e_k\), and set
\[
 C_{ik,h}(b)(x)=\int_{\partial(x+S_{ik,h})}b,
                 \qquad x\in B_{1/3},\quad 0<h<1/16 .
\]
This integral makes sense for almost every \(x\).
By translation and Minkowski's inequality its \(L^p(B_{1/3})\)
norm is at most \(4h\|b\|_{L^p(B_{1/2})}\).
For the smooth forms \(b_j\) apply Stokes' theorem and then
pass to the limit. For every smooth \(\phi\) supported in
\(B_{1/4}\) this gives
\[
 h^{-2}\int_{B_{1/3}}\phi(x) C_{ik,h}(b)(x)\,dx
 =\left\langle T_{ik},\,
        h^{-2}\int_0^h\!\int_0^h
              \phi(\,\cdot-se_i-re_k)\,ds\,dr\right\rangle.
\]
Here \(T_{ik}\) is the coefficient of \(dz_i\wedge dz_k\)
in \(T\) before taking its Hodge dual. The averaged test differs
from \(\phi\) by \(O_\phi(h)\) in \(W^{1,p'}\), \(p'=p/(p-1)\).
Take the complementary coefficients of the finite list
\(\eta_\ell\), including the signs in the wedge product.
One pairing with a coefficient of \(T\) has absolute value at
least \(c/6\). Consequently for some fixed sufficiently small
\(h>0\) and some \(i<k\) the function \(w=C_{ik,h}(b)\)
satisfies
\[
             \|w\|_{L^1(B_{1/3})}\ge c_1,\qquad
             \|w\|_{L^p(B_{1/3})}\le C .
\]
All constants are independent of \(u\). For
\(A=\{x\in B_{1/3}\colon |w(x)|>c_2\}\), H\"older's inequality gives
\[
 c_1\le c_2|B_{1/3}|+C|A|^{1-1/p}
 \quad\Longrightarrow\quad
 |A|\ge c_3>0\qquad(2c_2|B_{1/3}|\le c_1).
\]
Pass to a subsequence with \(C_{ik,h}(b_j)\to w\) a.e.
For \(\Gamma_x=\partial(x+S_{ik,h})\), translation averaging gives
\[
 \int_{B_{1/3}}\int_{\Gamma_x}
       \big(|\partial_\tau a_j|^2+V_{1/R_j}(a_j)\big)
                  \,dl\,dx\le C h g_j .
\]
Let \(I_j(x)\) denote the inner integral. Then
\[
 \sum_j|\{x\in B_{1/3}\colon I_j(x)>R_j^{1/2}\}|
 \le Ch\sum_j g_j R_j^{-1/2}<\infty .
\]
For a.e. \(x\) and all large \(j\), \(I_j(x)\le R_j^{1/2}\).
The potential bound implies \(\max_{\Gamma_x}|a_j|>3/4\), while
\[
 \min_{\Gamma_x}|a_j|\le1/2
 \quad\Longrightarrow\quad
 I_j(x)\ge R_j\int_{1/2}^{3/4}(1-s^2)\,ds>R_j^{1/2}.
\]
Hence \(|a_j|\ge1/2\) on \(\Gamma_x\). By the inequality of Cauchy
and Schwarz,
\[
 \int_{\Gamma_x}|j(a_j)-d\arg a_j|\,dl
        \le C R_j^{-1}I_j(x)\le C R_j^{-1/2},
\]
where forms of degree one on the left are restricted to the tangent.
By exactness it follows for almost every \(x\) that
\[
      \frac{2\pi}{\lambda_j}\deg(a_j,\Gamma_x)
                       \longrightarrow w(x).
\]
Hence \(\sup_j|\deg(a_j,\Gamma_x)|=\infty\) for a.e. \(x\in A\).
For a.e. such \(x\), \(0\notin\Gamma_x\). By compactness,
\[
 \{Z/|Z|\colon Z\in\Gamma_x\}\cap K_\infty=\varnothing
 \quad\Longrightarrow\quad
 \inf_{Z\in\Gamma_x}|u(sZ)|>0\quad\text{for every sufficiently large }s .
\]
Homotopy in \(s\) would make the degrees eventually constant. Thus
for any cover \(K_\infty\subset\bigcup_\ell B_{r_\ell}(\omega_\ell)\),
\(r_\ell\le1\), up to a null set,
\[
 A\subset\bigcup_\ell\{x\colon\dist(x,[0,1]\omega_\ell-\partial S_{ik,h})\le r_\ell\}.
\]
Each difference set consists of four Lipschitz images of rectangles
and is covered by \(Cr_\ell^{-2}\) balls of radius \(Cr_\ell\). Hence
\[
 c_3\le |A|\le C\sum_\ell r_\ell^{-2}r_\ell^4
 = C\sum_\ell r_\ell^2,\qquad \Hs^2_\infty(K_\infty)\ge c_0 .
\]
A radius larger than one already gives the required bound.
\end{proof}

\medskip
Does every global minimizer in \(\R^4\) satisfy
\(\liminf_{R\to\infty}G(R)/\log R<\infty\)?
Any minimizer outside the two classes of Theorem~\ref{finite} satisfies
\[
 \frac{G(R)}{\log R}\longrightarrow\infty,\qquad
 \frac{G(R)}{\log^2 R}\longrightarrow0 .
\]
Moreover, by Propositions~\ref{smallslab} and~\ref{angzero},
\[
 \limsup_{R\to\infty}\frac{h(R)}{R}\ge\sigma,\qquad
 \Hs^2_\infty(K_\infty)\ge c_0 .
\]

At the radii selected in Proposition~\ref{tests}, with \(t=\log R\),
we have
\[
 \frac{j(u_R)}{\sqrt{G(R)}}\weak\alpha\ \Longrightarrow\ d\alpha=0,
 \qquad
 \max_l\left|\frac{t}{G(R)}\int d j(u_R)\wedge\eta_l\right|\ge c .
\]
The argument by opposite translations controls the first
normalization at scale \(t^2\). In the range \(t\ll G(R)\ll t^2\)
we still lack a bound on the second normalization.

\section{A global minimizer in dimension eight}\label{detsec}
\rh{The determinant cone in dimension eight}

Let us turn to the construction in dimension eight. In the coordinates
\eqref{matrix} we first construct a solution \(\Psi\) vanishing on
\(\Vc\). We then estimate the energy of perturbations outside a
ball and minimize with trace \(\Psi\) on expanding balls to prove
Theorem~\ref{eight}. The only
earlier results we use are those of Section~\ref{prelim}.

\subsection{The determinant cone and the auxiliary solution}\label{exterior}

Write \(t\ge s\ge0\) for the singular values of \(X\). For
\(t>s>0\) use
\begin{equation}\label{sv}
 X=P\begin{pmatrix}t e^{i\psi}&0\\0&s e^{i\theta}\end{pmatrix}Q^T,
                    \qquad P,Q\in\SU(2).
\end{equation}
Observe that varying \(\theta\) traces a circle in the complex
normal line at the nearest matrix of rank one. For \(t>s\) its
center is unique and independent of the frame. The determinant
has phase \(\psi+\theta\). The exceptional sets have measure zero.
For \(B\) containing the compact support of \(w\) in its interior
let
\[
 \Delta_\Psi(w)=E(\Psi+w,B)-E(\Psi,B),\qquad
 \Psi\cdot w=\operatorname{Re}(\overline\Psi w).
\]

The maps used in Section~\ref{exhaust} have modulus at most one.
It therefore suffices to begin with \(|w|\le2\).

\begin{prop}\label{ext8}
There are \(c>0,\ R_0>0\) and a smooth solution
\(\Psi=f(t,s)e^{i(\psi+\theta)}\) with \(0<f<1\) for \(s>0\)
and \(\Psi^{-1}(0)=\Vc\), such that
\begin{equation}\label{outer}
           2\Delta_\Psi(w)\ge c\int_{\R^8}\frac{|w|^2}{|X|^2}\,dX
\end{equation}
for every compactly supported \(H^1\) perturbation in
\(\R^8\setminus\overline B_{R_0}\) with \(|w|\le2\).
\end{prop}

For any compact variation of finite energy in this exterior,
we project onto the closed unit disk by \(\Pi\) and obtain
\[
 |\Pi(\Psi+w)-\Psi|\le2,\qquad
 \Delta_\Psi(w)\ge\Delta_\Psi(\Pi(\Psi+w)-\Psi)\ge0.
\]
We prove \eqref{outer} using Proposition~\ref{plane}.
Proposition~\ref{bestext} determines the optimal asymptotic constant.

We will need a lower bound for the angular energy of arbitrary
perturbations. All angular integrals use the probability measure
\(d\mu\) consisting of normalized Haar measure on the two copies
of \(\SU(2)\) and normalized Lebesgue measure on the two circles.
Set
\[
 d=t^2-s^2,\qquad J=tsd^2,\qquad h=s^{-2}+t^{-2},\qquad
 \mathcal W=\{(t,s):0<s<t\}.
\]
The integral of a function on matrix space is its integral in
\eqref{sv} against \(4\pi^4 J\,dt\,ds\,d\mu\).

Here are the metric calculation and the angular estimate together.
For each fixed \(t,s,P,Q\) let \(w_{k\ell}\) be the component of
frequency \(k\) in \(\theta\) and \(\ell\) in \(\psi\), including
the exponential factors. The operators \(\partial_t,\partial_s\)
are orthonormal and perpendicular to the angular directions.
\begin{lemma}\label{ang}
For each \(t>s>0\), the angular part of the Euclidean gradient
satisfies
\begin{equation}\label{four}
 \int |\nabla_{\rm ang}w|^2\,d\mu\ \ge\
 \sum_{k,\ell\in\Z}\left(\frac{k^2}{s^2}+\frac{\ell^2}{t^2}
                    +\frac{4|k-\ell|}{(t+s)^2}\right)
                    \int |w_{k\ell}|^2\,d\mu .
\end{equation}
For a function of \(t,s,\psi+\theta\) independent of \(P,Q\),
the angular integrand is \(h|\partial_\theta w|^2\).
\end{lemma}

\begin{proof}
At fixed \(P,Q\) the angular coordinate derivatives have lengths
\(t,s\) and are orthogonal. Vary the two frames by right
multiplication with infinitesimal matrices
\[
               M(a)=\begin{pmatrix}0&-\bar a\\a&0\end{pmatrix},
                   \qquad M(b),\quad a,b\in\C .
\]
In the moving frame the entries outside the diagonal of the variation are
\[
       -s e^{i\theta}\bar a+t e^{i\psi} b,\qquad
        t e^{i\psi}a-s e^{i\theta}\bar b .
\]
This real linear map has singular values \(t+s,t-s\), each
twice. The remaining diagonal frame variations only change the
two angular coordinates. Thus the angular volume factor is
\(ts(t^2-s^2)^2\) times a constant, by invariance of Haar measure.
Equivalently one can first take the frames modulo their diagonal
circles and then integrate the two phases. The factor in the
volume formula follows from \(|S^7|=\pi^4/3\) and
\(\int_0^{\pi/4}\cos v\sin v\cos^2(2v)\,dv=1/12\), using
\(t=r\cos v,\ s=r\sin v\).

For each frame the derivatives \(X_1,X_2\) generated by \(M(1),M(i)\)
are skew adjoint for Haar measure and
\([X_1,X_2]\) is twice the generator of the diagonal circle,
up to sign. On \(w_{k\ell}\) this generator acts by \(i(\ell-k)\),
since a diagonal change of frame adds its parameter to \(\psi\)
and subtracts it from \(\theta\). Expanding
\(\|(X_1\pm iX_2)w_{k\ell}\|_2^2\ge0\), we obtain
\[
 \|X_1 w_{k\ell}\|_2^2+\|X_2 w_{k\ell}\|_2^2
                      \ge 2|\ell-k|\,\|w_{k\ell}\|_2^2.
\]
The inverse metric in the four variables outside the diagonal is bounded
below by \((t+s)^{-2}\) times the identity. Note that the four
derivatives commute with Fourier projection in the two phase variables.
Summing the two frame bounds and adding the two angle
derivatives proves the lemma.
\end{proof}

For scalar functions of the two radii put
\[
 \mathcal L=\frac1J\partial_t(J\partial_t)+\frac1J\partial_s(J\partial_s)
   =\partial_{tt}+\partial_{ss}
      +\left(\frac1t+\frac{4t}{d}\right)\partial_t
      +\left(\frac1s-\frac{4s}{d}\right)\partial_s .
\]
We construct a solution of
\begin{equation}\label{profile}
                 -\mathcal L f+hf=(1-f^2)f .
\end{equation}
Recall that the radial profile \(F\) of the 2d vortex satisfies
\[
       -F''-s^{-1}F'+s^{-2}F=(1-F^2)F .
\]
By \cite[Lemma A.1]{GPS} we have
\(F(s)=c_0s+O(s^3)\), \(c_0>0\), at the origin, and at infinity
\begin{equation}\label{asy}
 F=1-\frac1{2s^2}+O(s^{-4}),\qquad
 F'=s^{-3}+O(s^{-5}),\qquad F''=-3s^{-4}+O(s^{-6}).
\end{equation}

A subsolution and a supersolution on \(\mathcal W\) are
\[
 f_0(t,s)=\frac{ts}{\sqrt{(t^2+B)(s^2+B)}},
                 \qquad F(s),
\]
for a sufficiently large absolute \(B\). Indeed, for
\(p=t^2+B,\ q=s^2+B\),
\[
 \frac{(-\mathcal L+h)f_0}{f_0}
   =\frac{t^2+4B}{p^2}+\frac{s^2+4B}{q^2}+\frac{4B}{pq}
   \le 6(p^{-1}+q^{-1}),
 \qquad 1-f_0^2\ge \tfrac B2(p^{-1}+q^{-1}).
\]
Take \(B\ge12\), increasing it to have \(s/\sqrt{s^2+B}\le F(s)\)
by \eqref{asy} and the expansion at zero.
The residual of \(F\) in \eqref{profile} is
\(F/t^2+4sF'/d>0\).

On bounded smooth subdomains exhausting \(\mathcal W\), prescribe
\(f_0\) on the boundary. Iteration of \(-\mathcal L+h+2\) with right hand
side \(3f-f^3\), starting at \(f_0\), is increasing and bounded by
\(F\) by the maximum principle. Taking the iteration limit and
then a diagonal subsequence gives a solution with
\begin{equation}\label{bound}
                       f_0\le f\le F(s).
\end{equation}
By the metric formula we have
\[
 -\Delta\Psi=\e^{i(\psi+\theta)}(-\mathcal L f+hf)
              =(1-|\Psi|^2)\Psi
              \qquad\text{on }\{t>s>0\}.
\]
The sets \(\{t>s=0\},\ \{t=s>0\},\ \{0\}\) have real codimensions
\(2,3,8\), respectively. On a fixed ball choose cutoffs
\(\eta_j\to1\) off these sets, vanishing near them, with
\(\|D\eta_j\|_2\to0\). Use a distance cutoff at the origin first,
then logarithmic cutoffs for the first set and distance cutoffs
for the second. For any smooth compact cutoff \(\chi\) in the ball,
we test against \((\chi\eta_j)^2\Psi\) and obtain
\[
 \int (\chi\eta_j)^2|D\Psi|^2\,dX
 \le C\int \big((\chi\eta_j)^2+|D(\chi\eta_j)|^2\big)\,dX\le C_\chi .
\]
Hence \(\Psi\in H^1_{\rm loc}\). Letting \(j\to\infty\) in the tests
\(\eta_j\varphi\) extends the equation to \(\R^8\). Elliptic regularity and
\eqref{bound} imply
\[
 \Psi\in C^\infty,\ |\Psi|<1,\ \Psi^{-1}(0)=\Vc.
\]

By the equation for \(\Psi\) we have
\begin{equation}\label{gap}
 2\Delta_\Psi(w)=
 \int \left(|\nabla w|^2-(1-f^2)|w|^2
                         +\tfrac12(2\Psi\cdot w+|w|^2)^2\right)\,dX .
\end{equation}

In distributions,
\[
 e(\Psi)=\tfrac14\Delta |\Psi|^2+
            \tfrac12 f^2(1-f^2)+\tfrac14(1-f^2)^2 .
\]
The Laplacian term contributes \(O_\varphi(R^6)\) against
\(\varphi(X/R)\) for fixed \(\varphi\in C_c^\infty\).
Proposition~\ref{prof8} below gives
\begin{equation}\label{rough}
                0\le F(s)^2-f(t,s)^2\le C/t^2
                         \quad (t\ge T_0).
\end{equation}
By \eqref{asy}, the remaining two terms together equal
\(\tfrac12 s^{-2}+O(s^{-4}+t^{-2})\) for \(s\ge1,\ t\ge T_0\).
The errors and the region \(s\le1\) have integral \(O_\varphi(R^6)\)
on the scaled support, using \(J\le t^5s\).
In the leading integral replace \((1-s^2/t^2)^2\) by one
and \(\varphi(X/R)\) by its value at \(s=0\). The errors have
the same bound by integration of \((s/t)^2+s/R\) against \(ds/s\)
up to \(t=O(R)\). Thus
\[
 \int\varphi(X/R)e(\Psi)\,dX
 =2\pi^4\int_1^\infty t^5\log t
       \int\varphi\big((t/R)P\,{\rm diag}(e^{i\psi},0)Q^T\big)
                     \,d\mu\,dt+O_\varphi(R^6).
\]
The area element of the cone is \(2\pi^3 t^5\,dt\) times the
invariant probability measure on its link. Indeed, the normal
disk element is \(2\pi s\,ds\) with normalized angle, and
\(4\pi^4J/(2\pi s)\to 2\pi^3t^5\). This proves the measure
convergence in \eqref{lim} for \(\Psi\). The unit sphere has zero limit
measure and \(\Hs^6(\Vc\cap B_1)=\pi^3/3\), which proves the
energy assertion.

For \eqref{outer} we need the coefficient in \eqref{rough}
to approach one for large \(s\), uniformly up to \(s=t\).

\begin{prop}\label{prof8}
There are absolute \(C,T_0\) for which \eqref{rough} holds.
For each \(\eta>0\) there is \(S_\eta\) such that
\begin{equation}\label{est8}
      0\le F(s)^2-f(t,s)^2\le (1+\eta)t^{-2}
                                \qquad (t\ge s\ge S_\eta).
\end{equation}
\end{prop}

\begin{proof}
Let \(v=F-f\) and
\[
 L=-\mathcal L+h-1+f^2+fF+F^2,\qquad
 L_s=-\partial_{ss}-s^{-1}\partial_s+s^{-2}-1+f^2+fF+F^2 .
\]
Then
\begin{equation}\label{vlin}
                Lv=F/t^2+4sF'/d,\qquad
                Lf=(fF+F^2)f>0.
\end{equation}
For \(t\ge1\), \eqref{bound} gives \(f\ge c F\) with absolute
\(c>0\). Put \(G=F+\lambda s F'\) with \(\lambda>0\) small.
The identities
\[
 L_s F=(f^2+fF)F,\qquad
 L_s(sF')=2(1-F^2)F-(2F^2-f^2-fF)sF'
\]
follow from the 2d equation and its derivative under dilation.
Since \(sF'/F\) is bounded, choosing \(\lambda\) small gives
\(L_sG\ge c_1 F\) uniformly. Indeed, the negative part in the
second identity is bounded by \(C F^3\), and the positive terms
control \(F^3+(1-F^2)F\) with a positive coefficient.
For this fixed \(\lambda\), monotonicity of \(F\) and \eqref{asy}
imply \(F(s)\le G(s)\le C F(s)\) and \(s|G'(s)|\le C F(s)\)
for every \(s>0\), uniformly in \(t\ge1\).
For a small fixed \(\delta>0\) set \(G_1=G/(1+\delta s^2)\).
The product rule gives
\[
               L_s G_1\ge \frac{c_1 F}{2(1+\delta s^2)} .
\]
In fact the absolute error from differentiating the factor is
at most \(C\delta F/(1+\delta s^2)\), by the bounds on \(G,G'\).

Fix \(0<\eta<1\) and put \(a=1/2+\eta/4\).
By \eqref{bound} and \eqref{asy},
\(L_sG/F\to2\) uniformly in \(t\ge s\) as \(s\to\infty\).
For any fixed \(M_0>0\) we may therefore choose \(M\) so large
that \(H=aG+M G_1\) satisfies, for all \(t\ge1\) in the wedge,
\begin{equation}\label{Hbound}
              L_s H\ge (1+\eta/4)F+M_0 F/(1+s^2).
\end{equation}
For large \(s\), observe that \(a L_sG\ge(1+\eta/4)F\).
On the remaining bounded interval we increase \(M\).
We have \(H\to a\), \(sH'\to0\) as \(s\to\infty\).
For any real \(p\) and function \(K(s)\),
\begin{equation}\label{prod}
 t^p L(t^{-p}K)=L_s K+(1-p^2)t^{-2}K+
                                      4(pK+sK')/d .
\end{equation}

To prove \(L(t^{-2}H)\ge Lv\), choose \(\sigma<1\) close
enough to one that \(\sigma^{-2}<1+\eta/2\). Since \(s^3 F'\to1\),
\(2H+sH'\to1+\eta/2\), and \(sF'\le CF/(1+s^2)\), the term
containing \(d^{-1}\) in \(t^2(Lv-L(t^{-2}H))\) satisfies
\[
 \frac4d(t^2sF'-2H-sH')\le
 \begin{cases}
 0 & \sigma t\le s<t,\\
 C_\eta F/(1+s^2)+C_HF/t^2 & s<\sigma t
 \end{cases}
\]
for large \(t\). The constant \(C_\eta\) is independent of \(M\).
In \eqref{Hbound} choose \(M_0>C_\eta\), then \(M\), then
\(T\) large enough to absorb \(C_HF/t^2\) for \(t\ge T\).

By \eqref{prod}, \(L(t^{-3}G)\ge0\) for \(t\ge T\), increasing
\(T\) if necessary. Indeed, \(3G+sG'>0\) for large \(s\), and
on bounded intervals the error is at most \(C F/t^2\).
Choose \(M_1\) so that \(t^{-2}H+M_1t^{-3}G\ge v\) on \(t=T\).
By \eqref{prod} with \(p=0\) and
\(G'=(1-2\lambda)s^{-3}+O(s^{-5})>0\) for large \(s\),
\(LG\ge c_2 F\) for \(t\ge T\), after increasing \(T\).
Hence
\[
 L((t^2+s^2)G)=(t^2+s^2)LG-16G-4sG'>0 .
\]
For \(\epsilon>0\), let
\[
 P=(v-t^{-2}H-M_1t^{-3}G-\epsilon(t^2+s^2)G)_+.
\]
Since \(v\le F\le G\), \(P=0\) for large \(t\).
At the two edges we have \(P=O(s)\) as \(s\to0\) and
\(J=O((t-s)^2)\) as \(s\to t\) on this bounded range.
Smoothness in a fixed frame bounds the derivatives, so we may
use cutoffs at both edges. Testing with \(JP\) and using
\eqref{vlin} on \(\mathcal W\cap\{t>T\}\), we obtain
\[
 0\ge\int J\left(f^2|\nabla(P/f)|^2+(fF+F^2)P^2\right)\,dt\,ds
 \ge0 .
\]
Thus \(P=0\). Letting \(\epsilon\downarrow0\) gives
\[
                0\le F-f\le t^{-2}H+M_1 t^{-3}G .
\]
This proves \eqref{rough} with a fixed \(\eta\), and
\eqref{est8} follows since \(F+f\le2\) and \(2a=1+\eta/2\).
\end{proof}

\subsection{The 2d estimate on normal slices}\label{pl8}

For \(v=U+w\), \(w\in H^1(\R^2)\), the renormalized energy
\(W\) of Section~\ref{prelim} is given by
\begin{equation}\label{W}
 2W(v)=\int_{\R^2}\left(|Dw|^2-(1-|U|^2)|w|^2+
                              \tfrac12(|v|^2-|U|^2)^2\right)\,dy.
\end{equation}
This follows by approximation or integration by parts. In the latter
argument the boundary term tends to zero along suitable circles
since \(w\in H^1\) and \(F'=O(r^{-3})\).
Recall that \(W\ge0\), with equality exactly on the orbit
of \(U\). To apply the local coercivity estimate
\eqref{orb}, we first show that almost minimizing maps
approach this orbit even if the size of the support of
the perturbation tends to infinity.

\begin{lemma}\label{compact}
Suppose \(v_j-U\) has compact support and belongs to \(H^1\),
\(|v_j|\le3\), and \(W(v_j)\to0\). Then \(d_U(v_j)\to0\).
In particular, for large \(j\) there exist \(b_j\in\R^2\) and
\(|\gamma_j|=1\) such that
\begin{equation}\label{dist8}
 \|v_j(\cdot+b_j)-\gamma_j U\|_{\mathcal H}^2
  +\||v_j(\cdot+b_j)|^2-|U|^2\|_2^2\le C W(v_j).
\end{equation}
\end{lemma}

\begin{proof}
Let \(\mathcal F_j(y)=W(y)+\|y-v_j\|_2^2\) on \(U+H^1\).
By \eqref{W} and Sobolev embedding, \(\mathcal F_j\) is
continuous. Its second variation satisfies
\[
 \mathcal F_j''(y)[h,h]
 =\int_{\R^2}\big(|Dh|^2+(1+|y|^2)|h|^2+2(y\cdot h)^2\big)\,dy
 \ge\|h\|_{H^1}^2 .
\]
Thus \(\mathcal F_j\) is coercive and strictly convex. Projection
onto \(\overline D_3\) decreases each term on compact perturbations
since \(|v_j|\le3\), and approximation extends this to \(U+H^1\).
The unique minimizer \(y_j\) satisfies
\[
 \begin{gathered}
 |y_j|\le3,\qquad 0\le W(y_j)\le\mathcal F_j(v_j)=W(v_j),\qquad
 \|y_j-v_j\|_{H^1}^2\le2W(v_j),\\
 -\Delta y_j=(1-|y_j|^2)y_j-2(y_j-v_j).
 \end{gathered}
\]
For \(0<\alpha<1\), interior estimates and \(y_j-U\in L^2\) imply
\[
 \sup_{j,p}\|y_j\|_{C^{1,\alpha}(B_1(p))}\le C_\alpha,\qquad
 \lim_{|x|\to\infty}(y_j-U)(x)=0\quad\text{for each }j .
\]
Thus \(\deg(y_j,\partial B_R)=1\) for \(R\) large depending on \(j\),
and \(y_j^{-1}(0)\ne\varnothing\). For arbitrary \(p_j\), let
\(Y_j=y_j(\cdot+p_j)\to Y\) in \(C^1_{\rm loc}\) along a subsequence.
For \(\zeta\in C_c^\infty(B)\) on any disk \(B\),
\[
 E(Y_j,B)-E(Y_j+\zeta,B)\le W(y_j)\longrightarrow0 .
\]
By the 2d classification \cite{Mir,Sand},
\(Y=\lambda,\lambda \tau_c U\) or \(\lambda\overline{\tau_c U}\), \(|\lambda|=1\).

We need a uniform bound, at arbitrary centers \(p\),
\begin{equation}\label{cost8}
            E(y_j,B_R(p))\le\pi\log R+C\qquad (R\ge2).
\end{equation}
For fixed \(j,p\), translation invariance \cite[Proposition 1]{GPS}
implies
\[
 E(y_j,B_R(p))-\pi\log R\longrightarrow\gamma+W(y_j).
\]
If the difference exceeds a large constant \(M\), take the last
radius \(R\) where it equals \(M\). The gradient bound implies
\(R\to\infty\) as \(M\to\infty\). At this radius,
\[
 \int_{\partial B_R(p)}e(y_j)\,ds\le\pi/R,\qquad
 \|1-|y_j|^2\|_\infty\le C R^{-1/2}
               \quad\text{on }\partial B_R(p).
\]
The second bound follows by Sobolev embedding in arclength.
For \(y_j=\rho\e^{i(k\theta+\gamma_0+\phi)}\) on the circle,
with \(\int_0^{2\pi}\phi\,d\theta=0\), we obtain
\[
  k^2\le (\min\rho)^{-2}=1+O(R^{-1/2}),\qquad
  \|\phi\|_{H^1(S^1)}\le C .
\]
Thus \(|k|\le1\). Interpolate \(\rho\) to one over width one and
\(\phi\) to zero on \(R/2<r<R-1\). The circle bounds and
Poincar\'e's inequality give energy \(O(1)\) on these annuli.
The constant map for \(k=0\) or
\(\min(r,1)\e^{i(k\theta+\gamma_0)}\) for \(|k|=1\) fills
the inner disk. Thus
\[
             \pi\log R+M\le\pi\log R+C+W(y_j),
\]
a contradiction for large \(M\).

Let \(Z_j^0=y_j^{-1}(0)\). Around any \(p_j\in Z_j^0\)
a subsequence of \(y_j(p_j+\cdot)\) converges in \(C^1_{\rm loc}\)
to a vortex with one simple zero at the origin. Local injectivity
and convergence on compact annuli imply
\[
 \ell_j:=\inf_{p\ne q\in Z_j^0}|p-q|\to\infty,\qquad
 |y_j|\ge9/10\quad\text{if }\dist(\cdot,Z_j^0)\ge D_0
\]
for fixed \(D_0\) and large \(j\). Indeed, if
\(\dist(p_j,Z_j^0)\to\infty\) and \(|y_j(p_j)|<9/10\), then
\[
 |Y(0)|\le9/10
 \quad\Longrightarrow\quad
 |\deg(Y,\partial B_R)|=1
 \quad\Longrightarrow\quad
 Z_j^0\cap B_R(p_j)\ne\varnothing
\]
for some fixed \(R\) and all large \(j\), a contradiction.

If \(p,q\) realize a finite \(\ell_j\), both annuli with radii
\(D_0,\ell_j/3\) have degree of absolute value one and lie in
\(B_{2\ell_j}(p)\). By \eqref{cost8},
\[
 2\pi(9/10)^2\log\frac{\ell_j}{3D_0}
 \le E(y_j,B_{2\ell_j}(p))\le\pi\log(2\ell_j)+C ,
\]
which is impossible. Thus the zero is unique and its degree
is positive by the behavior at infinity. Translate it to zero
and multiply by a constant phase. Along a subsequence,
\(y_j\to U\) in \(C^1_{\rm loc}\).
For \(r>D\ge D_0\), write \(y_j=\rho\e^{i(\theta+\phi)}\) with
a real lift. On \(A=\{D<r<R\}\) we have
\[
 \begin{gathered}
 \int_A\nabla\theta\cdot\nabla\phi\,dy=0,\\
 e(y_j)-\frac1{2r^2}
 =\frac{|\nabla\rho|^2+\rho^2|\nabla\phi|^2}{2}
 +\frac{(1-\rho^2)^2}{4}
 +\rho^2\nabla\theta\cdot\nabla\phi+\frac{\rho^2-1}{2r^2},\\
 |(\rho^2-1)\nabla\theta\cdot\nabla\phi|
 +\frac{|\rho^2-1|}{2r^2}
 \le\tfrac18(1-\rho^2)^2+C r^{-2}|\nabla\phi|^2+C r^{-4}.
 \end{gathered}
\]
Take \(D\) large and let \(R\to\infty\). By \eqref{asy} we get
\[
 c\int_{r>D}\big(|\nabla\rho|^2+|\nabla\phi|^2+(1-\rho^2)^2\big)\,dy
 \le W(y_j)-\int_{r<D}\big(e(y_j)-e(U)\big)\,dy+C/D^2 .
\]
Since \(y_j\overline U=\rho F\e^{i\phi}\) and \(1-F^2\le C/r^2\),
\[
 \begin{aligned}
 \limsup_j\int_{r>D}\big(&|D((y_j-U)\overline U)|^2+
 (1-F^2)|D(y_j-U)|^2+(\rho^2-F^2)^2\big)\,dy\\
 &\le C\limsup_j\left(W(y_j)-\int_{r<D}(e(y_j)-e(U))\,dy\right)
       +C/D^2=C/D^2 .
 \end{aligned}
\]
Since \(\|v_j-y_j\|_{H^1}=o(1)\) also after the same translations
and rotations, local convergence implies
\[
 \limsup_j d_U(v_j)^2\le C/D^2\longrightarrow0 .
\]
The argument applies to every subsequence. Now use \eqref{orb}
and, when \(W=0\), \cite[Proposition 2]{GPS}.
\end{proof}

We need an estimate with its leading constant when the potential
coefficient is less than one on a bounded part of a slice.
For \(T>0\), \(y\in\R^2\) and \(r=|y|\), recall that
\(U_T(y)=U(Ty)=F(Tr)y/r\). For a compactly supported perturbation
\(w\), put \(v=U_T+w\), \(\eta=|v|^2-|U_T|^2\) and
\[
 \mathcal D_T(w)=2W(v(\cdot/T))
       =\int_{\R^2}\big(|Dw|^2-A_T |w|^2+T^2\eta^2/2\big)\,dy,
             \qquad A_T=T^2(1-F(Tr)^2).
\]
For every \(\epsilon>0\),
\begin{equation}\label{pot}
        \frac{T^2}{2}\int\eta^2\,dy\le(1+\epsilon)\mathcal D_T(w)
                                             +C_\epsilon .
\end{equation}
Indeed, if \(Y=v(\cdot/T)\) and \(0<\lambda<1\), then
\[
 0\le W(Y(\cdot/\lambda))
   =W(Y)-\pi\log\lambda
              -\tfrac{1-\lambda^2}{4}\int(1-|Y|^2)^2\,dy .
\]
The equality follows by a change of variables on expanding disks.
The dilated vortex differs from \(U\) in \(H^1\) by \eqref{asy}.
Choose \(\lambda\) small and use the squared triangle inequality
with a small error and \(\int(1-|U|^2)^2\,dy<\infty\).

\medskip
\noindent\emph{Reduction to normal slices.}
Write \(z=s^2/t^2\). On \(\Omega_+=\{z\ge3/4\}\), by
\eqref{est8} and \eqref{asy}, \(|X|^2(1-f^2)\le5\) for large \(|X|\).
The radial Hardy inequality on each ray gives, for exterior perturbations,
\[
 \int_{\Omega_+}\big(|\nabla w|^2-(1-f^2)|w|^2\big)\,dX
 \ge (9-5)\int_{\Omega_+}\frac{|w|^2}{|X|^2}\,dX .
\]

For \(z<3/4\) we integrate over curves \(T=t\Phi(z)\)
in the plane of \((t,s)\), attaching the circle in \(\theta\)
to each curve. The aim is to keep at least the full 2d
Dirichlet integral on each resulting surface. To see the
restriction this imposes, the coarea formula gives the weight
\(K=t(t^2-s^2)^2/(T^5|\nabla_{t,s}T|)\) after removing
the surface element and \(T^5\,dT\). If \(\Phi\) is smooth
near zero with \(\Phi(z)=1-bz+O(z^2)\), then
\[
 |\nabla_{t,s}T|=1+(b+2b^2)z+O(z^2),\qquad
 K=1-2(b-1)^2z+O(z^2).
\]
Thus \(K\ge1\) requires \(b=1\). We take the following
choice, which also gives a strict Hardy inequality at the
other end of the curve,
\[
 T=t(1-4z/3)^{3/4},\qquad
 N=(1+16z/3+4z^2/9)^{1/2}.
\]
We have
\[
 (T_t,T_s)=(1-4z/3)^{-1/4}(1+2z/3,-2\sqrt z).
\]
On a level curve \(s\) runs from zero to infinity, and its
arclength element is \(A\,ds\), with \(A=N/(1+2z/3)\).
Use the conformal radius \(r\) for the metric
\(A^2ds^2+s^2d\theta^2\), given by
\[
       d\log r=A\,d\log s\quad(T\text{ fixed}),\qquad
                       r/(s/T)\to1\quad(s/T\to0).
\]
Indeed, \(s/T=\sqrt z(1-4z/3)^{-3/4}\), and \(A=1+O(z)\)
at zero. Hence \(z\) is a function of \(r\) alone. Put
\begin{equation}\label{weights}
 K=\frac{t(t^2-s^2)^2}{T^5|\nabla_{t,s}T|}
   =\frac{(1-z)^2}{(1-4z/3)^{7/2}N},\qquad
 \beta=\frac{s^2}{T^2r^2},\qquad M=\frac{z}{r^2}.
\end{equation}
Note that the weights in \eqref{weights} depend only on \(r\). They satisfy
\begin{align}
 &K>1\quad(r>0),\qquad K=1+O(r^4),\quad
             \beta=1+O(r^2),\quad M=1+O(r^2)\quad (r\to0),\label{zero}\\
 &\lim_{r\to\infty}\frac{r K'}K
       =p=\frac{14/3}{\sqrt{7/3}},\qquad
     \lim_{r\to\infty}K\beta=\infty,\qquad
                          \inf_{r>0}K\beta>0 .\label{tail8}
\end{align}
To check \(K>1\), the logarithmic derivative in \(z\) is
\[
 -\frac2{1-z}+\frac{14/3}{1-4z/3}
       -\frac{8/3+4z/9}{1+16z/3+4z^2/9}.
\]
The sum of the first two terms increases from \(8/3\) and
the last fraction decreases from \(8/3\). For \eqref{tail8}
divide the logarithmic derivative of \(K\) in \(s/T\) by
\(A\to\sqrt{7/3}\). The logarithmic slope of \(K\beta\)
at infinity is \(p+2/\sqrt{7/3}-2>0\).

Let \(w\) now denote a complex function on one such plane, with
Fourier components \(w_k\) in \(\theta\), including their exponential
factors. In the application we take the original perturbation in
\eqref{sv} times \(e^{-i\psi}\), fixing \(T,P,Q,\psi\). Put
\[
 \xi=e^{i\theta},\qquad
 m_k=|k|+2{\bf1}_{\{k=2,\ s\le t/8\}},\qquad
 a_T=T^2\beta(1-f^2),\qquad
 \eta_f=|w|^2+2f\,\xi\cdot w .
\]
In expressions on the plane \(f=f(t,s)\) is evaluated along the
chosen level curve. The functional to be estimated is
\begin{equation}\label{func}
 G_T(w)=\int_{\R^2}K\left(|Dw|^2-a_T |w|^2+
            M\sum_{k\in\Z}m_k |w_k|^2+\frac{T^2\beta}{2}\eta_f^2\right)\,dy .
\end{equation}
Put \(c=4t^2/(t+s)^2\). Since \(c\ge1\), for \(k,\ell\in\Z\)
\[
 \ell^2+c|k-\ell|\ge|\ell|+|k-\ell|\ge |k| .
\]
If \(k=2\) and \(s\le t/8\), then
\[
 c\ge256/81>3,\qquad
 \ell^2+c|2-\ell|\ge\min\{2c,1+c,4\}=4 .
\]
Thus the left side of the first inequality is at least \(m_k\).
Apply \eqref{four} of Lemma~\ref{ang} in \eqref{gap} before integration in \(T\),
keeping the tangential derivative along each level curve. By coarea,
\[
 J\,dt\,ds=T^5KsA\,dT\,ds,\qquad sA\,ds=(s/r)^2r\,dr .
\]
Write \(d\mu=d\mu'\,d\theta/(2\pi)\). The contribution to
\(2\Delta_\Psi\) from \(z<3/4\) is bounded below by
\[
 \frac{4\pi^4}{2\pi}\int_0^\infty T^5
       \left(\int G_T(w)\,d\mu'\right)\,dT .
\]
The weight on the right of \eqref{outer} satisfies
\[
              K\frac{s^2}{r^2(t^2+s^2)}
                  \le C\big({\bf1}_{r<1}+{\bf1}_{r\ge1}K/r^2\big).
\]

We now state the 2d estimate. The supports may approach zero
or infinity as \(T\) varies.
\begin{prop}\label{plane}
There are \(c>0,\ T_*>0\) such that, for every \(T>T_*\)
and every smooth compactly supported \(w\) on the punctured
plane with \(|w|\le2\),
\begin{equation}\label{want}
 G_T(w)\ge c\left(\mathcal D_T(w)+
        \int_{r<1}|w|^2\,dy+\int_{r\ge1}K |w|^2/r^2\,dy\right).
\end{equation}
\end{prop}

For the remaining values \(0<T\le T_*\), the support of an
exterior perturbation is contained in \(r>R_*\) on each plane,
where \(R_*\) can be chosen arbitrarily large by increasing
the exterior radius. There \(s\) is also large and by \eqref{est8}
we have \(r^2 a_T=s^2(1-f^2)\le 9/5\).
Let \(H>0\) be radial and \(rH'/H\ge p_0>0\) on \(r>B\).
For compactly supported \(w\), integrating by parts, we obtain
\begin{equation}\label{hard}
 \begin{aligned}
 \int_{r>B} H|\partial_r w|^2\,dy
 &\ge\int_{r>B}H\left|\partial_r w+\frac{p_0 w}{2r}\right|^2\,dy
       +\frac{p_0^2}{4}\int_{r>B}\frac{H|w|^2}{r^2}\,dy\\
 &\qquad +\frac{p_0 H(B)}2\int_0^{2\pi}|w(B,\theta)|^2\,d\theta .
 \end{aligned}
\end{equation}
In view of \eqref{tail8}, we may take \(H=K,\ p_0=3\).
Since \(9/4>9/5\), this proves the estimate on the remaining planes.

To apply these arguments one first cuts off the perturbation
near the exceptional coordinate sets, as in Section~\ref{exterior}. On any
one slice \(T>0\) the cutoffs and bounded support keep it
away from zero and infinity. It is worth pointing out that we
can integrate the estimates without a boundary condition at \(z=3/4\).
Indeed, the derivatives used in the two regions are tangential
to the respective slices.
Bounded compactly supported \(H^1\) changes follow by mollification
and the capacity cutoffs with values in \([0,1]\). Thus
Proposition~\ref{plane} implies Proposition~\ref{ext8}.

\medskip
\noindent\emph{Proof of Proposition~\ref{plane}.}
In the proof we integrate over \(\R^2\) with respect to
Lebesgue measure. Fourier sums are integrated on full circles.
For a union \(I\) of annuli let \(\mathcal R_T(I)\) be the
integral over \(I\) of the difference of the densities defining
\(G_T\) in \eqref{func} and \(\mathcal D_T\). Thus
\begin{align}
 \mathcal R_T(I)=\int_I\Big(& (K-1)|Dw|^2+
          (A_T-Ka_T)|w|^2+KM\sum_k m_k|w_k|^2 \notag\\
        &+\tfrac12 T^2\big(K\beta\eta_f^2-\eta^2\big)\Big)\,dy.
                                                        \label{rem}
\end{align}
We first give estimates uniform in \(T\) large, with
\(|w|\le2\). Constants without a subscript will be independent
of the radii of the annuli in these estimates.

For small \(r\), using \(s=Tr(1+O(r^2))\), we have
\begin{align}
 |f-F(Tr)|&\le C/T^2,\qquad
                     |A_T-Ka_T|\le C ,\label{fit}\\
 Ka_T-A_T&\le 1+\epsilon+C r^2+C_\epsilon/(1+T^2r^2) . \label{fit2}
\end{align}
Here \(0<\epsilon<1\) is arbitrary. For \eqref{fit} use the bound on \(F-f\)
in the proof of Proposition~\ref{prof8} and
\(s F'\le C/(1+s^2)\). To check the other estimates set
\(H_0(l)=l^2(1-F(l)^2)\). By \eqref{asy},
\(|l H_0'(l)|\le C/(1+l^2)\), and \(H_0\) is bounded.
Use
\[
 Ka_T-A_T=
 \frac{K H_0(s)-H_0(Tr)}{r^2}
           +K T^2\beta(F(s)^2-f^2).
\]
By \eqref{rough} and \eqref{est8} we have
\[
 \begin{aligned}
 r^{-2}|K H_0(s)-H_0(Tr)|&\le Cr^2+\frac C{1+T^2r^2},\\
 KT^2\beta(F(s)^2-f^2)&\le
 \begin{cases}
 (1+\epsilon)KM & s\ge S_\epsilon,\\
 C_\epsilon/(1+T^2r^2)&s<S_\epsilon .
 \end{cases}
 \end{aligned}
\]
This proves \eqref{fit2}. Furthermore
\begin{equation}\label{poterr}
 \tfrac12 T^2(K\beta\eta_f^2-\eta^2)
 \ge -C(r^2+T^{-2})T^2\eta^2-C|w|^2/(1+T^2r^2)
\end{equation}
by \eqref{fit}, \eqref{zero} and Young's inequality on the
term \(C|\eta||w|\).

On every fixed annulus \(0<\delta<r<B<\infty\) we have
uniformly
\begin{equation}\label{mid}
 |f-F(Tr)|=O_{\delta,B}(T^{-2}),\qquad
 A_T\to r^{-2},\qquad a_T\le r^{-2}+M+o(1)
\end{equation}
by the same estimates. On \(r>B\), for \(B\) sufficiently
large,
\[
 s\ge cT,\ |f-F(Tr)|\le C/s^2,\qquad r^2a_T\le9/5.
\]
Recall that \(s\le Tr\) since \(A\ge1\) in the definition
of \(r\). Since \(K\beta\to\infty\), the
last term of \eqref{rem} is bounded below there by
\(-C K|w|^2/(s^2 r^2)\). Applying \eqref{hard} to
\(H=K-1\) with \(p_0=3\), and keeping a small fraction
of the gradient, gives
\begin{equation}\label{tailc}
 \mathcal R_T(r>B)\ge c\int_{r>B} K(|Dw|^2+|w|^2/r^2)\,dy
                 \qquad(B\ge B_0,\ T\ge T_0).
\end{equation}
Here \(9/4>9/5\), \(K/(K-1)\to1\), and the boundary term
in \eqref{hard} is nonnegative. We also use
\begin{align}
 G_T(w)\ge c\Big(&\mathcal D_T(w)
       +\int_{r<B_0}(K-1)|Dw|^2\,dy
       +\int_{r>B_0}K(|Dw|^2+|w|^2/r^2)\,dy\Big)-C .
                                                       \label{coarse}
\end{align}
On \(r<B_0\), \eqref{fit} and \eqref{mid} bound the scalar
coefficient in \eqref{rem}. Since \(\inf K\beta>0\), the
potential difference is bounded below by
\(-(1-\lambda)T^2\eta^2/2-C|w|^2\) for a fixed
\(0<\lambda<1\), by the same bounds and Young's inequality.
Use \eqref{pot} with \((1-\lambda)(1+\epsilon)<1\),
the bound on \(|w|\), and \eqref{tailc}.

Let us treat the two normalizations together. For \(T_j\to\infty\)
write
\[
 v_j=U_{T_j}+w_j,\qquad \eta_j=|v_j|^2-|U_{T_j}|^2,\qquad
 \mathcal D_j=\mathcal D_{T_j}(w_j).
\]
Take either \(d_j=1\) for every \(j\) or \(d_j\downarrow0\).
Assume \(\mathcal D_j/d_j^2\) is bounded, and on all compact
annuli away from zero assume
\[
 w_j/d_j\rightharpoonup w_\infty\ \text{in }H^1,\qquad
 w_j/d_j\to w_\infty\ \text{in }L^2,\qquad
                      \|T_j\eta_j/d_j\|_2\le C_{\delta,B}.
\]
On a subsequence suppose the measures
\(T_j^2\eta_j^2\,dy/(2d_j^2)\) converge locally off zero
to \(\nu\). If \(d_j=1\), suppose that
\(v_\infty=\xi+w_\infty\) has modulus one and degree one on
almost every centered circle. If \(d_j\to0\), the identity for
\(\eta_j\) implies \(w_\infty=i\xi g\) with \(g\) real.
In either case
\begin{equation}\label{nu}
               \nu(\R^2\setminus\{0\})\le
                            \liminf_j \mathcal D_j/d_j^2 .
\end{equation}

Take a subsequence realizing the lower limit. Around any compact
annulus choose \(\Omega=\{r_-<r<r_+\}\) with
\[
 \begin{gathered}
 \nu(\partial\Omega)=0,\qquad w_\infty|_{\partial\Omega}\in H^1,\qquad
 \|w_j/d_j-w_\infty\|_{L^2(\partial\Omega)}\to0,\\
 \sup_j\left(\|w_j/d_j\|_{H^1(\partial\Omega)}
 +\|T_j\eta_j/d_j\|_{L^2(\partial\Omega)}\right)<\infty .
 \end{gathered}
\]
Use almost everywhere convergence of the circle \(L^2\) errors,
then Fatou's lemma on pairs of radii and a common subsequence.
By compactness of \(H^1(S^1)\hookrightarrow C^0(S^1)\) we get
uniform convergence on \(\partial\Omega\).

If \(d_j=1\), put \(q=\bar\xi v_\infty\). Then
\[
 |q|=1,\qquad dj(q)=2\det Dq\,dy_1\wedge dy_2=0,\qquad
 \int_{\partial B_r}j(q)=2\pi\deg(q,\partial B_r)=0
 \quad\text{for a.e. }r .
\]
The Jacobian identity follows by approximation, since
\(\operatorname{rank}Dq\le1\) a.e. Hence \(j(q)=dg\),
\(v_\infty=\xi\e^{ig}\) for \(g\in H^1(\Omega)\) after adding a
constant. If \(d_j\to0\), use \(w_\infty=i\xi g\).
Take \(g\) on a larger annulus so that the chosen traces are in \(H^1\).
For the interior replacement the chain rule and dominated convergence give
\[
 V_j=U_{T_j}\e^{id_j g},\qquad
 |V_j|=|U_{T_j}|,\qquad
 (V_j-U_{T_j})/d_j\longrightarrow w_\infty
 \quad\text{in }H^1(\Omega).
\]
On \(\partial\Omega\), by the trace bounds,
\[
 \begin{gathered}
 v_j/U_{T_j}=\rho_j\e^{i(d_jg+\alpha_j)},\qquad
 \|\rho_j-1\|_\infty=o(1),\qquad \|\alpha_j\|_\infty=o(d_j),\\
 \|\partial_\theta\rho_j\|_2+\|\partial_\theta(d_jg+\alpha_j)\|_2
       +T_j\|\rho_j-1\|_2\le Cd_j .
 \end{gathered}
\]
On its collar of fixed small
width \(\ell\), let \(\tau\) be the distance from the boundary
divided by \(\ell\). Use the map
\[
 U_{T_j}\big(1+(1-\tau)(\rho_j-1)\big)
       \exp\big(i(d_jg+(1-\tau)\alpha_j)\big),
\]
where \(\rho_j,g,\alpha_j\) are extended from the circle
constantly along rays. Use the interior formula
on the remaining annulus, mapping its radial interval linearly
onto that of \(\Omega\) in the argument of \(g\) only.
Denote the interpolant on the two collars \(C_\ell\) by \(Y_j\)
and put \(h_j=Y_j-U_{T_j}\). By the trace bounds and the uniform
\(C^1(\Omega)\) bound on \(U_{T_j}\) we have
\[
 \begin{aligned}
 \int_{C_\ell}\big(r^{-2}|\partial_\theta h_j|^2+
     T_j^2(|Y_j|^2-|U_{T_j}|^2)^2\big)\,dy&\le C\ell d_j^2,\\
 \int_{C_\ell}|\partial_r h_j|^2\,dy
     &\le d_j^2\big(C\ell+o_j(1)/\ell\big).
 \end{aligned}
\]
Write \(\widetilde w_{j,\ell}\) for the replacement perturbation,
equal to \(w_j\) off \(\Omega\), and put
\(I=\int_\Omega(|Dw_\infty|^2-r^{-2}|w_\infty|^2)\,dy\).
The radial reparametrization tends strongly to the identity
on \(H^1\) by smooth approximation. Thus
\[
 \begin{aligned}
 \limsup_{\ell\downarrow0}\limsup_j
 d_j^{-2}\mathcal D_{T_j}(\widetilde w_{j,\ell},\Omega)&\le I,\\
 \liminf_j d_j^{-2}\mathcal D_{T_j}(w_j,\Omega)&\ge I+\nu(\Omega)
 \end{aligned}
\]
by weak lower semicontinuity in the second line. Here the second
argument restricts the integral to \(\Omega\). By 2d minimality,
\[
 0\le\mathcal D_{T_j}(\widetilde w_{j,\ell})
 \quad\Longrightarrow\quad
 \liminf_j\mathcal D_j/d_j^2\ge\nu(\Omega).
\]
Exhaustion proves \eqref{nu}.

For an annulus \(A=\{\delta<r<B\}\) with \(\nu(\partial A)=0\),
\eqref{mid} now implies
\begin{align}
 \liminf_j \mathcal R_{T_j}(\delta<r<B)/d_j^2
 &\ge\int_{\delta<r<B}(K-1)|\partial_r w_\infty|^2\,dy
                +\int_{\delta<r<B}(K\beta-1)\,d\nu .\label{rlim}
\end{align}
Indeed, the difference between \(\eta_f\) and \(\eta_j\),
multiplied by \(T_j/d_j\), tends to zero in \(L^2\) there.
For the angular terms, after the limiting scalar subtraction
their lower bound on each circle, in normalized circle measure, is
\[
 \frac{K-1}{r^2}\sum_k(k^2-1)|(w_\infty)_k|^2
          +KM\sum_k(m_k-1)|(w_\infty)_k|^2 .
\]
Pass to the limit in finite Fourier sums and use nonnegativity
of the omitted high frequencies. Both sums are nonnegative.
In the first case one may replace \(w_\infty\) by \(v_\infty\)
since the coefficient at one is zero. Parseval and degree give
\[
 \sum |(v_\infty)_k|^2=\sum k|(v_\infty)_k|^2=1.
\]
Use \(k^2\ge k\) for integers and \(m_k\ge k\).
In the second case the squared coefficients at \(1+l\) and
\(1-l\) agree by reality of \(g\), which gives the same signs.

Suppose \eqref{want} fails. There are \(T_j\to\infty\)
and \(w_j\ne0\) as in Proposition~\ref{plane} such that
\[
 G_{T_j}(w_j)\le j^{-1}d_j^2,\qquad
 d_j^2=\mathcal D_j+\int_{r<1}|w_j|^2\,dy+
                              \int_{r\ge1}K|w_j|^2/r^2\,dy .
\]
By \eqref{coarse}, \(d_j\) is bounded, since \(|w_j|\le2\)
and the part \(1<r<B_0\) has fixed weight. First use the
annular argument with normalization one. The local bounds follow
from \eqref{coarse}, \(K>1\), and \eqref{pot}. Take a diagonal
subsequence and use the notation \(w_\infty,\nu\) above.
The limit \(v_\infty=\xi+w_\infty\) has modulus one.
Its degree is constant on almost all circles by closedness of
the phase differential. It equals one. Indeed,
\[
  \int_{B_0}^\infty \frac{K}{r}
      \int_0^{2\pi}(|w_\infty|^2+|\partial_\theta w_\infty|^2)
                                     \,d\theta\,dr<\infty
\]
by \eqref{tailc} and \eqref{coarse}. Thus on some large circles
\(v_\infty\) is uniformly close to \(\xi\).

By \eqref{fit}, \eqref{poterr}, \eqref{pot} and \(|w_j|\le2\),
\[
              \liminf_j\mathcal R_{T_j}(r<\delta)\ge-C\delta^2.
\]
Pass to a subsequence with \(\mathcal D_j\to D_0\).
Combine \eqref{nu}, \eqref{rlim} and \eqref{tailc}.
Writing \(\nu_*=\nu(\R^2\setminus\{0\})\), take
\(\delta\downarrow0\) and \(B\to\infty\) through continuity
radii. Since \(K\beta\) is bounded below by a positive constant,
we obtain
\begin{equation}\label{rigid}
 0\ge D_0-\nu_*+\int K\beta\,d\nu
                      +\int(K-1)|\partial_r w_\infty|^2\,dy\ge0.
\end{equation}
Note that \((1-K\beta)_+\le1\) and \(\nu\) is finite.
Since \(\nu_*\le D_0\) and \(\inf K\beta>0\), \eqref{rigid}
implies \(D_0=\nu_*=0\) and \(\partial_r w_\infty=0\).
The integrability at infinity implies \(w_\infty=0\). Keeping
\(B>B_0\) fixed and applying \eqref{tailc} along a subsequence
attaining the upper limit, we obtain
\[
 \limsup_j\int_{r>B}K|w_j|^2r^{-2}\,dy=0,\qquad
 \int_{r<\delta}|w_j|^2\,dy\le4\pi\delta^2 .
\]
Local convergence on the intervening annuli gives \(d_j\to0\).

To estimate concentration at \(r=0\), we normalize by \(d_j\).
By \eqref{dist8} of Lemma~\ref{compact}, applied
to \(v_j(\cdot/T_j)\), there are \(b_j\in\R^2\) and unit complex
numbers \(\gamma_j\) such that, with \(Z_j(y)=U_{T_j}(y-b_j)\),
\begin{align}
 \int \big(&|D((v_j-\gamma_j Z_j)\overline{Z_j})|^2+
 (1-|Z_j|^2)|D(v_j-\gamma_j Z_j)|^2 \notag\\
          &\hspace{32mm}+T_j^2(|v_j|^2-|Z_j|^2)^2\big)\,dy
                         \le C\mathcal D_j\le C d_j^2 .\label{shift8}
\end{align}
In the coordinates of \(U\) the translation is \(T_j b_j\).
By \eqref{shift8} and \(v_j\to\xi\) in \(L^2_{\rm loc}\), a
nonzero limit \(b\) of \(b_j\) would imply
\[
 D\left(\xi\,\overline{(y-b)/|y-b|}\right)=0
                  \quad\text{off }\{0,b\}.
\]
If \(|b_j|\to\infty\), a subsequence of \(Z_j\) tends locally
to a unit constant, giving \(D\xi=0\) off zero. Both are
impossible. Hence \(b_j\to0\).

For this paragraph suppress \(j\) and put \(\alpha=|b|\),
\(\lambda=T^{-1}\), \(h_1=(v-\gamma Z)\overline Z\).
We first prove
\begin{equation}\label{anchor}
             \|v-Z\|_{L^4(B_1)}\le C(d_j+\alpha).
\end{equation}
By \eqref{shift8}, \(\|Dh_1\|_2\le Cd_j\). On \(B_3\) put
\(H(x)=(v-\gamma Z)(b+\lambda x)\), \(m=\av_{B_3}H\).
Since \(\inf_{B_3}(1-|U|^2)>0\), we obtain
\[
 \begin{aligned}
 \|DH\|_2+\|D(H\bar U)\|_2&\le Cd_j,\\
 |m|\|DU\|_2
 &\le\|D(H\bar U)\|_2+\|DH\|_2+\|DU\|_\infty\|H-m\|_2
 \le Cd_j,\\
 \|H\|_4&\le C\|H\|_{H^1(B_3)}\le Cd_j .
 \end{aligned}
\]

On \(2<r<3\),
\[
 \|h_1-(1-\gamma)\|_2
       \le C(d_j+\alpha+\lambda^2|1-\gamma|)
\]
by the definition of \(d_j\), the derivative bounds on the fixed
annulus for \(U_T\), and \(1-|Z|^2=O(\lambda^2)\).
For the means \(m_k\) of \(h_1\) on consecutive dyadic annuli
about \(b\), from scale \(\lambda\) to one, Poincar\'e's inequality,
bounded overlap and \eqref{shift8} imply
\[
 \sum_{k<N}|m_{k+1}-m_k|
 \le\sqrt{N}\left(\sum_{k<N}|m_{k+1}-m_k|^2\right)^{1/2}
 \le C\sqrt{1+\log T}\,d_j .
\]
Changing the outer annulus to \(2<r<3\) adds at most \(C d_j\)
by Poincar\'e's inequality on a fixed disk. Thus
\[
              |1-\gamma|\le C(\alpha+d_j\sqrt{1+\log T}).
\]
The \(L^4\) norm of \(h_1-(1-\gamma)\) on \(B_1\) is therefore
at most \(C(d_j+\alpha)\) by the annular mean estimate and
the Sobolev inequality with mean subtracted on \(B_4\). Since
\(\|1-|Z|^2\|_4=O(\lambda^{1/2})\), the same bound holds for
\((v-Z)\overline Z=h_1-(1-\gamma)|Z|^2\).
Away from \(B_{\lambda}(b)\) divide by \(\overline Z\), whose
modulus is bounded below. On the small disk use the rescaled
estimate above and \(\lambda^{1/2}|1-\gamma|\le C(d_j+\alpha)\).
This proves \eqref{anchor}.

Regard \(b\) as a complex number. Taylor expansion on
\(r>2(\alpha+\lambda)\) gives
\begin{equation}\label{trans8}
 \left\|Z-U_T-L_b\right\|_{L^2(B_1)}\le C\alpha,\qquad
 L_b(y)=\frac{-b+\bar b\,e^{2i\theta}}{2r}\,
                          {\bf1}_{r>2(\alpha+\lambda)} .
\end{equation}
Indeed, for \(r>2(\alpha+\lambda)\), Taylor's formula and
\(|D(U_T-\xi)|\le C\lambda^2/r^3\) imply
\[
 |Z-U_T-L_b|\le C(\alpha^2/r^2+\alpha\lambda^2/r^3),\qquad
 \int_{2(\alpha+\lambda)}^\infty
 (\alpha^4/r^4+\alpha^2\lambda^4/r^6)r\,dr\le C\alpha^2 .
\]
On the inner disk,
\[
 \|Z-U_T\|_{L^2(B_{2(\alpha+\lambda)})}
 \le C(\alpha+\lambda)\min\{1,\alpha/\lambda\}\le C\alpha
\]
since \(\|DU_T\|_\infty\le C/\lambda\).
From \eqref{anchor} and \eqref{trans8} we obtain
\[
       c\alpha\sqrt{\log(1/(2(\alpha+\lambda)))}
             =\|L_b\|_{L^2(B_1)}\le C(d_j+\alpha)
\]
with a fixed positive \(c\) for large \(j\). Consequently
\begin{equation}\label{mom}
  |b_j|=o(d_j),\qquad
 \|w_j-L_{b_j}\|_{L^2(B_\delta)}
                \le C\delta^{1/2}d_j+o(d_j)\qquad(0<\delta<1).
\end{equation}
Observe that the Fourier coefficients of \(L_{b_j}\) at frequencies
zero and two have equal norm. All its other coefficients vanish.

One more consequence of \eqref{shift8} is
\begin{equation}\label{mod}
 \int_{r<\delta} (r^2+T_j^{-2})T_j^2\eta_j^2\,dy
                   \le C(\delta^2+T_j^{-2})d_j^2+C |b_j|^2.
\end{equation}
For the translated modulus use \(x=T_j y\) and set
\(P(x)=1-F(|x|)^2\). We use
\[
    \int (1+|x|^2)|P(x-a)-P(x)|^2\,dx\le C |a|^2.
\]
For \(|a|\le1\) this follows by integrating the gradient,
since \(|DP|\le C(1+|x|)^{-3}\). For \(|a|>1\) use the
\(L^2\) norm of \(P\) on \(|x|\le2|a|\), then the gradient
bound outside. Set \(a=T_j b_j\) and use \eqref{shift8}.
This proves \eqref{mod}. The same reasoning on any bounded
disk gives local boundedness of \(T_j\eta_j/d_j\) in
\(L^2\) away from zero.

\medskip
\noindent\emph{Second compactness argument.}
After normalization we obtain
\begin{equation}\label{atom}
 \liminf_j\frac{\mathcal R_{T_j}(r<\delta)}{d_j^2}
     \ \ge\ \frac14\liminf_j\int_{r<\delta}\frac{|w_j|^2}{d_j^2}\,dy
                             -C\sqrt\delta
\end{equation}
for all small fixed \(\delta\). We check the coefficient.
In \eqref{fit2} take \(\epsilon=1/16\).
The term with denominator \(1+T_j^2r^2\) is harmless since
\[
 \int_{B_\delta}\frac{|w_j|^2}{1+T_j^2r^2}\,dy
     \le C\delta d_j^2+o(d_j^2).
\]
For the remainder in \eqref{mom} use its \(L^2\) bound,
and for \(L_{b_j}\) use
\[
 \int_{2/T_j}^\infty\frac{1}{r(1+T_j^2r^2)}\,dr\le C,\qquad |b_j|=o(d_j).
\]
This and \eqref{mod} control \eqref{poterr}. The derivative term
in \eqref{rem} is nonnegative. For \(k=2\), \(m_2=4\),
\(KM\ge1-C\delta^2\). By \eqref{mom},
\[
 \left|\int_{r<\delta}|(w_j)_2|^2\,dy
 -\tfrac12\int_{r<\delta}|w_j|^2\,dy\right|
 \le C\sqrt\delta\,d_j^2+o(d_j^2).
\]
Consequently
\[
 \mathcal R_{T_j}(r<\delta)\ge
 \left(2(1-C\delta^2)-1-\tfrac1{16}\right)
 \int_{r<\delta}|w_j|^2\,dy-C\sqrt\delta\,d_j^2-o(d_j^2),
\]
which proves \eqref{atom} along every subsequence.

We now have the hypotheses for the normalized annular argument.
For \(0<\delta<1<B_0<B\), use \eqref{atom} on \(r<\delta\)
and \eqref{tailc} on \(r>B\). On the intervening annulus
\eqref{mod} controls the modulus term. Since \(K-1>0\),
\eqref{rem} and the upper bound on \(G_{T_j}/d_j^2\) imply
\[
 \|w_j/d_j\|_{H^1(\delta<r<B)}^2+
 \int_{r>B}\frac{K}{d_j^2}(|Dw_j|^2+r^{-2}|w_j|^2)\,dy
 \le C_{\delta,B}.
\]
Take a diagonal subsequence
as in \eqref{nu}--\eqref{rlim}, with
\[
 D_0=\lim\mathcal D_j/d_j^2,\qquad w_\infty=i\xi g.
\]
Local strong \(L^2\) convergence off zero and the normalization
give, along a subsequence,
\[
      |w_j/d_j|^2\,dy\weak |w_\infty|^2\,dy+m_0\delta_0
                    \quad\text{in }B_1,\qquad m_0\ge0 .
\]

By \eqref{nu}, \eqref{rlim}, \eqref{atom} and
\eqref{tailc}, as in \eqref{rigid}, we have
\[
       0\ge D_0-\nu_*+\int K\beta\,d\nu+
               \int(K-1)|\partial_r w_\infty|^2\,dy+m_0/4\ge0 .
\]
Thus \(D_0=m_0=0\) and \(w_\infty=0\) by integrability at
infinity. With the outer radius fixed, \eqref{tailc} again
controls the exterior integral. By local convergence on annuli
and \(m_0=0\), we get
\[
 1=\frac{\mathcal D_j}{d_j^2}+
      \int_{r<1}\frac{|w_j|^2}{d_j^2}\,dy+
      \int_{r\ge1}\frac{K|w_j|^2}{r^2d_j^2}\,dy\longrightarrow0.
\]
This contradiction proves Propositions~\ref{plane} and~\ref{ext8}.
\hfill\(\square\)

\subsection{Minimization on expanding balls and the optimal constant}\label{exhaust}

\begin{proof}[Proof of Theorem~\ref{eight}]
By the direct method and projection onto the closed unit disk,
choose \(w_R\) with
\[
 w_R=\Psi\ \text{outside }B_R,\quad |w_R|\le1,\qquad
 E(w_R,B_R)=\min_{v|_{\partial B_R}=\Psi}E(v,B_R).
\]
By interior estimates, along some \(R_j\to\infty\),
\[
 \begin{gathered}
 w_{R_j}\longrightarrow u\quad\text{in } C^\infty_{\rm loc}(\R^8),\\
 E(u,B)-E(u+\zeta,B)
 =\lim_j\big(E(w_{R_j},B)-E(w_{R_j}+\zeta,B)\big)\le0
 \end{gathered}
\]
for every ball \(B\) and \(\zeta\in C_c^\infty(B)\), hence for
\(\zeta\in H^1_0(B)\cap L^4(B)\) by density.

Let \(0\le\chi\le1\) be smooth, zero on \(B_{R_0+1}\) and one
outside \(B_{R_0+2}\). By \eqref{outer} and interior estimates
on the fixed ball,
\[
 c\int_{\R^8}\frac{\chi^2|w_R-\Psi|^2}{|X|^2}\,dX
  \le 2\Delta_\Psi(\chi(w_R-\Psi))
  \le 2\Delta_\Psi(w_R-\Psi)+C\le C .
\]
By Fatou's lemma we obtain \eqref{pin}. Since \(u-\Psi\) solves
a linear system with bounded coefficients and
\(\big||u|^2-|\Psi|^2\big|\le2|u-\Psi|\), a cutoff test gives,
for \(R\ge1\),
\[
 \begin{aligned}
 \int_{B_R} \big(|D(u-\Psi)|^2+\big||u|^2-|\Psi|^2\big|^2\big)\,dX
   &\le C\int_{B_{2R}}|u-\Psi|^2\,dX\le C R^2,\\
 \int_{B_R}|e(u)-e(\Psi)|\,dX
   &\le C R\big(E(\Psi,B_R)^{1/2}+R\big)=o(R^6\log R).
 \end{aligned}
\]
This proves \eqref{lim}.

For \eqref{current} put \(\alpha=d\arg\det X\) off \(\Vc\).
By the volume formula we have \(|\alpha|=\sqrt h\in L^1_{\rm loc}\).
Recall that \(\det X\) vanishes simply at each regular point of its
divisor. By the divisor formula \cite[Chapter III, (2.15)]{Dem}
and dominated convergence using \eqref{bound}, we obtain
\[
 \frac1{2\pi}\star d\alpha=[\Vc],\qquad
 j(\Psi_R)=f(Rt,Rs)^2\alpha\to\alpha
                    \quad\text{in }L^1_{\rm loc}.
\]
On each fixed ball the preceding bounds imply
\[
 \|u_R-\Psi_R\|_2=O(R^{-3}),\qquad
 \|D(u_R-\Psi_R)\|_2=O(R^{-2}),\qquad
 \|D \Psi_R\|_2=O(\sqrt{\log R}).
\]
It follows that
\[
 \begin{aligned}
 \|j(u_R)-j(\Psi_R)\|_1
 &\le\|u_R\|_2\|D(u_R-\Psi_R)\|_2
 +\|u_R-\Psi_R\|_2\|D\Psi_R\|_2\\
 &\le C(R^{-2}+R^{-3}\sqrt{\log R})\longrightarrow0 .
 \end{aligned}
\]
Thus \(j(u_R)\to\alpha\) in local \(L^1\).
The difference of currents in \eqref{current} is
\((2\pi)^{-1}\star d(j(u_R)-\alpha)\). Its flat norm on
each fixed ball is bounded by the \(L^1\) norm of
\(j(u_R)-\alpha\) there, divided by \(2\pi\). This
also gives \eqref{current} for \(\Psi\) by the same estimate.
\end{proof}

\medskip
\noindent\emph{The optimal exterior constant.}
We now determine the optimal constant in \eqref{outer} for
arbitrary compactly supported perturbations.

\begin{prop}\label{bestext}
For the solution \(\Psi\) of Proposition~\ref{ext8} we have
\begin{equation}\label{optimal}
 \lim_{R\to\infty}\inf_{w}
 \frac{2\Delta_\Psi(w)}{\displaystyle\int_{\R^8}|w|^2/|X|^2\,dX}=1 .
\end{equation}
Here the infimum is taken over all nonzero \(w\in H^1\cap L^4\)
with compact support in \(\R^8\setminus\overline B_R\).
\end{prop}

We estimate the concentration at zero and the radial energy
of the phase on fixed annuli. Put
\[
        L(r)=\frac{Kz}{r^2(1+z)},\qquad
        \Lambda(w)=\int_{\R^2}L(r)|w|^2\,dy .
\]
Note that \(L\) is precisely the weight of the inverse square
integral in the original variables. It tends to one at the center
and satisfies \(L\le (3/7)K/r^2\) on the whole plane.

First, the following radial inequality holds for functions
with finite \(\int K|\partial_r w|^2\,dy\) and
\(\int_{r>1}K|w|^2/r^2\,dy\), locally in \(H^1\) off the origin,
\begin{equation}\label{radial}
              \int K|\partial_r w|^2\,dy\ge \Lambda(w).
\end{equation}
To see this, put a dot for \(d/d\log r\). Completing the
square with \(\partial_r w+(z/r)w\) gives the coefficient
\[
 \dot z+z\dot K/K-z^2=
       z\left(\frac{2(1-4z/3)}{N}
                           (1+z K_z/K)-z\right).
\]
Here \(\dot z=2z(1-4z/3)/N\) by the conformal coordinate,
and \(K_z\) denotes differentiation with respect to \(z\).
We have
\[
   2(1-4z/3)(1+z K_z/K)\ge \tfrac43(1+8z/3)\ge\tfrac43 N .
\]
Indeed, setting \(v=4z/(3-4z)\), the difference in the
first inequality is
\[
 \frac{32+8v-12v^2+204v^3+189v^4}
      {3(1+v)(4+v)(4+24v+21v^2)}>0 .
\]
For \(0\le v\le1\) the constant dominates the negative
term, and for \(v\ge1\) the cubic does. Since
\(z+1/(1+z)\le37/28<4/3\), this proves the coefficient
bound. On an annulus the lower bound from completing the
square contains the nonnegative inner boundary term
\(\int Kz|w|^2\,d\theta\) and its negative at the outer radius.
The latter tends to zero along a sequence by the integrability
assumption. This proves \eqref{radial} by exhaustion.

We prove that for every \(\epsilon>0\) and all sufficiently
large \(T\) the functions in Proposition~\ref{plane} satisfy
\begin{equation}\label{best}
                        G_T(w)\ge(1-\epsilon)\Lambda(w).
\end{equation}
Suppose this fails along a sequence \(T_j\to\infty\) for
some fixed \(0<\epsilon<1\). Take \(w_j\ne0\) violating
\eqref{best}, and use the same \(d_j^2\) as in the first
compactness argument. Then
\[
 c d_j^2\le G_{T_j}(w_j)\le (1-\epsilon)\Lambda(w_j)
                                              \le C d_j^2 .
\]
For \(B,T\) large, \eqref{tailc} holds even after subtracting
\(\int_{r>B}L|w|^2\,dy\) from its left side, with a possibly smaller
constant on the right. Indeed, \(9/4>9/5+3/7\). Likewise
\eqref{coarse} holds for \(G_T-\Lambda\) since \(L\) is
bounded on the remaining disk. Hence \(d_j\) is bounded.
Pass to a subsequence with a limit for \(d_j\), and put
\(a_j=1\) if the limit is positive and \(a_j=d_j\)
if the limit is zero. In either case
\begin{equation}\label{positive}
            \liminf_j\Lambda(w_j)/a_j^2>0 .
\end{equation}

For \(a_j=1\), \eqref{coarse} and \eqref{pot} give compactness
on annuli and the degree of \(v_\infty\). For \(a_j=d_j\to0\),
\[
 \mathcal D_j\le d_j^2\to0,\qquad
 \sup_j G_{T_j}(w_j)/d_j^2<\infty ,
\]
so \eqref{shift8}--\eqref{mod} and the local derivative bounds
following \eqref{atom} apply. Thus we have \eqref{nu} and
\eqref{rlim} with normalization \(a_j\), and the integrability
at infinity required in \eqref{radial}. Write
\[
    \xi+w_\infty=\xi\mathrm e^{ig}\quad(a_j=1),\qquad
    w_\infty=i\xi g\quad(a_j\to0).
\]
In the first case the real lifts on nested annuli can be
made consistent by adding multiples of \(2\pi\).

We next prove that \(Dg\in L^2(\R^2)\), where derivatives
are first taken off zero. For \(a_j\to0\) the first term
in \eqref{shift8} suffices. In fact
\[
  \frac1{d_j}D\big((v_j-\gamma_j Z_j)\overline Z_j\big)
                          \rightharpoonup iDg
\]
on every fixed annulus. For the term \(w_j\overline Z_j/d_j\)
this follows by local convergence. For the term
\((U_{T_j}-Z_j)\overline Z_j/d_j\) use
\(|b_j|=o(d_j)\) and the uniform local \(C^2\) bounds
away from the two centers. The remaining derivative is
\((1-\gamma_j)D|Z_j|^2/d_j\), which tends to zero
by the estimate for \(|1-\gamma|\) in the proof of
\eqref{anchor} and \(D|Z_j|^2=O(T_j^{-2})\) there.
We conclude by exhaustion.

For \(a_j=1\), a separate estimate near zero is useful.
Apply the minimization in Lemma~\ref{compact} to
\(v_j(\cdot/T_j)\) with \(W\) bounded. Denote the minimizer by
\(Y_j\). By convexity and interior estimates as before, we have
\[
 \|Y_j-v_j(\cdot/T_j)\|_{H^1}\le C,\qquad
 \|Y_j\|_\infty+\|DY_j\|_\infty+
                   \int(1-|Y_j|^2)^2\,dx\le C .
\]
For the potential use \eqref{pot} and boundedness of the moduli.
Recall that the proof of \eqref{cost8} uses only bounded energy
saving and the gradient bound. Thus on each compact annulus \(A\),
\[
 \begin{gathered}
 E(Y_j,B_{T_j})\le\pi\log T_j+C,\qquad
 \sup_j\|Y_j(T_j\,\cdot)\|_{H^1(A)}<\infty,\\
 \|Y_j(T_j\,\cdot)-v_\infty\|_{L^2(A)}
 \le C/T_j+\|v_j-v_\infty\|_{L^2(A)}\longrightarrow0 .
 \end{gathered}
\]

For every fixed \(0<\delta<1/4\), along a subsequence we have
\begin{equation}\label{corelow}
                 E(Y_j,B_{\delta T_j})\ge
                               \pi\log(\delta T_j)-C
\end{equation}
with \(C\) independent of \(\delta\).
In fact the potential and Lipschitz bounds cover
\(\{|Y_j|\le1/2\}\) by \(N\le C\) unit disks. Pass to limits
of their centers divided by \(T_j\) in \(\R^2\cup\{\infty\}\).
The interval \((\delta/3,2\delta/3)\) contains a subinterval of
length \(c\delta\) separated from all finite limiting radii by
\(c\delta\), with \(c=c(N)>0\). Local \(L^2\) convergence, Fatou's
lemma for the angular energies and compactness on the circle give,
for a radius \(s\) in this subinterval and a subsequence,
\[
  Y_j(T_js\e^{i\theta})\longrightarrow v_\infty(s\e^{i\theta})
       \ \text{uniformly},\qquad
  \deg(Y_j,\partial B_{sT_j})=1.
\]
Rescale \(B_{\delta T_j}\) to \(D_1\) with \(a=(\delta T_j)^{-1}\).
For fixed \(\delta\), the energy is at most \(\pi\log T_j+C\le
a^{-1/2}\) for large \(j\). Apply \cite[Proposition 2.1]{SaSe}
as in the proof of \eqref{planlow}, with radius sum less than
\(c/10\) and parameter \(\pi\). Every disk meeting the zeros
inside \(D_{s/\delta}\) lies strictly inside that circle, since
the zeros stay at distance at least \(c/2\) from it. Those disks
carry total degree one. Hence
\[
 E(Y_j,B_{\delta T_j})\ge\pi\log(1/a)-C(c),
\]
as required in \eqref{corelow}.

Subtract \eqref{corelow} from the bound on \(B_{T_j}\). Since
\(\int_{\delta<r<1}D\theta\cdot Dg\,dy=0\), we obtain
\[
 \pi\log(1/\delta)+\tfrac12\int_{\delta<r<1}|Dg|^2\,dy
 =\tfrac12\int_{\delta<r<1}|Dv_\infty|^2\,dy
 \le \pi\log(1/\delta)+C .
\]
At infinity use \(\e^{ig}=1+\bar\xi w_\infty\) and \eqref{tailc},
\[
 \int_{r>1}|Dg|^2\,dy\le
 2\int_{r>1}(|Dw_\infty|^2+r^{-2}|w_\infty|^2)\,dy<\infty .
\]

This finite Dirichlet integral permits the improvement
\begin{equation}\label{phasecost}
       \nu_*+\int_{\R^2} |Dg|^2\,dy
                       \le \liminf_j\mathcal D_j/a_j^2 .
\end{equation}
Apply the argument of \eqref{nu} to \(v_j\e^{ia_j\phi}\) for
real \(\phi\in C_c^\infty(\R^2\setminus\{0\})\). The traces
satisfy the same bounds, \(g\) changes to \(g+\phi\) and
\(\nu\) stays fixed. The change of \(\mathcal D_j/a_j^2\) is
\[
 \int_{\R^2}\left(|v_j|^2|D\phi|^2+
       \frac{2}{a_j}\operatorname{Im}(\bar v_j Dv_j)\cdot D\phi\right)\,dy
 \longrightarrow \int_{\R^2}(|D\phi|^2+2Dg\cdot D\phi)\,dy .
\]
For \(a_j=1\) use weak \(H^1\) and strong \(L^2\) convergence,
with \(\int D\theta\cdot D\phi\,dy=0\). For \(a_j\to0\) put
\(h_j=w_j/a_j\). Since \(\Div j(U_{T_j})=0\), use
\[
 \begin{aligned}
 \frac{j(v_j)-j(U_{T_j})}{a_j}
 &=\im\big(\overline{U_{T_j}}Dh_j+
             \bar h_jDU_{T_j}+a_j\bar h_jDh_j\big)\\
 &\longrightarrow\im\big(\bar\xi D(i\xi g)-i\bar\xi gD\xi\big)
 =Dg
 \end{aligned}
\]
in distributions off zero. Thus
\[
 \nu_*+\int|Dg|^2\,dy
 \le\liminf_j\mathcal D_j/a_j^2+\int|D(g+\phi)|^2\,dy .
\]
Truncation of \(g\), logarithmic cutoffs at zero and infinity,
and mollification on annuli give \(\inf_\phi\|D(g+\phi)\|_2=0\).
This proves \eqref{phasecost}.

For \(a_j=1\) we have
\[
 \liminf_j\mathcal R_{T_j}(r<\delta)\ge-C\delta^2,\qquad
 \int_{r<\delta}L|w_j|^2\,dy\le C\delta^2 .
\]
For \(a_j=d_j\), take \(\epsilon=\gamma/2\) in \eqref{fit2}
with \(0<\gamma<1\). Since \(m_2=4\), the calculation in
\eqref{atom} and \eqref{mom} gives, for small \(\delta\),
\[
 \liminf_j\frac{\mathcal R_{T_j}(r<\delta)-
 (1-\gamma)\int_{r<\delta}|w_j|^2\,dy}{d_j^2}
 \ge-C_\gamma\sqrt\delta .
\]
Use \(L=1+O(r^2)\), let \(\delta\downarrow0\) and then
\(\gamma\downarrow0\). In both cases we obtain
\[
 \liminf_{\delta\downarrow0}\liminf_j
 \frac{\mathcal R_{T_j}(r<\delta)-\int_{r<\delta}L|w_j|^2\,dy}
      {a_j^2}\ \ge 0 .
\]
Use the improved estimate on \(r>B\), \eqref{rlim} on intervening
annuli and \eqref{phasecost}, passing first to the sequence
limit and then exhausting through continuity radii. All negative
terms are integrable by \eqref{nu} and the weighted \(L^2\)
bounds. We obtain
\begin{align*}
 \liminf_j\frac{G_{T_j}(w_j)-\Lambda(w_j)}{a_j^2}
 &\ge\int K\beta\,d\nu+\int |Dg|^2\,dy
          +\int(K-1)|\partial_r w_\infty|^2\,dy-\Lambda(w_\infty)\\
 &\ge \int K|\partial_r w_\infty|^2\,dy-\Lambda(w_\infty)\ge0 .
\end{align*}
Here \(|\partial_r w_\infty|=|\partial_r g|\) in both
cases, and the last inequality is \eqref{radial}.
In view of \eqref{positive}, this contradicts the strict reverse
of \eqref{best}.

For \(|w|\le2\), the lower bound in \eqref{optimal} follows from
\eqref{best} for large \(T\), from \(9/4-9/5>3/7\) on the
slices, and from the radial estimate for \(z\ge3/4\) preceding
\eqref{weights}. For a general finite energy
change write \(\Psi+w=v\), let \(v_0\) be its projection onto
the closed unit disk, and put \(w_0=v_0-\Psi\). Then
\[
  2\Delta_\Psi(w)\ge2\Delta_\Psi(w_0)+2\int_{\R^8} |v-v_0|^2\,dX .
\]
Indeed, \(|Dv_0|\le|Dv|\) and
\((1-|v|^2)^2/4\ge(|v|-1)^2\) on \(|v|>1\).
For \(\delta>0\) and \(|X|>R\),
\[
  \frac{|w|^2}{|X|^2}\le (1+\delta)\frac{|w_0|^2}{|X|^2}
               +(1+1/\delta)R^{-2}|v-v_0|^2 .
\]
Let \(R\) tend to infinity and \(\delta\) to zero. This proves
the full lower bound.

\medskip
\noindent\emph{Sharpness.}
For this last calculation use the complex coordinates of
\eqref{matrix}, in which \(2\det X=\sum_{j=1}^4 z_j^2\), and use
\(\rho=|X|\). On the real and imaginary parts of \(z\) define
\(A_1(a,b)=(a,-b)\), \(A_2(a,b)=(b,a)\).
Let \(Z_i=D\Psi[A_i X]\) and set
\[
 P_X=\rho^{-2}\sum_i A_i X\otimes A_i X,\qquad
 B_X=\rho^{-2}\sum_i(X\cdot A_i X)A_i .
\]
Write \(P,P_0,B\) for the spherical averages of
\(\rho^2 P_X[D\Psi],\rho^2(I-P_X)[D\Psi],\rho^2 B_X[D\Psi]\),
as functions of \(\tau=\log\rho\). Here
\[
 M[D\Psi]=\sum M_{ij}\partial_i \Psi\cdot\partial_j \Psi.
\]
The second variation is
\[
 Q_\Psi(v)=\int_{\R^8}\left(|Dv|^2-(1-f^2)|v|^2+2(\Psi\cdot v)^2\right)\,dX.
\]
With \(\chi\in C_c^\infty(\R)\), \(v_i=\rho^{-3}\chi(\tau) Z_i\),
one has
\begin{align*}
 \frac{\sum_i Q_\Psi(v_i)}{|S^7|}
  &=\int \left((\dot\chi-\chi)^2 P+4\chi^2(P_0+B)
                                +(2\chi^2-2\chi\dot\chi)B\right)\,d\tau,\\
 \frac1{|S^7|}\sum_i\int\frac{|v_i|^2}{\rho^2}\,dX
  &=\int \chi^2P\,d\tau .
\end{align*}
Indeed, the linearized operator applied to \(Z_i\) equals
\(-2 A_i:D^2\Psi\). For a radial multiplier \(\psi\), integration
by parts using \(A_i^2=I,\ \tr A_i=0\) gives
\[
 Q_\Psi(\psi Z_i)=\int\left(
 ((\psi')^2+4\psi\psi'/\rho)|Z_i|^2+2\psi^2|D\Psi|^2
 -\frac{2\psi\psi'}{\rho}(X\cdot A_i X)A_i[D\Psi]\right)\,dX.
\]
Substitution proves the formulas.

We verify \(P=12\tau+O(1)\), \(P_0=O(1)\), \(B=O(1)\).
In the singular value variables \(\rho^2=t^2+s^2\),
the spherical density in \(s\) is
\(12s(t^2-s^2)^2/\rho^6\) on \(0<s<\rho/\sqrt2\).
We have \(|Df|\le C/(1+s^2)\) there. For bounded \(s\)
use the bounded gradient of \(\Psi\). For large \(s\) compare
\(\Psi\) with \(\zeta=\det X/|\det X|\) on unit balls.
The modulus difference \(1-f\) and the equation residual of
\(\zeta\) are bounded by \(C/s^2\) by \eqref{bound} and
\(|D\zeta|^2=h\), \(\Delta\zeta=-h\zeta\).
The interior gradient estimate gives the stated bound,
since \(|Df|\le|D(\Psi-\zeta)|\).
Thus \(\rho^2|Df|^2\) has bounded spherical average.
The phase gradient is in the range of \(P_X\). Its contribution
to \(P\) is
\[
  12\int_0^{\rho/\sqrt2}
       \frac{(t^2-s^2)^2}{\rho^2 t^2s}\,f^2\,ds
                       =12\log\rho+O(1)
\]
by \eqref{bound}. For \(B\) observe that
\(\|B_X\|=2ts/\rho^2\) by anticommutation, so even the
absolute contribution of the phase gradient has bounded
average, by the same integral with this extra factor.
These computations give all three bounds.

Take \(\chi(\tau)=\chi_0(\tau/H)\) for a fixed nonzero
smooth cutoff supported in \(1<\tau/H<2\).
For \(N_i=\int_{\R^8}|v_i|^2\rho^{-2}\,dX\) these identities give
\[
 cH^2\le\sum_i N_i\le CH^2,\qquad
 \min_{i:N_i>0}\frac{Q_\Psi(v_i)}{N_i}
 \le \frac{\sum_iQ_\Psi(v_i)}{\sum_i N_i}=1+O(H^{-1}).
\]
The supports lie in \(\{\rho>\e^H\}\). By \eqref{gap},
\(2\Delta_\Psi(\lambda v_i)/\lambda^2\to Q_\Psi(v_i)\)
as \(\lambda\to0\) for fixed \(H\). Sending \(H\to\infty\)
proves the reverse inequality in \eqref{optimal}.
\hfill\(\square\)

\medskip
\noindent\emph{Proof of Corollary~\ref{interval}.}
Let \(u(x,y)=v(x)\) on \(\R^d\times\R^k\), \(k\ge1\).
For a compact variation \(\varphi\) supported in \(B\times B'\),
Fubini's theorem gives
\[
 E(u+\varphi,B\times B')-E(u,B\times B')
 =\int_{B'}\!\left[E(v+\varphi(\cdot,y),B)-E(v,B)\right]\,dy
     +\frac12\int_{B\times B'}|D_y\varphi|^2\,dx\,dy .
\]
Thus minimality passes to the extension. Conversely, suppose
\(E(v+\psi,B)<E(v,B)\). Take \(\varphi(x,y)=\psi(x)\chi_L(y)\),
where \(\chi_L=1\) on \(B_L^k\), \(\chi_L=0\) outside \(B_{L+1}^k\)
and \(|D\chi_L|\le2\). For \(B'=B_{L+2}^k\) the difference above is
\[
 \omega_k L^k\big(E(v+\psi,B)-E(v,B)\big)
          +O_{v,\psi}(L^{k-1})<0
 \qquad\text{for large }L .
\]
The error follows from \(v,\psi\in H^1(B)\cap L^4(B)\).
The growth hypothesis passes in both directions since
\[
 \omega_k (R/2)^k E(v,B_{R/2}^d)
     \le E(u,B_R^{d+k})\le \omega_k R^k E(v,B_R^d).
\]
Extend from dimension two or three to four and apply
Theorem~\ref{finite}. Every added direction is tangent to the
zero plane in the nonconstant case. Restriction to four variables
proves the last assertion. For \(n=8+k\), the extension in
Theorem~\ref{eight} has limiting measure
\((\Hs^6\restr\Vc)\otimes\mathcal L^k\), with
\[
 \int_{B_1^k}2\omega_6(1-|y|^2)^3\,dy=2\omega_{6+k},
 \qquad \operatorname{Sing}(\Vc\times\R^k)=\{0\}\times\R^k .
\]
\hfill\(\square\)

\appendix
\section{Joining two maps in a thin layer}\label{append}
\rh{Interpolation between traces}

In the proof of Proposition~\ref{local} we have to compare two
sequences with different traces. On a collar of a cube their
limiting currents and normalized phase gradients agree. We show
that we can join the maps inside this collar with energy
\(o(L_k)\) in the successive limits.

Let \(\eps_k\downarrow0\), \(L_k=|\log\eps_k|\), and
\(Q_r=(-r,r)^n\) in dimension \(n\ge3\). We use the filling norm
of \cite[Section 2.5]{ABO}, in which a small current is the
boundary of a current of small total variation.

\begin{lemma}\label{join}
Let \(a_k,b_k\) be smooth maps into the closed unit disk on a
neighborhood of \(\overline{Q}_{r+2\delta}\), with combined energy
\(O(L_k)\) there, where \(0<2\delta<r\). Suppose that on
\(A=Q_{r+2\delta}\setminus\overline Q_{r-2\delta}\),
\[
 \alpha_k=j(a_k)-j(b_k),\qquad
 \alpha_k/\sqrt{L_k}\weak0\ \text{in }L^2(A),\qquad
 d\alpha_k=d\beta_k,\quad |\beta_k|(A)=o(1)
\]
for forms \(\beta_k\) of degree one with measure coefficients. If \(a_k\) minimizes for
its own trace on interior subcubes, then
\[
 \limsup_k\frac{E_{\eps_k}(a_k,Q_{r-\delta})}{L_k}
 \le \limsup_k\frac{E_{\eps_k}(b_k,Q_{r+\delta})}{L_k}.
\]
\end{lemma}

\begin{proof}
Work on the smaller collar \(A'\) obtained by replacing \(2\delta\)
by \(3\delta/2\). There are smooth real functions \(\phi_k\) on \(A'\)
such that
\begin{equation}\label{lift}
 \|\alpha_k-d\phi_k\|_{L^1(A')}=o(1),\qquad
 \|\phi_k\|_{L^1(A')}=o(\sqrt{L_k}).
\end{equation}
Choose mollifiers \(\rho_k\) supported in \(B_{\delta/4}\) with
\(\|\rho_k*\alpha_k-\alpha_k\|_{L^1(A')}=o(1)\). Recall that
\(A'\) is simply connected. Since \(d(\alpha_k-\beta_k)=0\), we can take
\[
 d\phi_k=\rho_k*(\alpha_k-\beta_k),\qquad
 \int_{A'}\phi_k\,dx=0,\qquad
 \|\alpha_k-d\phi_k\|_{L^1(A')}\le o(1)+|\beta_k|(A)=o(1).
\]
By Poincar\'e's inequality and compactness in \(L^1\),
\[
 \left.
 \begin{aligned}
 \sup_k\|\phi_k/\sqrt{L_k}\|_{W^{1,1}(A')}&<\infty,\\
 d\phi_k/\sqrt{L_k}&\to0\quad\text{in distributions}
 \end{aligned}
 \right\}
 \ \Longrightarrow\
 \phi_k/\sqrt{L_k}\to0\quad\text{in }L^1(A').
\]

Divide each face of \(\partial Q_r\) into cubes of side
\(h=2r/N\), with \(N\) fixed for now. Translate the whole grid by
\(y\in Q_\delta\). For \(1\le d\le n-1\), write \(A_d\) for the sum
of the two tangential energies on the faces of dimension \(d\), counted once.
We can choose a translation \(y=y_k\) so that, simultaneously,
\begin{align}
 A_d&\le C_{r,\delta} h^{d-(n-1)}L_k ,
 \label{grid}\\
 \sum_e\int_e|\alpha_k-d\phi_k|\,ds&=o(1),\qquad
 \max_{p\ {\rm vertex}}|\phi_k(p)|=o(\sqrt{L_k}).\label{edge}
\end{align}
Indeed, the total volume in dimension \(d\) of the grid faces is
\(O_r(h^{d-(n-1)})\). Fubini's theorem gives the bound in
\eqref{grid} in average. For fixed \(h\), \eqref{lift} gives the
other two estimates in average. Markov's inequality gives all
three bounds on one grid. Constants in \eqref{grid} are independent
of \(h\). All small errors below are taken first as \(k\to\infty\)
with \(h\) fixed.

On each edge \(e\), both moduli tend uniformly to one. Indeed, by
\eqref{grid} and the one-dimensional Sobolev inequality we have
\[
 \|1-|a_k|^2\|_\infty^2
 \le h^{-1}\|1-|a_k|^2\|_2^2
      +4\|1-|a_k|^2\|_2\|a_k'\|_2
 \le C_h\eps_k L_k=o(1),
\]
and likewise for \(b_k\). The differential of the argument of
\(a_k\overline b_k\) is
\[
 \gamma_k=\frac{j(a_k)}{|a_k|^2}-\frac{j(b_k)}{|b_k|^2}.
\]
On the edge graph \(G\), by \eqref{edge} and the inequality of
Cauchy and Schwarz, we have
\[
 \begin{aligned}
 \|\gamma_k-d\phi_k\|_{L^1(G)}
 &\le\|\gamma_k-\alpha_k\|_{L^1(G)}+o(1)
 \le C_h\eps_k L_k+o(1)=o(1),\\
 \int_\sigma\gamma_k&=\int_\sigma(\gamma_k-d\phi_k)\in2\pi\Z\cap(-\pi,\pi)
 =\{0\}
 \end{aligned}
\]
for every simple cycle \(\sigma\) and all large \(k\). Take a
continuous argument \(\theta_k\) with \(|\theta_k(p_0)|\le\pi\)
at one vertex. Integrating along paths, we obtain
\[
 \max_p|\theta_k(p)|\le\pi+2\max_p|\phi_k(p)|
 +\|\gamma_k-d\phi_k\|_{L^1(G)}=o(\sqrt{L_k}),
\]
where the maxima are over the vertices.

Let us now join the traces on \(\partial(Q_r+y_k)\times[0,h]\).
On \(e\times[0,h]\) put
\[
 W(x,t)=\left[\left(1-\frac th\right)|a_k|+\frac th|b_k|\right]
    \frac{b_k}{|b_k|}\exp\left(\mathrm i\left(1-\frac th\right)\theta_k\right).
\]
These maps agree on vertical edges. Observe that for \(x\in e\)
the interpolated modulus lies between \(|a_k(x)|\) and
\(|b_k(x)|\). Since the radial potential decreases on
\([0,1]\), we have pointwise
\[
 V_{\eps_k}(W(x,t))
   \le V_{\eps_k}(a_k(x))+V_{\eps_k}(b_k(x)).
\]
The tangential derivative is bounded by \(C(|a_k'|+|b_k'|)\).
For the potential and the vertical derivative we use, at either
end \(p\) of \(e\),
\[
 \begin{aligned}
 \int_{e\times(0,h)}V_{\eps_k}(W)\,ds\,dt
 &\le h\int_e\big(V_{\eps_k}(a_k)+V_{\eps_k}(b_k)\big)\,ds,\\
 \int_e\theta_k^2\,ds&\le 2h\theta_k(p)^2+2h^2\int_e|\theta_k'|^2\,ds .
 \end{aligned}
\]
Consequently, for the sum \(B_1\) of the rectangle energies,
\[
 \frac1h\sum_e\int_e(|a_k|-|b_k|)^2\,ds\le C_h\eps_k^2 L_k,
 \qquad B_1\le ChA_1+o_h(L_k).
\]

For each face \(F\) of dimension \(d\ge2\), extend the prescribed map on
the boundary of \(F\times[0,h]\) constantly on rays from the center.
The end faces carry the original maps, and the sides have been
filled in the preceding step. In dimension \(d+1\ge3\) this is an
\(H^1\) extension. Radial integration of the squared gradient
uses \(\int_0^1 s^{d-2}\,ds<\infty\), and the potential uses
\(\int_0^1 s^d\,ds\). Summing gives
\[
 B_d\le C_n h(A_d+B_{d-1}),\qquad
 B_{n-1}\le C_{r,\delta} hL_k+o_h(L_k)
\]
by \eqref{grid}. Here \(B_d\) sums the energies on the prisms
over all faces of dimension \(d\).

Use \((x,t)\mapsto y_k+(1-t/r)(x-y_k)\) to put this layer inside
\(Q_r+y_k\). For \(h<r/2\) this map and its inverse have uniformly
bounded Lipschitz constants. Fill the remaining cube with \(b_k\)
contracted about \(y_k\) by \(1-h/r\). Its gradient and potential
energies are multiplied by \((1-h/r)^{n-2}\) and \((1-h/r)^n\).
Minimality with \(a_k\), using
\(Q_{r-\delta}\subset Q_r+y_k\subset Q_{r+\delta}\), gives the
assertion on letting \(k\to\infty\) and then \(h\downarrow0\).
\end{proof}

\section*{Acknowledgements}
Yong Liu was supported by the National Natural Science Foundation of
China under Grant No.~12471204. Leiga Zhao was supported by the National Natural Science Foundation of
China under Grant No.~12571112.

The authors used  ChatGPT 6.2 during the exploration of the proof.  The authors independently worked and verified all theorem statements and  proofs and take full responsibility for the contents of the paper.

\rh{References}

\end{document}